\documentclass[10pt]{article}
\usepackage{fontspec}
\DeclareMathSizes{10}{10}{8}{6}
\usepackage[letterpaper,margin=1in,includeheadfoot,headheight=14pt,headsep=8pt,footskip=20pt]{geometry}
\usepackage[cmex10]{amsmath}
\usepackage{amssymb,amsthm,mathtools}
\usepackage{array,booktabs,enumitem,xcolor,fancyhdr}
\usepackage[unicode,hyperfootnotes=false,bookmarksnumbered,bookmarksopen=false,bookmarksdepth=2]{hyperref}
\definecolor{Ink}{gray}{0}
\definecolor{Sea}{gray}{0}
\definecolor{Grey}{gray}{0}
\definecolor{Rule}{gray}{0.55}
\hypersetup{colorlinks=true,linkcolor=Sea,citecolor=Sea,urlcolor=Sea,
pdftitle={Quartic frequency shifts and polynomial lifespans for periodic deep-water gravity waves},pdfsubject={Long-time dynamics of periodic gravity water waves},pdfkeywords={Periodic gravity waves, long-time existence, quartic Birkhoff normal form, small divisors, modified energies},pdfauthor={Bing He, Huasong Xiao, Junfei Cao}}
\newtheoremstyle{paper}{6pt}{5pt}{\normalfont}{}{\color{Ink}\bfseries}{.}{0.6em}{}
\theoremstyle{paper}
\newtheorem{theorem}{Theorem}[section]
\newtheorem{proposition}[theorem]{Proposition}
\newtheorem{lemma}[theorem]{Lemma}
\newtheorem{corollary}[theorem]{Corollary}

\numberwithin{equation}{section}
\setlist{itemsep=2pt,topsep=4pt,parsep=2pt,leftmargin=2em}
\allowdisplaybreaks[2]
\fancypagestyle{opening}{\fancyhf{}
\fancyfoot[C]{\small\color{Ink}\thepage}}
\usepackage{mathrsfs}

\makeatletter
\renewcommand\section{\@startsection{section}{1}{0pt}{-13pt plus -2pt minus -2pt}{7pt}{\normalfont\Large\bfseries\color{Ink}\raggedright}}
\renewcommand\subsection{\@startsection{subsection}{2}{0pt}{-11pt plus -2pt minus -2pt}{5pt}{\normalfont\large\bfseries\color{Sea}\raggedright}}
\renewcommand\subsubsection{\@startsection{subsubsection}{3}{0pt}{-9pt}{4pt}{\normalfont\normalsize\bfseries\color{Ink}\raggedright}}
\renewcommand\paragraph{\@startsection{paragraph}{4}{0pt}{-7pt plus -2pt minus -2pt}{-0.65em}{\normalfont\normalsize\bfseries}}

\renewcommand{\l@section}{\@dottedtocline{1}{1em}{2.65em}}
\newcommand*\l@division[2]{\par\addvspace{6pt}\noindent{\color{Sea}\bfseries #1}\par\nobreak}
\newcommand*{\toclevel@division}{0}
\makeatother
\newcommand{\division}[2]{%
 \par
 \ifdim\dimexpr\pagegoal-\pagetotal\relax<9\baselineskip\clearpage\fi
 \addvspace{16pt}\phantomsection
 \addcontentsline{toc}{division}{#1\texorpdfstring{\ }{ }#2}
 \noindent{\color{Sea}\bfseries\large #1\ #2}\par\nobreak
 \vspace{-3pt}\noindent{\color{Rule}\rule{\linewidth}{0.6pt}}\par\nobreak}
\newcommand{\frontheading}[2]{\par\phantomsection\section*{#1}\markboth{#1}{}\addcontentsline{toc}{section}{#2}}
\newcommand{\doclabel}[1]{\par\noindent{\small\color{Sea}\bfseries #1}\par\nobreak\smallskip}
\newcommand{\keepheading}{\par\ifdim\dimexpr\pagegoal-\pagetotal\relax<6\baselineskip\newpage\fi}

\newcommand{\tocpart}[1]{\phantomsection\addcontentsline{toc}{division}{#1}}
\newtheorem*{fullB}{Theorem A}
\newtheorem*{polyP}{Theorem B}

\begin{document}
\setlength{\abovedisplayskip}{7pt plus 2pt minus 2pt}
\setlength{\belowdisplayskip}{7pt plus 2pt minus 2pt}
\setlength{\abovedisplayshortskip}{3pt plus 2pt}
\setlength{\belowdisplayshortskip}{4pt plus 2pt minus 1pt}
\thispagestyle{opening}
\pdfbookmark[1]{Quartic frequency shifts and polynomial lifespans for periodic deep-water gravity waves}{title}
\begin{center}
{\LARGE\bfseries\color{Ink}Quartic frequency shifts\\[2pt]
and polynomial lifespans\\[2pt]
for periodic deep-water gravity waves\par}
\vspace{9pt}
{\large\bfseries Bing He \quad Huasong Xiao \quad Junfei Cao\textsuperscript{*}\par}
\vspace{5pt}
{\small School of Mathematics, Guangdong University of Education, Guangzhou 510303, China\par}
\vspace{3pt}
{\small \textsuperscript{*}Corresponding author: \href{mailto:jfcaomath@163.com}{jfcaomath@163.com}\par}
\end{center}
\begin{abstract}
We consider two-dimensional gravity waves of infinite depth with
a fixed spatial period and no surface tension. For data of size
\(\varepsilon\) we give a finite nonresonance criterion on the
Fourier intensities that guarantees a lifespan of at least
\(c\varepsilon^{-5}\). For data satisfying this criterion the result
answers Berti's question \(P_{2,4}\) at the scales
\(\varepsilon^{-4}\) and \(\varepsilon^{-5}\). The phases are
arbitrary, and the estimate is uniform over all high-frequency tails
within a prescribed Sobolev ball. Under either of two product laws,
almost every profile satisfies the criterion at all sufficiently small
amplitudes, with constants depending on the profile. The proof controls
the drift of the quartic frequency shifts and uses an energy weight
that is constant on moving intervals around possible resonances.

For each fixed integer \(N\ge5\) we also prove a lifespan bound
\(c_N\varepsilon^{-N}\) on open sets near profiles supported on positive
modes with distinct squarefree parts. The regularity depends on \(N\).
Positive quadratic forms control the interactions within resonant blocks.
For fixed profiles on positive squarefree modes the admissible amplitudes
have density one at zero. Allowing the center to vary gives open sets
at every sufficiently small amplitude.
\end{abstract}
\begingroup
\renewcommand{\thefootnote}{}
\footnotetext{\par
\textit{Funding.} Supported by the National Natural Science Foundation of China
(Grant No.~12471176).}
\endgroup

\section*{Introduction}\phantomsection\addcontentsline{toc}{section}{Introduction}
We study the lifespan of small periodic solutions of the
two-dimensional gravity water-wave equations in infinite depth.
At fixed period the linear frequencies admit nontrivial four-wave
resonances, but the corresponding interaction coefficients vanish.
As Dyachenko and Zakharov \cite{DZ} and Craig and Worfolk \cite{CW}
showed, the quartic normal form preserves each action, the squared
modulus of a normal form coordinate. Berti, Feola and Pusateri
\cite{BFP} justified the reduction and proved stability up to time
\(c\varepsilon^{-3}\) for all sufficiently small, regular data.

The first possible transfer of energy between actions in this
normal form occurs at degree five. Berti \cite[\S\,2.2, \(P_{2,4}\)]{Berti}
asked whether one could use the quartic Hamiltonian to obtain longer
lifespans after excluding some initial data. Theorem~A gives a finite
criterion for both times he specifies, \(\varepsilon^{-4}\) and
\(\varepsilon^{-5}\). It imposes no condition on the phases and
only a norm bound on the high-frequency tail.

\begin{center}\small
\renewcommand{\arraystretch}{1.12}
\begin{tabular}{@{}l>{\raggedright\arraybackslash}p{0.37\linewidth}>{\raggedright\arraybackslash}p{0.28\linewidth}l@{}}
\toprule
Result & Condition on the data & Energy estimate & Time\\
\midrule
\hyperref[main:A]{Theorem A} &
Finite test on intensities in both directions &
Moving intervals of constant weight &
\(c\varepsilon^{-5}\)\\
\hyperref[main:B]{Theorem B} &
Positive squarefree modes in the leading profile &
Quadratic forms on resonant blocks &
\(c_N\varepsilon^{-N}\)\\
\bottomrule
\end{tabular}
\end{center}
In Theorem~B we fix \(N\) before choosing the regularity and the
neighborhoods. Almost global existence for general small data is
the separate question \(P_{2,3}\).

\clearpage
\pdfbookmark[1]{Contents}{contents}
\begingroup\small\linespread{1.02}\selectfont\setlength{\parskip}{0pt}
\tableofcontents
\endgroup

\medskip
\doclabel{A five-wave resonance}
Write \(v_j\) for the complex normal form coordinate at signed mode
\(j\ne0\), with a bar denoting conjugation. Consider the interaction
\(v_1^2v_{16}\bar v_9^2\) \cite{DLZ}. Its momentum and linear
frequency mismatch both vanish,
\[
 2+16-2\cdot9=0,\ 2+\sqrt{16}-2\sqrt9=0.
\]
Its Hamiltonian coefficient is nonzero (Appendix~\ref{resonance:sec}).
In the quartic frequency mismatch the coefficient of \(|v_1|^2\)
is \((1+16-18)/\pi=-1/\pi\). With the other actions fixed, at
most one value of \(|v_1|^2\) leaves the interaction resonant.
The difficulty lies in keeping this gap open as the actions evolve,
uniformly over the untested modes.

\medskip
\doclabel{The equations and the size of a solution}
Take horizontal period \(2\pi\), unit gravity and zero surface tension. The velocity potential is harmonic in the fluid domain \(y<\eta(t,x)\), has finite Dirichlet energy per period and has trace \(\psi(t,x)\) on the free surface. Both the elevation \(\eta\) and the trace \(\psi\) are real and have mean zero on \(\mathbb T=\mathbb R/(2\pi\mathbb Z)\). Let \(G(\eta)\) be the Dirichlet--Neumann operator, the outward normal derivative multiplied by the arclength density. The graph equations are
\[
 \partial_t\eta=G(\eta)\psi,\ \partial_t\psi=-\eta-\tfrac12\psi_x^2+
       \frac{(G(\eta)\psi+\eta_x\psi_x)^2}{2(1+\eta_x^2)}
       \pmod{\mathbb R}.
\]
The potential is defined up to a function of physical time \(t\).
The zero-mean convention fixes that freedom. For the expansion
of the Dirichlet--Neumann operator about a flat interface see
Craig and Sulem \cite{CS}, and for analyticity see \cite{BMV}.

Write \(u_j\) for the coefficient of \(e_j(x)=e^{ijx}/\sqrt{2\pi}\).
Thus \(\bar u_j=\overline{u_j}\), whereas \((\bar u)_j=\bar u_{-j}\).
The multiplier \(|D_x|^b\) has symbol \(|j|^b\) off zero and vanishes at zero.
On the mean-zero space \(H^r_0=H^r_0(\mathbb T;\mathbb C)\) use
\(\|u\|_r^2=\sum_{j\ne0}|j|^{2r}|u_j|^2\). Combine the two real data into
\[
 w=\frac{|D_x|^{-1/4}\eta+i|D_x|^{1/4}\psi}{\sqrt2}.
\]
For \(j>0\) the two coordinates \(w_j,w_{-j}\) can be prescribed separately.
Let \(\Pi_E\) project onto the Fourier modes in \(E\).
We call the low-frequency Fourier projection \(\Pi_{\le F}w\)
onto \(0<|j|\le F\) the prefix and write \(\Pi_{>F}w\) for the tail.
At the surface the vertical velocity is
\(B_{\rm v}=(G(\eta)\psi+\eta_x\psi_x)/(1+\eta_x^2)\)
and the horizontal velocity is \(V_{\rm h}=\psi_x-\eta_xB_{\rm v}\).
Section~\ref{balanced:sec} constructs \(g\) from the conformal interface
derivative and velocity. Both theorems control
\[
 \mathcal N_R=\|g\|_R+\|\eta\|_{R+1}+\|\psi\|_{R+1}
                   +\|V_{\rm h}\|_R+\|B_{\rm v}\|_R.
\]
With \(r_p=R+7/4\), the hypothesis \(w(0)\in H^{r_p}_0\) amounts to
\(\eta(0)\in H^{R+3/2}_0\) and \(\psi(0)\in H^{R+2}_0\). The change of coordinates uses this extra regularity before we estimate \(\mathcal N_R\).
Uniqueness holds among small graphs with both components continuous
in time in \(H^{R+1}_0\) (Theorem~\ref{balanced:main}).
\frontheading{The quintic time scale for full-spectrum data}{Theorem A. The quintic time scale for full-spectrum data}\label{main:A}
The two signs of the mode index distinguish directions of propagation.
We impose no symmetry or sparsity condition.

\doclabel{The frequency shift}
In action variables \(J=(J_j)_{j\ne0}\), the quartic normal form is
\(\tfrac12 J\cdot\mathsf B J\). Its derivative \(\mathsf B J\) gives
the corrections to the linear frequencies \(\sqrt{|j|}\).
For a monomial in \(v,\bar v\), let \(\nu_j\) count the occurrences
of \(v_j\) minus those of \(\bar v_j\). We call \(\nu\) its net angle
and \(Q_\nu\) its momentum. With \(\mathbf1\) denoting an indicator,
set
\[
\begin{aligned}
 &\pi\mathsf B_{ij}=ij\min(|i|,|j|)-\tfrac12|i|^3\mathbf1_{i=j},\ i,j\in\mathbb Z\setminus\{0\},\\
 &Q_\nu=\sum_j j\nu_j,\ D_\nu(J)=\nu\cdot\mathsf B J-Q_\nu\pi^{-1}\sum_j j|j|J_j .
\end{aligned}
\]
For zero momentum, \(D_\nu\) is the quartic mismatch in the example
above. For a group of low modes carrying momentum to a high mode,
the subtraction removes the common transport velocity multiplied
by \(Q_\nu\).

\medskip
\doclabel{The finite nonresonance criterion}
Fix \(B_0\ge1\), \(\gamma>0\) and \(0<\varepsilon\le1\). Set
\[
 R=100000,\ r_p=R+7/4,\ d=2R+42,\ L=\lfloor\varepsilon^{-1/2048}\rfloor .
\]
These choices are sufficient. The cutoff must grow fast enough
to control the tail and slowly enough to allow a second division.
For example, \(x/2\le L\le x\), with \(x=\varepsilon^{-1/2048}\), gives
\[
 \varepsilon^3 L^{-4096}\le 2^{4096}\varepsilon^5,\
 \varepsilon L^{735}\le\varepsilon^{1313/2048}.
\]
See Sections~\ref{source:return} and~\ref{high:inverse} and
Lemma~\ref{kernel:neutral}. The test is asymptotic, since \(L\ge2\)
only for \(\varepsilon\le2^{-2048}\). We do not optimize \(R\) or \(L\).

Let \(\mathfrak N_L\) consist of the integer sequences \(\nu\)
supported on \(0<|j|\le L\) with \(0<\|\nu\|_{\ell^1}=\sum_j|\nu_j|\le10\).
Put \(k_\nu=\min_{\nu_j\ne0}|j|\). For a profile \(a=(a_j)_{j\ne0}\) set
\(a^{[L^2]}=\Pi_{\le L^2}a\), \(J^{[L^2]}_j=|a^{[L^2]}_j|^2\).
Require
\[
 \|a^{[L^2]}\|_{r_p}\le B_0,\ k_\nu^d|D_\nu(J^{[L^2]})|\ge4\gamma
\ (\nu\in\mathfrak N_L).
\]
The dependence on \(k_\nu\) comes from a triangular structure.
All actions with \(|j|<k_\nu\) drop out of \(D_\nu\).
For \(|j|=k_\nu\) the coefficient of \(J_j\) is
\(-\nu_j|j|^3/(2\pi)\), even if both signs occur.
Thus at least one of the first active actions has a nonzero slope.
\begin{fullB}
There exist \(\delta,c,C,\varepsilon_0>0\) such that, for every \(0<\varepsilon\le\varepsilon_0\) and every prefix passing the test, all data
\[
\begin{aligned}
 &w(0)=\varepsilon(a^{[L^2]}+b_{\rm in}+f),\ b_{\rm in}=\Pi_{\le L^2} b_{\rm in},\ f=\Pi_{>L^2}f,\\
 &\|b_{\rm in}\|_{r_p}\le\delta L^{-83/2},\ \|f\|_{r_p}\le B_0
\end{aligned}
\]
give rise to a unique small classical graph solution satisfying
\[
 \boxed{|t|\le c\varepsilon^{-5},\ \mathcal N_R(t)\le C\varepsilon.}
\]
The constants depend only on \(B_0,\gamma\), the regularity and the fixed cutoffs.
\end{fullB}
Strict inequalities in the two perturbation bounds give an open
cylinder in \(H^{r_p}_0\). Its physical radii are
\(\varepsilon\delta L^{-83/2}\) (of order \(\varepsilon^{1+83/4096}\))
and \(\varepsilon B_0\). To test a given datum, take
\(a^{[L^2]}=\varepsilon^{-1}\Pi_{\le L^2}w(0)\) and \(b_{\rm in}=0\).
The tail may depend on the prefix.

\medskip
\doclabel{Open neighborhoods at every small amplitude}
Choose the \(a_j\) independently, uniformly on centered disks or
according to centered circular complex Gaussian laws, with squared
radii or second moments \(\rho_j=|j|^{-2r_p-1}(1+\log |j|)^{-2}\).
For any \(0<\xi<1\) one choice of \(B_0,\gamma\) works for all
integer \(L\ge1\) on a set of probability at least \(1-\xi\).
Corollary~\ref{lifespan:prob} gives balls of radius
\(\delta'\varepsilon^{1+83/4096}\) about \(\varepsilon a\) uniformly
on this set, and with profile-dependent constants almost surely. Increasing \(R\) permits any fixed exponent
greater than one (Corollary~\ref{lifespan:arbitrary}).

\frontheading{Polynomial time at a prescribed amplitude}{Theorem B. Polynomial time at a prescribed amplitude}\label{main:B}
Write a positive mode as \(j=u^2\operatorname{sf}(j)\), where
\(u\ge1\) is an integer and the squarefree part \(\operatorname{sf}(j)\)
may equal one. Modes of the same squarefree part have commensurate
linear frequencies. In the statements of the lifespan results, \(S\) denotes a set of physical modes.
For Theorem~B take \(S\) to be any set of positive squarefree integers,
possibly infinite, and call \(a=\Pi_S a\) a leading profile.

Write \(S_{\rm nf}^{[m]}\) for the map from normal form variables
to \(w\) through degree \(m\), with identity linear part and generators
of zero resonant part (Section~\ref{normal:sec}). Here the superscript
denotes degree, while on \(a^{[L^2]}\) it denotes a Fourier cutoff.

\begin{polyP}
Fix an integer \(N\ge5\), \(\beta>0\), \(0<\omega\le1/2\) and \(B\ge1\). There are finite regularity indices \(R=R(N,\beta)\) and \(t_0=t_0(N,\beta,\omega)\) and positive constants \(c,C,\varepsilon_0\). Set \(r_p=R+7/4\). For every leading profile with \(\|a\|_{t_0}\le B\) and every \(0<\varepsilon\le\varepsilon_0\), one can use a finite prefix of \(a\) to select a physical center \(p_\varepsilon\) such that
\[
 \operatorname{supp}p_\varepsilon\subset\{|j|\le F\},\ F=\lceil\varepsilon^{-\beta}\rceil,\ \|p_\varepsilon-S_{\rm nf}^{[N-3]}(\varepsilon a)\|_{R+2}
       \le C\varepsilon^{4-\omega}.
\]
All initial data satisfying
\[
 \|\Pi_{\le F}w(0)-p_\varepsilon\|_{r_p}\le B\varepsilon^{N-2},
\ \|\Pi_{>F}w(0)\|_{r_p}\le B\varepsilon
\]
give rise to a unique small classical graph solution with
\[
 \boxed{|t|\le c\varepsilon^{-N},\ \mathcal N_R(t)\le C\varepsilon .}
\]
The constants \(c,C,\varepsilon_0\) are uniform over the stated sets of leading modes, profiles and perturbations.
\end{polyP}
Theorem~\ref{centers:th} constructs the center.
Corollary~\ref{test:extend} relaxes the condition on \(S\) to injectivity
of \(\operatorname{sf}\) on \(S\subset\{1,2,\ldots\}\), for instance
\(S=\{4,18,75\}\) with parts \(1,2,3\). Only \(a\) is restricted
in support. The physical perturbations may occupy every mode.

For fixed \(a\ne0\) any \(j\) with \(a_j\ne0\) satisfies
\(|w_j(0)|\ge\varepsilon|a_j|/2\) throughout the family for small
enough \(\varepsilon\).

\medskip
\doclabel{Amplitude-dependent choice of the center}
The polynomial correction suppresses low-order forcing outside
\(S\). Theorem~B then adjusts small leading coefficients at each
\(\varepsilon\) to separate coupled frequencies. For \(N\ge6\) the
allowed displacement can exceed the prefix radius \(B\varepsilon^{N-2}\).

For a fixed profile on squarefree modes, without this adjustment,
Theorem~\ref{polynomial:th} gives time \(c\varepsilon^{-N}\)
for the data \eqref{polynomial:data} on a set \(E\) of amplitudes with

\[
 |(0,b)\setminus E|\le C b^{1+1/(N-3)} .
\]
Here \(|\cdot|\) denotes Lebesgue measure on the amplitude axis.
Thus \(E\) has density one at zero. In Theorem~B the center
may depend on \(\varepsilon\), and no amplitudes are removed.
Theorem~\ref{test:test} gives a finite test for prescribed physical data.

\medskip
\phantomsection\label{centers:apart}\doclabel{Comparison of the data classes}
Two disjoint resonant frequency pairs with the same squarefree part
prevent the centers in Theorem~B from satisfying the fixed margin
of Theorem~A as \(\varepsilon\to0^+\). We give the calculation in
Section~\ref{selection:angles}.

\frontheading{The role of quartic frequency shifts}{Method and relation to earlier work}
\doclabel{The gain required at degree five}
A quintic resonance can change an \(O(\varepsilon^2)\) action at
rate \(O(\varepsilon^5)\), exhausting the bound by time
\(\varepsilon^{-3}\). For the example above, a normalized mismatch
separated from zero supplies a divisor of order \(\varepsilon^2\).
Integration by parts gives boundary terms of order
\(\varepsilon^3\). Differentiating the reciprocal introduces a
squared divisor, against which the integral must still gain two powers
of \(\varepsilon\).

For semilinear Schrödinger equations on the circle, Bernier, Faou and
Grébert \cite{BFG} used rational normal forms with action-dependent
divisors to obtain stability on open sets for any prescribed polynomial
time. For water waves the change of variables itself can cost derivatives.
We therefore work at two levels of regularity. A polynomial
substitution at lower regularity gives the actions and the equations
for modes outside the leading set. The highest Sobolev norm is estimated
in the balanced variable \(g\) along the same solution. Sections
\ref{balanced:sec} and~\ref{normal:sec} justify this passage. In
particular no rational change of coordinates on the highest Sobolev
space is required.

\medskip
\doclabel{Theorem A. A resonance that moves with the actions}
The first nonzero column of \(D_\nu\) controls both the initial
gap and its evolution. Its slope bounds the probability of a small
gap (Section~\ref{selection:sec}). Its position \(k_\nu\) implies
that only the actions with \(|j|\ge k_\nu\) can affect the gap.
Section~\ref{actions:sec} estimates their increments simultaneously.

For a fixed integer shift \(q\ne0\) and \(n>|q|\), the linear gap
\[
 \sqrt{n+q}-\sqrt n=\frac{q}{\sqrt{n+q}+\sqrt n}
\]
can be as small as the nonlinear shift when \(n\) reaches order
\(\varepsilon^{-4}\). Below a suitable multiple of this scale the
gap controls division. Above it we modify the high-frequency energy
weight so that its frequency derivative vanishes across the intervals
where division could fail. These intervals may overlap. Their centers
follow a time average of the actions, whose slower variation controls
the time derivative of the weight. In both regions the two contributions
of transport must be paired before estimation to avoid losing a derivative.
Sections~\ref{source:sec}--\ref{high:sec} implement these cancellations.
Section~\ref{lifespan:sec} compares the energies at two times
on a common interval. On shorter intervals of length
\(o(\varepsilon^{-5})\), the strong norm varies by
\(o(\varepsilon)\) (Corollary~\ref{lifespan:variation}).

\medskip
\doclabel{Theorem B. Energy exchange within resonant blocks}
Even after the quartic shifts, exterior modes can exchange energy.
The squarefree parts confine this exchange to blocks of bounded size.
Freezing the coefficients gives forms
\(\tfrac35 I\le P_h\le\tfrac53 I\) on the blocks indexed by \(h\).
The bounds are independent of the number of blocks and of the
smallest nonzero leading amplitude (Section~\ref{polynomial:sec}).
In the energy recursion of Section~\ref{energy:sec}, the two largest
frequencies either enter the same substitution, reducing the weight
inherited from the previous step, or enter separately, allowing us
to pair the transport terms. Sections~\ref{centers:finite}
and~\ref{test:screen} construct centers and test prescribed data.

\medskip
\doclabel{Related results}
Wu \cite{Wu} exploits the quartic cancellation in physical space
and obtains time of order \(\varepsilon^{-3}\) under smallness
assumptions on a scaling-invariant norm and a higher norm, allowing
steep waves. For period \(2\pi L_0\), Deng, Ionescu and Pusateri
\cite[Theorem~1.2]{DIPfirst} obtain a deterministic lower bound
of order \(\varepsilon^{-3}\min(\varepsilon^{-3},L_0^{3/4})\)
under their Sobolev smallness condition. The gain up to
\(\varepsilon^{-6}\) uses a growing period. Their second paper
\cite{DIP} treats random data on large tori. Here the period is
fixed and randomness enters only in measuring the set of centers.

Berti, Maspero and Murgante \cite{BMM} obtain almost global existence
for a full-measure set of surface tensions. We fix the surface
tension at zero. Feola and Giuliani \cite{FG} construct linearly
stable quasiperiodic traveling waves for this equation. Our estimates
control nonlinear perturbations on open sets for finite times.

\medskip
\doclabel{The two regularity levels}
The local Cauchy theory of Alazard, Burq and Zuily \cite{ABZ} uses
a good unknown related to Alinhac's. Alazard and Delort \cite{AD}
control Sobolev norms by a paradifferential normal form, and Hunter,
Ifrim and Tataru \cite{HIT} construct modified energies in holomorphic
coordinates. Here the energy estimates also require bounds on how
the remainder changes when one large Fourier frequency varies.

The reduction of Berti, Feola and Pusateri \cite{BFP} identifies
the integrable quartic Hamiltonian. Its derivatives separate frequencies
that coincide at linear order. We estimate the drift of the actions at
lower regularity while controlling the energy of the same solution
at the highest regularity.

For Theorem~A we take \(R=100000\) and \(d=2R+42\). The first
row lists the two Sobolev indices used for the normal form. Each of
the remaining bounds is a power on one Fourier input and lies below
\(s-1=99485\), the exponent available for absolute summation.
\begin{center}
\small
\begin{tabular}{@{}lll@{}}
\toprule
Estimate & Required index or weight & Reference\\
\midrule
Weak normal form & \(s_+=R-130,\ s=R-514\) & \S\ref{actions:weak}\\
Action flux tail & \(82406\) & \eqref{actions:tail}\\
Low-frequency energy & \(44768+4006\) & \eqref{low:ba}\\
Second high-frequency division & \(\lceil2d/5\rceil+700\) & \eqref{high:slope}\\
\bottomrule
\end{tabular}
\end{center}
For instance, in the action flux estimate let \(n\) and \(m\) be
the largest and third largest frequency magnitudes. If \(n\le100m^2\),
assigning \(s-1\) derivatives to each of the two largest inputs leaves
at most \(2(d+3+128+40000-2(s-1))=82406\) powers of \(m\).
The gain of \(40000\) powers on the omitted tail is thus uniform
in the upper frequency cutoff.

\medskip
\doclabel{Proofs of the two lifespan bounds}
Theorems~\ref{balanced:main} and~\ref{normal:main} provide the
flow and finite normal form used in both proofs.
\begin{itemize}
\item For Theorem~A, Proposition~\ref{selection:all} transfers the
physical test to the initial actions. On a common interval,
Proposition~\ref{actions:main} bounds their drift and
Propositions~\ref{source:out}, \ref{low:main} and~\ref{high:main}
control the energy. Theorem~\ref{lifespan:th} checks the hypotheses of
these estimates on the same solution and improves both the norm
bound and the divisor margin before continuation.
\item For Theorem~B, Propositions~\ref{estimates:induct} and
\ref{estimates:limit} yield the strong estimate in
Proposition~\ref{energy:result}. Proposition~\ref{substitutions:joint}
combines it with the exterior estimate. For a fixed leading profile
Lemma~\ref{blocks:metric} constructs the forms on the frozen blocks.
At a prescribed amplitude Theorem~\ref{centers:th} adjusts the center
and repeats the construction with different weights.
Theorem~\ref{test:test} gives a test in physical coordinates.
\end{itemize}

\division{Part I}{The physical flow and its normal form}

\section{The balanced flow and the one-derivative gain}\label{balanced:sec}

We use holomorphic coordinates as in \cite{HIT} and differentiate
the full vector field in one high Fourier mode. Four paraproducts
account for the terms of orders \(1,1/2,0,-1/2\). For the remainder
we need both a derivative of smoothing and estimates for differences
in the high frequency. We prove these bounds on a common ball in
the low norm, with at most exponential growth in the Taylor degree.
In constructing the local flow we project the output only after
solving for the velocity.

\subsection{Spaces, notation and main estimates}

Let \(\alpha\) be the conformal boundary parameter. Use the orthonormal basis \(e^{ij\alpha}/\sqrt{2\pi}\) and the \(H^s\) weight \([j]^s=\max(1,|j|)^s\). Here \(|D|\) multiplies the \(j\)-th coefficient by \(|j|\). Write \(H^s_0\) for the mean-zero subspace and \(H^s_-\) for the strictly negative modes. Parameter and physical averages are denoted by \(\langle f\rangle\) and \(\langle f\rangle_x\). Let \(\mathcal H\) have symbol \(-i\operatorname{sgn}j\), set \(\Lambda=|D|^{1/2}\) and define \(\Lambda^{-1}\) to vanish at zero. Write \(\Pi_0 f=\langle f\rangle\) and use
\[
 P=(1-i\mathcal H)/2,\ \bar P=1-P,\ P_-=P-\tfrac12\Pi_0 .
\]
The first two operators each retain half the constant mode. Thus \(P^2=P-\Pi_0/4\), whereas \(P_-\) is the orthogonal projection onto strictly negative frequencies. In the left paraproduct below, \(f\) is the low-frequency coefficient and \(v\) the input carrying the higher frequency (the carrier). We set
\[
 (T_fv)_j=(2\pi)^{-1/2}\sum_{k+l=j}
 \chi\big(l/|k+l/2|\big) f_l v_k .
\]
The smooth real even cutoff \(\chi\) takes values in the unit interval, equals one on \(|t|\le1/32\) and vanishes on \(|t|\ge1/16\). Set it to zero when the denominator vanishes. On its support \(|l|\le2|k|/31\), so input and output have like signs and comparable magnitudes.

Let \(W,V\) have strictly negative frequencies and set \(Z_0=\Lambda V,\ J=1+W\). In this section \(J\) denotes the conformal derivative, \(W\) its perturbation from one and \(V\) the complex surface velocity in conformal coordinates. Write \(x\) for the physical horizontal coordinate and denote differentiation in \(\alpha\) by \(\partial\) or a subscript \(\alpha\). Set
\begin{equation}\label{balanced:data}
\begin{aligned}
 &F=P(V/\bar J-\bar V/J),\ b=P(V/\bar J)+\bar P(\bar V/J),\\
 &a=i\{\bar P(\bar V\,\partial V)-P(V\,\partial\bar V)\},\ B=(\partial V)/\bar J+(\partial\bar V)/J,\\
 &C=J/\bar J,\ D=(1+a)/J^2,\ \lambda=\sqrt{1+a}/|J|,\ A=C/\lambda,\ E=A^{-1}.
\end{aligned}
\end{equation}
Choose the branch of the square root that equals one at the origin. Here \(A\) denotes the balancing coefficient \(A_b\), distinct from the frequency threshold below. Put \(U=T_A Z_0\). The rotation from \((W,U)\) to \(g\) preserves each Sobolev norm. Set \(g_0=0\) and
\[
 g_j=(W-U)_j/\sqrt2\ (j<0),\ g_j=\overline{(W+U)_{-j}}/\sqrt2\ (j>0).
\]
On \((W,Z_0)\) use the following vector field, displaying \(V_t\) for comparison with physical velocity.
\begin{equation}\label{balanced:vf}
 W_t=-\partial(FJ),\ V_t=(iW-P\partial |V|^2)/J-F\partial V .
\end{equation}
Since \(b=F+\bar V/J\), introducing the material derivative \(D_t=\partial_t+b\partial\) gives the equivalent equations
\[
 D_tW=\partial\bar V-J\partial b,\ JD_t V=i(W-a).
\]
The second uses \(\bar V\partial V-P\partial|V|^2=-ia\). These equations preserve the support of the state in strictly negative frequencies, while coefficients may have constant terms. Compute \(A_t\) by \eqref{balanced:vf} and set \(U_t=T_{A_t}Z_0+T_A\Lambda V_t\). Rotation gives the full vector field \(\mathcal V(g)\).

Set
\[
 q=(D_t A)E-\tfrac12 b_\alpha-B,\ c=-\tfrac12 C E_\alpha-C_\alpha E,\ d=-\tfrac12 A D_\alpha .
\]
In the \((W,U)\) basis the four classes of paraproducts form the operator
\begin{equation}\label{balanced:P}
 \mathcal P_-=
 -T_b\partial\,{\rm Id}
 +iT_\lambda\Lambda\begin{pmatrix}0&1\\1&0\end{pmatrix}
 +\begin{pmatrix}-T_{b_\alpha}&0\\0&T_q\end{pmatrix}
 +\begin{pmatrix}0&T_c\\T_d&0\end{pmatrix}\Lambda^{-1}.
\end{equation}
Write \(\mathcal P(g)\) for its rotation and apply it to \(g\). The last two matrices give the terms \(\mathcal R_0\) and \(\mathcal R_{-1/2}\) of orders zero and minus one half. Inverting the balancing map means undoing the rotation and solving \(T_A Z_0=U\) for \(Z_0\) at fixed \(W\). This equation is nonlinear because \(A\) depends on \(V=\Lambda^{-1}Z_0\) through \(a\).

We use \(\mathbb N=\{1,2,\ldots\}\) and \(\mathbb N_0=\mathbb N\cup\{0\}\). Put \(x_+=\max(x,0)\). Write \(C^j H^r\) for \(C^j\) dependence on time with values in \(H^r\), with \(C=C^0\). A subscript \(\ge j\) on a Taylor expansion retains all degrees at least \(j\). In estimates, \(X\lesssim Y\) means \(X\le CY\) for a constant independent of the varying amplitudes and frequencies unless otherwise specified. A subscript records additional dependence, and \(X\asymp Y\) means both inequalities hold.

\begin{theorem}\label{balanced:main}
There is a constant \(\delta_*>0\) independent of regularity. For every \(r\ge3\), on the open set \(\{g\in H^r_0:\|g\|_3<\delta_*\}\) the inverse balancing map is real analytic at the same regularity and \(\mathcal V\) is real analytic into \(H^{r-1}_0\). The difference \(\mathcal R_{+1}(g)=\mathcal V(g)-\mathcal P(g)g\) is real analytic into \(H^{r+1}_0\). Let \(K_p\) denote its symmetric Taylor kernel of degree \(p\ge2\), normalized by \(1/p!\). If the two largest input magnitudes are \(n,m\) in decreasing order, then
\begin{equation}\label{balanced:kernel}
 |K_p|\le C^p m^2/n,\ \|(\mathcal R_{+1})_{\ge j}(g)\|_{r+1}
 \le C_{r,j}\|g\|_r\|g\|_3^{j-1}\ (j\ge2).
\end{equation}
The radius of analyticity depends only on the low norm. High-norm constants may depend on \(r\). See Proposition~\ref{analytic:series} and \eqref{balanced:tame} for the degree factors. For input frequencies \(k_i\) write \(\sum_{\rm low}\) for the sum omitting one input of largest magnitude. When \(n>512\sum_{\rm low}|k_i|\), fix all other inputs and the sign and component of the largest one. Before final projection the kernel extends to real values of the largest frequency magnitude and satisfies \(|\partial_n^h K_p|\le 2^h h!\, C^p m^2 n^{-1-h}\), with the same \(C\) for all \(p\ge2,\ h\in\mathbb N_0\). Estimate \eqref{balanced:kernel} holds unchanged under any final output multiplier of modulus at most one. Frequency derivatives exclude this multiplier. Segments used for finite differences must remain in the separated region.

For every integer \(R\ge8\) there exist \(r_R,\tau_R>0\) such that if \(\|g(0)\|_R\le r_R\), then on \([-\tau_R,\tau_R]\) there is a unique \(C H^R_0\cap C^1 H^{R-1}_0\) balanced solution. It recovers a small classical graph solution, unique among small graphs with both real components in \(C H^{R+1}_0\). Writing \(V_{\rm h}, B_{\rm v}\) for the physical horizontal and vertical surface velocities, we have
\[
 \|\eta\|_{R+1}+\|\psi\|_{R+1}
 +\|V_{\rm h}\|_R+\|B_{\rm v}\|_R\le C_R\|g\|_R.
\]
If \(\|g(t)\|_R\le r_R\) up to a finite endpoint, the solution extends past it. For sufficiently small \(w(0)\in H^{R+7/4}_0\) the balanced data depend continuously on \(w(0)\) and satisfy \(\|g(0)\|_R\le C_R\|w(0)\|_{R+7/4}\).
\end{theorem}

The derivative gain concerns the differentiated variables.
Lemma~\ref{gain:coarse} treats the inverse map, and
Lemma~\ref{limits:tails} separates the nonsmoothing terms.
We identify the kernels by polarization in \eqref{balanced:factor}
and sum them by Proposition~\ref{analytic:series}.
The top-order change of graph coordinates requires only continuity.

\keepheading
\subsection{Passage between physical graphs and conformal coordinates}\label{balanced:graph}

Using the surface velocities defined in the introduction,
write the graph equations as
\begin{equation}\label{balanced:ww}
 \eta_t=G(\eta)\psi,\ \psi_t=-\eta-\tfrac12\psi_x^2+\tfrac12(1+\eta_x^2)B_{\rm v}^2
 \pmod{\mathbb R}.
\end{equation}
We maintain \(\langle\eta\rangle_x=\langle\psi\rangle_x=0\).
For an irrotational flow the circulation over a horizontal period
below the interface is independent of depth. By Cauchy--Schwarz a
nonzero value would give infinite energy. This period generates the
fundamental group, so the potential is single-valued and periodic.
The additive gauge absorbs the Bernoulli constant.

\paragraph{Recovering the graph from the differentiated interface.}
Let \(\partial^{-1}\) denote the mean-zero primitive. With \(\xi=\partial^{-1}W\) and \(Q_*=\partial^{-1}(JV)\) set
\begin{equation}\label{balanced:means}
\begin{aligned}
 &\zeta=\xi-i\langle \Im\xi\,\Re W\rangle,\ Z=\alpha+\zeta=X+iY,\ \mathcal Q=Q_*-\langle\Re Q_*\,\Re W\rangle,\\
 &\eta\circ X=Y,\ \psi\circ X=\Re\mathcal Q .
\end{aligned}
\end{equation}
Since \(JV\) has strictly negative frequencies, \(Z_\alpha=J,\ \mathcal Q_\alpha=JV\). Equation \eqref{balanced:means} imposes \(\langle\Re\zeta\rangle=\langle\Im\mathcal Q\rangle=0\) and \(\langle Y X_\alpha\rangle=\langle\Re\mathcal Q\,X_\alpha\rangle=0\). The two pairs of averages use different measures.

Nonpositive modes extend holomorphically to the lower half-plane. If \(\|W\|_\infty<1/2\), Poisson extension preserves the bound. Integration along segments gives
\[
 \tfrac12|z_1-z_2|\le |Z(z_1)-Z(z_2)|
                   \le\tfrac32|z_1-z_2|.
\]
On the real-line cover, \(X_\alpha>1/2\) makes the boundary a graph. The image of the interior is connected and open. Injectivity makes it disjoint from the graph. Indeed \(\Im Z(-iy)\le-y+\|\zeta\|_\infty<\inf\eta\) for large \(y>0\), so the image lies below the graph. If \(Z(z_j)\) tends to a point strictly below it, \(|z_j|\le |Z(z_j)|+\|\zeta\|_\infty\) gives a convergent subsequence of preimages. Its limit cannot be on the real axis. The image is thus relatively closed below the graph and fills this domain. Conformal maps preserve Dirichlet energy. The real part of \(\mathcal Q\circ Z^{-1}\) gives the desired harmonic potential. In the lower half-plane only decaying exponentials are admissible for nonzero horizontal modes and only constants for the zero mode, so the trace determines it uniquely. Dividing complex derivatives and differentiating tangentially give
\begin{equation}\label{balanced:traces}
 V=(V_{\rm h}-iB_{\rm v})\circ X,\ G(\eta)\psi=B_{\rm v}-\eta_xV_{\rm h},\ \psi_x=V_{\rm h}+\eta_x B_{\rm v}.
\end{equation}
In the horizontal coordinate \(x\), \(V_{\rm h}=\phi_x|_{y=\eta}\) and \(B_{\rm v}=\phi_y|_{y=\eta}\). Here \(G(\eta)\psi\) is the flux per unit horizontal length. Inverting the last two equations, with \(p=\psi_x,\ a_g=\eta_x,\ g_\eta=G(\eta)\psi\), gives
\[
 V_{\rm h}=\frac{p-a_g g_\eta}{1+a_g^2},\ B_{\rm v}=\frac{g_\eta+a_g p}{1+a_g^2}.
\]

\paragraph{Recovering the parameter from the graph.}
First consider regularity under composition. For integer \(m\ge3\), if \(X=\mathrm{Id}+d_1\) with \(\|d_1\|_m\) sufficiently small, then \(u\mapsto u\circ X^{\pm1}\) is bounded on \(H^j\) for integers \(0\le j\le m\) and strongly continuous in \((u,d_1)\). At order zero use Jacobian bounds and smooth approximation. For higher orders we use the identities
\[
 (u\circ X)'=(u'\circ X)X',\ (u\circ X^{-1})'=(u'/X')\circ X^{-1}
\]
together with the fact that \(X',1/X'\) are bounded in \(H^{m-1}\) and hence act as uniformly bounded multipliers on \(H^j\) for \(0\le j\le m-1\), by the embedding into \(L^\infty\) at \(j=0\) and the one-dimensional Sobolev algebra property otherwise. Thus induction gives the asserted bounds and strong continuity, since each differentiation uses the preceding order of composition and continuous multiplication. Integrating along the segment between two displacements yields
\[
 \|u\circ X_1-u\circ X_2\|_j
 \le C_m\|u\|_{j+1}\|X_1-X_2\|_j,\ 1\le j\le m.
\]
For a small real graph \((\eta,\psi)\in (H^{m+1}_0)^2\), solve the following equations in an \(H^m\) ball
\[
 Y=\eta\circ X,\ X=\mathrm{Id}+\mathcal H Y .
\]
The preceding estimate gives contraction constant \(C_m\|\eta\|_{m+1}<1/2\). This restriction on graph data may depend on \(m\). The common radius in Theorem~\ref{balanced:main} concerns maps of the balanced variable \(g\). With \(f=\eta_x\circ X\) we have \((1-f\mathcal H)Y_\alpha=f\). The coefficient is small in \(H^m\), where the Neumann inverse gives the same solution as in \(H^{m-1}\). Hence \(Y\in H^{m+1}\) and depends strongly continuously on the graph. Set
\[
 \zeta=\mathcal H Y+iY,\ \Psi=\psi\circ X,\ \mathcal Q=2P_-\Psi+\langle\Psi\rangle,\ W=\zeta_\alpha,\ V=\mathcal Q_\alpha/J .
\]
Then \(W,V\in H^m_-\). Zero physical averages give the two constants in \eqref{balanced:means}. Conversely, holomorphicity and the horizontal gauge give \(\Re\zeta=\mathcal H Y\). Uniqueness of the fixed point and of holomorphic completion makes the constructions mutually inverse.

\paragraph{From graph solutions to the differentiated system.}
For small graph solutions in \(C(H^{m+1}_0)^2\), equation \eqref{balanced:traces} puts the physical right-hand sides in \(C H^m\). In our gauge the spatial constant in \eqref{balanced:ww} vanishes since
\[
 \left\langle\psi_x^2-
    \frac{(G(\eta)\psi+\eta_x\psi_x)^2}{1+\eta_x^2}\right\rangle_x
 =\langle V_{\rm h}^2-B_{\rm v}^2+2\eta_x V_{\rm h} B_{\rm v}\rangle_x
 =\Re\langle V^2J\rangle=0.
\]
The last product has strictly negative frequencies. Write \(X_h=X(t+h)\), \(X=X(t)\) and set
\[
 f_h=\int_0^1\eta_x(t)\circ\big(X+\theta(X_h-X)\big)\,d\theta .
\]
Subtracting the coordinate equations at the two times gives
\[
 (1-f_h\mathcal H)\frac{Y(t+h)-Y(t)}{h}
 =\frac{\eta(t+h)-\eta(t)}h\circ X_h .
\]
In \(H^m\) we have \(f_h\to f(t)\) and the right-hand side tends to \(\eta_t(t)\circ X\). Continuity of the Neumann inverse gives \((1-f\mathcal H)Y_t=\eta_t\circ X\). Likewise \(\Psi_t=\psi_t\circ X+(\psi_x\circ X)\mathcal H Y_t\), so \(W,V\in C H^m\cap C^1 H^{m-1}\).

The kinematic equation yields
\[
 X_\alpha Y_t-Y_\alpha X_t
   =(G(\eta)\psi)\circ X\,X_\alpha=-\Im\mathcal Q_\alpha .
\]
Division by \(|J|^2\) gives \(\Im(Z_t/J)=\Im(\bar V/J)\). Since \(V/\bar J-\bar V/J\) is purely imaginary, the zero-mode convention gives \(F-\bar F=V/\bar J-\bar V/J\) and hence \(\Im(\bar V/J)=\Im(-F)\). We have \(\Re\langle Z_t/J\rangle=0\) since both factors have nonpositive frequencies and \(\langle J^{-1}\rangle=1\). Also \(\langle F\rangle\) is purely imaginary. Thus the real function \(Z_t/J+F\) with nonpositive frequencies vanishes and \(D_t Z=\bar V\). The potential equation gives \(\Re D_t\mathcal Q=-Y+|V|^2/2\). Since \(b=F+\bar V/J\), the function \(\mathcal Q_t-i\zeta+P|V|^2+F\mathcal Q_\alpha\) is purely imaginary with nonpositive frequencies and real mean, so it too vanishes. Thus
\[
 Z_t=-FJ,\ \mathcal Q_t=i\zeta-P|V|^2-F\mathcal Q_\alpha .
\]
Differentiating both equations and using \(V=\mathcal Q_\alpha/J\) yields \eqref{balanced:vf}.

\paragraph{From the differentiated system to a physical solution.}
Conversely assume \eqref{balanced:vf} and integrate using \eqref{balanced:means}. Initially \(Z_t=-FJ+c_Z(t)\). Since \(\langle FJ\rangle\) is purely imaginary, the horizontal gauge gives \(\Re c_Z=0\). Moreover
\[
 0=\partial_t\langle YX_\alpha\rangle
   =\Im\langle(D_t Z)\bar J\rangle
   =\Im\langle(\bar V+c_Z)\bar J\rangle=\Im c_Z .
\]
Next compute \(\partial D_t\mathcal Q=V\,\partial\bar V+i(W-a)
=iW+\bar P\partial |V|^2\). Integration gives the equation for \(\mathcal Q_t\) up to a constant \(c_Q\). The gauge on the imaginary potential, \(\langle\Re\zeta\rangle=0\) and strict negative frequency support of \(F\mathcal Q_\alpha\) imply \(\Im c_Q=0\). Take real parts and return to physical coordinates. The preceding identity \(\Re\langle V^2J\rangle=0\) and the physical mean of the potential give \(\Re c_Q=0\). This proves \eqref{balanced:ww}. The same difference quotients justify time differentiation of the coordinate change one order lower.

Positivity also follows directly. For real states
\[
 a=\frac1{2\pi}\sum_{h\ge1}
       \left|\sum_{\mu\ge h}V_{-\mu} e^{-i\mu\alpha}\right|^2\ge0.
\]
Indeed the kernel at \(-\mu,\nu\) is \(\min(\mu,\nu)\), with both projections weighted by one half at equality. Summation may be interchanged since \(\sum\sqrt\mu\,|V_{-\mu}|<\infty\). Even assuming only \(V\in H^m\), \(m\ge3\), we have
\[
 \|a\|_m\le C_m\|V\|_m\sum_{\mu\ge1}\mu |V_{-\mu}|
 \le C'_m\|V\|_m^2 .
\]
On \(\mu\ge\nu\) we have \([\nu-\mu]^m\le\mu^m\) and the kernel is \(\nu\), so use square summability for the former and absolute summability for the latter. Interchange them on the other region. This proves the pressure formula below at velocity regularity. To verify interior dynamics, write \(\Phi=\mathcal Q\circ Z^{-1}\) and \(\phi=\Re\Phi\). A physical interior point remains interior for a short time. Differentiating there in time and taking the interface trace gives
\[
 \Phi_t=(\mathcal Q_t-VZ_t)\circ Z^{-1},\ (\Phi_t)\circ Z\big|_{\mathbb R}=i\zeta-P|V|^2 .
\]
In the first equality \(V=\mathcal Q_\alpha/Z_\alpha\) denotes its holomorphic extension. Indeed for \(\zeta,\mathcal Q\in C H^{m+1}\cap C^1H^m\), \(m\ge3\), the Fourier series of the time and first spatial derivatives converge absolutely on the closed lower half-plane and \(|Z_\alpha|\ge1/2\). Thus one can differentiate the inverse and take continuous traces. In the second equality the system for \(Z_t,\mathcal Q_t\) cancels the two \(F\mathcal Q_\alpha\) terms. Taking real parts gives \(\phi_t\circ Z=-Y-|V|^2/2\), using the half weight of \(P\) at zero. Consequently
\[
 p_{\rm fl}=-\phi_t-\tfrac12|\nabla\phi|^2-y
\]
vanishes on the free surface. Harmonicity and the gradient of the pressure formula show that \(\nabla\phi\) solves the incompressible irrotational Euler equations with gravity \((0,-1)\). Since \(D_t Z=\bar V\), the surface operator \(D_t\) is the pullback of the material derivative. Using \(p_{{\rm fl},x}=-\eta_x p_{{\rm fl},y}\) on the surface gives
\[
 D_tV=i+i\frac{\bar J}{X_\alpha}(p_{{\rm fl},y}\circ Z).
\]
Comparison with \(D_tV=i-i(1+a)/J\) yields \(-p_{{\rm fl},y}\circ Z=(1+a)X_\alpha/|J|^2>0\). More directly, use \(V=(V_{\rm h}-iB_{\rm v})\circ X\) with \(D_tX=V_{\rm h}\circ X\) and put \(p_*=(p_{{\rm fl},y}\circ Z)\circ X^{-1}\) to obtain
\[
 (\partial_t+V_{\rm h}\partial_x)V_{\rm h}=\eta_x p_*,
\ (\partial_t+V_{\rm h}\partial_x)B_{\rm v}=-1-p_* .
\]
If \(W,V\in C H^m\cap C^1H^{m-1}\), the right-hand sides belong to \(C H^m\) and both velocities to \(C H^m\cap C^1H^{m-1}\). Here the material derivative differs from the partial time derivative at fixed horizontal coordinate.

\keepheading
\subsection{The inverse balancing map and its coefficients}\label{balanced:ring}

In the exponential basis \(e^{ik\alpha}\) use the Wiener norm \(\|f\|_{\mathcal A}=\sum_k|\widehat f(k)|\) with \(\widehat f(k)=f_k/\sqrt{2\pi}\). On complexifying real analytic expressions, conjugates of \(W,Z_0\) become independent positive-frequency components. Conjugate entire barred formulas before complexification, so multiplication preserves input frequency labels. Use the maximum norm over all components and their partners.

\begin{proposition}\label{analytic:series}
Let \(K_p\) be a momentum-preserving \(p\)-linear map allowing finitely many components and conjugated inputs. Inputs have no zero mode. Write \(n\) for the largest magnitude and, for \(p\ge2\), \(m\) for the second largest. Set \(\nu=\sum_{i=1}^p|k_i|\) and denote the ordered kernel for fixed components by \(K_p^\circ\). For \(r\ge \rho\) each hypothesis in the table gives an estimate of the form
\[
 \|K_p(f_1,\ldots,f_p)\|_{a}
 \le C_0^p p^{r+b}\sum_{i=1}^p\|f_i\|_r\prod_{j\ne i}\|f_j\|_\rho .
\]
\[
 \begin{array}{c|c|c|c|c}
  \text{degree}& |K_p^\circ|\text{\ bound}&a&b&\rho\\\hline
  p\ge1 & C^p\nu^\theta,\ \theta=0,1/2,1&r-\theta&0&3\\
  p\ge2 & C^p m^2/n&r+1&2&3\\
  p\ge2 & C^p m^{5/2}/n^{3/2}&r+3/2&5/2&4\\
  p\ge2 & C^p(m^2/n^{3/2}+m^3/n^2)&r+3/2&5/2&3
 \end{array}
\]
Here \(C_0\) depends only on \(C\), the number of components and the basis normalization. The estimate persists under termwise absolute values of kernels or a final output multiplier of modulus at most one. If these kernels are the symmetric coefficients at each degree, the resulting map is real analytic on \(\{g\in H^r_0:C_0\|g\|_\rho<1\}\).
\end{proposition}
\begin{proof}
We call each input position of a multilinear kernel a slot. Reflect the indices of conjugate inputs and let \(a_i(k)\) sum the absolute Fourier coefficients over components. Then \(k_{\rm out}=\sum k_i\) and \([k_{\rm out}]\le\nu\le pn\) even when the sum vanishes. Order by decreasing magnitude, breaking ties by position. For the first row fix only the leading slot \(i\). Then
\[
 [k_{\rm out}]^{r-\theta}\nu^\theta\le (pn)^r.
\]
In this sum first bound the entire weight by \(p^r |k_i|^r\), then drop the ordering. Factoring \(C^p\) out of the kernel bound gives a nonnegative convolution with square-sum norm at most
\[
 p^r\||k|^r a_i\|_{\ell^2}\prod_{j\ne i}\|a_j\|_{\ell^1}.
\]
In rows two and three put \(\sigma=1,3/2\) and fix the ordered leading slots \(i,l\). Then
\[
 [k_{\rm out}]^{r+\sigma}\frac{m^{1+\sigma}}{n^\sigma}
 \le p^{r+\sigma}|k_i|^r |k_l|^{1+\sigma}.
\]
The corresponding convolution has square-sum norm at most
\[
 p^{r+\sigma}\||k|^r a_i\|_{\ell^2}
 \||k|^{1+\sigma}a_l\|_{\ell^1}\prod_{u\ne i,l}\|a_u\|_{\ell^1}
 .
\]
Here \(\||k|^{1+\sigma}a_l\|_{\ell^1}\le
 (\sum_{k\ne0}|k|^{2+2\sigma-2\rho})^{1/2}\||k|^\rho a_l\|_{\ell^2}\) with summation exponents \(-2,-3\) respectively. The remaining sums of absolute values are controlled by \(H^\rho\). For each fixed \(i\) the sum over \(l\) costs at most \(p-1\), so \(p^{r+\sigma}(p-1)\le p^{r+\sigma+1}\). The sum over \(i\) remains explicit on the right. Equal or cancelling leading frequencies are still assigned only once. For \(p=2\) the remaining product is one. The constants in the convolution bounds are absorbed in \(C_0^p\).

For the last row, keep the restriction \(|k_l|\le|k_i|\) until the two leading slots have been summed together. After extracting \(p^{r+3/2}|k_i|^r\), the remaining weight is at most
\[
 |k_l|^2+\frac{|k_l|^3}{\sqrt{|k_i|}}.
\]
The first term is covered by the \(H^3\) estimate above. For the second write \(u_k=|k|^r a_i(k)\), \(v_h=|h|^3 a_l(h)\). Cauchy--Schwarz at fixed output \(j\) gives
\[
\sum_j\left(\sum_{\substack{k+h=j\\0<|h|\le |k|}}
               \frac{u_k v_h}{\sqrt{|k|}}\right)^2\le \|v\|_{\ell^2}^2
       \sum_{k\ne0}\frac{u_k^2}{|k|}\sum_{0<|h|\le |k|}1
 =2\|u\|_{\ell^2}^2\|v\|_{\ell^2}^2 .
\]
The factor \(2|k|\) counts both signs, including ties. The estimate holds first for finite sequences and then by monotone convergence. Convolve with the remaining \(\ell^1\) inputs and sum over the at most \(p-1\) choices of \(l\) for each \(i\). This yields \(p^{r+5/2}\) without increasing the low regularity.

For instance, let \(N\ge1\) bound the number of scalar choices per slot (including conjugations) and the number of output components. For the stated bases and the maximum norm on components one may take \(C_0=4N^2\max(1,C)\) in this proposition. Indeed each weighted absolute sum above costs at most \((\sum_{k\ne0}|k|^{-2})^{1/2}<2\), and in the last row the combined cost for the second slot is at most \(2+\sqrt2<4\). There are at most \(N^{p+1}\) choices, and passing from exponential to orthonormal kernels introduces \((2\pi)^{(1-p)/2}\le1\).

In the complexified space take \(C_0\|g\|_\rho\le\theta_0<1,\ \|g\|_r\le B\). Differentiating \(K_p(g,\ldots,g)\) a total of \(a'\) times involves at most \(p^{a'}\) slot choices. For \(p>a'\) the norm in unit \(H^r\) directions is at most
\[
 C_0^{a'+1}(1+B)\,p^{r+b+1+a'}\theta_0^{p-a'-1}.
\]
We may take \(C_0\ge1\). The exponent of \(p\) may be rounded up to the next integer. The ratio of consecutive majorants then tends to \(\theta_0\) for \(0<\theta_0<1\), so the series is summable for fixed \(r,a'\). The original series is a locally uniform limit of continuous holomorphic polynomials, hence real analytic on real states. Using \(p^r\) just once at the final output gives \(\lim_{p\to\infty}(p^{r+b+1+a'})^{1/p}=1\) and thus a common low-norm radius. Summed norm constants still depend on \(r\). For instance, multiplying two unit frequencies of like sign produces magnitude two, already costing \(2^r\) in the quadratic term.
\end{proof}
\begin{lemma}\label{gain:coarse}
Use \((W,U)\) and their complexified partners as inputs. For \(p\) nonzero incoming frequencies \(k_1,\ldots,k_p\) put \(\nu=\sum |k_i|\). Initially let \(K_p(\mathcal F)\) denote the symmetric formal kernel, the mixed coefficient in the given \(p\) exponential directions divided by \(p!\). The table holds for all \(p\ge1\) with constants independent of frequency and degree. For each map the kernel coincides with \(\mathrm d^p\mathcal F(0)/p!\).
\[
\begin{array}{c|l}
\text{kernel bound}&\mathcal F\\ \hline
 C_*^p & Z_0,\ V,\ F,\ b,\ a,\ C,\ D,\ \lambda,\ A,\ E\\
 C_*^p\nu^{1/2} & V_t,\ B\\
 C_*^p\nu & W_t,\ (Z_0)_t,\ a_t,\ A_t,\ b_\alpha,\ q,\ c,\ d,\ U_t,\
           \mathcal V,\ \mathcal P(g)g
\end{array}
\]
For some \(\delta>0\) independent of \(r\) and for \(g\in H^r_0,\ \|g\|_3<\delta,\ r\ge3\), the series in rows one and three converge in \(H^r,H^{r-1}\) respectively to the maps given by the defining formulas. Row two holds in \(H^{r-1/2}\). All maps are real analytic.
\end{lemma}
\begin{proof}
We first construct the inverse balancing map in the unweighted absolute-sum norm. Marking each input then gives coefficient bounds uniform in degree on the same contraction ball.

\paragraph{Inversion in the low norm.}
If all components of \(W,Z_0\) have norm at most \(u\le1/16\), then
\[
 \|a\|_{\mathcal A}\le u^2,\ \max(\|F\|_{\mathcal A},\|b\|_{\mathcal A})\le 2u/(1-u).
\]
The first estimate uses the combined bilinear kernel \(a=\mathscr B(Z_0,\bar Z_0)\). Incoming frequencies \(-\mu,\nu\) with \(\mu,\nu\ge1\) give multiplier
\[
 \frac{\mu\,\bar P(\nu-\mu)+\nu\,P(\nu-\mu)}{\sqrt{\mu\nu}}
 =\frac{\min(\mu,\nu)}{\sqrt{\mu\nu}}\le1 .
\]
The projection symbols each contribute one half at equality. This identity is exact for \(a\), including the full dependence of \(Z_0\) on the balanced state. The paraproduct and this bilinear map have \(\mathcal A\times\mathcal A\to\mathcal A\) norms at most one. In \(A=J^{3/2}\bar J^{-1/2}(1+a)^{-1/2}\) split \(\pm3/2\) as \(\pm1\) plus \(\pm1/2\). Each factor has binomial coefficients of modulus at most one, so the absolute series for \(C,D,\lambda,A,E\) are majorized by
\[
 Q(u)=(1-u)^{-3}(1-u^2)^{-1}
\]
where the last factor majorizes the pressure contribution \((1+a)^{\pm1/2}\) since \(a\) is quadratic in the velocity. We use \(Q(u)-1\) after removing the constant terms and \(Q'(u)\) for derivatives in unit directions. On this interval \(Q'(u)\le8,\ Q(u)-1\le8u\). Set \(u_{\rm an}=1/128,\ t_{\rm an}=u_{\rm an}/2\). If \(\|W\|_{\mathcal A},\|U\|_{\mathcal A}\) and their partners are bounded by \(t_{\rm an}\), then
\begin{equation}\label{balanced:fixed}
 Z_0=U-T_{A-1} Z_0
\end{equation}
and its partner equation map the \(u_{\rm an}\) ball to itself with contraction constant at most
\[
 Q(u_{\rm an})-1+u_{\rm an}Q'(u_{\rm an})\le 2u_{\rm an}Q'(u_{\rm an})\le \tfrac{13}{2}u_{\rm an}<\tfrac12 .
\]
Indeed \(Q'\) is increasing by positivity of the series, and \(Q'(u)=Q(u)(3/(1-u)+2u/(1-u^2))\) gives \(Q'(1/128)<13/4\). Iteration converges locally uniformly on the small ball, yielding a unique analytic inverse. The cutoff guarantees \(T_1 Z_0=Z_0\) and preserves strict half-axis support of each component.

\paragraph{Marked algebra and polarization.}
For a finite label set \(I\) assign each label \(a'\) a frequency \(k_{a'}\ne0\) and a component. Introduce commuting variables with \(t_{a'}^2=0\) and put \(t_S=\prod_{a'\in S}t_{a'}\), \(k_S=\sum_{a'\in S}k_{a'}\). Use the finite-dimensional algebra
\[
 \mathscr A_I=\left\{
      \sum_{S\subset I}f_S t_Se^{ik_S\alpha}\right\},
\ \|f\|_I=\sum_{S\subset I}|f_S|.
\]
Products convolve only disjoint subsets. In particular the coefficient at \(t_S e^{ik_S\alpha}\) of the paraproduct is
\[
 (T_f h)_S=\sum_{A_1\sqcup A_2=S}
  \chi\left(\frac{k_{A_1}}{|k_{A_2}+k_{A_1}/2|}\right) f_{A_1} h_{A_2}
\]
with the same convention at zero denominator. Each ordered disjoint pair contributes to just one subset, its union. Thus
\[
 \|T_f h\|_I\le\sum_{A_1\cap A_2=\emptyset}|f_{A_1}||h_{A_2}|
 \le\|f\|_I\|h\|_I .
\]
The same proof gives the product bound and applies to any multiplier of modulus at most one on the two subsets. No associativity of paraproducts is used.
\emph{Subsets with zero total frequency retain their labels.} If \(S\ne\emptyset\) but \(k_S=0\), both \(P,\bar P\) multiply by \(1/2\), while \(P_-\), the strictly positive projection and \(\partial,\Lambda^{\pm1}\) vanish. The paraproduct cutoff equals one for this coefficient against a nonzero carrier and zero if this is the carrier. In ordinary products and \eqref{balanced:fixed} it still occupies slots \(S\) and increases degree. Strict half-axis projection of the state removes only the corresponding output, preserving coefficient means upstream. All preceding estimates carry over. With \(\nu_I=\sum_{a'\in I}|k_{a'}|\) we have \(\|\partial\|_{\mathscr A_I\to\mathscr A_I}\le\nu_I\).

Let \(p=|I|\ge1\). At each input slot insert \((t_{\rm an}/p)\,t_{a'} e^{ik_{a'}\alpha}\) and sum by component. The total norm is at most \(t_{\rm an}\). The product and multiplier bounds just proved give the same contraction, with the same \(Q\) and radius, in every \(\mathscr A_I\). Take the iteration limit in \eqref{balanced:fixed}. Every nontrivial substitution increases the degree, so the recursion terminates for each set of labels. For an expression \(\mathcal F\) near zero, its symmetric Taylor kernel of degree \(p\), denoted by \(K_p(\mathcal F)\), satisfies on these unit exponentials
\begin{equation}\label{balanced:factor}
    [t_I]\mathcal F=(t_{\rm an}/p)^p\,p!\,K_p(\mathcal F).
\end{equation}
Here \([t_I]\) extracts the coefficient of \(t_I\) and strips off the unique exponential \(e^{ik_I\alpha}\). This polarization identity counts \(p!\) permutations even with repeated modes. Thus \(\|\mathcal F\|_I\le M\) implies
\[
 |K_p(\mathcal F)|\le M\frac{p^p}{t_{\rm an}^p\,p!}
 \le M(e/t_{\rm an})^p .
\]
Indeed \(p^p/p!\) starts at one and the ratio of consecutive terms is \((1+1/p)^p\le e\). The marked norm controls the sum over internal allocations before polarization. Thus the estimate counts every substitution in the inverse balancing map, with no additional factor for the number of trees. Homological division in Section~\ref{normal:sec} entails a separate frequency loss.

\paragraph{Time derivatives in the marked algebra.}
The subscript \(t\) means evaluating the differential on \eqref{balanced:vf}. No local solution is needed yet. Set \(u=u_{\rm an},\,L=\nu_I\ge1\) and \(Q_*=Q(u)\). Two velocities on disjoint subsets with frequencies \(-\mu,\nu\) satisfy
\[
 \frac{|\mu-\nu|}{\sqrt{\mu\nu}}\le\sqrt{\mu+\nu}\le\sqrt L .
\]
For the first step square both sides and use \(\mu^2+\nu^2\le\mu\nu(\mu+\nu)\). Hence \(P\partial(V\bar V)\) has norm at most \(u^2\sqrt L\) and \(\|\partial V\|_I\le u\sqrt L\). Substituting into \eqref{balanced:vf} gives
\[
\begin{aligned}
 &\|W_t\|_I\le C_W L,\ \|V_t\|_I\le C_V\sqrt L,\ \|(Z_0)_t\|_I\le C_V L,\\
 &C_W=\frac{2u(1+u)}{1-u},\ C_V=\frac{u+3u^2}{1-u}.
\end{aligned}
\]
The same holds for positive-frequency partners. Strict half-axis support allows \((Z_0)_t\) and \((\bar Z_0)_t\) in the pressure kernel above. Explicitly,
\begin{equation}\label{limits:time}
a_t=\mathscr B((Z_0)_t,\bar Z_0)+\mathscr B(Z_0,(\bar Z_0)_t),\ A_t=\frac A2\left(3\frac{W_t}J-\frac{\bar W_t}{\bar J}
                          -\frac{a_t}{1+a}\right).
\end{equation}
Hence \(\|a_t\|_I\le2u C_V L\) and
\[
 \|A_t\|_I\le Q_*\left(\frac{2C_W}{1-u}
               +\frac{u C_V}{1-u^2}\right)L=:C_A L.
\]
Using \(\|\partial\|\le L\) and setting \(b_{\rm an}=2u/(1-u)\), we obtain for the remaining terms
\[
\begin{aligned}
 &\|B\|_I\le b_{\rm an}\sqrt L,\ \|c\|_I+\|d\|_I\le 2Q_*^2 L,\\
 &\|q\|_I\le \big[Q_*(C_A+b_{\rm an}Q_*)+3b_{\rm an}/2\big]L,\ \|U_t\|_I\le (u C_A+Q_* C_V)L .
\end{aligned}
\]
In the last term hold the cutoff fixed and add derivatives on the coefficient and carrier. Consider the four terms of \eqref{balanced:P} in order. With \(C_q=Q_*(C_A+b_{\rm an}Q_*)+3b_{\rm an}/2\) the respective bounds per output component are
\[
 u b_{\rm an} L,\ u Q_*\sqrt L,\ u\max(b_{\rm an},C_q)L,\ 2u Q_*^2 L .
\]
The third and fourth coefficients already cost one \(L\) and the identity and \(\Lambda^{-1}\) have norm at most one on the carrier. Thus both branches together still cost at most \(C L\). These norms cover the entire label set. Formula \eqref{balanced:factor} gives the asserted symmetric kernel bounds. Basis normalization, component choices and rotation each cost at most a fixed constant to the power \(p\).

\paragraph{Identification of the sum with the actual vector field.}
Apply the first estimate in Proposition~\ref{analytic:series} to all three kernel bounds. Choose the radius small enough that complexified inputs satisfy \(C_0\|g\|_3<1/2\) and have Wiener norm below \(t_{\rm an}/2\), using only the fixed rotation and, for mean-zero \(f\), the bound
\[
 \|f\|_{\mathcal A}
 \le \left(\frac1{2\pi}\sum_{k\ne0}|k|^{-6}\right)^{1/2}\|f\|_3 .
\] The series converge at the three indicated regularities. We verify that they implement the defining operations.

For finite Fourier inputs multiply the state by a complex parameter \(z\) and its independent partners by the same \(z\). On \(|z|<2\) the Wiener contraction and absolute series give the undifferentiated inverse and coefficients. Each substitution raises the initial degree of successive differences by at least one since \(A-1\) has no constant term and its difference multiplies \(Z_0\), also without constant term. Degree refers to inputs. Spatial constants may have positive degree. Starting at zero, degree \(p\) stabilizes by step \(p\). Thus each Taylor coefficient of the Wiener solution equals the value in \eqref{balanced:factor}. In \(\mathcal A\), absolute summation over slots bounds the first-row term of degree \(p\) by \((C_2\|g\|_{\mathcal A})^p\), where \(C_2\) absorbs all complex component choices. Restricting the low-norm ball to \(2C_2\|g\|_{\mathcal A}<1\) still leaves the radius independent of \(r\). Both the first-row series and defining map are Wiener continuous and hence agree by density of trigonometric polynomials. The convolution bounds give convergence in \(H^r\). Taking \(W,Z_0\) as inputs likewise proves analyticity of the forward balancing map at the same regularity. Contraction uniqueness makes these maps inverse near zero in the low norm. Inverses agree on intersections of regularity classes, as do lower-order differentials restricted to more regular directions.

One can also check the coefficient identification directly, without a limit of differentiated iterates. In the Wiener space insert \(\sum_{a'\in I}s_{a'}v_{a'}\) with independent complex parameters and unit exponential directions. The analytic germ of the inverse at \(s=0\) can be reduced modulo \((s_{a'}^2:a'\in I)\). Products, fixed bounded Fourier multipliers and the paraproduct descend to the quotient by multilinearity. A scalar analytic composition there is its finite Taylor polynomial in the nilpotent increment. Momentum gives the single exponential at \(k_S\) in the coefficient for each subset \(S\). In the reduced fixed point equation the unknown coefficient of \(Z_0\) on \(S\) occurs only on the left, since \(A-1\) and \(Z_0\) both have zero empty coefficient. Induction over \(|S|\) gives the marked solution, after rescaling the parameters as in \eqref{balanced:factor}. This argument retains subsets with \(k_S=0\) and never imposes an internal Fourier cutoff.

Substitute in \eqref{balanced:vf} and \eqref{limits:time}. The reciprocals \(J^{-1},(1+a)^{-1}\) satisfy the same marked bound \(Q(u_{\rm an})\) and hence converge by the first-row estimate. Since \(V\in H^{r+1/2}\), the terms \(B,P\partial|V|^2,F\partial V\) belong to \(H^{r-1/2}\), and \(W_t,\Lambda V_t\) to \(H^{r-1}\). All remaining products are continuous there by the convolution estimate and \(r-1\ge2\). Evaluated at \(zg\) for \(|z|<2\), the resulting holomorphic functions have the marked coefficients by finite multiplication in each degree. This identifies the time field without differentiating a limit of iterates.
\end{proof}

\subsection{Variation at high frequency and square-root multipliers}\label{balanced:block}

\begin{lemma}\label{limits:path}
For a low label set \(I\) put \(M=\sum_{a\in I}|k_a|\). For \(n>512M\) add a label \(t_H\) with \(t_H^2=0\) to a strictly negative component. Denote its coefficient by \(\delta\). Take
\[
 \delta W=e^{-in\alpha}w_1,\ \delta U=e^{-in\alpha}u_1 .
\]
Factors without \(\delta\) on the right are evaluated on the background without the high label. For internal paraproducts, the full inverse and time derivatives, respectively, we obtain
\[
 \delta(T_fh)=f\,\delta h,\ \delta Z_0=E\,\delta U,\ \delta U_t=A_t E\,\delta U+A\Lambda\,\delta V_t .
\]
Retain low zero modes of coefficients as in \eqref{balanced:data}. For positive high frequencies exchange partners, reflect frequencies and conjugate scalar coefficients.
\end{lemma}
\begin{proof}
Write \(f^{(0)}\) for the part without the high label. Barred states are independent partners in the complexification. Rewrite conjugate formulas in these partners before labeling. For this input \(\delta\bar W=\delta\bar U=0\), but mixed coefficients such as \(\bar A\) still vary. Inductively each subexpression satisfies
\[
 f=f^{(0)}+t_H e^{-in\alpha} f^{(1)},\ f^{(0)}, f^{(1)}\in\mathscr A_I,\ \delta f=e^{-in\alpha} f^{(1)} .
\]
Constants and state inputs have this form. Only disjoint subsets contribute to a product. They contain at most one factor \(t_H\) in total, and their momenta sum to the momentum of the union. Expand analytic scalar compositions at the constant term. Since positive-degree increments vanish to power \((|I|+2)\), finitely many products suffice. Fourier multipliers preserve momentum and paraproducts merely insert a cutoff into the sum. Momentum has magnitude at most \(M\) without the high label and lies in \([-n-M,-n+M]\) with it. In the latter case \(P,P_-\) equal one and \(\bar P,\Pi_0\) vanish. In particular, all strictly positive state variations vanish. The absolute cutoff argument is at most \(M/(n-3M/2)<1/32\) for a high carrier and at least \((n-M)/(n/2+3M/2)>1/16\) for a high coefficient, with cutoff zero for vanishing denominator.

For each subexpression the high coefficient belongs to \(\mathscr A_I\) after removing \(e^{-in\alpha}\). Before removing the exponential the rules are
\[
\begin{array}{c|l}
 \text{operation}&\text{coefficient with high label}\\\hline
 fg&(\delta f)g^{(0)}+f^{(0)}\delta g\\
 \varphi(f)\ \text{(analytic)}&\mathrm d\varphi(f^{(0)})[\delta f]\\
 P f,\ \bar P f,\ P_- f,\ \Pi_0 f&\delta f,\ 0,\ \delta f,\ 0\\
 \partial f,\ \Lambda^{\pm1} f&\partial\,\delta f,\ \Lambda^{\pm1}\delta f\\
 T_f g& f^{(0)}\delta g
\end{array}
\]
The first two rows select a single factor \(t_H\) in the finite expansion. The multiplier row reads the full subset momentum and the last uses the two cutoff values. For the full vector field, fix the inverse iteration step, form \(V=\Lambda^{-1}Z_0\) and its partner, then use products, projections and scalar compositions in \eqref{balanced:data} to obtain \(A\) and its partner for the next step. For instance the pressure term becomes
\[
 \delta a=-i\big((\delta V)\partial\bar V+
                       V\partial\delta\bar V\big)
          =-i(\delta V)\partial\bar V .
\]
Indeed \(\bar P\) annihilates the entire high negative-frequency term, and \(\bar V\) has no such variation since its frequencies are strictly positive. Nonempty zero-momentum subsets in \(a^{(0)}\) remain. After stabilization, \eqref{balanced:vf} and \eqref{limits:time} use only the same operations. One may expand \(\mathscr B\) factorwise via the original formula for \(a\). Finally both terms of \(U_t\) and all of \eqref{balanced:P} use the last row on previously treated quantities. Rotation takes fixed linear combinations. This accounts for every high label position at each substitution while retaining the original low background.

Check the inverse iteration separately. At step \(j\) use \(Z_0\) and its partner to compute \(A^{[j]}\). Then
\[
 \delta Z_0^{[j+1]}=\delta U-
       \big((A^{[j]})^{(0)}-1\big)\delta Z_0^{[j]} .
\]
Stabilization in finitely many steps holds for every subset of \(I\cup\{H\}\) by the preceding section. This avoids interchanging differentiation and the limit of the iteration before the derivatives have been estimated. Stabilization gives \(A^{(0)}\delta Z_0=\delta U\). Ordinary inversion of the low coefficient gives \(\delta Z_0=E\delta U\), without invoking \(T_ET_A=1\) on the full space.

Apply \eqref{limits:time} before marking. With the notation
\[
 X_0=(W,\bar W,Z_0,\bar Z_0),\ Y_0=(W_t,\bar W_t,\Lambda V_t,\Lambda\bar V_t),
\]
the chain rule gives
\[
 \delta A_t=\mathrm d^2 A(X_0)[\delta X_0,Y_0]
                    +\mathrm d A(X_0)[\delta Y_0].
\]
Both background and field variations on the coefficient side of \(T_{A_t}Z_0\) are cut off. For a high carrier retain all of the low \(A_t\), including the mean from velocity pairs \(-\mu,\mu\). In \(T_A\Lambda V_t\) only \(A\Lambda\delta V_t\) survives. The ordinary product \(b\partial V\) and quotient \((W-a)/J\) still require both derivative contributions. After reflection the projection row reads \(0,\delta f,0,0\) and the remaining rules are conjugated termwise.
\end{proof}

\begin{lemma}\label{gain:gain}
Let \(K_p\) denote the symmetric kernel of \(\mathcal V(g)-\mathcal P(g)g\) of multilinear degree \(p\), normalized as in Lemma~\ref{gain:coarse}. Let \(p\ge2\) inputs have largest and second largest magnitudes \(n,m\). Then
\[
\begin{aligned}
 &|K_p|\le C^p m^2/n\ \text{for all frequency tuples},\\
 &|\partial_n^h K_p|\le 2^h h!\, C^p m^2 n^{-1-h}\ \text{if } n>512\Big(\sum |k_i|-n\Big).
\end{aligned}
\]
The derivative bound concerns the continuous extension before output projection, with low inputs, spatial sign of the highest input and all components fixed. For any Fourier multiplier \(P_{\rm out}\) with \(|P_{\rm out}(j)|\le1\) and any \(r\ge3\),
\[
 \|P_{\rm out} K_p(f_1,\ldots,f_p)\|_{r+1}
 \le C^p p^{r+2}\sum_i\|f_i\|_r\prod_{\ell\ne i}\|f_\ell\|_3 .
\]
Here \(C\) is independent of \(h,p,r\) and \(P_{\rm out}\). For \(P_{\rm out}=1\) the series is real analytic into \(H^{r+1}\) on a common low-norm ball and sums to the actual field minus the four terms in \eqref{balanced:P}. No derivative acts on the output multiplier.
\end{lemma}
\begin{proof}
Put \(p\ge2,\ n=\max|k_i|,\ M=\sum|k_i|-n\), and let \(m\)
be the second largest magnitude. If \(n\le512M\), Lemma~\ref{gain:coarse}
gives \(n|K_p|\le2C_*^pn(n+M)\le2\cdot512\cdot513\,C_*^p(p-1)^2m^2\),
which is at most \(C^pm^2\). This includes near cancellation of two
large inputs in one coefficient.

Assume \(n>512M\). In Lemma~\ref{limits:path} scale the low inputs by
\(t_{\rm an}/(p-1)\), take highest frequency \(-n\) and let
\((w_1,u_1)\) run through the two unit vectors.

Put \(v=\delta V\). The projection half-axes in \eqref{balanced:data} give
\[
 \delta b=v/\bar J,\ \delta a=-iv\,\partial\bar V .
\]
Substitution into the equivalent material form of \eqref{balanced:vf} gives
\[
 \delta W_t=-\partial(b\,\delta W+Cv),\ \delta V_t=iD\,\delta W-b\,\partial v-Bv .
\]
The first identity uses \(FJ=bJ-\bar V\) and \(J\delta b=Cv\). In the second, the two zeroth-order velocity terms combine by \(-\delta b\,\partial V-i\delta a/J=-(\partial V/\bar J+\partial\bar V/J)v\). The interface term follows from \(i/J-i(W-a)/J^2=iD\).

\paragraph{Factoring out the high exponential.}
On \(\mathscr A_I\) set
\[
 K=i\partial,\ R_\beta=(1+K/n)^\beta,\ R_\pm=R_{\pm1/2}.
\]
Then \(\|K\|\le M\) and \(K\) obeys the product rule. For a low coefficient \(f\),
\[
 -\partial(e^{-in\alpha}f)=in e^{-in\alpha}R_1 f,\ \Lambda^{\pm1}(e^{-in\alpha}f)=n^{\pm1/2}e^{-in\alpha}R_\pm f .
\]
In particular \(v=n^{-1/2}e^{-in\alpha}(R_- E)u_1\), so before multiplication by \(b\) we have \(-\partial v=i\sqrt n\,e^{-in\alpha}(R_+E)u_1\) by \(R_1R_-=R_+\). Substituting these expressions into the linearized equations and using Lemma~\ref{limits:path} gives, after removing \(e^{-in\alpha}\), the matrix
\begin{equation}\label{balanced:matrix}
\begin{aligned}
 &L_{11}=in R_1 b,\ L_{12}=i\sqrt n\,R_1(C\,R_-E),\\
 &L_{21}=i\sqrt n\,A R_+ D,\ L_{22}=A_t E+in A R_+(b\,R_+E)-A R_+(B\,R_-E).
\end{aligned}
\end{equation}
Each square-root multiplier acts only on the bracketed expression or single factor immediately to its right. For example, the inner and outer roots in \(R_+(b\,R_+E)\) read the frequency of \(E\) and the combined frequency of \(b,E\) respectively. Products in the algebra obey the same \(M\) bound since repeated labels vanish.

\paragraph{Exact remainders for each frequency assignment.}
Fix \(S\subseteq I\) and take coefficients in \(\mathscr A_I\).
In the following ordered partitions, empty parts are allowed.
Write \(e=k_{S_1},\ l=k_{S_2}\) whenever the corresponding parts occur, and set
\[
 r_*=\sqrt n,\ s_*=\sqrt{n-e},\ t_1=\sqrt{n-e-l},\ h_*=\sqrt{n-l}.
\]
On the term indexed by \(T\), \(K\) has eigenvalue \(-k_T\). Hence \eqref{balanced:matrix}
gives
\[
\begin{aligned}
 &(L_{11})_S=i(n-k_S)b_S,\ (L_{12})_S=i\sum_{{S_2}\sqcup {S_1}=S} C_{S_2} E_{S_1}(s_*-l/s_*),\\
 &(L_{21})_S=i\sum_{{S_3}\sqcup {S_2}=S} A_{S_3} D_{S_2} h_*,\\
 &(L_{22})_S=\sum_{{S_3}\sqcup {S_1}=S}(A_t)_{S_3} E_{S_1}
 +\sum_{{S_3}\sqcup {S_2}\sqcup {S_1}=S} A_{S_3} E_{S_1}
       \big(i b_{S_2} s_*t_1-B_{S_2} t_1/s_*\big).
\end{aligned}
\]
The two nested multipliers in the last sum act on the terms indexed by \({S_1}\)
and \({S_1}\sqcup {S_2}\) in that order. The frequency of \({S_3}\) enters only
in the final convolution. The identity
\((n-e-l)/s_*=s_*-l/s_*\) gives the second entry. All shifts are
signed, and \(|e|+|l|\le M<n\) with an absent shift set to zero.
Rationalizing root differences gives
\[
 \begin{aligned}
 &s_*-\frac{l}{s_*}-r_*+\frac{e/2+l}{r_*}=-\frac{e^2}{2r_*(r_*+s_*)^2}-\frac{le}{r_*s_*(r_*+s_*)},\\
 &h_*-r_*+\frac{l}{2r_*}=-\frac{l^2}{2r_*(r_*+h_*)^2},\\
 &s_*t_1=n-e-\frac l2-\frac{l^2}{2(s_*+t_1)^2},\ \frac{t_1}{s_*}=1-\frac{l}{s_*(s_*+t_1)} .
\end{aligned}
\]
The first two errors are \(O(M^2n^{-3/2})\). Since \(CE=AD=\lambda\), summation gives the leading off-diagonal factor \(i\sqrt n\,\lambda\), followed at order \(n^{-1/2}\) by
\[
 c=i\big(K(CE)-C KE/2\big),\ d=i A KD/2,\ c+d=-3\lambda_\alpha/2 .
\]
Here \(D=\lambda E,\ C=\lambda A,\ AE=1\). All identities hold in the algebra, even on subsets with zero coefficient of \(\lambda\). Only the full element, whose constant term is one, may be inverted.

For the last entry the two denominators \(2(s_*+t_1)^2,s_*(s_*+t_1)\) lie in \(k[n-M,n+M]\) with \(k=8,2\), respectively. Replacing their reciprocals by \(1/(kn)\) costs at most \(2M/(kn^2)\). The \(n^{-1}\) coefficients are independent of \(e\), so \(AE=1\) reduces them to \(i\kappa/n\) with \(\kappa=b_{\alpha\alpha}/8-B_\alpha/2\). Absolute convolution and \(\|B\|_I\le CM\) bound the error. Using \(A_t E-bA E_\alpha=(D_t A)E\) and \(in R_1 b=in b-b_\alpha\), we obtain
\begin{equation}\label{balanced:expansion}
 L=
 in b\,{\rm Id}
 +i\sqrt n\,\lambda\begin{pmatrix}0&1\\1&0\end{pmatrix}
 +\begin{pmatrix}-b_\alpha&0\\0&q\end{pmatrix}
 +n^{-1/2}\begin{pmatrix}0&c\\d&0\end{pmatrix}
 +\frac{i}{n}\begin{pmatrix}0&0\\0&\kappa\end{pmatrix}
 +\mathcal E_n .
\end{equation}
Here \((\mathcal E_n)_{11}=0\) and the off-diagonal and lower right entries have norms at most \(CM^2 n^{-3/2}\) and \(CM^3n^{-2}\) respectively.
For comparison, varying the high input in \eqref{balanced:P} applies \(\partial,\Lambda,\Lambda^{-1}\) to the unshifted high carrier, yielding \(-in,\sqrt n,n^{-1/2}\). All paraproduct variations on the coefficient side vanish. The lower right term \(A_tE\) has no high root multiplier and contributes only to \(q\). The root product containing \(b\) gives \(i b_{\alpha\alpha}/(8n)\) and the root times inverse root containing \(B\) gives \(-i B_\alpha/(2n)\). By \(\|\partial\|\le M,\ \|b\|_I\le C,\ \|B\|_I\le CM\) their sum has norm at most \(CM^2/n\). Thus subtraction holds simultaneously for every label subset. For a positive high frequency, exchange all conjugate partners and reflect spatial frequencies. Complexification of the real system gives the entrywise conjugate matrix. Rotating to the two positive spatial frequency branches gives the following coefficients of orders zero and minus one half from input \(\gamma\) to output \(\tau\),
\[
 \mathsf R_{\tau\gamma}=\tfrac12(-b_\alpha+\tau\gamma\bar q),\ \mathsf T_{\tau\gamma}=\tfrac12(\gamma\bar c+\tau\bar d).
\]
The branches are ordered as \((g_n,\bar g_{-n})\), \(n>0\). Multiply on the left by \((1,\tau)/\sqrt2\) and on the right by \((1,\gamma)^{\mathsf T}/\sqrt2\) to obtain the two formulas. In particular \(2\Re\mathsf T_{\tau\tau}=-3\tau\lambda_\alpha/2\).

\paragraph{Recovering symmetric kernels from one variation.}
Give the \(p-1\) low directions \(v_a\) and one high direction \(v_H\) distinct labels. Put \(\rho_0=t_{\rm an}/(p-1)\) and use input \(x=\rho_0\sum_{a\in I}t_a v_a+t_H v_H\) where \(v_a,v_H\) include their exponentials. Extract \(t_I t_H\) in \(K_d(x,\ldots,x)\). Only \(d=p\) contributes. The high label has \(p\) positions and the other \(p-1\) labels have \((p-1)!\) permutations. Thus for fixed input and output components, after removing the total exponential,
\[
 [t_I]L^{\rm rem}=p!\,\rho_0^{p-1}
       K_p(v_H,(v_a)_{a\in I}).
\]
Here \(L^{\rm rem}\) is the corresponding entry of \eqref{balanced:matrix} after subtraction of the four paraproducts. Even for coincident low directions, permute labels before identifying directions. The high direction needs no scaling since we extract only its linear coefficient and the low background stays in the same ball throughout inversion.
\paragraph{One complex disk for all allocations.}
Freeze the projections and paraproduct cutoffs on the ray \(n>512M\) as in Lemma~\ref{limits:path}. The nontrivial remainders on the high path are given by the four rationalized identities above, with principal roots and \(z\) in place of \(n\). They are holomorphic in \(\Re z>M\). The low coefficients are independent of \(z\). On the closed disk
\[
 |z-n|\le 511n/512,\ \Re z\ge n/512>M ,
\]
the continued expression agrees with the frozen formula even where the real cutoff would change. For each allocation \(|e|+|l|\le M\), with \(e=0\) in the second identity. All radicands have the same imaginary part and positive real parts. Their roots lie in a common closed quadrant, so
\[
 |r_*+s_*|,\ |r_*+h_*|\ge |r_*|,\ |s_*+t_1|\ge |s_*|.
\]
The inner root may be small compared with \(\sqrt n\). The restriction on the two shifts gives
\[
 \frac{|l|}{|s_*|^2}\le\frac{M-|e|}{|z|-|e|}
     \le\frac M{|z|},\ \frac{|l|}{|s_*|}\le\frac M{\sqrt{|z|}} .
\]
The second bound follows by multiplying the first by \(|l|\le M\) and taking square roots. After subtracting the orders \(1,1/2,0,-1/2\) in \eqref{balanced:expansion}, the four scalar remainders, in the order of the identities above, are therefore bounded by
\[
 \frac{3M^2}{2|z|^{3/2}},\ \frac{M^2}{2|z|^{3/2}},\ \frac{M^2}{2|z|},\ \frac{M}{|z|}.
\]
For the third and fourth factors we have subtracted \(z-e-l/2\) and \(1\), respectively. The term \(A_t E\) cancels exactly. The low factors \(A,C,D,E\) have marked norms at most \(Q_*\), and \(\|b\|_I\le b_{\rm an}<1,\ \|B\|_I\le b_{\rm an}\sqrt M\). Sum over disjoint allocations by absolute convolution. Since \(|z|>M\ge1\), each entry satisfies
\[
 \|L^{\rm rem}_{ij}(z)\|_I
   \le \frac{3Q_*^2 M^2}{2|z|}\le 768Q_*^2 M^2/n .
\]
For the positive half-axis use \(\overline{L^{\rm rem}(\bar z)}\) and reflected low inputs. Cauchy's estimate and extraction of the low labels now give, before rotation,
\[
 |\partial_n^h K_p|
 \le \left(\frac{512}{511}\right)^h h!\,
 \frac{768Q_*^2(p-1)^{p-1}}{p!\,t_{\rm an}^{p-1}}\,
 \frac{M^2}{n^{1+h}} .
\]
Indeed \(M\le(p-1)m\), and with \(a'=p-1\) we have
\[
 \frac{(a')^{a'}}{a'!}\,\frac{(a')^2}{a'+1}
 \le e^{a'} 2^{a'} .
\]
Thus all derivative orders admit a single exponential factor \(C_1^p\), including the fixed rotation and basis factors. We use \(2^h\) in the statement for simplicity.
For clarity, if the fixed conversion costs are bounded by \(B^p\) with \(B\ge1\), the factor after taking out \(m^2\) is at most \(768Q_*^2 B^p(2\exp(1)/t_{\rm an})^{p-1}\). Thus one may take
\[
 C_1=(1+B)(1+768Q_*^2)(1+2\exp(1)/t_{\rm an})
\]
in this separated estimate. The continuation and the circle bound precede the choice of \(h\). Restriction to the real axis gives the same derivatives at the center for every \(h\).

For fixed low inputs write \(K_p\) for the kernel at integer frequencies, \(\widetilde K_p\) for its extension and \(P_{\rm out}(k_{\rm out})K_p\) for the final output kernel, with output fixed by momentum. For instance if \(n,n+l>512M\), putting \(n_*=\min(n,n+l)\) gives
\[
 |\partial_n^h(\widetilde K_p(n+l)-\widetilde K_p(n))|
 \le 2^{h+1}(h+1)!\, C_1^p m^2 |l|\,n_*^{-2-h}.
\]
Integrate over the segment. This estimate applies before any final projection. For an output multiplier \(P\), write \(P_0,P_1\) for its values at the two outputs and \(K_0,K_1\) for the unprojected kernels. Then
\[
 P_1K_1-P_0K_0=P_1(K_1-K_0)+(P_1-P_0)K_0.
\]
Only the first term uses the segment estimate. At a jump of a sharp cutoff the second term retains the undifferenced bound and the indicator of a crossing.

\paragraph{Summation and differences at fixed regularity.}
For independent directions \(f_1,\ldots,f_p\), row two of Proposition~\ref{analytic:series} gives
\begin{equation}\label{balanced:tame}
 \|K_p(f_1,\ldots,f_p)\|_{r+1}
 \le C_0^p p^{r+2}\sum_i\|f_i\|_r\prod_{j\ne i}\|f_j\|_3 .
\end{equation}
Take \(C_0\) large enough for both the coarse and the improved kernel bounds after summation over components. Choose \(0<\delta_*<1/(2C_0)\) so that the \(H^3\) ball also lies in the Wiener contraction domain of Lemma~\ref{gain:coarse}. For fixed \(r\) this absorbs the polynomial dependence on degree, including the choices of slots for any fixed number of derivatives. The sum is locally analytic in \(H^{r+1}\). Let \(S_J\) be its partial sum through degree \(J\). The continuous inclusion \(H^{r+1}\hookrightarrow H^{r-1}\) takes the strong limit of \(S_J\) to its limit in \(H^{r-1}\). By Section~\ref{balanced:ring} these same partial sums converge there to the actual field difference. Uniqueness of the latter limit proves the gain without assuming that the difference lies in the stronger space. On the diagonal the sum over the \(p\) slots costs one more power of \(p\). For \(p=j+k,\ j\ge2\), use \(p\le j(1+k)\) and \(C_0\|g\|_3<1/2\). Thus in \eqref{balanced:kernel} we can take
\[
 C_{r,j}=C_0^j j^{r+3}\sum_{k\ge0}(1+k)^{r+3}2^{-k}.
\]
For \(r=3\) the sum equals \(\left.x^{-1}(x\partial_x)^6(x/(1-x))\right|_{x=1/2}=18\,732\). This factor enters the tail bound after the choice of \(C_0\). In particular the ball is fixed before \(r,j\) are chosen. The difference bound uses the whole series starting at degree two. For \(g,\tilde g\) in this ball, telescoping over slots also gives
\[
\|\mathcal R_{+1}(g)-\mathcal R_{+1}(\tilde g)\|_{r+1}
 \le C_r\big((\|g\|_3+\|\tilde g\|_3)\|g-\tilde g\|_r
 +(\|g\|_r+\|\tilde g\|_r)\|g-\tilde g\|_3\big).
\]

To justify termwise differentiation of any fixed order, consider the tail \(p\ge j\) and \(a\ge0\) derivatives. Only \(p\ge a\) contributes, with at most \(p^a\) slot choices per term. Put \(G_b=\|g\|_b\) and take directions \(h_1,\ldots,h_a\). Estimate \eqref{balanced:tame} bounds the \(H^{r+1}\) norm of the derivative sum by
\[
 C_{r,j,a}\left(
 G_3^{(j-a)_+}\sum_{\ell=1}^a\|h_\ell\|_r\prod_{i\ne\ell}\|h_i\|_3
 +G_rG_3^{(j-a-1)_+}\prod_{i=1}^a\|h_i\|_3\right).
\]
Only \(p\ge a+1\) produces the second term. For \(a=0\) the first is absent. We summed a polynomial times a geometric series for \(C_0G_3<1/2\). This holds for independent complexified components, giving locally uniform convergence in a complex neighborhood of each point and real analyticity by restriction. All bounds allow an output multiplier of modulus at most one. If output projections converge modewise to the identity, square summability gives strong convergence for fixed inputs. Continuity and finite covers give uniform strong convergence on compact input sets, generally unavailable on bounded balls.
\end{proof}

\begin{corollary}\label{balanced:matrixdiff}
In signed momentum coordinates let \(L_q(k;g)\) be the matrix of
\(\mathrm d\mathcal R_{+1}(g)\) from \(k\) to \(k+q\), with zero
output mode filled by zero. Take forward differences \(\Delta\) in \(k\) at
fixed \(q\) before output projection. For \(h\in\mathbb N_0,\ \sigma\ge0\)
put \(a=3+h+\sigma\) and
\[
 \mathfrak s_{h,\sigma}(L)=
   \sum_{q\in\mathbb Z}[q]^\sigma
    \sup_k N_k^{1+h}\|\Delta^h L_q(k)\|_{\rm op},
\ N_k=\min_{0\le i\le h}|k+i|,
\]
where \(k,\ldots,k+h\) must all have the same strict sign. On the low-norm ball of Theorem~\ref{balanced:main}, reduced once independently of \(h,\sigma\) if necessary, for \(T\ge1\),
\[
 \mathfrak s_{h,\sigma}(L(g))+
 T^{1/2}\mathfrak s_{h,\sigma}\big(L(g)-L(\Pi_{\le T}g)\big)
 \le C_{h,\sigma}\|g\|_a .
\]
Here the projection acts on the background alone. Along \(C^1 H^a\) paths,
\[
 \mathfrak s_{h,\sigma}(\partial_t L(g))
 \le C_{h,\sigma}\big(\|\partial_tg\|_a+\|g\|_a\|\partial_tg\|_3\big).
\]
\end{corollary}
\begin{proof}
At degree \(p\) mark one of the \(p\) inputs and fix the other
momenta. Let \(q,M,u\) be their sum, sum of magnitudes and maximum
magnitude. For \(N_k>512M\) integrate the \(h\)-th derivative over
the unit \(h\)-cube. After multiplication by \(N_k^{1+h}\) the
bound is \(2^hh! C^p u^2\). Otherwise the largest magnitude in
each stencil term is at least \(N_k\) and the second at most \(u\).
The lattice bound and the binomial sum give \(2^h C^p u^2(512M)^h\),
even across the separation boundary.

Take the supremum before summation. Each tuple contributes to one
\(q\), with \([q]\le M\le(p-1)u\). Put the weight \(u^{a-1}\) on a
largest background slot. For the truncation error \(u>T\), so
\(\sum_{|j|>T}|j|^{a-1}|g_j|\lesssim T^{-1/2}\|g\|_a\)
by Cauchy--Schwarz. Without truncation use the same estimate with
\(T^{-1/2}\) replaced by one. Summing the remaining slots in
\(\ell^1\) costs at most \((C\|g\|_3)^{p-2}\). Differentiation
marks at most \(p-1\) slots, according as the derivative carries
the weight or leaves it on \(g\). The factors polynomial in \(p\)
do not change the convergence radius. By \eqref{balanced:tame}, the differentiated
series represents the derivative of the actual field entry by entry.
\end{proof}

For \(h=\sigma=0\), Young's inequality now gives the
\(\ell^2\) bound after weighting the input by its frequency magnitude,
with error \(O(T^{-1/2}\|g\|_3)\).

\begin{lemma}\label{limits:tails}
Denote the rotated terms of orders zero and minus one half in \eqref{balanced:P} applied to \(g\) by \(\mathcal R_0,\mathcal R_{-1/2}\) and set \(\mathcal R=\mathcal R_0+\mathcal R_{-1/2}+\mathcal R_{+1}\). For \(r\ge3,\ p\ge2\) let subscript \(p\) indicate input degree. Then
\[
\begin{aligned}
 &\|b_p\|_r+\|(\lambda-1)_p\|_r+
 \|(\mathcal R_0)_p\|_r+\|(\mathcal R_{-1/2})_p\|_{r+1/2}
                  +\|(\mathcal R_{+1})_p\|_{r+1}
\\
 &\ \le C_r C_0^p p^{r+1+1/r}\|g\|_r\|g\|_3^{p-1}.
\end{aligned}
\]
The first two bounds also hold for \(p=1\). The constant \(C_0\) is independent of \(r,p\). In the common ball of analyticity \(C_0\|g\|_3\le\theta<1\) and for \(j\ge2\),
\[
 \mathcal V_{\ge j}
 =-T_{b_{\ge j-1}}\partial g-iT_{(\lambda-1)_{\ge j-1}}\Lambda g+
       \mathcal R_{\ge j}.
\]
The sum of the \(H^r\) norms of the two coefficients above is at most \(C_{r,j,\theta}\|g\|_r\|g\|_3^{j-2}\) and \(\|\mathcal R_{\ge j}\|_r\le C_{r,j,\theta}\|g\|_r\|g\|_3^{j-1}\). For any \(\theta<\theta'<1\) all three quantities are bounded by \(C_{r,\theta,\theta'}(\theta')^j\|g\|_r\).
\end{lemma}
\begin{proof}
For \(b,\lambda-1\) use Lemma~\ref{gain:coarse} and the first row of Proposition~\ref{analytic:series}. The diagonal estimate for \(\mathcal R_{+1}\) needs a little more care. Direct substitution in \eqref{balanced:tame} gives \(p^{r+2}p=p^{r+3}\). Let \(n,m\) be the two largest \(x_i=|k_i|\), counted with multiplicity. Write \(A_r=\sum_i x_i^r\), \(B_i=\sum_{\ell\ne i}x_\ell^2\) and \(\nu=\sum_i x_i\). Deleting any one slot leaves a magnitude at least \(m\), so \(B_i\ge m^2\). Convexity and \(\nu\le pn\) first give
\[
 [k_{\rm out}]^{r+1}\frac{m^2}{n}
 \le p^r\sum_i x_i^r B_i .
\]
There are \(p(p-1)\) ordered pairs, giving \(p^rp(p-1)\le p^{r+2}\) on the diagonal. To improve this further, split \(\nu^{r+1}=\nu^{r-1}\nu^2\). By H\"older and Cauchy--Schwarz, for every \(i\),
\[
 \nu^{r-1}\le p^{(r-1)^2/r}A_r^{1-1/r},\ \nu^2\frac{m^2}{n}\le p(n^2+B_i)\frac{m^2}{n}\le2pn B_i .
\]
Since \(n\le A_r^{1/r}\), minimizing over \(i\) yields
\[
 [k_{\rm out}]^{r+1}\frac{m^2}{n}
 \le 2p^{r-1+1/r} A_r\min_i B_i
 \le 2p^{r-1+1/r}\sum_i x_i^r B_i .
\]
For each ordered pair put the \(r\)-weighted factor in \(\ell^2\) and the others in \(\ell^1\) as in the second row of the proposition. This gives \(2p^{r+1+1/r}\) with the same exponential constant. The factor two is absorbed into \(C_r\).

The coefficients \(f\) of orders zero and minus one half have zero constant term in the state. At \(r=3\) the coarse bound gives \(\|f_{p-1}\|_{\mathcal A}\le C\|f_{p-1}\|_2
 \le C_0^p p^4\|g\|_3^{p-1}\). Paraproduct support gives \(|k+l|\le(33/31)|k|\), so
\[
 \|T_f\Lambda^{-\delta}u\|_{r+\delta/2}
 \le (33/31)^{r+\delta/2}\|f\|_{\mathcal A}\|u\|_r,\ \delta=0,1 .
\]
On the carrier \(\Lambda^{-\delta}\) contributes \(|k|^{-\delta/2}\), exactly cancelling the extra weight. First sum squares after translation at fixed \(l\), then sum absolutely over \(l\). Taking \(u\) to be the corresponding linear state gives the degree bounds. In summing over \(p\ge j\) both principal coefficients start at degree \(j-1\) and are real. The geometric tail estimate follows from \(\sum_p p^{r+1+1/r}(\theta/\theta')^p<\infty\).
\end{proof}
\begin{lemma}\label{majorant:endpoint}
In the negative-frequency \((W,U)\) basis write
\[
 \mathcal R_{+1}^{(-)}=
 \binom{0}{iT_\kappa\Lambda^{-2}U}+\mathcal R_{\rm rest}^{(-)},
\ \kappa=b_{\alpha\alpha}/8-B_\alpha/2 .
\]
For \(p\ge2\) the symmetric kernel of the remaining term satisfies
\[
 |K_p(\mathcal R_{\rm rest}^{(-)})|
 \le C^p\left(\frac{m^2}{n^{3/2}}+\frac{m^3}{n^2}\right).
\]
The ratio of the second term to the first is \(m/\sqrt n\). Their relative size reverses at \(n=m^2\).
On a sufficiently small \(H^3\) ball, for every \(r\ge3\) and \(j\ge2\),
\[
 \|(\mathcal R_{\rm rest}^{(-)})_{\ge j}\|_{r+3/2}
 \le C_{r,j}\|g\|_r\|g\|_3^{j-1}.
\]
\end{lemma}
\begin{proof}
Only the lower right entry of \eqref{balanced:expansion} has an \(n^{-1}\) term. On \(n>512M\), the paraproduct subtracts exactly this term. The high input can occur only in the carrier, where the cutoff equals one. The off-diagonal errors are \(O(M^2 n^{-3/2})\) and the remaining diagonal error is \(O(M^3 n^{-2})\). Extract the low labels as in Lemma~\ref{gain:gain}, absorbing powers of \(p-1\) from \(M\le(p-1)m\) into the exponential base.

On \(n\le512M\), the added paraproduct has coefficient shift \(l\) and carrier \(k\) with \(|l|\le2|k|/31\). The two factors \(|l|^2/|k|\) and \(|l|\nu_I/|k|\) cost at most \(C\nu_I\), where \(\nu_I\) is the sum of magnitudes of the coefficient inputs. Together with the coarse bound on the original difference, the cost is at most \(C^p(n+M)\). The second summand covers this region. Indeed, writing \(t=n/(512M)\le1\) gives the exact margin
\[
 512^2\cdot513M^3-n^2(n+M)
 =512^2 M^3(1-t)(512t^2+513t+513)\ge0 .
\]
Again use \(M\le(p-1)m\).

For \(r\ge3\), \(\kappa\in H^{r-2}\subset\mathcal A\), so the subtracted term is defined in \(H^{r+1}\). The last row of Proposition~\ref{analytic:series} bounds the sum of the remaining terms in \(H^{r+3/2}\) by
\[
 C_0^j\|g\|_r\|g\|_3^{j-1}\sum_{p\ge j}p^{r+7/2}(C_0\|g\|_3)^{p-j}.
\]
Decrease the common radius once so that \(C_0\|g\|_3\le1/2\). The sum agrees with the actual difference in \(H^{r+1}\). Any final orthogonal Fourier projection preserves the bound.
\end{proof}

The distinction between the last two rows of Proposition~\ref{analytic:series} matters at \(r=3\). The coarser bound \(m^{5/2}n^{-3/2}\) alone would give a harmonic sum. Indeed, consider the model bilinear kernel equal to this positive weight. For an integer \(L\ge2\) put \(H_L=\sum_{h=1}^L h^{-1}\). Take Fourier coefficients \(k^{-3}/\sqrt L\) on \(2L\le k\le4L\) in the first slot and \(h^{-7/2}/\sqrt{H_L}\) on \(1\le h\le L\) in the second, zero elsewhere. Both \(H^3\) norms stay bounded. At each \(3L\le j\le4L\), every \(h\) contributes with \(k=j-h\), and the output coefficient multiplied by \(j^{9/2}\) is at least \(\sqrt{H_L/L}\). Summing the squares over these outputs gives at least \(H_L\). This rules out an endpoint estimate based on the coarse majorant alone. The two terms for the actual field are tested separately below.

The high-region estimate \eqref{high:forcing} treats both terms together using the full remainder's one-derivative gain.

\subsection{Local solutions and strong convergence}\label{balanced:flow}

After rotation write
\[
 \mathcal V(g)=L(g)g+\mathcal R(g),\ L(g)=-T_b\partial-iT_\lambda\Lambda .
\]
By Lemma~\ref{limits:tails}, for \(m\ge3\) we have
\[
 \|b\|_3+\|\lambda-1\|_3\le C\|g\|_3,\ \|\mathcal R(g)\|_m\le C_m\|g\|_m\|g\|_3 .
\]
All three maps are locally Lipschitz at fixed regularity with constants controlled by the low-norm analyticity margin and high-norm bound, by telescoping their series over slots.

\paragraph{Local lifespan.}
Fix integers \(m\ge7\) and \(K\ge1\). Let \(P_K\) project only the final state onto \(0<|j|\le K\). For initial state \(g_{\rm in}\) solve the finite-dimensional ODE
\[
 \dot g_K=P_K\mathcal V(g_K),\ g_K(0)=P_Kg_{\rm in} .
\]
For each evaluation at \(g_K\), solve the full inverse \eqref{balanced:fixed} and compute all internal products before applying \(P_K\) to the output. In the \(H^m\) energy move \(P_K\) to the other factor and drop it. For \(p(k)=k\) or \(\sqrt{|k|}\) put \(j=k+l\). The cutoff is symmetric in \(j,k\) and \(b,\lambda\) are real. For nonzero \(j,k\) on the cutoff support, taking real parts pairs the two contributions of each coefficient and leaves the difference
\[
 \left|\frac{|j|^m}{|k|^m}p(k)
       -\frac{|k|^m}{|j|^m}p(j)\right|
 \le C_m |l| .
\]
Let \(u=\min(|j|,|k|)\), \(x=\max(|j|,|k|)/u\). On the support, \(1\le x\le\beta=33/31\) and \(u(x-1)=|l|\). For \(\theta=1,1/2\) the difference is
\(u^\theta(x^m-x^{\theta-m})\le C_m u(x-1)\)
by the mean value theorem. For each \(l\), Cauchy--Schwarz pairs the two translates of the weighted state. For \(f=b,\lambda-1\) use
\(\sum_{l\ne0}|l||f_l|\le(\sum_{l\ne0}|l|^{-4})^{1/2}\|f\|_3\).
Constant coefficients drop out. Including the remainder gives
\[
 \left|\frac d{dt}\|g_K\|_m^2\right|
      \le C^{\rm loc}_m\|g_K\|_3\|g_K\|_m^2 .
\]
Choose \(C^{\rm loc}_m>0\) and \(r_m>0\) so the closed \(2r_m\) ball lies in the domain of these estimates. If \(\|g_{\rm in}\|_m\le r_m\), then up to the first exit in either time direction, \(\|g_K\|_3\le2r_m\). Thus
\[
 \|g_K(t)\|_m^2\le r_m^2 e^{2C^{\rm loc}_m r_m|t|}\le2r_m^2
\ \text{for}\ |t|\le\tau_m:=\frac{\log 2}{2C^{\rm loc}_m r_m}.
\]
This excludes an exit, and continuation of the finite-dimensional equation gives the common interval. The full field satisfies \(\|\mathcal V(g_K)\|_{m-1}\le C_m' r_m\) there, before output projection.

\paragraph{A weighted estimate for the high frequencies.}
A weight that increases up to a chosen frequency and then stays constant gives a direct error bound for the approximation. Fix an integer \(h\ge1\) and \(D\ge1\). Write \(\omega_D\) for the Fourier multiplier with symbol
\[
 \omega_D(j)=\min\{1,(|j|/D)^h\}.
\]
All estimates below are uniform in \(D\) and the projection indices. Constants may depend on \(m,h\) and \(T=\tau_m\). We claim
\begin{equation}\label{balanced:tail}
 \sup_{|t|\le T}\|\omega_D g_K(t)\|_m
 \le C_{m,h,T}\|\omega_D g_{\rm in}\|_m .
\end{equation}
For the principal part, the ratio \(y\) of the larger to the smaller combined weight \(|j|^m\omega_D(j)\) lies between \(x^m\) and \(x^{m+h}\). For \(\theta=1,1/2\) the paired difference is \(u^\theta(y-x^\theta/y)\), nonnegative and increasing in \(y\). Thus the preceding pairing at order \(m+h\) bounds it by \(C_{m+h}|l|\), even across the change of weight at \(D\). No norm of the state at order \(m+h\) enters.

For a paraproduct, \(\omega_D(j)\le\beta^h\omega_D(k)\) on its support. The Wiener bounds in Lemma~\ref{limits:tails} therefore give
\[
 \|\omega_D\mathcal R_0(g)\|_m+
 \|\omega_D\mathcal R_{-1/2}(g)\|_m
 \le C_{m,h}\|g\|_3\|\omega_D g\|_m .
\]
For the remaining term, in row two of Proposition~\ref{analytic:series} keep the largest slot \(i\) until we have used
\(\omega_D(k_{\rm out})\le p^h\omega_D(k_i)\). The same convolution estimate as in \eqref{balanced:tame} gives
\[
 \|\omega_D(\mathcal R_{+1})_p(g)\|_{m+1}
 \le C_0^p p^{m+h+3}\|\omega_Dg\|_m\|g\|_3^{p-1}.
\]
The series sums on the same low-norm ball. As \(P_K\) commutes with the weight, pairing the equation now gives
\(
 |(\|\omega_D g_K\|_m^2)'|\le C_{m,h}\|g_K\|_3\|\omega_D g_K\|_m^2
\),
which proves \eqref{balanced:tail}. The carrier estimate for the two principal terms, using \(|p(k)|\le|k|\), also gives
\[
 \|\omega_D\mathcal V(g)\|_{m-1}
 +\|\omega_D\mathcal R_{+1}(g)\|_{m+1}
 \le C_{m,h}\|\omega_D g\|_m .
\]

\paragraph{Comparing the common low frequencies.}
Let \(K'\ge K\ge2\) and use the same initial datum. Set \(D=K/2\), \(s=m-1\), \(e=g_K-g_{K'}\) and \(b_D=\|\omega_Dg_{\rm in}\|_m\). Take a smooth even function \(0\le\phi\le1\) equal to one on \([-1,1]\) and zero outside \((-2,2)\). Let \(S_D\) have symbol \(\phi(j/D)\) and put \(z=S_De\). By \eqref{balanced:tail},
\[
 \|e-z\|_m+D\|e-z\|_s\le C b_D ,
\]
since \(1-S_D=(1-S_D)\omega_D\) and on this support \(D|j|^s\le |j|^m\). The bound uses the weighted estimates on the two solutions separately. On mean-zero fields \(S_DP_K=S_DP_{K'}=S_D\). Thus \(z(0)=0\) and
\[
 \dot z={}L(g_K)z+[S_D,L(g_K)]e
 +S_D\big((L(g_K)-L(g_{K'}))g_{K'}+\mathcal R(g_K)-\mathcal R(g_{K'})\big).
\]
For either principal multiplier,
\(
 |\phi(j/D)-\phi(k/D)|\,|p(k)|\le C|l|
\)
on the paraproduct support. Indeed, for a nonzero difference the smaller magnitude is below \(2D\) and hence \(|k|\le2\beta D\). Apply the mean value theorem. Summing first at fixed shift and then using the weighted absolute coefficient sums from the energy estimate bounds the commutator in \(H^s\) by \(C\|e\|_s\). The differences of \(b,\lambda\) have Wiener norms bounded by \(C\|e\|_s\). Hence
\[
 \|(L(g_K)-L(g_{K'}))g_{K'}\|_s
 \le C\|e\|_s\|g_{K'}\|_{s+1}.
\]
The remainder is Lipschitz in \(H^s\) on this ball. Pairing the equation for \(z\) at order \(s\), with \(\|e\|_s\le\|z\|_s+C b_D/D\), gives
\[
 |(\|z\|_s^2)'|\le C(\|z\|_s^2+b_D^2/D^2).
\]
Gronwall's inequality yields \(\sup_{|t|\le T}\|z(t)\|_s\le C b_D/D\). The factor \(D^{-1}\) compensates for the last derivative since \(\|z\|_m\le2D\|z\|_s\). Consequently
\[
 \sup_{|t|\le T}\|g_K(t)-g_{K'}(t)\|_m
 \le C_{m,h,T}\|\omega_{K/2}g_{\rm in}\|_m .
\]
The same right-hand side, with a possibly larger constant, bounds the differences of the projected fields in \(H^{m-1}\) and of the projected smoothing remainders in \(H^{m+1}\). For either map \(\mathcal F\) decompose the difference as
\[
 P_K(\mathcal F(g_K)-\mathcal F(g_{K'}))+(P_K-P_{K'})\mathcal F(g_{K'}).
\]
Use local Lipschitz continuity for the first term. The second uses the weighted bound for \(\mathcal F\) and \eqref{balanced:tail}, since \(\omega_D=1\) on its support.

\paragraph{Convergence, rates and uniqueness.}
For each datum \(b_D\to0\) by dominated convergence in the Fourier sum, uniformly on compact sets by finite covers since \(\|\omega_D\|_{H^m\to H^m}\le1\). The full sequence thus converges in \(C H^m\cap C^1H^{m-1}\). By continuity of the field and strong convergence of the final projections the limit satisfies \(\dot g=\mathcal V(g)\). Likewise
\[
 P_K\mathcal R_{+1}(g_K)\longrightarrow\mathcal R_{+1}(g)
\ \text{in } C H^{m+1}.
\]
These convergences are uniform on compact sets of initial data.
Indeed, by the uniform Cauchy estimate the limiting solution map is
continuous there. The trajectories together have compact image in
\(H^m\), as do their images under the field in \(H^{m-1}\) and the
smoothing remainder in \(H^{m+1}\). Output projections thus converge
uniformly on all three images. For \(0<\sigma\le h\), \(\omega_D(j)\le(|j|/D)^\sigma\)
yields
\[
\|g_K-g\|_{C H^m}\le C_{m,h,T}(2/K)^\sigma
\|g_{\rm in}\|_{m+\sigma}.
\]

For two exact solutions, apply the difference estimate at order \(s=m-1\) directly to their difference, with no projection or commutator. The regularity \(C H^m\cap C^1H^{m-1}\) justifies the pairing, so Gronwall's inequality gives uniqueness. On a convergent sequence of initial data together with its limit, the projected solution maps are continuous and converge uniformly in \(C H^m\cap C^1H^{m-1}\). This proves continuous dependence.

Write \(\mathscr T:(W,Z_0)\mapsto g\) for the forward balancing map and \(\mathscr X=(W_t,\Lambda V_t)\) for the original field. By definition \(\mathcal V(\mathscr T X)=\mathrm d\mathscr T(X)[\mathscr X(X)]\) in \(H^{m-1}\) for \(X=(W,Z_0)\in H^m\). Both balancing maps are analytic and mutually inverse in \(H^{m-1}\). Differentiating \(X(t)=\mathscr T^{-1}g(t)\) gives \(\dot X=\mathscr X(X)\), recovering \eqref{balanced:vf}. Before passage to the limit \(g_K\) need not solve the graph equations.

\subsection{Physical data, uniqueness of graph solutions and continuation}\label{balanced:restart}

\paragraph{Transforming physical data.}
For \(w\in H^{R+7/4}_0\) use
\[
 \eta=|D_x|^{1/4}(w+\bar w)/\sqrt2,\ \psi=|D_x|^{-1/4}(w-\bar w)/(i\sqrt2).
\]
Thus \(\eta\in H^{R+3/2}\) and \(\psi\in H^{R+2}\). Put \(m_*=R+3/2\). Section~\ref{balanced:graph} gives \(Y\in H^{R+1}\). For this fixed \(X\) composition is bounded on \(H^R,H^{R+1}\) and hence on \(H^{R+1/2}\) by Hilbert scale interpolation. Indeed apply the three-lines theorem to finite input and output projections of \([D]^{R+z} C_X[D]^{-R-z}\), where \(C_X u=u\circ X\) and \([D]\) has symbol \([j]\). Imaginary powers are unitary on both boundaries. Removing the projections gives a bound uniform on small balls. Continuous dependence still needs proof since initially the displacement varies continuously only in \(H^{R+1}\). Put \(a_*=R+1/2\) and assume in \(H^{R+1}\) that \(X_j-\mathrm{Id}\to X-\mathrm{Id}\). If \(u_j\to u\) in \(H^{a_*}\), for any trigonometric polynomial \(p\),
\[
 \|C_{X_j}u_j-C_Xu\|_{a_*}
 \le C_R\big(\|u_j-u\|_{a_*}+2\|u-p\|_{a_*}\big)
      +\|(C_{X_j}-C_X)p\|_{a_*}.
\]
The last term vanishes by strong continuity at integer order \(H^{R+1}\). Letting \(p\to u\) proves strong continuity. In particular \(f=\eta_x\circ X\) depends continuously on the data in \(H^{a_*}\) with sufficiently small norm. The operator \(h\mapsto f\mathcal H h\) varies continuously in operator norm there with norm below \(1/2\). By
\[
 Y_\alpha=(1-f\mathcal H)^{-1}f
\]
and the Neumann series, \(Y_\alpha\) depends continuously in \(H^{a_*}\). Using the known mean, \(Y\) and \(X-\mathrm{Id}\) thus depend continuously in \(H^{m_*}\). The identity \((\psi\circ X)'=(\psi'\circ X)X'\) and the algebra property of \(H^{a_*}\) give continuous dependence also for \(\Psi\in H^{m_*}\). This yields a uniform operator bound for \(C_X\) on \(H^{m_*}\).

Hence \(W,V\in H^{R+1/2}_-\). The initial map from physical to
balanced data is continuous near zero and satisfies
\begin{equation}\label{local:initial}
 \mathscr I_R: H^{R+7/4}_0\to H^R_0
,\ \|\mathscr I_R(w)\|_R\le C_R(\|\eta\|_{m_*}+\|\psi\|_{m_*})
 \le C_R'\|w\|_{R+7/4}.
\end{equation}
The regularities in the transformation are as follows, without support restrictions.
\[
\begin{array}{c|c|c|c|c}
  \text{physical input}&\eta,\ \psi&Y,\ \Psi&W,\ V&W,\ \Lambda V\\\hline
  R+7/4&R+3/2,\ R+2&R+3/2&R+1/2&R
\end{array}
\]
The last column gives the common regularity of the pair. In fact \(W\) retains an extra half derivative. The powers in \(w\) alone give
\[
 2\|w\|_s^2=\|\eta\|_{s-1/4}^2+\|\psi\|_{s+1/4}^2
\]
by reality of the two physical functions. The estimate for \(g\) also has to control \(\Lambda V\), with \(V=\mathcal Q_\alpha/J\).

\paragraph{Linearization at the origin in the top norm.}
Two estimates distinguish the size of a single datum from the effect of moving the background. Write \(\rho=\|w\|_{R+7/4}\) and let \(\mathcal L\) be the Fourier multiplier with entries \(2|j|^{5/4}\). For \(\rho\) sufficiently small,
\[
 \|\mathscr I_R(w)\|_R\le C_R\|w\|_{R+5/4},\ \|\mathscr I_R(w)-\mathcal Lw\|_R\le C_R\rho^{3/2}.
\]
Indeed \(Y=\eta\circ X\) and the composition bounds give
\(\|W\|_R\lesssim_R\|\eta\|_{R+1}\). Since \(J^{-1}\) is uniformly bounded in \(H^{R+1/2}\), the same argument for \(\psi\circ X\) gives
\(\|\Lambda V\|_R\lesssim_R\|\psi\|_{R+3/2}\). The boundedness of \(T_A\) and the isometry in the definition of \(g\) give the first estimate.

For the second, put \(d=X-\mathrm{Id}\), so \(\|d\|_{m_*}\lesssim_R\rho\). The preceding composition bounds hold uniformly for \(\mathrm{Id}+\theta d\), \(0\le\theta\le1\). For \(b=R+1\) or \(R+3/2\), split a mean-zero \(f\in H^{b+1/2}\) at frequency \(L\ge1\). Integrate the derivative along this segment on the low part and bound the two compositions separately on the high part. This gives
\[
 \|f\circ X-f\|_b
 \lesssim_R \|d\|_b\|\Pi_{\le L}f\|_{b+1}+\|\Pi_{>L}f\|_b
 \lesssim_R(\rho L^{1/2}+L^{-1/2})\|f\|_{b+1/2}.
\]
Both contributions in parentheses are \(O(\sqrt\rho)\) precisely when \(L\asymp\rho^{-1}\). Take \(L=\lceil\rho^{-1}\rceil\) for \(\rho>0\) and use \((f,b)=(\eta,R+1),(\psi,R+3/2)\). In the respective norms one can replace \(Y,\Psi\) by \(\eta,\psi\) at cost \(O_R(\rho^{3/2})\). Replacing \(J^{-1}\) by one in \(V\) and \(T_A\) by the identity in \(U\) costs \(O_R(\rho^2)\) in the balanced norm, by the algebra bound on \(J^{-1}-1\) and the analytic coefficient bound on \(A-1\). At \(j<0\) the linear terms \((\mathcal H+i)\partial\eta\) and \(2\Lambda P_-\partial\psi\) have coefficients \(2|j|\eta_j\) and \(-2i|j|^{3/2}\psi_j\). Taking their difference on the negative half-axis and the conjugated sum on the positive half-axis, each divided by \(\sqrt2\), gives \(\mathcal Lw\).

In particular the derivative at zero exists at the indicated top regularity. On the small \(\rho\)-ball, convergence to zero in any \(H^{R+d'}\), \(d'<7/4\), implies convergence of the balanced data to zero in \(H^R\), by interpolation up to \(R+5/4\) if necessary. The first estimate compares only with zero.

A comparison at a moving background requires its high-frequency tail. Write \(x=(\eta,\psi)\), let \(x_*\) denote another small datum and use the sum norm on pairs. For \(L\ge1\),
\[
 \|g-g_*\|_R\lesssim_R
 \|x-x_*\|_{m_*}+\|\Pi_{>L}x_*\|_{m_*}
 +\|\Pi_{\le L}x_*\|_{m_*+1}\|\eta-\eta_*\|_R .
\]
Indeed, put \(d=X-X_*=\mathcal H(Y-Y_*)\). First use \(Y=\eta\circ X\) at order \(R\), absorbing the term \(C_R\|\eta_*\|_{R+1}\|d\|_R\), to get \(\|d\|_R\lesssim_R\|\eta-\eta_*\|_R\). At order \(m_*\) split
\[
 Y-Y_*=(\eta-\eta_*)\circ X+
          (C_X-C_{X_*})\Pi_{>L}\eta_*+
          d\int_0^1(\Pi_{\le L}\eta_*)'\circ(X_*+\theta d)\,d\theta .
\]
Use the uniform composition bounds for the first two terms. For the integrand \(h\) use
\(\|dh\|_{m_*}\lesssim_R\|d\|_{m_*}\|h\|_R+\|d\|_R\|h\|_{m_*}\),
by Fourier convolution. The first term is absorbed since \(\|h\|_R\lesssim_R\|\eta_*\|_{R+1}\). The second gives the last term of the claimed estimate. Repeat the splitting for \(\Psi-\Psi_*\), now using the bound for \(d\) already obtained. Differentiation, division by \(J\), and the forward balancing map are locally Lipschitz from these conformal data to \(g\) in the indicated norms. For \(x_*\) bounded in \(H^{m_*+1}\) let \(L\to\infty\) to get a Lipschitz estimate with constant depending on that bound. On any compact set of centers the tail tends uniformly to zero, giving uniform continuity by first fixing \(L\).

\paragraph{Reconstruction, uniqueness and continuation.}
For local balanced solutions with \(m=R\), inversion gives \(W,\Lambda V\in C H^R\cap C^1H^{R-1}\). The two primitives in \eqref{balanced:means} lie in \(C H^{R+1}\). Composition and \eqref{balanced:traces} give the physical bounds of the theorem and put both graph components in \(C^1 H^R\). To compare physical variables \(w\) recovered from \(g_1,g_2\), pull each real difference \(f_1\circ X_1^{-1}-f_2\circ X_2^{-1}\) back by \(X_1\) and apply the first-order displacement estimate to \(f_2\circ X_2^{-1}\in H^{R+1}\). Thus the \(H^R\) differences of both components are controlled by \(C_R\|g_1-g_2\|_R\) and in particular \(\|w_1-w_2\|_{R-2}\le C_R\|g_1-g_2\|_R\).

Conversely, for a small graph solution with \(\eta,\psi\in C H^{R+1}\), Section~\ref{balanced:graph} gives \(W,V\in C H^R\cap C^1 H^{R-1}\). The spatial assumption alone cannot yield \(\Lambda V\in H^R\). Indeed, at a single time take \(\eta=0\) and \(\psi=\delta\sum_{j\ge1}j^{-R-2}\cos(jx)\) with \(\delta\ne0\) small. Then \(X=\mathrm{Id}\), \(J=1\) and \(V=2P_-\psi_x\), so in our normalization
\[
 \|\psi\|_{R+1}^2=\pi\delta^2\sum_{j\ge1}j^{-2},
\ \|\Lambda V\|_R^2=2\pi\delta^2\sum_{j\ge1}j^{-1}=\infty .
\]
For this reason we compare reconstructed trajectories one order below the strong norm. For a graph trajectory the available regularity gives \(\Lambda V\in C H^{R-1/2}\cap C^1H^{R-3/2}\). The balancing map and its chain rule therefore give a solution \(g\in C H^{R-1}\cap C^1H^{R-2}\). Apply uniqueness at \(m=R-1\ge7\) to compare two such solutions. Graphs agreeing initially coincide throughout the common small neighborhood.

Shrink \(r_R\) so that the \(2r_R\) ball lies in the common domain
of inversion, reconstruction and lower-order uniqueness, with
\(X_\alpha>1/2\) and \(2C_Rr_R\) below the physical smallness threshold.
If \(\|g\|_R\le r_R\) up to a finite endpoint \(T\), restart at
any interior \(t_0\) with \(|T-t_0|<\tau_R/2\). Uniqueness on the
overlap extends the solution past \(T\) in either time direction,
without a bound on \(\|w(t)\|_{R+7/4}\). This proves
Theorem~\ref{balanced:main}.

\keepheading
\subsection{High-frequency remainder bounds and the physical Hamiltonian}\label{balanced:use}

For \(g=\varepsilon u\) in the strong ball,
\eqref{balanced:kernel} gives
\(\varepsilon^{-1}\|\Pi_{\ge A}\mathcal R_{+1}(g)\|_R
 \le C_R\varepsilon A^{-1}\|u\|_R^2\).
At \(A=a_0\varepsilon^{-4}\) this is of order \(\varepsilon^5\).
A gain of only half a derivative would give order \(\varepsilon^3\).
Only the output is projected.

\paragraph{Analyticity of the physical graph equations at lower regularity.}
We verify graph-field analyticity separately and fix symplectic signs for the physical normal form. Set \(r=R-2,\ q_*=r-5/4\) and \(E_s=L^2((-\infty,0),H_x^s)\). Flatten the domain by \(y=z+\eta(x)\) and put \(u_{\rm fl}(x,z)=\phi(x,z+\eta(x))\). The energy matrix is
\[
 A_g=\begin{pmatrix}1&-\eta_x\\-\eta_x&1+\eta_x^2\end{pmatrix}.
\]
On \(E_0\) let \(\Pi_{\nabla}\) denote the orthogonal projection onto the closure of gradients of zero-trace functions. This space splits by horizontal modes into \(\{(ijv,v'):v\in H^1_0(-\infty,0)\}\) at nonzero frequencies and \(\{(0,h):h\in L^2(-\infty,0)\}\) at zero since any \(L^2\) function orthogonal to all compactly supported test derivatives vanishes. Thus \(\Pi_{\nabla}\) has norm one on every \(E_s\). With \(P_0 f=e^{z|D_x|}f\) we have \(\|\nabla P_0 f\|_{E_s}=\||D_x|^{1/2}f\|_{H^s}\) and \(\Pi_{\nabla}\nabla P_0 f=0\). In \(E_0\) the zero-trace condition and weak harmonic equation respectively yield
\[
 (1-\Pi_{\nabla})(\nabla u_{\rm fl}-\nabla P_0\psi)=0,\ \Pi_{\nabla} A_g\nabla u_{\rm fl}=0 .
\]
Check the first modewise. For nonzero modes a square-integrable gradient puts the potential in \(H^1\), with zero trace after subtraction of the Poisson extension. At zero only the vertical derivative needs square integrability. The second identity follows by orthogonality of every zero-trace test gradient to \(A_g\nabla u_{\rm fl}\). Combining gives
\[
 \nabla u_{\rm fl}=(1+\Pi_{\nabla}(A_g-1))^{-1}\nabla P_0\psi .
\]
If \(w\in H^r_0\), then \(\eta_x\in H^{q_*}\) and \(\psi\in H^{r+1/4}\), so \(\nabla P_0\psi\in E_{q_*}\). For sufficiently small \(\|w\|_r\) the one-dimensional algebra bound and \(H^{q_*}\hookrightarrow L^\infty\) give
\[
 \max_{s\in\{0,q_*\}}\|\Pi_{\nabla}(A_g-1)\|_{E_s\to E_s}
 \le C_{q_*}(\|\eta_x\|_{q_*}+\|\eta_x\|_{q_*}^2)<1/2 .
\]
The two Neumann series agree termwise. Their sum in \(E_{q_*}\) is therefore the gradient of the finite-energy solution and depends real analytically on \(w\). Testing against \(\nabla P_0 f\) and using duality between \(E_{q_*}\) and \(E_{-q_*}\) gives
\[
 |\langle G(\eta)\psi,f\rangle|
 \le C\|A_g\nabla u_{\rm fl}\|_{E_{q_*}}\|f\|_{H^{1/2-q_*}} .
\]
The pairing integrates over the physical boundary. Hence \(G(\eta)\psi\) depends real analytically on \(w\) into \(H^{r-7/4}\). This algebra contains \(\psi_x,\eta_x\) and \((1+\eta_x^2)^{-1}\) is analytic on a small ball. Thus the right-hand side of \eqref{balanced:ww} is analytic there. Returning to \(w\) loses at most another \(1/4\) derivative, so \(X_{\rm ww}:H^r_0\to H^{r-2}_0\) is real analytic. Here \(r\) is fixed.

\paragraph{Boundary traces and energy variation.}
Write \(U=\nabla u_{\rm fl}\), \(F_g=A_g U\). Both depend analytically on the data in \(E_{q_*}\). The identities
\[
 \partial_z(F_g)_2=-\partial_x(F_g)_1,\ \partial_z U_1=\partial_x U_2
\]
control the two vertical derivatives in \(E_{q_*-1}\). For either \(f=(F_g)_2\) or \(f=U_1\),
\[
 \|f(\cdot,0)\|_{H^{q_*-1/2}}^2
 \le 2\|f\|_{E_{q_*}}\|\partial_z f\|_{E_{q_*-1}} .
\]
Indeed integrate \(\partial_z|\widehat f(j,z)|^2\) up to zero for each horizontal mode, distribute the weight as \([j]^{q_*}[j]^{q_*-1}\) and sum by Cauchy--Schwarz. This uses the inhomogeneous trace norm, including the zero mode. Testing the divergence equation against the Poisson extension identifies the first trace as \(G(\eta)\psi\), and the second is \(\psi_x\). Solving \((1+\eta_x^2)U_2=(F_g)_2+\eta_x U_1\) recovers the vertical trace and then the horizontal trace \(U_1-\eta_x U_2\), in agreement with \eqref{balanced:traces}.

Take \(H=\tfrac12\int\eta^2\,dx+\tfrac12\langle U,A_g U\rangle_{E_0}\). Differentiating \((1-\Pi_{\nabla})U=\nabla P_0\psi\) gives
\[
 \langle A_g U,\delta U\rangle_{E_0}
 =\langle A_g U,\nabla P_0\delta\psi\rangle_{E_0}
 =\langle G(\eta)\psi,\delta\psi\rangle ,
\]
since \(\Pi_{\nabla} A_g U=0\). At fixed trace this vanishes. For the height increment \(h\) the remaining kinetic term has integrand
\[
 \tfrac12 U\cdot A_g'[h]U=-h_x(U_1-\eta_x U_2)U_2 .
\]
In physical variables its integral is \(-\int h_x\int_{-\infty}^{\eta(x)}\phi_x\phi_y\,dy\,dx\). For smooth data differentiate the inner integral, first with a fixed horizontal lower boundary below the graph. Harmonicity gives \(\partial_x(\phi_x\phi_y)=\partial_y(\phi_x^2-\phi_y^2)/2\). The lower boundary term tends to zero by Fourier decay at depth. The moving upper limit contributes \(+\eta_xV_{\rm h}B_{\rm v}\). Integration by parts in \(x\) therefore gives the kinetic height derivative
\[
 \tfrac12(V_{\rm h}^2-B_{\rm v}^2)+\eta_x V_{\rm h}B_{\rm v}
 =\tfrac12(V_{\rm h}+\eta_x B_{\rm v})^2-\tfrac12(1+\eta_x^2)B_{\rm v}^2
 =\tfrac12\psi_x^2-\frac{(G(\eta)\psi+\eta_x\psi_x)^2}{2(1+\eta_x^2)} .
\]
To pass to general \(w\) in the small \(H^r_0\) ball, project both \(w\) and the test direction onto \(0<|j|\le n\) and let \(n\to\infty\). The left side, the variation of \(H\), converges by analyticity of the gradient map into \(E_{q_*}\) and of the coefficient matrix acting there. On the right the traces converge in \(H^{q_*-1/2}\) by the trace inequality applied to differences and the two vertical derivative identities. This space is an algebra, so the boundary formulas pass to the limit. All these convergences are uniform on compact sets of data and directions by continuity and the contraction property of the projections. Thus \(\eta_t=\delta_\psi H,\ \psi_t=-\delta_\eta H\) modulo constants in the potential, or equivalently \(\dot w=-i\partial_{\bar w}H\) in orthonormal complex Fourier variables. Here \(\partial_{\bar w_j}\) treats \(w_j\) and \(\bar w_j\) as independent variables.

\begin{proposition}\label{balanced:orbit}
Let \(w=\Upsilon(g)\) be the physical variable reconstructed by \eqref{balanced:means}. On a compact interval where a balanced solution stays in the small \(H^R_0\) ball,
\[
 \dot w=X_{\rm ww}(w),\ \|w\|_{R+3/4}+\|\dot w\|_{R-1/4}\le C_R\|g\|_R
\]
with both quantities continuous in the indicated spaces. For \(w_K=\Upsilon(g_K)\) on the common existence interval of the projected solutions, \(K\ge2\), one has
\[
 \sup_t\|\dot w_K-X_{\rm ww}(w_K)\|_{R-1/4}
 \le C_R\|\omega_{K/2}g_{\rm in}\|_R
\]
with \(h=1\) in the weight. The Hamiltonian identity for \(w\) and the high projection bound of this subsection for \(g\) hold on the same interval whenever \(\|g\|_R\le B_*\varepsilon\) there.
\end{proposition}

\begin{proof}
First allow an arbitrary small curve \(g\in C H^R_0\cap C^1 H^{R-1}_0\). Inverting the balancing map at the two orders and using \eqref{balanced:means} gives \(\zeta,\mathcal Q\in C H^{R+1}\cap C^1 H^R\), with their time derivatives bounded in \(H^R\) by \(C_R\|\dot g\|_{R-1}\). Indeed the derivative of the inverse is bounded on the small \(H^{R-1}\) ball, and each primitive gains one order. For either \(f=\eta,\psi\) put \(m_f=f\circ X\), respectively \(Y,\Re\mathcal Q\). Then
\[
 \dot f=\left(\dot m_f-\frac{\partial m_f}{X_\alpha}\dot X\right)\circ X^{-1}
\ \text{in }H^R .
\]
To see this, subtract \(f(t)\circ X(t+h)\) from \(m_f(t+h)\), divide by \(h\) and compose with \(X(t+h)^{-1}\). In the term with \(f(t)\) held fixed, integrate \(f_x(t)\) along the segment of displacements. Strong continuity of composition in \(H^R\) and the algebra estimate give the formula. Thus \(\dot w=\mathscr D_g\dot g\) for a real-linear map with
\(\|\mathscr D_g v\|_{R-1/4}\le C_R\|v\|_{R-1}\).
For any such direction the physical components have mean zero. Indeed, differentiating \(\langle m_f X_\alpha\rangle=0\) and integrating by parts gives \(\langle(\mathrm dm_f)X_\alpha-(\partial m_f)\mathrm dX\rangle=0\). All factors in this expression vary strongly continuously with \(g\in H^R,v\in H^{R-1}\), by the chain rule and strong continuity of composition. The reconstructed \(H^{R+1}\) graphs give the asserted bound for \(w\).

Through every such small state the exact local solution recovers \eqref{balanced:ww}, hence
\(\mathscr D_g\mathcal V(g)=X_{\rm ww}(\Upsilon(g))\).
Here the harmonic extension in the Hamiltonian computation agrees with the conformal one by uniqueness at finite energy. The identity first holds in \(H^{R-4}\), and its left side lies in \(H^{R-1/4}\) with the claimed bound by Lemma~\ref{gain:coarse}. Shrink the initial ball so that all projected trajectories stay in this neighborhood. Their defect is exactly
\(-\mathscr D_{g_K}(1-P_K)\mathcal V(g_K)\).
The discarded field has zero mean and is supported in \(|j|>K\), where \(\omega_{K/2}=1\). The weighted field bound following \eqref{balanced:tail} and that estimate itself give the second assertion.

For fixed initial data the defect tends to zero. Strong convergence in \(C H^R\) gives \(w_K\to w\) in \(C H^{R+3/4}\) by reconstruction and \(X_{\rm ww}(w_K)\to X_{\rm ww}(w)\) in \(C H^{R-4}\) by analyticity. The convergence in \(C^1 H^{R-1}\) and the formula for \(\mathscr D_g v\) even give \(\dot w_K\to\dot w\) in \(C H^{R-1/4}\). The projected remainders converge by the same tail estimate in \(C H^{R+1}\). On overlapping local intervals uniqueness identifies both limits. The high projection bound is then applied directly to \(g\), independently of the rate in the defect estimate.
\end{proof}

For later use, Lemma~\ref{gain:gain} also bounds
\((n\partial_n)^a\widetilde K_p\) by \(C_a C^p m^2/n\) in the
separated region, by expansion in \(n^h\partial_n^h\).
Both carrier signs use the same real \(b,\lambda\). Reflection
and conjugation recover their Fourier coefficients at \(l\)
from those at \(-l\), and real polarization followed by
complexification gives the identity for each label. With incoming
momentum \(k\) and time sign \(\sigma\), the two multipliers are
\(-ik\) and \(-i\sigma\sqrt{|k|}\).
\keepheading
\section{Finite normal forms along the physical solution}\label{normal:sec}

For each fixed Hamiltonian degree \(M\ge5\) we construct two state polynomials. One reads off the resonant dynamics at lower regularity. The other expresses the balanced variable in terms of those dynamics and correction terms. Both identities hold along the full physical solution. Corollary~\ref{normal:approx} quantifies the error of truncating the data in a weaker norm.

\subsection{Conventions and statement}

Write \(z_j^+=z_j,\ z_j^-=\bar z_j\) for \(j\ne0\). In a monomial \(\prod_i z_{j_i}^{\sigma_i}\), slot \(i\) has incoming momentum \(\sigma_i j_i\) and time frequency \(\sigma_i\sqrt{|j_i|}\) with \(\sigma_i=\pm1\). Set
\[
 \Phi=\sum_i\sigma_i\sqrt{|j_i|}.
\]
Scalar Hamiltonians have zero total momentum. In state maps total input momentum equals output frequency. Kernel bounds hold for each prescribed input and time sign. For a Hamiltonian \(H\) take the vector field and bracket
\[
 (X_H)_j=-i\partial_{\bar z_j}H,\ \{F,H\}=\mathrm dH[X_F],\ H_2=\sum_{j\ne0}\sqrt{|j|}\,|z_j|^2 .
\]
Then \(\{H_2,\cdot\}\) multiplies each monomial by \(-i\Phi\). Treat \(z_j,\bar z_j\) as independent in termwise computations and set \((X_F)_{\bar z_j}=i\partial_{z_j}F\) by complex linear extension. Let \(I=(I_j)_{j\ne0}\), \(I_j=z_j\bar z_j\), and \(z^u=\prod_j z_j^{u_j}\) for finite nonnegative multi-indices. Even a nonreal monomial \(F=c z^u\bar z^{u'}\) satisfies \(\mathrm d I[X_F]=i(u-u')F\). Combine conjugate terms before restricting to the real tangent space.

\paragraph{Symplectic and Fourier conventions.}
For real \(\eta,\psi\) take \(\Omega=\int_{\mathbb T}\mathrm d\eta\wedge\mathrm d\psi\,dx\) so that \(\Omega(X_H,\cdot)=\mathrm dH\). Substituting the inverse transformation of \(w\) on nonzero modes gives
\[
 \Omega=\sum_{j\ne0}\mathrm d\eta_j\wedge\mathrm d\psi_{-j}
       =i\sum_{j\ne0}\mathrm dw_j\wedge\mathrm d\bar w_j .
\]
Indeed \(\eta_j=|j|^{1/4}(w_j+\bar w_{-j})/\sqrt2\) and \(\psi_{-j}=|j|^{-1/4}(w_{-j}-\bar w_j)/(i\sqrt2)\). Wedges with two \(w\) or two \(\bar w\) factors cancel between \(j,-j\) and the other terms combine. Likewise the quadratic energy \(\tfrac12\sum_j(|\eta_j|^2+|j||\psi_j|^2)\) reduces to \(H_2(w)\). The physical phase space already fixes the volume and factors out constant potential traces, so symplectic contractions omit \(j=0\). Ordinary products and harmonic traces retain their own zero-mode conventions.

The following integers depend only on \(M\). Here \(U\) is a bound on kernel exponents, distinct from the balanced velocity component. The parameter \(D\) denotes derivative loss, with spatial and map derivatives denoted by \(\partial_x\) and \(\mathrm d\) respectively.
\begin{equation}\label{normal:loss}
 B_2=3,\ B_d=B_{d-1}+
       \left\lceil\frac{2^{d-1}}{d-2}\right\rceil\ (3\le d\le M),
\ U=B_M(M-2),\ D=4U+12M+32 .
\end{equation}
We may enlarge \(D\). Choose integers \(R\ge 2D+20,\ s=R-D\). The values \(B_2,\ldots,B_{10}\) are \(3,7,11,17,25,38,60,97,161\). In particular \(M=8\) gives \(U=360,\ D=1568\). Let \(\mathcal L\) denote the diagonal multiplier with entries \(\mathcal L_j=2|j|^{5/4}\) and use \(O_a(\delta)\) for quantities of \(H^a\) norm at most \(C\delta\). On the mean-zero spaces \(\|\mathcal L f\|_{a-5/4}=2\|f\|_a\) for every real \(a\), by Parseval. Constants may depend on \(M,R\), fixed balls and cutoff profiles, independently of interval length and actual spectrum.

\begin{theorem}\label{normal:main}
There are state polynomials \(S,T\) of degree at most \(M-1\) with identity linear part and real homogeneous Hamiltonians \(Z_d\) for \(4\le d\le M\). Write \([\,\cdot\,]_a\) for the homogeneous part of degree \(a\) and \([\,\cdot\,]_{\le a}\) for the Taylor polynomial through that degree. Here \(S=S_{\rm nf}\) maps normal form coordinates to physical coordinates and \(T=T_{\rm nf}\) maps in the reverse direction, with \([S\circ T]_{\le M-1}=[T\circ S]_{\le M-1}=\mathrm{Id}\). Each \(Z_d\) contains only terms with \(\Phi=0\). In each \(Z_d\) the coefficient of any monomial with exactly one positive or exactly one negative incoming momentum vanishes. The quartic term is
\begin{equation}\label{normal:B}
 Z_4=\tfrac12 I\cdot\mathsf B I,\ \pi\mathsf B_{jl}=jl\min(|j|,|l|)-\tfrac12|j|^3\mathbf1_{j=l}.
\end{equation}
All these polynomials preserve momentum and have real coefficients in complex monomials.

On any compact interval of existence with \(\|g\|_R\le B_*\varepsilon\) and sufficiently small \(0<\varepsilon\), write \(w=\Upsilon(g)\) for the physical complex variable. Then \(v=T(w)\) satisfies
\begin{equation}\label{normal:eq}
 v\in C^1 H^s_0,\ \|v\|_{R-2-U}+\|\dot v\|_{R-4-U}\le C\varepsilon,\ \dot v=X_{H_2}(v)+\sum_{d=4}^M X_{Z_d}(v)+O_s(\varepsilon^M).
\end{equation}
The subscript on \(J_a\) below denotes degree. For \(1\le a\le M-1\) write \(J_a=[T\circ\Upsilon]_a\) and set \(P_a=-\mathcal L J_a\ (2\le a\le M-1)\). Then
\begin{equation}\label{normal:return}
 J_1=\mathcal L^{-1},\ g=\mathcal L v+\sum_{a=2}^{M-1}P_a(g)+O_{s-2}(\varepsilon^M).
\end{equation}
The remainder in \eqref{normal:return} stays \(O_{s-2}(\varepsilon^M)\) after one time derivative along the solution. All \(J_a,P_a\) preserve momentum and commute with componentwise conjugation. Writing \(n\) for the largest input magnitude, the kernels are bounded by \(C_M n^D\) and \(P_2\) requires only \(C_M n\).
\end{theorem}

\subsection{From the graph field to finite algebraic identities}\label{normal:identity}

\paragraph{Kernels and frequency powers of the Dirichlet--Neumann operator.}
In the orthonormal Fourier basis,
\[
 H=\tfrac12\int_{\mathbb T}(\eta^2+\psi G(\eta)\psi)\,dx ,
\ \eta=|D_x|^{1/4}(w+\bar w)/\sqrt2,\ \psi=|D_x|^{-1/4}(w-\bar w)/(i\sqrt2).
\]
Section~\ref{balanced:use} gives real analyticity of the physical field \(X_{\rm ww}:H^{R-2}_0\to H^{R-4}_0\) and the symplectic signs above. Start with ordinary exponentials. For \(b\ne0\) the harmonic function \(e^{ibx+|b|y}\) has trace satisfying
\[
 G(\eta)e^{ibx+|b|\eta}
       =(|b|-ib\eta_x)e^{ibx+|b|\eta} .
\]
The trace can have nonzero mean. Subtracting it leaves the identity unchanged since the constant extension gives \(G(\eta)1=0\). Differentiate successively along labelled trigonometric directions. For height slots \(E\) put \(k_A=\sum_{i\in A}k_i\).
For \(b\in\mathbb Z\) the kernel is defined with the potential held fixed,
\[
 K(b;E)e^{i(b+k_E)x}
   =\left.\left(\prod_{i\in E}\partial_{t_i}\right)
       G\left(\sum_{i\in E}t_i e^{ik_i x}\right)e^{ibx}\right|_{t=0}.
\]
Then \(K(0;E)=0\), \(K(b;\emptyset)=|b|\) and for nonempty sets
\begin{equation}\label{normal:DN}
 K(b;E)=|b|^{|E|+1}+b|b|^{|E|-1}k_E
 -\sum_{\emptyset\ne A\subseteq E}|b|^{|A|}
                         K(b+k_A;E\setminus A).
\end{equation}
The first two terms come from differentiating the right side of the
trace identity. On its left, \(A\) records the derivatives falling on
the exponential. Since every term in the sum has fewer height slots,
\eqref{normal:DN} determines all kernels up to any given order by
induction, simultaneously for all integer potential frequencies.
A relabelling that preserves the assigned momenta transports subsets,
their complements and their sums, so it preserves the kernel even
when frequencies coincide.

Put \(m=|E|\ge1,\ r=b+k_E,\ L=|b|+\sum_{i\in E}|k_i|\). Then
\[
 |K(b;E)|\le 2^m m!\,|b|\,|r|\,L^{m-1}.
\]
Indeed the two direct terms combine to \(b|b|^{m-1}r\). At each
recursive step the output \(r\) stays fixed and the current potential
frequency has magnitude at most \(L\). Each term of the full expansion
has \(m\) frequency factors before the final \(r\) or \(|r|\), the
first of magnitude \(|b|\). It is indexed by disjoint nonempty subsets
removed in order, possibly leaving a nonempty remainder for the direct
term. Fix an order on the labels. List the removed subsets consecutively,
sorting within each subset and marking its last position, then append the
sorted remainder. This is an injection into permutations with a subset
of marked positions. Thus if \(m\le M\) and all input magnitudes are
at most \(n\), the bound is \(C_M n^{m+1}\).
A Hamiltonian of degree \(d\) has two potential slots and \(d-2\) height slots. In complex variables the product of height multipliers is at most \(n^{(d-2)/4}\) and each potential multiplier has modulus at most one. Thus for \(d\ge3\) use \(n^{d-1+(d-2)/4}\le n^{3(d-2)}\). Restoring the normalization for products in the orthonormal basis changes only a fixed constant.

\paragraph{Homological equation and recursion for frequency powers.}
In the current degree-\(d\) Hamiltonian term \(H_d^{\rm cur}\) denote the part with \(\Phi=0\) by \(Z_d\). We choose the generator to satisfy
\[
 \{F_d,H_2\}=-(H_d^{\rm cur}-Z_d),\ [F_d]_{\Phi=0}=0
\]
where the second condition fixes its resonant part. Let \(\#\) denote the mixed derivative at zero in the labeled input directions without factorial normalization. On \(\Phi\ne0\) we have \((F_d)^\#=i(H_d^{\rm cur})^\#/\Phi\) since \(\{F_d,H_2\}\) has multiplier \(+i\Phi\). Update successively by \(\exp(\{F_d,\cdot\})\). For \(d=3\) zero momentum equates the largest magnitude to the sum of the other two. For any time signs,
\begin{equation}\label{normal:three}
 |\Phi|\ge\sqrt a+\sqrt b-\sqrt{a+b}\ge2-\sqrt2
\ (a,b\ge1).
\end{equation}
Here \(a,b\) are the smaller momentum magnitudes. First minimize the signed root sum in modulus, then use monotonicity of \(\sqrt a+\sqrt b-\sqrt{a+b}\) in each variable. The two unit magnitudes with the same sign and the magnitude two with the opposite sign attain the lower bound. Hence \(Z_3=0\). For the general estimate take all \(2^d\) independent sign choices for the sum of the \(d\) roots, retaining multiplicities. The monic polynomial with these roots has integer coefficients. Indeed each coefficient is a polynomial over the integers in the radicals, even in each radical separately. Remove all powers of the indeterminate dividing the polynomial. If \(\Phi\ne0\), the remaining constant term has modulus at least one and includes the factors \(\Phi,-\Phi\). Each other factor has modulus at most \(d\sqrt n\). Thus
\[
 |\Phi|^{-1}\le(d\sqrt n)^{2^{d-1}-1}
              \le C_M n^{2^{d-1}}.
\]
We use the last, coarser power in \eqref{normal:loss} and
Section~\ref{energy:input}.

\paragraph{Balance within each squarefree class.}
In a signed sum of square roots of positive integers, write each
root as \(u\sqrt h\) with \(h\) squarefree. If the sum vanishes,
then for each \(h\) the signed sum of its multipliers \(u\)
vanishes, counting repetitions.

Indeed, adjoining the relevant prime roots one at a time gives a
rational basis of their squarefree products, with independent sign
changes of the prime roots. Inductively, if the next root belonged
to the old field, each old sign change would fix or negate it since
its square is rational. Distinct basis products have distinct sign
characters, so it would be a rational multiple of one product.
Squaring contradicts parity of the new prime valuation. The extension
is therefore quadratic and each old sign change extends with either
sign on the new root. This proves the assertion, including \(h=1\).

\paragraph{Labeled contractions.}
To distinguish physical modes from incoming momenta abbreviate \(z_{\sigma k}^{\sigma}\) by \((k,\sigma)\). For a homogeneous scalar \(F_a\) write \(F_a^\#(A)\) for this mixed derivative on distinctly labeled slots \(A\), without division by \(a!\). After complexification use independent parameters even for labels with identical spatial and time signs. For \(T_0\) with \(a+b-2\) labels and total momentum zero put \(k_A=\sum_{\ell\in A} k_\ell\). Then
\[
\begin{aligned}
 &\{F_a,H_b\}^{\#}(T_0)=\sum_{\substack{A\subset T_0,\ |A|=a-1\\ k_A\ne0}}\ \sum_{\tau=\pm1}
       (-i\tau)\,F_a^\#(A\cup\{(-k_A,-\tau)\})
\\
 &\ \ {}\cdot H_b^\#((T_0\setminus A)\cup\{(k_A,\tau)\}).
\end{aligned}
\]
This is the product rule for \(\mathrm dH_b[X_{F_a}]\). The derivative of \(H_b\) in \(z_{\tau k_A}^{\tau}\) pairs with that component of the generating field, so differentiate \(F_a\) in the conjugate coordinate and multiply by \(-i\tau\). Only two time signs remain for fixed \(A\). To recover unlabeled coefficients divide by \(m!\) for each complex coordinate with time sign repeated \(m\) times, multiplying these factorials. Separately the Lie factor \(1/\ell!\) comes from applying the same generator \(\ell\) times. By \(e_j e_l=e_{j+l}/\sqrt{2\pi}\) the orthonormal factor for the original Hamiltonian is \((2\pi)^{1-d/2}\) and for a state map of degree \(d\) it is \((2\pi)^{(1-d)/2}\). For two scalars the product exponent \(2-(a+b)/2\) matches degree \(a+b-2\), with no extra normalization.

\paragraph{Coefficients of the cubic generating flow.}
Write \(D_3=\{F_3,\cdot\}\). Since \(D_3H_2=-H_3\), for \(j\ge1\) the coefficient of \(D_3^j H_3\) in \(\exp(D_3)(H_2+H_3)\) is \(1/j!-1/(j+1)!\). Before the next flow,
\[
 \begin{aligned}
 &[e^{D_3}H]_4=H_4+\tfrac12D_3H_3,\\
 &[e^{D_3}H]_5=H_5+D_3 H_4+\tfrac13 D_3^2H_3,\\
 &[e^{D_3}H]_6=H_6+D_3 H_5+\tfrac12D_3^2H_4+\tfrac18D_3^3H_3 .
\end{aligned}
\]
The quadratic term contributes \(-D_3^2H_3/6\) and \(-D_3^3H_3/24\) to the last two lines respectively. Coordinate flows retain the usual Lie factorials. A bracket contracts opposite nonzero momenta at two vertices. Cutting this internal edge determines its frequency by the sum of external momenta on either side. Successive brackets join distinct trees without cycles. For a coordinate root use the side away from the prescribed output. Thus each internal magnitude is at most the sum of input magnitudes. At fixed degree we multiply kernels and sum over finitely many slot choices without an independent high internal sum. Canonical contractions omit zero, while zero potential frequencies in the trace recursion follow \eqref{normal:DN}.

Assign degree increments \(d-2\) to nonlinear Hamiltonians and \(a-1\) to state maps. Both increments are additive under contraction. For a state substitution let \(K_b\) be homogeneous of degree \(b\) and let \(L(0)=0\). With \(\Pi_b(I)\) the unordered partitions of the input labels into \(b\) nonempty blocks, the mixed derivative is
\[
 (K_b\circ L)^\#(I)=
 \sum_{\pi\in\Pi_b(I)} \mathrm d^b K_b(0)
       \big[(L^\#(A))_{A\in\pi}\big].
\]
Each inner output has momentum \(k_A\). Zero state outputs are omitted. Symmetry of the outer differential accounts for the ordering of the blocks. Each term has total increment
\[
 (b-1)+\sum_{A\in\pi}(|A|-1)=|I|-1 .
\]
For a bracket the corresponding identity is \((a-2)+(b-2)=(a+b-2)-2\). At fixed \(M\), all counts of partitions, contractions and component choices enter only the constant. A frequency factor of exponent \(u\) at an internal vertex costs at most \((Mn)^u\) by the edge identity above.

 Suppose before eliminating degree \(d\) each nonlinear exponent is bounded by \(B_{d-1}\) times its increment. Then \(F_d\) has exponent at most \(B_{d-1}(d-2)+2^{d-1}\le B_d(d-2)\). For the first bracket with \(H_2\) use the homological equation directly. Subsequent nonlinear brackets add kernel powers. By induction all \(Z_d,F_d\) and coordinate substitutions through the prescribed degree have kernel exponents at most \(B_M\) times their increments, hence at most \(U\). Reality of Hamiltonian values and reality of complex monomial coefficients are distinct properties. The physical involution \((\eta,\psi)(x)\mapsto(\eta(-x),-\psi(-x))\) acts componentwise by \(w_j\mapsto\bar w_j\). The original Hamiltonian is real and invariant, hence has real coefficients. Solving for \(F_d\) divides by \(i\Phi\) up to sign and yields purely imaginary coefficients while preserving conjugacy of paired terms. Thus \(F_d\) is real-valued and \(X_{F_d}\) has real coefficients. Each substitution and updated Hamiltonian preserves the corresponding properties.

\paragraph{Stability of canonical identities for fixed labels.}
Put \(Y_M=X_{H_2}+\sum_{d=4}^M X_{Z_d}\).
For at most \(M-1\) marked inputs of momenta \(k_i\), retain all
nonzero \(\pm\sum_{i\in B}k_i\) in a finite canonical space. Restrict
only external Hamiltonian coordinates, using the full trace kernels
of \eqref{normal:DN}. Take \(S,T\) to be the degree-\((M-1)\) Taylor
polynomials of \(\phi_{F_3}^1\circ\cdots\circ\phi_{F_M}^1\) and its
inverse, where \(\phi_F^t\) is the flow of \(X_F\). We need only
derivatives at zero, so the domain of each flow may depend on the space.
Cutting a tree edge isolates a subtree whose vertex momentum identities
sum to the partial sum of its leaves, up to sign. Internal contractions
cancel and a zero sum gives no canonical edge. Projection and division
alter coefficients only. Thus enlarging the space preserves every
coefficient under consideration, and the symplectic chain rule gives
\begin{equation}\label{normal:formal}
 [\mathrm dT\,X_{\rm ww}-Y_M\circ T]_{\le M-1}=0,\ [S\circ T]_{\le M-1}=[T\circ S]_{\le M-1}=\mathrm{Id}.
\end{equation}
Indeed the full finite-dimensional symplectic map \(\widetilde S\) satisfies \(\mathrm d\widetilde S\,X_{H\circ\widetilde S}
=X_H\circ\widetilde S\). Multiply by the inverse differential and return to old variables for the first identity. Terms above Hamiltonian degree \(M\) retain at least \(M\) state inputs after differentiation. The same holds for coordinate terms of degree \(M\) differentiated against a field with zero constant term. This proves the finite-order identities. It remains to estimate the remainders in the relevant Banach spaces.

\subsection{Cubic generator and vanishing for one-sided momenta}\label{normal:one}

Work first with labeled symmetric derivative tensors in \(\eta,\psi\), suppressing the common degree-\(d\) factor \((2\pi)^{1-d/2}\). Indeed each normalized Fourier factor contributes \((2\pi)^{-1/2}\) and integration at total momentum zero contributes \(2\pi\). For a bracket of degrees \(a_1,a_2\) the two normalization factors multiply to \((2\pi)^{1-(a_1+a_2-2)/2}\), exactly the factor at the contracted degree. Let potential momenta be \(a,b\) and the height momentum \(c\) with \(a+b+c=0\). By \eqref{normal:DN} the tensor of \(H_3\) is \(-ab-|a||b|\). Set
\[
 F_3=-\tfrac12\int_{\mathbb T}(\mathcal H\eta)^2 |D_x|\psi\,dx .
\]
At potential slot \(a\) and height slots \(c,d\) its tensor is \(|a|\operatorname{sgn}(cd)\). The real bracket is \(\{F,H\}=\int(F_\psi H_\eta-F_\eta H_\psi)\,dx\). In \(\{F_3,H_2\}\) the three-height tensors sum to \(\sum_{\rm cyc}|a|\operatorname{sgn}(bc)
=\operatorname{sgn}(abc)(a+b+c)=0\). The two-potential tensor is
\[
 -|a||b|\operatorname{sgn}(c)
      \big(\operatorname{sgn}(a)+\operatorname{sgn}(b)\big)
 =ab+|a||b| .
\]
Thus \(\{F_3,H_2\}=-H_3\). By \eqref{normal:three} this uniquely determines the cubic generator.

\begin{lemma}\label{normal:oneside}
After the cubic substitution every nonzero Hamiltonian monomial of degree at least three has at least two positive and two negative incoming momenta. All later \(Z_d\) and \(F_d\) for \(d\ge4\) share this property.
\end{lemma}
\begin{proof}
Complexify the height and potential independently. Take the Hamiltonian
vector field before restricting the inputs to positive frequencies.
On this subspace the harmonic extension has the formal expression
\(f(x-iy)\), where \(f(x-i\eta(x))=\psi(x)\). Indeed the trace map
in \(f\) is the identity plus terms of positive height degree, and its
inverse preserves positive frequencies at every order. These are the
trace coefficients of \eqref{normal:DN}. Consequently
\[
 G(\eta)\psi=(-i-\eta_x)f'(x-i\eta)=-i\psi_x .
\]
Equation \eqref{balanced:ww} reduces to
\[
 \eta_t=-i\psi_x,\ \psi_t=-\eta-\frac{\psi_x^2}{1-i\eta_x}.
\]
No constant correction occurs since all nonlinear terms have strictly positive frequencies.

The two variational derivatives of \(F_3\) are
\((F_3)_\psi=-|D_x|(\mathcal H\eta)^2/2\) and
\((F_3)_\eta=\mathcal H((\mathcal H\eta)|D_x|\psi)\).
Using \(\mathcal H=-i,\ |D_x|=-i\partial_x\) on positive inputs gives
\(\eta_\theta=-i\eta\eta_x,\ \psi_\theta=-i\eta\psi_x\).
The time-one map from \((u,f)\) is therefore
\[
 x=\alpha+i u(\alpha),\ \eta(x)=u(\alpha),\ \psi(x)=f(\alpha).
\]
At time \(\theta\) use \(i\theta u\) in place of \(iu\). The inverse displacement is determined successively by degree and preserves positive support. At fixed \(x\), \(\alpha_\theta=-iu/(1+i\theta u_\alpha)\) verifies both equations. At time one let \(u_t=-if_\alpha,\ f_t=-u\). Then
\[
 \alpha_t=-\frac{f_\alpha}{1+i u_\alpha}=-\psi_x,\ 1-i\eta_x=\frac1{1+i u_\alpha}.
\]
Using \(\eta_t=u_t+u_\alpha\alpha_t\) and \(\psi_t=f_t+f_\alpha\alpha_t\) recovers the two equations on positive modes. All inverses here are formal at the identity.

Let \(S_3\) denote the cubic flow at time one and put \(K=H\circ S_3-H_2\). On positive inputs the calculation gives \(X_H\circ S_3=\mathrm d S_3\,X_{H_2}\). For each coefficient use the finite symmetric set of partial sums from the proof of \eqref{normal:formal}. The symplectic chain rule and invertibility of \(\mathrm d S_3\) then imply \(X_K=0\) on this subspace. For \(j>0\) its \(j\)-th components are \(\partial_{\psi_{-j}}K\) and \(-\partial_{\eta_{-j}}K\). A monomial with exactly one negative momentum survives in the corresponding derivative as a monomial of independent positive variables. Its coefficient is unchanged and no other monomial in that derivative produces the same exponents. It therefore vanishes. Restricting the scalar \(K\) before differentiation would discard precisely these terms.

Reflection treats a unique positive momentum. At each incoming momentum
\(k\ne0\) the change from \((\eta_k,\psi_k)\) to \((w_k,\bar w_{-k})\)
is invertible. Thus the entire nonlinear part of \(H\circ S_3\) supplies
the initial terms for the induction, one degree at a time. The two sign
counts need not agree. Phase projection and division by nonzero phases preserve both sign counts. A nonlinear bracket removes one momentum of each sign from the combined list, leaving at least two of each. Bracketing with \(H_2\) only multiplies by the phase up to a constant.
\end{proof}

\subsection{Quartic resonance tensor}\label{normal:quartic}

After the cubic substitution the quartic Hamiltonian is \(A_4=H_4+\tfrac12\{F_3,H_3\}\). Again take potential slots \(a,b\) and height slots \(c,d\). Put \(s_0(h)=\operatorname{sgn}h\). After removing \(|a||b|\) the quartic tensor is \(L_0+(L_1+L_2)/2\), where
\[
\begin{aligned}
 &L_0=|b+c|+|b+d|-|a|-|b|,\\
 &L_1=-|c+d|s_0(cd)(1+s_0(ab)),\\
 &L_2=-\sum_{(h,l)=(a,b),(b,a)}
        \sum_{t\in(c,d)}s_0(t)\big(|h+t|s_0(l)+h+t\big).
\end{aligned}
\]
To verify the first line, put \(r=b+c+d=-a\) and keep the two height
slots labelled even when their momenta coincide. The one-height kernel
is \(K(x;\{y\})=x(x+y)-|x||x+y|\). Inserting it twice into
\eqref{normal:DN} gives
\[
 K(b;\{c,d\})=
 |b|\bigl(br-(b+c)r-(b+d)r\bigr)
 +|b||r|\bigl(|b+c|+|b+d|-|b|\bigr)=|a||b|L_0 .
\]
This factorization precedes the change to complex coordinates. It uses
the mixed derivative in two labelled slots, with no Taylor factorial.
For example, \(a=b=1,\ c=d=-1\) gives \(K=L_0=-2\).
The multiplicities enter when the labelled tensor is evaluated on
repeated arguments.
The term \(L_1\) contracts the potential slot of \(F_3\) with the height slot of \(H_3\) at internal momentum \(\pm(c+d)\). The term \(L_2\) contracts a height slot of \(F_3\) with a potential slot of \(H_3\), leaving external potential \(h\) and height \(t\). Before removing \(|a||b|\) this term is precisely
\[
 -|h|s_0(-t(h+t))\big(-l(h+t)-|l||h+t|\big).
\]
A zero internal edge contributes zero. Count repeated slots separately.

By Lemma~\ref{normal:oneside} only two positive and two negative spatial momenta remain. Time signs also split evenly since one root equaling the sum of three would have square exceeding the sum of their squares, violating momentum. If positive time slots lie on one spatial side, the two pairs of root magnitudes have equal sums and equal sums of squares, hence coincide. Otherwise denote positive momentum roots by \(x,y\) and negative momentum roots by \(z,t\), with positive time slots \(x,z\). Then
\[
 x+z=y+t,\ x^2+y^2=z^2+t^2,\ (x-t)(x+y+z+t)=0 .
\]
Thus \(x=t,\ y=z\). In either case the factors pair into conjugate coordinates, leaving only actions.

Order spatial momenta as \(u,-u,v,-v\) with \(u\ge v>0\). Slotwise substitution yields
\[
\begin{array}{c|rrr|r}
 \text{potential slots}&L_0&L_1&L_2&L_0+(L_1+L_2)/2\\\hline
 (u,-u)&0&0&0&0\\
 (u,v),(-u,-v)&-2v&-2(u+v)&2(u-v)&-4v\\
 (u,-v),(-u,v)&0&0&0&0\\
 (v,-v)&2(u-v)&0&-4(u-v)&0
\end{array}
\]
The table extends from \(u>v>0\) to \(u=v>0\) by continuity.
The signs in \(L_1,L_2\) involve only nonzero external slots, and
internal sums enter continuously even when an edge disappears.
Keep the four labels distinct in taking this limit. For \(I_jI_l\) put \(u=\max(|j|,|l|)\) and \(v=\min(|j|,|l|)\). Changing incoming momentum slot \(a\) from height to potential introduces \(-i\sigma/\sqrt{|a|}\). For either like-signed pair of momenta the two time signs have product \(\operatorname{sgn}(jl)\). This includes \(l=-j\), for which the two signs are opposite although the momentum magnitudes agree. Restoring potential weights in the two nonzero choices gives \(8\operatorname{sgn}(jl)v\sqrt{uv}\) in total. The common four-height complex multiplier including basis normalization is \(\sqrt{uv}/(8\pi)\). Divide further by \(2!2!\) only when \(j=l\). Thus
\[
 [I_j I_l]Z_4=jl\min(|j|,|l|)/\pi\ (j\ne l),\ [I_j^2]Z_4=|j|^3/(4\pi).
\]
This is \eqref{normal:B}, including the off-diagonal term \(l=-j\).

\paragraph{Conversion between action conventions.}
Retain both propagation directions and put \(I_{\rm s}(k)=(I_k+I_{-k})/2\) and \(I_{\rm d}(k)=(I_k-I_{-k})/2\) for \(k>0\). The two action families in \cite[p.~1475, (6.18)--(6.19)]{BFP} give the quartic part
\[
 \sum_{k>0}\frac{k^3}{2\pi}\big(3I_{\rm d}(k)^2-I_{\rm s}(k)^2\big)
     +\frac4\pi\sum_{0<k<l}k^2l\,I_{\rm d}(k) I_{\rm d}(l) .
\]
The bracket in the first sum equals \((I_k^2+I_{-k}^2-4I_kI_{-k})/2\) and in the second sum \(4I_{\rm d}(k) I_{\rm d}(l)=(I_k-I_{-k})(I_l-I_{-l})\). Thus \(I_k^2\) and \(I_kI_{-k}\) have coefficients \(k^3/(4\pi),-k^3/\pi\) respectively. For unequal magnitudes \(I_{\delta k}I_{\delta' l}\) has coefficient \(\delta\delta' k^2 l/\pi\) with \(\delta,\delta'=\pm1,\ k<l\). Differentiation in \(I_j\) doubles only the square term, giving \(\partial_{I_j}Z_4=(\mathsf B I)_j\). Equivalently, in directed modes as in \cite[preprint, (1.22)]{BFP},
\[
 Z_4=\frac1{4\pi}\sum_{j\ne0}|j|^3(I_j^2-2I_jI_{-j})
      +\frac1\pi\sum_{|j|>|l|>0}jl|l|I_j I_l .
\]
The actions here use normal variables with linear part \(w\). With balanced inputs first apply \(\mathcal L^{-1}\) to every linear slot. This comparison checks only quartic normalization. Coefficients from degree five onward follow from \eqref{normal:DN}, the labeled Poisson bracket and our choice of generators.

\keepheading
\subsection{Error in the actual weak equation}\label{normal:field}

For a momentum-preserving \(b\)-linear map \(K\) with kernel bounded by \(C_M n^\ell\) and \(a\ge\ell+1\),
\begin{equation}\label{normal:tame}
 \|K(f_1,\ldots,f_b)\|_{a-\ell}
 \le C_{a,M}\sum_i\|f_i\|_a\prod_{j\ne i}\|f_j\|_1.
\end{equation}
On the region where input \(i\) has largest magnitude \(n\), use
\([k_{\rm out}]^{a-\ell}n^\ell\le b^{a-\ell}n^a\).
In the resulting majorant discard the ordering and convolve the weighted \(\ell^2\) sequence in slot \(i\) with \(b-1\) unweighted \(\ell^1\) sequences. The latter norms are bounded by the respective \(H^1\) norms times \((\sum_{j\ne0}|j|^{-2})^{1/2}\). The argument applies to absolute kernels and to polarized derivatives, with no bound on \(n\). The power of \(n\) is absorbed by the difference between input and output indices.

Put \(r=R-2\). On a fixed small ball in \(H^r_0\) form the actual difference
\[
 \mathcal D(w)=\mathrm dT(w)[X_{\rm ww}(w)]-Y_M(T(w)).
\]
The first term evaluates the polynomial differential of \(T\) on \(H^{r-2}\) with output in \(H^{r-2-U}\). The second maps \(H^r\) to \(H^{r-U}\) and then to \(H^{r-2U}\). Thus the difference is real analytic into \(H^{r-2U}\). By \eqref{normal:formal} its multilinear derivatives at zero on at most \(M-1\) trigonometric directions vanish at every output frequency. Fourier uniqueness gives zero vector-valued derivatives for fixed directions. Multilinear continuity and density extend this to \(H^r\) without summing modewise Taylor constants. Operator-norm continuity at zero bounds \(\mathrm d^M\mathcal D\) on a small ball. Vector-valued Taylor expansion yields
\[
 \mathcal D(w)=\frac1{(M-1)!}\int_0^1(1-t)^{M-1}
       \mathrm d^M\mathcal D(tw)[w,\ldots,w]\,dt,\ \|\mathcal D(w)\|_{r-2U}\le C\|w\|_r^M .
\]
Along the actual solution, Section~\ref{balanced:restart} gives \(w\in C H^r_0\cap C^1 H^{r-2}_0\) with \(\|w\|_r+\|\dot w\|_{r-2}\le C\varepsilon\). Apply \eqref{normal:tame} to \(T\) at \(r\) and to its polarized derivative at \(r-2\). On the unit ball this gives
\[
 \|T(w)\|_{r-U}\le C\|w\|_r,\ \|\mathrm dT(w)[h]\|_{r-2-U}\le C\|h\|_{r-2}.
\]
The polynomial on \(H^{r-2}_0\) agrees with the one on \(H^r_0\) by density. The chain rule on the former space gives
\(v\in C^1 H^{r-2-U}_0\) and \(\dot v=Y_M(v)+\mathcal D(w)\) in \(H^{r-2U}_0\), since \(U\ge2\). This proves \eqref{normal:eq}, with the stronger error index \(R-2-2U\).

\subsection{Differentiability of the graph and inverse maps}\label{normal:back}

\begin{lemma}\label{analytic:chart}
Put \(q_0=R-1\). Write the two real physical graph components \(f_{\rm ph}=\eta,\psi\) as
\[
 f_{\rm ph}\circ X=f,\ X(\alpha)=\alpha+\xi(\alpha),
\ f=Y,\ \Re\mathcal Q .
\]
Here \(\xi=X-\mathrm{Id}\) denotes the real horizontal displacement, whereas in \eqref{balanced:means} it denotes a complex primitive. Let \(\Pi_L\) project onto \(0<|j|\le L\). On a small ball in \(H^{q_0}_0\), for \(0\le k\le M\) and \(g\) in this ball,
\[
\begin{aligned}
 &\|\mathrm d^k(\Pi_L f_{\rm ph})(g)[u_1,\dots,u_k]\|_{q_0+1-k}\le C_{R,M}\prod_{\ell=1}^k\|u_\ell\|_{q_0},\\
 &\|\mathrm d^k(\Pi_L\Upsilon)(g)[u_1,\dots,u_k]\|_{q_0+3/4-k}\le C_{R,M}\prod_{\ell=1}^k\|u_\ell\|_{q_0}.
\end{aligned}
\]
Both bounds are uniform in \(L\). In particular \(\Upsilon:H^{q_0}_0\to H^{q_0-M}_0\) is \(C^M\) there.
\end{lemma}
\begin{proof}
By Lemma~\ref{gain:coarse} the quantities \(W,V,JV\) are real analytic at fixed regularity \(H^{q_0}\). Thus \eqref{balanced:means} and its primitive operator \(\partial^{-1}\) make \(f,\xi\) real analytic from \(H^{q_0}_0\) to \(H^{q_0+1}\). Both mean corrections are continuous bilinear operations and the physical zero modes vanish. On a smaller ball \(X_\alpha>1/2\) and derivatives of \(f,\xi\) through order \(M\) are uniformly bounded at the stated target regularity. This uses primitives of the differentiated interface and complex velocity.

For nonzero frequency \(j\), substitution and periodic integration by parts give
\begin{equation}\label{normal:integral}
 ij(f_{\rm ph})_j=(2\pi)^{-1/2}
        \int_{\mathbb T}f_\alpha(\alpha)e^{-ijX(\alpha)}\,d\alpha .
\end{equation}
Fix \(j\) and take \(k\) real Fréchet derivatives. Let \(A_0\subset\{1,\ldots,k\}\) index the directions acting on \(f_\alpha\), and let \(\pi\) be a partition of the complement into \(\ell=|\pi|\) nonempty blocks. Allow \(A_0=\emptyset\) and use the empty partition for an empty complement. The product rule gives each labeled partition once. Its contribution is the Fourier coefficient at \(j\) in the orthonormal basis, multiplied by \((-ij)^\ell/(ij)\). The function whose coefficient we take is
\[
 H_{A_0,\pi}=
 \left(\frac{\mathrm d_{A_0}f_\alpha}{X_\alpha}
                   \prod_{B\in\pi}\mathrm d_B\xi\right)\circ X^{-1}.
\]
Here \(\mathrm d_B\) denotes the mixed directional derivative, with the empty set giving the identity. The factor \(1/X_\alpha\) arises on returning to physical coordinates after differentiation under the integral. Multiply in \(H^{q_0}\) then compose at integer regularity by Section~\ref{balanced:graph} to obtain \(\|H_{A_0,\pi}\|_{q_0}\le C_{R,M}\prod_i\|u_i\|_{q_0}\). For each partition a single \(H_{A_0,\pi}\) supplies the entire output sequence, allowing direct use of Parseval. For \(j\ne0\) the weights satisfy
\[
 |j|^{q_0+1-k}|j|^{\ell-1}\le |j|^{q_0},\ |j|^{q_0+3/4-k}|j|^{\ell-1}|j|^{1/4}\le |j|^{q_0}.
\]
The first bound treats real components. The second includes the larger physical multiplier forming \(w\). Each directional derivative costs at most one derivative. For every \(k\), \(3/4=1-1/4\) is the single remaining gain from integration after the physical multiplier. For general \(f\) in \(H^{q_0}\) this gain cannot follow from composition alone even at \(X=\mathrm{Id}\).

At the lower common regularity take \(L'>L\ge1\). The second bound gives
\[
 \sup_g\|\mathrm d^k((\Pi_{L'}-\Pi_L)\Upsilon)(g)\|
     _{\mathscr B^k(H^{q_0}_0;H^{q_0-M}_0)}
 \le C_{R,M}L^{-(M-k+3/4)} .
\]
Here \(\mathscr B^k\) denotes continuous \(k\)-linear operators, with the value norm for \(k=0\). The finite-output derivatives converge uniformly in multilinear operator norm to continuous maps. Apply the fundamental theorem along segments in the ball at adjacent orders and let \(L\to\infty\) to identify these limits successively as Fréchet derivatives. By \eqref{normal:integral} the limit at order zero is \(\Upsilon\) itself, proving differentiability.
\end{proof}

For \(j<0,\ n=|j|\) the linear terms at zero are \(W_j=2n\eta_j,\ V_j=2ij\psi_j,\ U_j=-2in^{3/2}\psi_j\). Hence \(g_j=2n^{5/4}w_j\), also at positive frequencies by conjugating \(W+U\). Thus \(\mathrm d\Upsilon(0)=\mathcal L^{-1}\). This does not assert canonicity of balancing. For instance the symplectic form pulled back to \(g\) at zero is \(i\sum_{j\ne0}(4|j|^{5/2})^{-1}\mathrm dg_j\wedge\mathrm d\bar g_j\).

The fixed-degree kernels of \(f_\alpha,\xi\) are bounded. Indeed \(f_\alpha\) uses only \(\Im W\) or \(\Re(JV)\), and the real displacement uses the primitive of \(W\), so Lemma~\ref{gain:coarse} applies. In the degree-\(a\) coefficient of \eqref{normal:integral}, \(f_\alpha\) occupies at least one slot, so expansion of the exponential uses at most \(a-1\) factors of \(j\). After division by \(ij\) the physical multiplier costs at most \(|j|^{1/4}\). Thus each term is bounded by \(C_M |j|^{a-1-3/4}\le C_M n^{a-1}\) since \(1\le |j|\le an\). Thus \(J_a=[T\circ\Upsilon]_a\) has kernel exponent at most \(\max_{1\le b\le a}(B_M(b-1)+a-b)=B_M(a-1)\). For \(P_a\) the output multiplier adds \(5/4\) to the exponent, giving at most \(U+5/4\le D\). All formulas commute termwise with translations and hence preserve momentum.

Componentwise \(g_j\mapsto\bar g_j\) corresponds to \((W,V)(\alpha)\mapsto(\bar W,\bar V)(-\alpha)\) by \(A\mapsto\bar A(-\alpha)\), the real even cutoff and uniqueness of inversion. Then \eqref{balanced:means} gives \(\zeta\mapsto-\bar\zeta(-\alpha),\
\mathcal Q\mapsto-\bar{\mathcal Q}(-\alpha)\), that is, \((\eta,\psi)(x)\mapsto(\eta(-x),-\psi(-x))\). Hence \(\Upsilon\) commutes with componentwise conjugation. Since \(T\) has real coefficients, so do \(J_a,P_a\).

The frequency powers above are for fixed degree. Beyond the
truncation we estimate the remainder of the map directly.

Let \(W_M=T\circ\Upsilon\), with Taylor polynomial
\(J_{<M}=\sum_{a=1}^{M-1}J_a\).

\begin{proposition}\label{bracket:bridge}
Put \(r=R-2,\ q_0=R-1,\ r_0=q_0-M-U\) and use \(Y_M\) from \eqref{normal:formal}. Fix \(M,R\) and corresponding small balls. The graph map serves two purposes. Section~\ref{balanced:restart} gives for \(g\in H^R_0\) the estimate \(\|\Upsilon(g)\|_r\le C_R\|g\|_R\), permitting substitution in \(\mathcal D\). For \(M\) derivatives use the lower common regularity \(q_0-M\) of Lemma~\ref{analytic:chart}. In the table index \(a\) means \(H^a_0\) and \(b\ge U+1\).
\[
\begin{array}{c|c|c|c}
 \text{map}&\text{input}&\text{output}&\text{regularity}\\ \hline
 \mathcal V & R & R-1 &\text{real analytic}\\
 X_{\rm ww} & r & r-2 &\text{real analytic}\\
 S,\ T,\ Y_M & b & b-U &\text{polynomial}\\
 \mathcal D=\mathrm dT\, X_{\rm ww}-Y_M\circ T
                 &r&r-2U&\text{real analytic}\\
 \Upsilon &q_0&q_0-M&C^M\\
 W_M=T\circ\Upsilon,\ J_{<M}&q_0&r_0&C^M\\
 \mathcal L(W_M-J_{<M}) &q_0&r_0-2&C^M
\end{array}
\]
If \(\|g\|_R\le B_*\varepsilon\), then
\begin{equation}\label{bracket:cost}
\begin{aligned}
 &\|\mathcal D(\Upsilon(g))\|_{r-2U}
   +\|\mathrm dJ_{<M}(g)[\mathcal V(g)]-Y_M(J_{<M}(g))\|_{r_0-U}\le C\varepsilon^M ,\\
 &\|(W_M-J_{<M})(g)\|_{r_0}
  +\varepsilon\|\mathrm d(W_M-J_{<M})(g)\|_{H^{q_0}_0\to H^{r_0}_0}\le C\varepsilon^M .
\end{aligned}
\end{equation}
All bounds admit arbitrary orthogonal Fourier truncation at the output. In particular \(\mathcal L(W_M-J_{<M})\) and its first time derivative along actual solutions are both \(O(\varepsilon^M)\) in \(H^{r_0-2}_0\).
\end{proposition}
\begin{proof}
The first four rows follow from Sections~\ref{balanced:sec} and \ref{normal:field}. By Lemma~\ref{analytic:chart}, \(q_0-M\) is common to all derivatives of graph composition. Applying \(T\) there loses at most \(U\) derivatives, leaving at least \(r_0\). Applying \(\mathcal L\) costs at most two more, giving the last three rows. The number \(U\) in \eqref{normal:loss} bounds the kernel exponent of the whole polynomial. Section~\ref{normal:identity} has accumulated nested brackets by degree increments, so one application to all of \(T\) of \eqref{normal:tame} costs at most \(U\) derivatives. Subsequent application of \(Y_M\) costs at most another \(U\). Both losses enter \(R-s\).

\emph{Map remainder.}
Put \(e=W_M-J_{<M}\). For fixed \(M,R\) on a small ball in \(H^{q_0}_0\) the multilinear map \(\mathrm d^M W_M\) into \(H^{r_0}_0\) is bounded. Integral remainders for the map and its differential give
\[
\begin{aligned}
 &e(g)=\int_0^1\frac{(1-\theta)^{M-1}}{(M-1)!}
              \mathrm d^M W_M(\theta g)[g,\ldots,g]\,d\theta,\\
 &\mathrm de(g)[u]=\int_0^1\frac{(1-\theta)^{M-2}}{(M-2)!}
              \mathrm d^M W_M(\theta g)[g,\ldots,g,u]\,d\theta .
\end{aligned}
\]
Hence \(\|e(g)\|_{r_0}\le C\|g\|_{q_0}^M\) and \(\|\mathrm de(g)[u]\|_{r_0}\le C\|g\|_{q_0}^{M-1}\|u\|_{q_0}\).

\emph{Differentiation along curves.}
For any \(C^1H^{q_0}_0\) curve \(g(t)\) in this ball,
\[
 \partial_t W_M(g)=\mathrm dJ_{<M}(g)[\dot g]+\mathrm de(g)[\dot g]
\ \text{in }H^{r_0}_0 .
\]
If \(\|g\|_{q_0}+\|\dot g\|_{q_0}\lesssim\varepsilon\), the second term is already \(O_{r_0}(\varepsilon^M)\), without any equation for the curve.

Now start a local solution at any sufficiently small \(H^R_0\) state. Theorem~\ref{balanced:main} and Section~\ref{balanced:restart} give \(\dot g=\mathcal V(g)\in C H^{q_0}_0\), \(w=\Upsilon(g)\in C H^r_0\) and \(\dot w=X_{\rm ww}(w)\in C H^{r-2}_0\). On the right of \(W_M(g(t))=T(w(t))\) differentiate the input in \(H^{r-2}\) to get an identity in \(H^{r-2-U}\). Since \(r-2-U-r_0=M-3\ge0\), uniqueness of the derivative at the common regularity \(H^{r_0}\) gives
\[
 \mathrm dW_M(g)[\mathcal V(g)]
 =\mathrm dT(\Upsilon(g))[X_{\rm ww}(\Upsilon(g))].
\]
Taking the initial time proves the identity at every \(H^R_0\) state in the ball. The left side differentiates the full composition \(W_M\). Passing to its truncation requires subtracting \(\mathrm de(g)[\mathcal V(g)]\). Thus
\[
\begin{aligned}
 &\mathrm dJ_{<M}(g)[\mathcal V(g)]-Y_M(J_{<M}(g))
  ={}\mathcal D(\Upsilon(g))-\mathrm de(g)[\mathcal V(g)]
\\
 &\ \ {}+Y_M(W_M(g))-Y_M(J_{<M}(g)).
\end{aligned}
\]
The first term in \(H^{r-2U}\) is \(O(\varepsilon^M)\). For the second, Taylor remainders for a \(C^M\) map and its differential multiplied by \(\|\mathcal V(g)\|_{q_0}\lesssim\varepsilon\) still give \(O(\varepsilon^M)\) in \(H^{r_0}\). For the last difference use local Lipschitz continuity of \(Y_M:H^{r_0}\to H^{r_0-U}\). Since \(r-2U\ge r_0-U\) this proves \eqref{bracket:cost}. The second estimate bounds the time derivative of \(\mathcal L e(g)\) along solutions. Each output projection has norm at most one.

Thus all \(Z_d\) are computed in physical canonical variables. We use \(g\mapsto w\) to compare fields only, without repeating elimination on \(H\circ\Upsilon\) with a constant symplectic form in \(g\).
\end{proof}

\begin{corollary}\label{normal:approx}
In Proposition~\ref{bracket:bridge} put \(\mathcal E=\mathcal L(W_M-J_{<M})\) and let \(Q_K\) project onto \(0<|j|\le K\), \(K\ge1\). Along any of the solutions of Theorem~\ref{normal:main},
\[
\|\mathcal D(w)-Q_K\mathcal D(Q_Kw)\|_s
 +\sum_{j=0}^1
 \|\partial_t^j\big(\mathcal E(g)-Q_K\mathcal E(Q_Kg)\big)\|_s
 \le C K^{-1}\varepsilon^M .
\]
The projected arguments are evaluated by the full maps. No equation is imposed on them.
\end{corollary}
\begin{proof}
The vanishing Taylor coefficients give
\(\|\mathrm d\mathcal D(w)\|_{H^r_0\to H^{r-2U}_0}\le C\varepsilon^{M-1}\)
throughout the \(O(\varepsilon)\) ball. The graph bound in Theorem~\ref{balanced:main} gives \(\|w\|_{r+1}\le C\varepsilon\), so \(\|(1-Q_K)w\|_r\le C\varepsilon/K\). Integrate the differential on the segment from \(Q_Kw\) to \(w\).

For the time derivative use Lemma~\ref{analytic:chart} one index lower, at \(q=q_0-1=R-2\). Its proof is unchanged since \(q-M\ge U+1\). In particular \(\mathcal E:H^q_0\to H^{r_0-3}_0\) is \(C^M\), with the same coefficients on smooth inputs. Its first \(M-1\) Taylor degrees vanish. For \(j=0,1,2\), Taylor's formula on the \(O(\varepsilon)\) ball gives
\[
 \|\mathrm d^j\mathcal E\|_{\mathscr B^j(H^q_0;H^{r_0-3}_0)}
 \le C\varepsilon^{M-j}.
\]
Both \(g\) and \(\dot g\) are \(O(\varepsilon)\) in \(H^{q+1}_0\). Thus their tails in \(H^q_0\) cost at most \(C\varepsilon/K\). For the value use the first derivative bound. For the derivative in time write the difference before output projection as
\[
 \mathrm d\mathcal E(g)[(1-Q_K)\dot g]
 +\big(\mathrm d\mathcal E(g)-\mathrm d\mathcal E(Q_Kg)\big)[Q_K\dot g].
\]
The second term costs at most \(C\varepsilon^{M-2}(\varepsilon/K)\varepsilon\). Finally \(\mathcal D(w)\) in \(H^{r-2U}_0\) and \(\mathcal E(g),\partial_t\mathcal E(g)\) in \(H^{r_0-2}_0\) are \(O(\varepsilon^M)\). Their output tails gain \(K^{-1}\) in \(H^s_0\) since \(D\ge\max(2U+3,M+U+4)\). This use of weaker norms makes no uniform tail assumption in \(H^R_0\).
\end{proof}

\begin{lemma}\label{analytic:jets}
In the spaces and ball of \eqref{bracket:cost} take coefficients of the actual field difference through degree \(M-1\). For each fixed set of external labels compute \(T,Y_M\) on a finite canonical space containing all nonzero partial sums. The balanced field identity is
\begin{equation}\label{normal:balanced}
 [\,\mathrm dJ_{<M}(g)[\mathcal V(g)]-Y_M(J_{<M}(g))\,]_{\le M-1}=0 .
\end{equation}
Since \(J_1=\mathcal L^{-1}\), a diagonal weight \(\sum_j a_j|g_j|^2\) corresponds at quadratic order to \(\sum_j a_j\,4|j|^{5/2}|v_j|^2\), still a function of the actions. Along actual solutions the field difference in \(H^{r_0-U}\) is \(O(\varepsilon^M)\), and the remainder in \eqref{normal:return} and its first time derivative in \(H^{r_0-2}\) are both \(O(\varepsilon^M)\). Both bounds allow projection after all operations.
\end{lemma}
\begin{proof}
Write \(W_M=T\circ\Upsilon=J_{<M}+e\). At any small state the
chain rule in Proposition~\ref{bracket:bridge} gives
\(\mathrm dW_M[\mathcal V]-Y_M(W_M)=\mathcal D\circ\Upsilon\).
Use \(p<M\) independent trigonometric directions and take their mixed
derivative at zero. The right side has no terms below degree \(M\) by
\eqref{normal:formal}, the partial-sum rule and \(\Upsilon(0)=0\). On the left the only possible derivative of
order \(p+1\) multiplies \(\mathcal V(0)=0\). Thus replacing \(W_M\) by
\(J_{<M}\) leaves the coefficient unchanged. For this differentiation take \(\Upsilon\) into \(H^{q_0-M}\).
Since \(q_0-M\ge 2U+1\), the same polynomial and field bounds give
\(\mathcal D:H^{q_0-M}\to H^{q_0-M-2U}=H^{r_0-U}\). The identity extends by density.
At a fixed list of labels the internal momenta are partial sums, so this
argument uses no uniform time-one domain for the finite canonical maps.
The bounds follow from \eqref{bracket:cost} and
\(\partial_t(-\mathcal L e)=-\mathcal L\,\mathrm de[\mathcal V]\).
\end{proof}

\paragraph{Absolute summation after the finite cancellations.}
Write
\[
 \mathfrak B_M=\mathrm dJ_{<M}\,\mathcal V-Y_M\circ J_{<M},
\ q=R-1 .
\]
As above \(Q_K=\Pi_{\le K}\) on the mean-zero space. Let \(u_J,u_Y\ge1\) bound the kernel exponents of all homogeneous parts of \(J_{<M},Y_M\), respectively. One may take \(u_J=u_Y=U\) by the estimate following \eqref{normal:integral} and the construction of \(Y_M\). Use exponents for which \(\sigma_*:=q-u_J-u_Y\ge s+1\), as holds with these choices. These exponents refer to the largest input magnitude. For a homogeneous map \(F_p\), denote by \(F_p^{\rm abs}\) the multilinear convolution with the absolute values of its symmetric coefficients and of the input Fourier coefficients, retaining the prescribed signs of the momenta. Form the coefficients of \(\mathfrak B_{M,p}=[\mathfrak B_M]_p\) before taking absolute values. In particular \(\mathfrak B_{M,p}=0\) for \(p<M\) by \eqref{normal:balanced}.

For \(p\ge M\) we have, with \(C\) depending on \(M,R\),
\[
 \|\mathfrak B_{M,p}^{\rm abs}(f_1,\ldots,f_p)\|_{\sigma_*}
 \le C^p\prod_{i=1}^p\|f_i\|_q .
\]
Put \(\mathcal V_b=[\mathcal V]_b\). The differential contributes
\(aJ_a(g,\ldots,g,\mathcal V_b(g))\) with \(a-1+b=p\).
Proposition~\ref{analytic:series} and Lemma~\ref{gain:coarse} bound the absolute convolution of \(\mathcal V_b\) from \(b\) copies of \(H^q\) into \(H^{q-1}\) by \(C_0^b b^{q+1}\). Apply \eqref{normal:tame} to \(J_a\) at \(q-1\), leaving \(q-1-u_J\ge\sigma_*\). For a term of \(Y_M\circ J_{<M}\), first estimate every inner absolute convolution in \(H^{q-u_J}\) on its own group of inputs. Apply \eqref{normal:tame} to the outer map at this common index. Thus we lose \(u_J\) derivatives only once, regardless of the number of groups. This composition has bounded degree. In both calculations symmetrization averages over permutations of the inputs. The fixed factors and the polynomial in \(b\) are absorbed into \(C^p\).

If \(\|g\|_R\le B_*\varepsilon\), the resulting series of absolute convolutions is \(O_{\sigma_*}(\varepsilon^M)\) for sufficiently small \(\varepsilon\). In the sum restricted to at least one input of magnitude greater than \(K\), mark such a slot in at most \(p\) ways and use \(\|(1-Q_K)g\|_q\le K^{-1}\|g\|_R\). Outputs beyond \(K\) gain \(K^{-1}\) on passage from \(\sigma_*\) to \(s\). In particular,
\[
 \|\mathfrak B_M(g)-Q_K\mathfrak B_M(Q_K g)\|_s
       \le C_{M,R,B_*} K^{-1}\varepsilon^M .
\]
All internal operations at the projected input use the full equations. The estimate is uniform on the indicated ball. The order of operations matters here. Cutting an internal line before forming the coefficients could destroy the identities of degrees below \(M\).

\paragraph{Quadratic kernel and formal inverse.}
Take degree two in \eqref{normal:balanced}, multiply on the left by \(\mathcal L\) and use the absence of a quadratic term in \(Y_M\) together with \(\mathcal L J_2=-P_2\) to get
\[
 \mathrm dP_2(g)[-i\Lambda g]+i\Lambda P_2(g)=\mathcal V_2(g).
\]
For a monomial with output \(j=\sigma_1 j_1+\sigma_2j_2\ne0\) the left multiplier is \(-i(\sigma_1\sqrt{|j_1|}+\sigma_2\sqrt{|j_2|}-\sqrt{|j|})\). By \eqref{normal:three} and the coarse bounds of Section~\ref{balanced:ring} we obtain \(|P_2|\le C n\). This proves Theorem~\ref{normal:main}. To distinguish signs, \(\mathcal L J_2=-P_2\) is the quadratic term from \(g\) to \(\mathcal L v\). From \(v\) to \(g\) the quadratic term is \(P_2(\mathcal L v)\).

We can also invert the finite polynomial directly. Set \(G=\mathcal L J_{<M}=\mathrm{Id}-\sum_{a=2}^{M-1}P_a\). Writing \(H=G^{-1}\) locally for the formal inverse, solve \(G\circ H=\mathrm{Id}\) through degree \(M-1\) by
\[
 H_1=\mathrm{Id},\ H_a=\sum_{b=2}^a [P_b\circ H_{<a}]_a,\ 2\le a<M .
\]
Right composition with \(G\) shows that \(H\circ G\) and the identity solve the same triangular system \(G\circ X=G\) through that degree. An inverse tree with \(a\) leaves satisfies \(\sum_v(b_v-1)=a-1\) over its internal vertices of arities \(b_v\). Indeed each edge is counted once as a child, and there is one fewer edge than vertices. A string of quadratic substitutions can have depth \(a-1\).
 Each \(P_a\) has kernel exponent at most \((B_M+2)(a-1)\) and increments add on composition trees, giving the same bound for the degree-\(a\) term of \(G^{-1}\). Put \(\Gamma=G^{-1}\circ\mathcal L\). Then \(\Gamma_1=\mathcal L\) and for \(2\le a\le M-1\) the kernel exponent is at most \((B_M+2)(a-1)+5a/4\le(B_M+5)(a-1)\). Set \(U'=U+5(M-2)\). The composition \(\Gamma\circ W_M:H^{R-1}\to H^{r_0-U'}\) is \(C^M\). Its Taylor polynomial at zero through degree \(M-1\) is the identity. The same two Taylor estimates give
\[
 \|\Gamma(v)-g\|_{r_0-U'}+
 \|\partial_t(\Gamma(v)-g)\|_{r_0-U'}\le C\varepsilon^M.
\]
A single inequality for the common output loss is
\[
 D\ \ge\ \max\{M+U+3,\ 2U+2,\ M+2U+1,\ M+U+U'+1\}.
\]
The four terms cover passage from \(r_0-2,\ R-2-2U,\ r_0-U,\ r_0-U'\) respectively to \(s=R-D\). By \(U'=U+5(M-2)\) and \eqref{normal:loss} the largest term on the right is \(2U+6M-9\), below the chosen \(4U+12M+32\). The time derivative along \(H^{R-1}\) curves is already counted in \(q_0\).

For \(M=6,7\) we use the separate derivative count in
Section~\ref{actions:weak}. At \(M=7\), the general choice \(U=190\)
in \eqref{normal:loss} would require \(D=876\). The comparison in
Corollary~\ref{normal:approx} only needs
\(\max(2U+3,M+U+4)\le514\).

\subsection{Choice of physical data and inverse substitution in weak norms}\label{normal:initial}

\paragraph{Prescribing the leading weak variable.}
For \(2\le k\le M\) take physical data
\[
 w(0)=S(\varepsilon a)+\varepsilon^k f,\ \|a\|_{R+D+4}+\|f\|_{R+2}\le B_0 .
\]
Then \(\|w(0)\|_{R+2}+\|g(0)\|_R\le C\varepsilon\) and
\begin{equation}\label{normal:pre}
 v(0)=\varepsilon a+\varepsilon^k f+
                      O_s(\varepsilon^M+\varepsilon^{k+1}).
\end{equation}
The map \(S\) loses at most \(U\) derivatives, leaving more than \(R+2\). Thus Section~\ref{balanced:restart} gives the initial bound. By \eqref{normal:formal} the polynomial \(T\circ S-\mathrm{Id}:H^{R+D+4}\to H^{R+D+4-2U}\) vanishes through degree \(M-1\). Every nonlinear term of \(T\) involving \(\varepsilon^k f\) has at least one more small factor in the estimate into \(H^{R+2-U}\). Truncating \(S\) after degree \(k-1\) still gives \(v(0)=\varepsilon a+O_s(\varepsilon^k)\). The choice \(M=2N-2,\ k=N-2\) serves Theorem~B.

If
\[
 w(0)=\varepsilon a+\varepsilon^2 b+\varepsilon^3 f,\ \|a\|_{R+2}+\|b\|_{R+2}+\|f\|_{R+2}\le B_0 ,
\]
the same initial strong bound holds. Since \(T_2=[T]_2=-X_{F_3}\),
\[
 v(0)=\varepsilon a+\varepsilon^2\big(b-X_{F_3}(a)\big)
                    +O_{R+2-U}(\varepsilon^3).
\]
If \(a\) is supported in \(\Sigma\) all quadratic substitutions are supported in \((\pm\Sigma\pm\Sigma)\setminus\{0\}\), with independent signs. This uses only momentum and allows arbitrary phases and repeated slots.

\paragraph{Regularity of the inverse.}
Use \(q_0=R-1,\ r_0=q_0-M-U\) from Proposition~\ref{bracket:bridge}.
There \(W_M:H^{q_0}_0\to H^{r_0}_0\) is \(C^2\) with
\(\mathrm dW_M(0)=\mathcal L^{-1}\). Hence
\(v-\mathcal L^{-1}g=O_{r_0}(\varepsilon^2)\) by Taylor's formula,
so \(g-\mathcal L v=O_{r_0-2}(\varepsilon^2)\).
Symmetric polarization gives
\[
 P_2(g,g)-P_2(\mathcal L v,\mathcal L v)
 =P_2(g-\mathcal L v,g+\mathcal L v)=O_{r_0-3}(\varepsilon^3)
\]
since \(P_2\) loses one derivative. As \(r_0-3\ge s\),
\[
 g=\mathcal L v+P_2(\mathcal L v,\mathcal L v)+O_s(\varepsilon^3).
\]
More generally write \(v=v_0+v_1\) where \(v_i\) are complementary Fourier projections. If \(\|v_1\|_s\le C\varepsilon^2\) then
\[
 g=\mathcal L v+P_2(\mathcal L v_0,\mathcal L v_0)
                         +O_{s-9/4}(\varepsilon^3).
\]
Indeed \(\mathcal L\) loses \(5/4\) derivatives and \(P_2\) at most one more. If the weak bound for \(v_1\) holds in \(H^{s+1}\) the remainder lies in \(H^{s-2}\). With only the \(H^s\) bound one may uniformly use \(H^{s-D-4}\). This substitution uses no lower-order error on either input carrying top Sobolev weight.

\paragraph{All temporal signs of the inverse quadratic kernel.}
To evaluate the quadratic substitution at fixed modes, write \(x_{k,\eta}=g_{\eta k}^{\eta}/(2\sqrt\pi)\) with incoming momentum \(k\). Take inputs \(A=(a,\alpha), B=(b,\beta)\) and output \((k,\eta)\), where \(k=a+b,\ abk\ne0\). Set
\[
 r=\alpha\sqrt{|a|},\ t=\beta\sqrt{|b|},\ u=\eta\sqrt{|k|},\ \Delta=r+t-u,\ \chi_{a|b}=\chi(a/|b+a/2|).
\]
As before, the cutoff vanishes at zero midpoint. For opposite directions interchange inputs so that \(|a|>|b|\). In the table, \(\Pi\) denotes the mixed derivative of \(P_2(2\sqrt\pi x)/(2\sqrt\pi)\), with distinct labels even for identical inputs. Denoting the quadratic kernel of the balancing map itself by \(q_b\), we have
\begin{equation}\label{transition:Pi}
\begin{array}{c|c|c}
 & q_b & \Pi-q_b\\\hline
 ab>0 & \tfrac34\eta(\beta\chi_{a|b}+\alpha\chi_{b|a})
     &u(2u-r-t)/\Delta^2\\[1mm]
 ab<0 & -\tfrac14\eta\alpha\chi_{b|a}
     &-u^2/(2r(r-u))
\end{array}
\end{equation}
Here \(P_2\) is from \eqref{normal:return}. In the original orthonormal basis,
\[
 P_2=-B'_2,\ P_2^{\rm inv}(v)=P_2(\mathcal L v),\ (P_2^{\rm inv})^\circ_{k,\eta}(A,B)
 =\frac{\mathcal L_a\mathcal L_b}{2\sqrt\pi}\Pi .
\]
The superscript \(\circ\) denotes mixed differentiation. Multiply by \(1/2\) when summing over all ordered inputs to obtain the polynomial.

To prove both rows set \(\delta=\operatorname{sgn}k\) and take \(W_-=W,\ V_-=V\) on the negative half-axis and their conjugates on the positive one. Temporarily replace \(U_b\) by \(\Lambda V\). On its half-axis the linear leaf \((a,\alpha)\) contributes the ordinary exponential coefficients of \(W,V\) given by \(1,\operatorname{sgn}(a)/r\). Denote partial time differentiation divided by \(i\) by a superscript star and put \(\partial^\circ=\partial_x/i\). The quadratic terms on the output half-axis are
\[
[W_\delta^*]_2=-k[V_\delta W_\delta-V_\delta W_{-\delta}
                    +V_{-\delta}W_\delta]_2,\ [V_\delta^*]_2=[\delta W_\delta^2-kV_-V_+-V_\delta\partial^\circ V_\delta]_2 .
\]
Keep only coefficient \(k\) in both rows. The mixed derivatives are therefore
\[
\begin{array}{c|cc}
 & (W_\delta^*)^\circ&\delta(V_\delta^*)^\circ\\\hline
 ab>0&-u^2(1/r+1/t)&2-u^2/(rt)\\
 ab<0& u^2(1/r+1/t)&u^2/(rt).
\end{array}
\]
Denote half the sum of the first column and \(u\) times the second by \(N_2\). Restoring the paraproduct gives \([A_{b,\delta}]_1=(3W_\delta-W_{-\delta})/2\), which after rotation yields \(q_b\) in the table. Its linear input derivative and the change of variables in the linear output term sum to \(-\Delta q_b\). Thus the scaled kernel of the balanced field divided by \(i\) is \(N_2-\Delta q_b\). By \eqref{normal:balanced}, \(\Pi=q_b-N_2/\Delta\). Simplification using \(u^2=r^2+t^2\) and \(u^2=r^2-t^2\) respectively gives \eqref{transition:Pi}. In the second row \(r-u\) is nonzero since \(|k|<|a|\). The unsimplified expression together with \(|rt|\ge\sqrt{\max(|a|,|b|)}\) and \(|\Delta|\ge2-\sqrt2\) gives \(|\Pi|\lesssim\max(|a|,|b|)\). The signed roots incorporate all temporal signs, so output conjugation needs no extra minus sign.

\division{Part II}{Full-spectrum initial data and quintic time}
\section{Propagation of the initial frequency gaps}\label{actions:sec}

We estimate the change in the actions on every frequency tail.
The two normal forms used below are obtained by truncating the same
transformation at degrees five and six along a single solution.
On a closed interval of existence containing zero, assume a bound
on the strong norm and lower bounds on the initial divisors. Section~\ref{lifespan:sec} will recover the strong bound. Set
\[
\begin{aligned}
 &R=100000,\ r=R-2,\ s=R-514,\ s_+=s+384,\ h=s-1,\ h_+=s_+-1,\\
 &d=2R+42,\ b=d+3,\ L=\lfloor\varepsilon^{-1/2048}\rfloor,\ H=\lfloor\varepsilon^{-1/16384}\rfloor .
\end{aligned}
\]
Here \(b\) is the exponent on actions and \(H\) the lower cutoff, distinct from the transport coefficient and the Hamiltonian, respectively. We compute losses through degree seven separately. All estimates use physical time \(t\). We divide only the state by \(\varepsilon\). Constants may depend on \(R\), the fixed strong ball radius, divisor margin and coordinates.
Section~\ref{actions:weak} gives \(s_+=R-130\) for the two
truncated variables. We take \(s=R-514\) for their equations,
leaving \(256\) derivatives below \(R-258\) for the subsequent
estimates. This choice uses the degree-seven calculation.
For the general loss at a prescribed order see \eqref{normal:loss}.
\phantomsection\label{estimates:guide}\doclabel{Notation for the estimates}
For physical data in \(H^{R+7/4}\) the linear part of \(w\mapsto g\)
has symbol \(\mathcal L_j=2|j|^{5/4}\).
\begin{center}
\small\renewcommand{\arraystretch}{1.29}
\begin{tabular}{@{}>{\raggedright\arraybackslash}p{0.22\linewidth}>{\raggedright\arraybackslash}p{0.43\linewidth}>{\raggedright\arraybackslash}p{0.275\linewidth}@{}}
\toprule Symbols & Meaning & Reference\\\midrule
\(w,g,\mathcal P\)& Physical and balanced states, principal part & \eqref{balanced:P}\\
\(v,J_a,P_a\)& Weak variable and coefficients with \(P_a=-\mathcal L J_a\)& \eqref{normal:return}\\
\(z,z',I\)& Rescaled weak variables and actions & Section~\ref{actions:weak}\\
\(D_\nu,\mathsf B\)& Divisor after transport subtraction and quartic matrix & \eqref{selection:cols}\\
\(D_{\max},b_{\rm W}\)& Divisor bound and weight exponent \(2R+5/2\)& \S\ref{lifespan:fix}, \eqref{high:W}\\
\(\mathcal B,\mathcal U_{\tau,q},\mathcal C_{\rm L}\)& Low energy, shift test and first correction & \eqref{low:in}, \eqref{low:first}\\
\(\xi_\tau,W_H\)& Characteristic coordinate and high weight & \eqref{high:scalar}, \eqref{high:W}\\
\(H,L,\rho,A\)& Cutoffs, plateau width parameter and boundary & Section~\ref{lifespan:scale}\\
\({K_{\rm sm}}\) (smoothing)& Removed on a fixed trajectory & Section~\ref{high:limit}\\
\({K_{\rm en}}\) (energy)& Removed after integration & Section~\ref{energy:sec}\\
\bottomrule
\end{tabular}
\end{center}
\begin{center}
\small\renewcommand{\arraystretch}{1.29}
\begin{tabular}{@{}>{\raggedright\arraybackslash}p{0.22\linewidth}>{\raggedright\arraybackslash}p{0.43\linewidth}>{\raggedright\arraybackslash}p{0.275\linewidth}@{}}
\toprule Parameters & Meaning & Reference\\\midrule
\(K,F\) (data)& Profile and physical cutoffs & Section~\ref{centers:cyl}\\
\(D,U\) (normal form)& Derivative loss and kernel exponent & \eqref{normal:loss}\\
\(X,m,b_c,J_c,l_c\)& Largest and third largest lengths, low power, decay and derivative count & Proposition~\ref{estimates:induct}\\
\(S,o,h,Y_h,P_h\)& Leading and exterior sets, deficit, block vector and metric & \eqref{blocks:class}, \eqref{blocks:rotate}, \eqref{blocks:P}\\
\bottomrule
\end{tabular}
\end{center}
The weak regularity is \(s\). In Theorem~A the exact resonances
use \(s_{\rm ex}=s-1000\) and the high region uses \(s_{\rm hi}=s-1\).
In the recursion of Section~\ref{energy:sec} the low factors use
\(s_0=s-D-4\).

\phantomsection\label{bounds:compare}\doclabel{The second division in each estimate}
For a term \(A e^{i\theta}\) with nonvanishing phase speed
\(\Phi=\dot\theta\), subtracting the derivative of the primitive
\(A e^{i\theta}/(i\Phi)\) leaves
\[
 -e^{i\theta}\left(\frac{\dot A}{i\Phi}
 -\frac{A\dot\Phi}{i\Phi^2}\right).
\]
With a cutoff its derivative is included in \(\dot A\). For the
resulting sources, \(p\) counts the old reciprocal factors in the
order of the cited formulas. The new division requires separate
estimates for the actions and for each frequency region. Here
\(k\) denotes the smallest active mode length.
\begin{center}
\small\renewcommand{\arraystretch}{1.2}
\begin{tabular}{@{}>{\raggedright\arraybackslash}p{0.18\linewidth}>{\raggedright\arraybackslash}p{0.28\linewidth}>{\raggedright\arraybackslash}p{0.465\linewidth}@{}}
\toprule Quantity & Old reciprocal and \(p\) & New reciprocal and time derivative\\\midrule Actions, \eqref{actions:ordered} &
 \(D_\alpha(\widehat I)^{-1}\), \(\ (0,1,2)\)&
 \(D_\nu(\widehat I)^{-1}=O(k_\nu^d)\). Both relative time derivatives are \(O(\varepsilon^4)\) by \eqref{actions:ratios}.\\
Low region, \eqref{low:ba} &
 \(\Psi_T^{-1}\), \(\ (0,1,2,1)\)&
 \raggedright For \(q_a\ne0\) use \(O(\sqrt n/|q_a|)\). The relative derivative is \(O(\varepsilon^5\sqrt n/|q_a|)\) by \eqref{low:inv-time}.\tabularnewline High region, \eqref{high:F} &
 \(G_T(I,v)\), \(\ (0,1,1,2,0)\)&
 \(G_\alpha(I^\circ,v)\) is at most \(C k_\alpha^{d_{\rm wt}}/r_\alpha\). At fixed \(v\) the new and old derivative bounds gain factors \(\varepsilon^5/r_\alpha,\ \varepsilon^3/r_T\), respectively. See \eqref{high:inverseidentity}.\\
\bottomrule
\end{tabular}
\end{center}
The last high-region entry compares upper bounds without logarithmic differentiation where the cutoff may vanish. In the fourth low-region row the derivative of the root gap offsets the extra reciprocal. The second high-region row does incur an extra inverse radius from the \(v\) derivative.

The action sources already have zero momentum. Interchanging the sources is necessary for zero total net angle and requires the same cutoff in the two quintic fields. In the low region a zero shift can have nonzero net angle. Only there do we use the ordered half-sum based on \(\psi_T+\psi_S=\varepsilon^2(\nu_T+\nu_S)\) without dividing by the right-hand side. In the high region the outer derivative in the independent variable \(y\) annihilates the zero-shift coefficient. Substitution of \(Y\) before differentiation would introduce an extra chain rule factor.

The two corrected actions play different roles. The second primitive in
Section~\ref{actions:second} uses \(\widehat I\), while \(I^\sharp\)
controls the increments of \(I\) in \eqref{actions:result}.
The low-frequency divisor uses \(I\) itself. At high frequencies the
centers of the flat intervals, the second division and the neutral pair
exchange use the average \(I^\circ\) of Section~\ref{high:inverse}.
\subsection{Two truncations along one solution}\label{actions:weak}

On a balanced solution with \(\|g\|_R\le B_*\varepsilon\), Proposition~\ref{balanced:orbit} gives
\(w\in C H^r_0\cap C^1H^{r-2}_0\), \(\|w\|_r\le C\varepsilon\).
The field \(X_{\rm ww}\) is analytic from \(H^r_0\) to \(H^{r-2}_0\)
near zero. Use the generators of Section~\ref{normal:sec} with zero
resonant part. For \(M=6,7\) write \(T_{\le M-1}\) for
the degree-\((M-1)\) truncation of \(T_{\rm nf}\).

In the corresponding formal variables the Hamiltonian through degree
\(M\) is
\[
 H_2+\sum_{a=4}^M Z_a,\ H_2=\sum_{j\ne0}\sqrt{|j|}\,I_j,\ Z_4=\tfrac12 I\cdot\mathsf B I,\ I_j=|z_j|^2,
\]
where \(\mathsf B\) is the matrix in Theorem~A. Here \(z\) is a formal variable. Below we use the amplitude-normalized states in \eqref{actions:two}.
With \(u,u'\) the two multi-indices of nonnegative multiplicities, every monomial \(c_A m_A=c_A z^u\bar z^{u'}\) of \(Z_a\) satisfies
\[
 \alpha=u-u',\ Q_\alpha:=\sum j\alpha_j=0,\ \Phi_\alpha:=\sum\sqrt{|j|}\,\alpha_j=0.
\]
The net angle is \(\alpha\). The two factors of a neutral pair \(z_j,\bar z_j\) occupy two slots although their contributions to \(\alpha\) cancel.

\paragraph{Kernel exponents by degree.}
Let \(n\) be the largest external magnitude. A kernel exponent \(u\) means a bound \(Cn^u\) on each prescribed coefficient. The trace recursion \eqref{normal:DN} has order \(a+1\) for \(a\) height inputs. For degrees four through seven, allowing a quarter derivative per height and bounding the potential multipliers by one gives the initial exponents in the table below. At degree three the factor \(-jl-|j||l|\) at the two potential frequencies \(j,l\) costs \(3/4\) on each after normalization, with \(1/4\) on the height. Thus exponent two suffices.

Each canonical bracket joins two trees by one edge. Cutting it and adding momentum equations on one side determines its magnitude, bounded by the sum of external magnitudes. A zero-momentum canonical edge has no phase coordinate. Ordinary products retain constants. Thus bracket exponents add. At degree \(a\) a nonzero root sum is an algebraic integer of degree at most \(2^a\) with conjugates bounded by \(C\sqrt n\). Taking its norm gives reciprocal exponent \(2^{a-1}\). For current degree \(j\) and previous bounds \(u_a\) the generator exponent is \(f_j=u_j+2^{j-1}\). Keep only the resonant projection at this degree with bound \(u_j\). Update higher columns by \(\max_{\ell\ge0,\ a-\ell(j-2)\ge2}(u_{a-\ell(j-2)}+\ell f_j)\), treating removed terms as minus infinity. This gives
\begin{equation}\label{actions:powers}
\begin{array}{c|rrrrrr|r}
 &2&3&4&5&6&7& f_j\\ \hline
 \text{initial}&1&2&5&6&7&8&\\
 j=3&1&-&13&19&25&31&6\\
 j=4&1&-&13&19&43&40&21\\
 j=5&1&-&13&19&43&48&35\\
 j=6&1&-&13&19&43&48&75\\
 j=7&1&-&13&19&43&48&112
\end{array}
\end{equation}
For example, the degree-six column at \(j=4\) is \(\max(25,13+21,1+2\cdot21)=43\). The degree-seven column becomes \(40\) at \(j=4\), then \(\max(40,13+35)=48\) at \(j=5\). The absent cubic column contributes nothing. For a state substitution let \(a_j\) count uses of the generator of degree \(j\). Repetitions are allowed in either direction of substitution. The five ratios \(f_j/(j-2)\) are \(6,21/2,35/3,75/4,112/5\). Hence
\[
 \sum_{j=3}^7 a_j f_j
 \le\frac{112}5\sum_{j=3}^7 (j-2)a_j\le112 .
\]
Here the initial state map is linear with constant kernel and only increments through five occur. The retained Hamiltonians have exponents at most \(48\), including \(19,43\) for \(Z_5,Z_6\). Thus \(128\) is a common upper bound with room to spare.

\paragraph{From coefficients to actual errors.}
Apply \eqref{normal:tame} with losses \(128\) for
\(T=T_{\le M-1}\) and \(48\) for
\(Y_M=X_{H_2}+\sum_{a=4}^M X_{Z_a}\). The defect

\[
 \mathcal D_M(w)=\mathrm dT(w)[X_{\rm ww}(w)]-Y_M(T(w))
\]
is analytic from \(H^r_0\) to \(H^{r-176}_0\). The two terms
lose at most \(2+128\) and \(128+48\) derivatives, respectively.
The finite calculation \eqref{normal:formal} includes all nonzero
partial sums of the input momenta, so the Taylor coefficients below
degree \(M\) vanish on Fourier directions and hence by density on
\(H^r_0\). Thus \(\|\mathcal D_M(w)\|_{r-176}\le C\|w\|_r^M\).

Set \(z=T_{\le5}(w)/\varepsilon,\ z'=T_{\le6}(w)/\varepsilon\), where the prime indicates one extra degree of truncation. Write \(X_a=X_{Z_a}\). Since \(r-128=s_+,\ r-256=s+256\) the chain rule gives
\begin{equation}\label{actions:two}
 \begin{aligned}
 &\dot z=X_{H_2}(z)+\sum_{a=4}^6\varepsilon^{a-2}X_a(z)
                          +O_{s+256}(\varepsilon^5),\\
 &\dot z'=X_{H_2}(z')+\sum_{a=4}^7\varepsilon^{a-2}X_a(z')
                          +O_{s+256}(\varepsilon^6),\\
 &\|z\|_{s_+}+\|z'\|_{s_+}\le C,\ \|z'-z\|_{s_+}+\|\partial_t(z'-z)\|_{s+256}\le C\varepsilon^5 .
\end{aligned}
\end{equation}
Both states belong to \(C H^{s_+}_0\cap C^1 H^{s+256}_0\). The common homological convention leaves only degree six in \(T_{\le6}-T_{\le5}\). Subtracting the equations gives the derivative difference, the common field costing at most \(48\) further derivatives on the state difference. Each \(X_a\) is homogeneous of degree \(a-1\), yielding exactly \(\varepsilon^{a-2}\) after division by amplitude.

\paragraph{Return to balanced coordinates.}
Put \(\mathfrak T=[T\circ\Upsilon]_{\le M-1}\). Lemma~\ref{analytic:chart}
applied with \(M=7\) gives \(\Upsilon:H^{R-1}_0\to H^{R-8}_0\)
of class \(C^7\). The state polynomial costs at most \(128\)
derivatives by \eqref{actions:powers}. Taylor's formula therefore gives
\[
 \|(T\circ\Upsilon-\mathfrak T)(g)\|_{R-136}
 +\varepsilon
 \|\mathrm d(T\circ\Upsilon-\mathfrak T)(g)\|_{H^{R-1}\to H^{R-136}}
 \le C\varepsilon^M .
\]
By \(\dot g=O_{R-1}(\varepsilon)\) and the loss \(48\) for \(Y_M\),
the defect of \(\mathfrak T\) differs from \(\mathcal D_M(w)\) by
\(O_{R-184}(\varepsilon^M)\). Here the chain rule uses the actual
solution \(w=\Upsilon(g)\) in both terms, and \(r-176=R-178\).
Polarizing at time zero on arbitrary finite directions now gives
\eqref{normal:balanced} for these truncations. Since \(\mathcal L\) has order \(5/4\), the same estimate gives
\(\mathcal L(T\circ\Upsilon-\mathfrak T)(g)=O_{R-138}(\varepsilon^M)\),
also after one time derivative.

For the absolute convolution estimate after \eqref{normal:balanced}
we may take \(u_J=128,\ u_Y=48\), so \(\sigma_*=R-177\).
In degree \(a\le6\) the kernel of an arity-\(b\) coordinate term
costs at most \((112/5)(b-1)\) by \eqref{actions:powers}. The graph
factors together cost at most \(a-b\) by \eqref{normal:integral}.
Their sum is at most \(112\).

\subsection{Triangular columns and slow variables}\label{actions:angle}

Recall the set \(\mathfrak N_L\) from Theorem~A. For an angle \(\nu\) we abbreviate \(\|\nu\|_{\ell^1}\) to \(\|\nu\|_1\), and \(e_j\) in an angle denotes the unit sequence at mode \(j\). Let \(I(t)=(|z_j(t)|^2)_j\) for the lower truncation in \eqref{actions:two}. For an action sequence \(x\) define
\[
\begin{aligned}
 &k_\nu=\min_{\nu_j\ne0}|j|,\ M(x)=\pi^{-1}\sum j|j|x_j,\ D_\nu(x)=\nu\cdot\mathsf B x-Q_\nu M(x),\\
 &|x|_b=\sum_{j\ne0}|j|^b|x_j|,\ \|x\|_+=\max_{1\le k\le L} k^d\sum_{|j|\ge k}|j|^3 |x_j|,\ \mathfrak m(t)=\min_{\nu\in\mathfrak N_L} k_\nu^d |D_\nu(I(t))| .
\end{aligned}
\]
Here \(M(x)\) is the transport velocity, and \(\mathfrak m(t)\) is the smallest weighted gap. The space \(\ell^1_b\) has norm \(|\cdot|_b\). In \(D_\nu(x)=\sum_jD_{\nu,j}x_j\) the columns are
\[
 \pi D_{\nu,j}=\sum_i\nu_i i j(\min(|i|,|j|)-|j|)
                     -\tfrac12\nu_j|j|^3 .
\]
For \(|j|<k_\nu\) the entire column vanishes. If \(\nu\) comes from a list of slots, first add the time signs at each signed frequency \(i\). A neutral pair contributes zero to \(|\nu_i|\) even though it occupies two positions in the list. For \(r=|j|\), only \(|i|<r\) contributes to the first sum, where \(|i|r(r-|i|)\le r^3/4\). The diagonal \(i=j\) is disjoint from this range. Thus
\[
 \pi|D_{\nu,j}|
 \le r^3\left(\tfrac14\sum_{|i|<r}|\nu_i|+\tfrac12|\nu_j|\right)
 \le\tfrac12 r^3\|\nu\|_1.
\]
Equality holds for \(\nu=10e_j\). Root balance improves the constant
for the angles in Section~\ref{high:sec}.
For \(k=k_\nu\le L\), absolute summation gives
\(k^d |D_\nu(x)|\le \|\nu\|_1\|x\|_+/(2\pi)\)
for every \(x\) with finite third absolute moment, regardless of its support. The uniform constant \(5/\pi\) on \(\mathfrak N_L\) is attained by \(\nu=10e_1,\ x=e_1\), with \(e_1\) the unit sequence at frequency one. We use relaxed constants below. For \(a+c\ge3\),
\begin{equation}\label{actions:mixed}
\begin{aligned}
 &k^d |D_\nu(x)|\le20\|x\|_+\le20 |x|_b,\\
 &k^d |D_\nu(\mathrm dI(z)[v])|\le40 k^{b-a-c}\|z\|_a\|v\|_c,\\
 &\|\mathrm dI(z)[v]\|_+\le 2 L^{(b-a-c)_+}\|z\|_a\|v\|_c .
\end{aligned}
\end{equation}
For the last two lines take absolute values termwise in \(\mathrm dI(z)[v]=2\Re(\bar z v)\) and extract \(k^{3-a-c}\) on the tail before applying Cauchy--Schwarz. Below \(O_+(\delta)\) refers to the slow norm \(\|\cdot\|_+\) and \(O_{\ell_b^1}(\delta)\) to \(|\cdot|_b\). The uncorrected actions generally satisfy only the former bound.

\begin{proposition}\label{actions:main}
Assume \(\|g\|_R\le B_*\varepsilon\) and \(\mathfrak m(0)\ge3\gamma>0\). There exist \(c,\varepsilon_0>0\) such that for \(0<\varepsilon\le\varepsilon_0\) on the intersection of the interval of existence with \(|t|\le c\varepsilon^{-5}\),
\begin{equation}\label{actions:result}
 \mathfrak m(t)\ge5\gamma/2,\ \|I(t)-I(t')\|_+\le C(\varepsilon+\varepsilon^5|t-t'|).
\end{equation}
Write \(G_a=\mathrm dI[X_a]\). For every integer \(H\le K\le L\) there is a real sequence \(C_*(z)\) satisfying
\begin{equation}\label{actions:cstar}
|C_*|_b+\|\mathrm d C_*\|_{H^s\to\ell_b^1}\le C\varepsilon,\ |\dot C_*+\varepsilon^3G_5(z)+\varepsilon^4G_6(z)|_b\le C\varepsilon^5.
\end{equation}
Constants are independent of \(K,L\). State differentials are real and allow arbitrary \(H^s\) directions.
\end{proposition}

We distinguish three auxiliary actions. The first correction \(\widehat I\) supplies slowly varying coefficients in the second primitive and has a time derivative of order four. Adding both corrections to the squared modulus at the higher truncation gives \(I^\sharp\) with time derivative of order five. This controls increments of uncorrected \(I\) between any two times. Averaging \(I\) in Section~\ref{high:inverse} gives \(I^\circ\), which determines the high-frequency resonance centers. The last two constructions require time derivative bounds only in \(\|\cdot\|_+\).

First assume \(\mathfrak m(t)\ge2\gamma\) on any closed interval containing zero. Continuity provides this near zero.

\subsection{A single resonant source and the first correction}\label{actions:first}

Subscript \(K\) restricts all original slots in \(Z_a\) to \(|j|\le K\) before taking the field or action derivative. For instance
\[
 X_{a,K}=X_{Z_{a,K}},\ G_{a,K}=\mathrm dI[X_{a,K}]=i\sum_{A\ {\rm in}\ Z_{a,K}}\alpha c_A m_A .
\]
Divisors always use the full spectrum. Removing high outputs of \(X_a\) differs from truncating all original slots.

\begin{lemma}\label{actions:three}
For a resonant monomial of degree five through seven let the three largest magnitudes be \(n\ge n_2\ge m\). Then \(n_2\ge n/6\). If \(m<\sqrt n/10\), the two largest slots form a neutral pair, so the flux \(i\alpha c_A m_A\) has components only at magnitudes at most \(m\). Quintic terms have no neutral pair at any frequencies.
\end{lemma}
\begin{proof}
Momentum gives \(n\le(d-1)n_2\) at degree \(d\).
Suppose \(m<\sqrt n/10\). The lower slots have total root
magnitude at most \(5\sqrt m<\sqrt n\). By squarefree balance
(Section~\ref{normal:identity}) the two largest magnitudes must
have the same squarefree part \(h\) and opposite time signs.
Write \(n=hu^2,\ n_2=hv^2\). If \(u>v\), momentum gives
\[
 \sqrt n\le h(u-v)(u+v)=n-n_2\le(d-2)m<\sqrt n .
\]
Thus \(n=n_2\). The two momenta cancel since \(2n>(d-2)m\),
giving a neutral pair at one physical mode. At degree five removal
of any such pair would contradict \eqref{normal:three}.

\end{proof}

\paragraph{Estimates with tail weights.}
On bounded \(H^s\) balls, \(G_a:H^s\to\ell_b^1\ (5\le a\le7)\) is locally Lipschitz and
\begin{equation}\label{actions:tail}
 \sum_{a=5}^7 |G_a-G_{a,K}|_b+\|X_5-X_{5,K}\|_s
       \le C K^{-40000},\ \|X_5\|_{s+40000}\le C .
\end{equation}
Indeed write \(\|x\|_{\ell_h^1}=\sum |j|^h|x_j|\le C\|x\|_s\). Sum the flux absolutely after inserting \(n^{40000}\). For \(m\ge\sqrt n/10\) assign weight \(h\) to each of the two largest slots. The third needs exponent at most \(2(b+128+40000-2h)=82406<h\). Otherwise Lemma~\ref{actions:three} gives \(m^b n^{40128}\le n^{2h}m^h\) using \(m\le n\). These bounds allow different inputs, so telescoping gives Lipschitz continuity. For \(X_5\) after removing the output slot the largest input is at least \(n/4\) and the second at least \(\sqrt n/10\). Take the largest in \(\ell_s^2\), the second in an absolute sum with weight exponent \(2(40000+128)=80256<h\), and all others in absolute sums. Momentum convolution allows \(n^{40000}\) either to absorb additional output weight or, for \(n>K\), to extract \(K^{-40000}\). This proves both tail bounds.

\paragraph{First division.}
The quintic monomials are resonant and have zero momentum,
but their net angles are nonzero by Lemma~\ref{actions:three}.
For \(K\le L\) the gap hypothesis therefore permits the division
\[
 A_K=\sum_{\substack{A\ {\rm in}\ Z_{5,K}\\\alpha\ne0}}\frac{\alpha c_A m_A}{D_\alpha(I)},
\ \widehat I=I+\varepsilon A_L .
\]
Conjugation reverses both numerator vector and divisor, so \(A_K\) is real. Every slot of a quintic monomial has magnitude at least \(t_0=k_\alpha\). By \eqref{actions:mixed} and the assumed divisor bound,
\[
 |D_\alpha(I)|^{-1}\le C t_0^d,\ \left|\frac{D_\alpha(\mathrm dI[v])}{D_\alpha(I)}\right|
          \le C t_0^{1073}\|v\|_s,\ 1073=b-2s .
\]
Order the five magnitudes as \(n_1\ge\cdots\ge n_5\ge t_0\). Lemma~\ref{actions:three} gives \(n_2\ge n_1/6\), \(n_3\ge\sqrt{n_1}/10\). Put \(q=2(b+128-2h)=2406\). Then
\[
 n_1^{b+128}t_0^{d+1073}
 \lesssim n_1^h n_2^h n_3^q t_0^{d+1073}
 \le\prod_{\ell=1}^5 n_\ell^h .
\]
Indeed the last three slots supply \(n_3^{h-q}n_4^h n_5^h\ge t_0^{3h-q}\) with \(3h-q=296049>d+1073=201115\). The surplus in this comparison is \(3h-q-(d+1073)=R-5066\) with the indicated offsets. This counts only the last three slots and gives no regularity threshold for the full argument. The first two slots have already been used. For a derivative of a state factor, use \(\|v\|_{\ell_h^1}\) in that slot. Summing all five slots absolutely yields
\begin{equation}\label{actions:A}
 |A_K|_b+\|\mathrm dA_K\|_{H^s\to\ell_b^1}\le C .
\end{equation}

Write \(V_*=\varepsilon^4 X_6+O_{s+256}(\varepsilon^5)\). By \eqref{actions:two} and the kernel exponents, \(\|V_*\|_s\le C\varepsilon^4\). Both linear and quartic fields preserve \(I\). Every quintic monomial in \(Z_5\) has zero linear phase and zero momentum, so
\[
 \mathrm dA_K[X_{H_2}]=0,\ \mathrm dA_K[X_4]=-G_{5,K}.
\]
The second identity uses \(X_{4,j}=-i(\mathsf B I)_j z_j\). Retain \(G_6\) in \(\dot I\), applying \eqref{actions:mixed} only to the unstructured remainder, then add \(\varepsilon\dot A_L\) to obtain
\[
|\widehat I-I|_b\le C\varepsilon,\ \|\dot{\widehat I}\|_+\le C\big(\varepsilon^3L^{-40000}+\varepsilon^4+
                         \varepsilon^5 L^{1073}\big)\le C\varepsilon^4 .
\]
Here \(\varepsilon\,\mathrm dA_L[\varepsilon^3 X_5+V_*]\) is \(O_{\ell_b^1}(\varepsilon^4)\). Applying a generic product bound directly to \(\mathrm dI[V_*]\) would cost an extra power of \(L\) at order \(\varepsilon^4\).

For every tested angle \(\rho\) put \(k=k_\rho\). By the preceding estimates for \(\widehat I\), \eqref{actions:mixed} and the state bound in \(H^{s_+}\), reducing the amplitude yields
\begin{equation}\label{actions:ratios}
\begin{aligned}
 &|D_\rho(\widehat I)|\ge\gamma k^{-d},\ k^d |D_\rho(\widehat I-I)|\le C\varepsilon,\\
 &k^d |D_\rho(\dot{\widehat I})|\le C\varepsilon^4,\ k^d |D_\rho(\mathrm d\widehat I[v])|\le C k^{689}\|v\|_s,\\
 &|\widehat I_j-I_j|\le C\varepsilon |j|^{-b},\ |\dot{\widehat I}_j|\le C\varepsilon^4 |j|^{-b}
\ (0<|j|\le L).
\end{aligned}
\end{equation}
Here \(689=b-s-s_+\) and we used \(\mathrm d\widehat I[v]=2\Re(\bar z v)+\varepsilon\,\mathrm dA_L[v]\). The last derivative bound holds only on the indicated modes. It follows by setting \(k=|j|\) in the slow norm. We have yet to use a second division or increments between times.

\subsection{Second division and squared divisors}\label{actions:second}

Fix \(H\le K\le L\). Put
\[
 F=G_{6,K}+\mathrm d A_K[X_{5,K}].
\]
Both quintic sources use the same cutoff. Denote the ordered monomials by \(c_A m_A,c_S m_S\) with exponents \((a,a'),(u,u')\) and angles \(\alpha,\beta\). Write \(d_A=D_\alpha(I)\). Differentiating the second term slotwise yields
\begin{equation}\label{actions:ordered}
 \mathcal C(A,S)=i c_A c_S\alpha
 \left(\sum_j (u_j a'_j-u'_j a_j)
          \frac{m_{A+S-(e_j,e_j)}}{d_A}
     -D_\alpha(\beta)\frac{m_A m_S}{d_A^2}\right).
\end{equation}
Here \(e_j\) is the unit sequence at \(j\), and only removable pairs are summed.

\begin{lemma}\label{test:angles}
Count slots retaining every neutral pair. Combining ordered terms in \eqref{actions:ordered} with the sextic flux leaves the following three sources before we divide by the factor associated with the total net angle.
\[
\begin{array}{c|c|c|c|c}
 \text{source}&\text{old power }p&\text{slots}&\text{net angle}&
 \text{max. neutral pairs}\\\hline
 \mathrm dI[X_{6,K}]&0&6&\alpha_6&1\\
 \mathrm dm_A[X_{c_Sm_S}]&1&8&\alpha+\beta&2\\
 \mathrm d(D_\alpha^{-1})[X_{c_Sm_S}]&2&10&\alpha+\beta&3
\end{array}
\]
The last row differentiates the composition \(D_\alpha(I)^{-1}\). For repeated modes in the first two rows ordinary partial derivative multiplicities count all choices at each slot. After cancellation at zero total angle by exchange, no neutral pair requires division by a new frequency shift.
\end{lemma}
\begin{proof}
In the complexified differential the two directions at \(j\) are
\(-i\partial_{\bar z_j}(c_Sm_S)\) and \(i\partial_{z_j}(c_Sm_S)\).
These products have multiplicities \(a_j u'_j\) and \(a'_j u_j\)
with signs \(-i,+i\). Each removes two slots. In contrast,
\(\mathrm dI[X_{c_Sm_S}]=i\beta c_Sm_S\) differentiates the reciprocal
without a deletion. This proves \eqref{actions:ordered} also for repeated
variables. Both operations add the angles.

If \(\beta=-\alpha\), exchange the two ordered monomials. This preserves
the original cutoffs. The signed count and \(d_A\) both reverse, whereas
\(d_A^2\) and \(D_\alpha(\beta)=D_\beta(\alpha)\) are unchanged by zero
momentum and symmetry of \(\mathsf B\). Only the outside vector changes
sign. The sextic flux already contains its net angle as a factor.
In all surviving terms the number of unpaired slots is even.
Two would have equal root magnitudes and opposite time signs, hence
equal physical modes by momentum. This would be a neutral pair.
At least four remain, giving the last column.
\end{proof}

In remaining terms pair all neutral factors by coordinate. Record source, output component and slot choice in \(\lambda\) and write each term as
\[
 F_\lambda=C_\lambda D_\alpha(I)^{-p}
       \prod_{j\in\mathcal P_\lambda} I_j
       \prod_{(j,\sigma)\in\mathcal N_\lambda}z_j^\sigma .
\]
Here \(z_j^+=z_j,\ z_j^-=\bar z_j\). For pure sextic terms take \(p=0\) and omit the old divisor. Contractions and squared divisors in \eqref{actions:ordered} take \(p=1,2\) respectively. Pairing only rearranges powers. Include each neutral pair once in \(\mathcal P_\lambda\) without further permutations. Unpaired slots give \(\nu\ne0,\ Q_\nu=\Phi_\nu=0\) with \(4\le\|\nu\|_1\le10\) since the total count is even and a two-slot resonance is neutral. Replace all paired \(I_j\) and the \(I\) in old divisors by \(\widehat I\), keeping unpaired slots unchanged. Denote the result by \(F_\lambda^\flat\). Define
\[
 B_K=\sum_\lambda B_\lambda,\ B_\lambda=\frac{F_\lambda^\flat}{iD_\nu(\widehat I)},\ C_*=\varepsilon A_K+\varepsilon^2 B_K .
\]
Conjugation reverses \(i\) and \(\nu\), so \(B_K\) is real. Both old and new divisor angles are covered by the initial data test.

In \eqref{actions:ordered} the contracted pair may contain the output slot. We therefore retain its original magnitude as a separate weight. A derivative of the old reciprocal squares its denominator and deletes no slot.

\begin{lemma}\label{actions:prod}
Let \(n\) be the largest original magnitude and \(o\) the output magnitude. Put \(k=k_\nu\), with \(t_0=k_\alpha\) for two sources and \(t_0=1\) for pure sextics. Order the \(6+2p\) surviving magnitudes after contraction as \(P_i\) decreasingly, counting each neutral pair twice. For nonzero terms,
\begin{equation}\label{actions:prodineq}
 \prod_i P_i\ \gtrsim\ o^2 t_0^{2p}\max(\sqrt n,k^2).
\end{equation}
This holds even if the output slot has been contracted.
\end{lemma}
\begin{proof}
First establish three bounds on surviving slots. For pure sextics with third magnitude \(m<\sqrt n/10\) the two largest form a neutral pair and \(o\le m\). Their product controls \(o^2\sqrt n\). The other four are unpaired and their product controls \(k^2\). All other pure sextic terms satisfy \(P_2\ge n/5,\ P_3\ge\sqrt n/10\).

For two sources mark the three largest slots of a source containing \(n\). By momentum and Lemma~\ref{actions:three} their magnitudes satisfy \(r_1=n,\ r_2\ge n/4,\ r_3\ge\sqrt n/10\). For \(p=2\) no slot is removed. For \(p=1\) one is removed from each source. If mark \(a\) is removed the other source loses an internal edge of magnitude \(r_a\). Its four remaining momenta sum to a vector of magnitude \(r_a\), so one slot has magnitude at least \(r_a/4\). Use it as a replacement alongside the two surviving marks, counting labels separately even at equal magnitudes. In particular, if the marked largest is removed, \(r_2\) and its replacement are at least \(n/4\), so \(P_2\ge n/4\) and \(P_3\ge\min\{r_3,n/4\}\ge\sqrt n/10\). We need no bound \(P_3\ge r_3\). If all three survive no replacement is needed. In every case reordering gives \(P_i\ge r_i/4\) for \(1\le i\le3\), hence
\[
 P_1\ge n/4,\ P_2\ge n/16,\ P_3\ge\sqrt n/40 .
\]
Counting by source also gives
\[
\begin{array}{c|c|c|c}
 &\text{first source reaches }t_0/4&\text{second source reaches }t_0/4
      &\#\{i:P_i\ge t_0/4\}\\\hline
 p=1&4&\ge1&\ge5\\
 p=2&5&\ge2&\ge7
\end{array}
\]
The first row again balances the internal edge. In the second, nonzero \(D_\alpha(\beta)\) and triangular columns force a second-source slot of magnitude at least \(t_0\). Momentum gives another of magnitude at least \(t_0/4\). Moreover \(P_i\ge\min(t_0,k)\), since otherwise that slot could only come from the second source and could not pair with the first. Quintics contain no internal neutral pairs, so that slot would remain unpaired, contradicting the definition of \(k\).

Now \(P_1P_2\gtrsim n^2\ge o^2\). For the \(\sqrt n\) bound take out \(P_3\). One can still select \(2p\) slots whose product controls \(t_0^{2p}\) up to constants. For the \(k^2\) bound with \(p>0,\ t_0\ge k\), select outside the two largest \(2p\) slots reaching \(t_0/4\). Any two others reach \(k\). If \(p=0\) or \(t_0<k\) select two unpaired slots outside the two largest to control \(k^2\). The rest suffice for \(t_0^{2p}\). Each estimate uses each slot at most once. Together they give \eqref{actions:prodineq}.
\end{proof}

\paragraph{Two allocations of weights.}
By \eqref{actions:powers} pure sextics have kernel exponent \(43\). Two quintic kernels have combined exponent \(38\), and \(D_\alpha(\beta)\) adds at most three. Put \(\varpi_j=|j|^{-b/2}\). Then
\[
 \|\varpi\|_{\ell^1_{h_+}}<\infty,\ |\widehat I_j|\le |z_j|^2+C\varepsilon \varpi_j^2 .
\]
This absolute bound needs no positivity of \(\widehat I_j\). Expand the neutral pairs using the right side. Each slot uses either \(z\) or \(\varpi\), both bounded in \(\ell^1_{h_+}\). After removing slot weights the kernel for \(B_\lambda\) in \(\ell_b^1\) is bounded by a constant times
\[
 W=\frac{n^{43}o^b t_0^{pd} k^d}{\prod_i P_i^{h_+}} .
\]
Insert the \(k^2\) bound from \eqref{actions:prodineq} and use \(b-2h_+=307,\ d-2h_+=304\) to obtain
\[
 W\le C n^{43} o^{307}t_0^{304p} k^{304}.
\]
Even if the output slot has been removed \(o,t_0,k\le n\). Thus with \(\gamma_p=43+307+(p+1)304\),
\begin{equation}\label{actions:pay}
 W\le C n^{\gamma_p},\ (\gamma_0,\gamma_1,\gamma_2)=(654,958,1262).
\end{equation}
For any \(0\le u\le h_+\) split each surviving weight of order \(h_+\). At order \(h_+-u\) use the \(k^2\) bound of \eqref{actions:prodineq} and at order \(u\) the \(\sqrt n\) bound. Both contain exactly the same \(o^2t_0^{2p}\), so
\[
 W\le C n^{43}o^{307}t_0^{304p}k^{304}
             \left(\frac{k^2}{\sqrt n}\right)^u
   \le C n^{\gamma_p-u/2}k^{2u}.
\]
This transfers loss at the largest original magnitude to any unpaired slot. Taking \(u=4096\) gives
\begin{equation}\label{actions:pay2}
 W\le C n^{\gamma_p-2048} k^{8192}\le C n^{-786} k^{8192}.
\end{equation}
Any deleted edge is determined by the four remaining momenta of the first source. Choose the output among original slots. If removed, its magnitude and sign are fixed by the edge. Thus we can drop constraints and sum absolutely over surviving slots with multiplicity bounded in terms of the slot count, without an extra internal frequency sum.

For \(F_\lambda,F_\lambda^\flat\) omit the new divisor, replacing \(k^{8192}\) by \(k^{8192-d}\le1\). Each neutral pair replacement costs at most \(C\varepsilon\varpi_j^2\). By \eqref{actions:ratios} each old reciprocal replacement has relative error \(O(\varepsilon)\). Telescoping yields
\[
 \sum_\lambda
 \left(|F_\lambda|_b+|F_\lambda^\flat|_b+
       \varepsilon^{-1}|F_\lambda^\flat-F_\lambda|_b\right)\le C .
\]
By \eqref{actions:pay} values cost only \(K^{1262}\). A state derivative hitting any reciprocal has relative bound \(C K^{689}\|v\|_s\) by \eqref{actions:ratios}. On an unpaired slot use \(\|\Pi_{\le K}v\|_{\ell^1_{h_+}}\le C K^{384}\|v\|_s\). On a neutral pair \(\mathrm dI[v]\) similarly costs at most an extra \(K^{384}\), while \(\varepsilon\,\mathrm dA_L[v]\) is bounded componentwise by \(C\varepsilon\varpi_j^2\|v\|_s\) by \eqref{actions:A}. One derivative hits only one factor so the extra exponent is \(\max(689,384)\), giving
\[
 |B_K|_b\le C K^{1262},\ \|\mathrm d B_K\|_{H^s\to\ell_b^1}\le C K^{1951}.
\]
For fixed amplitude there are finitely many external slots, and the nested full-spectrum divisors are differentiable on an open \(H^s\) neighborhood. The estimates hold at points satisfying the \(H^{s_+}\) ball bound. Since \(1951<2048\), together with \eqref{actions:A} this gives the first bound of \eqref{actions:cstar}, allowing \(K=L\). Indeed \(s=99486,\ s_+=99870,\ b=200045\), so \(b-2s=1073\) and \(1262+(b-s-s_+)=1262+689=1951\). Thus
\[
 \varepsilon L^{1951}\le\varepsilon^{97/2048},\ \varepsilon^2 L^{1951}\le\varepsilon^{2145/2048}.
\]
The power \(8192\) in \eqref{actions:pay2} weights a designated slot and incurs no further power of \(L\) in this cutoff estimate.

\paragraph{Differentiating along the same solution.}
Put \(d_\rho^*=D_\rho(\widehat I)\) and let \(P,Z\) denote the neutral-pair and unpaired products of \(F_\lambda^\flat\) respectively. With cutoff, source and pairing fixed,
\[
 \dot B_\lambda=\frac{C_\lambda}{i(d_\alpha^*)^p d_\nu^*}
 \left(\dot P Z+P\dot Z-
 PZ\left(p\frac{D_\alpha(\dot{\widehat I})}{d_\alpha^*}
          +\frac{D_\nu(\dot{\widehat I})}{d_\nu^*}\right)\right).
\]
For \(p=0\) omit factors involving \(\alpha\). Differentiate \(P,Z\) factorwise without dividing by state values. The divisor powers after differentiation are \((p+1,1)\) and \((p,2)\) respectively, so for \(p=2\) they are \((3,1)\) and \((2,2)\), even if the angles agree. Estimate \eqref{actions:ratios} bounds each added reciprocal times its numerator by \(C\varepsilon^4\). For neutral pairs use \(|\dot{\widehat I}_j|\le C\varepsilon^4\varpi_j^2\). Thus apart from \(P\dot Z\), at fixed \(p\) the absolute sum in \(\ell_b^1\) is at most \(C\varepsilon^4 K^{\gamma_p}\).

In \(\dot Z\) the linear phases sum to zero. The quartic contributions sum to \(-i\varepsilon^2D_\nu(I)Z\) since \(Q_\nu=0\). This gives
\[
 -\varepsilon^2\sum_\lambda F_\lambda^\flat
                     \frac{D_\nu(I)}{D_\nu(\widehat I)}
      =-\varepsilon^2 F+O_{\ell_b^1}(\varepsilon^3).
\]
Estimate replacement errors by \eqref{actions:ratios} and the numerator bound only after cancelling the new divisor.

\emph{Remainder fields on unpaired slots.}
In \(P\dot Z\) differentiate only \(Z\) with \(\widehat I\) fixed. Let \(\mathrm d_Z B_K[V_*]\) denote the sum inserting \(V_*\) successively in these slots alone. By \(\|\Pi_{\le K}V_*\|_{\ell^1_{h_+}}\le C\varepsilon^4 K^{384}\) and \eqref{actions:pay},
\[
 |\mathrm d_Z B_K[V_*]|_b\le C K^{1262}\varepsilon^4K^{384}
                         = C\varepsilon^4 K^{1646}.
\]
For the quintic term the bound on the full differential would lose \(K^{1951}\). Instead, on an unpaired slot the original index satisfies \(|j|\ge k\). By \eqref{actions:pay2} the sum after insertion is at most
\[
 C\varepsilon^3\sum_{|j|\le K}|j|^{h_++8192}|(X_5)_j|
 \le C'\varepsilon^3\|X_5\|_{s+40000}.
\]
This uses \eqref{actions:tail} on the full field. The lower bound on \(|j|\) precedes the insertion and imposes no restriction on the new inputs. For neutral pairs and reciprocals we have already used \(\dot{\widehat I}\). In all,
\[
 \dot B_K=-\varepsilon^2 F+\rho_{B,K},\ |\rho_{B,K}|_b\le C(\varepsilon^3+\varepsilon^4 K^{1646})\le C\varepsilon^3.
\]
Finally,
\[
 \varepsilon\dot A_K=-\varepsilon^3G_{5,K}
      +\varepsilon^4\mathrm dA_K[X_5]+\varepsilon\,\mathrm dA_K[V_*].
\]
Multiply the identity for \(\dot B_K\) by \(\varepsilon^2\) and add. Since \(F=G_{6,K}+\mathrm dA_K[X_{5,K}]\), the only quartic-order contribution besides \(-\varepsilon^4G_{6,K}\) is \(\varepsilon^4\mathrm dA_K[X_5-X_{5,K}]\). Estimate cutoff errors by \eqref{actions:tail} and \eqref{actions:A} to obtain
\[
 |\dot C_*+\varepsilon^3G_5+\varepsilon^4G_6|_b
 \le C\big((\varepsilon^3+\varepsilon^4)K^{-40000}+\varepsilon^5\big)
 \le C\varepsilon^5 .
\]
The last step uses \(K\ge H\ge\frac12\varepsilon^{-1/16384}\) and \(40000>2\cdot16384\). This proves \eqref{actions:cstar}.

\subsection{Action increments and the first hitting time}\label{actions:flow}

To avoid weighted losses from the unstructured remainder in the first weak equation, put
\[
 I^\sharp=|z'|^2+C_*(z).
\]
On the same closed interval with \(\mathfrak m\ge2\gamma\), the equation for \(z'\) in \eqref{actions:two} gives
\[
 \partial_t |z'|^2=
   \varepsilon^3G_5(z)+\varepsilon^4G_6(z)+O_+(\varepsilon^5).
\]
The local Lipschitz estimates for \(G_5,G_6\) allow us to replace \(z'\)
by \(z\) in these two fluxes. The degree-seven flux is bounded in
\(\ell_b^1\). Write \(e=O_{s+256}(\varepsilon^6)\) for the remainder in the equation for \(z^\prime\).
Since \(b-2s_+=305\) and \(b-s_+-(s+256)=433\),
\eqref{actions:mixed} gives
\[
 \|I(z')-I(z)\|_+=\|\mathrm dI((z'+z)/2)[z'-z]\|_+
   \le C\varepsilon^5 L^{305},\ \|\mathrm dI(z')[e]\|_+\le C\varepsilon^6 L^{433}.
\]
Both losses are absorbed since \(L\le\varepsilon^{-1/2048}\).
Together with \eqref{actions:cstar} this yields
\[
 \|I^\sharp-I\|_+\le C\varepsilon,\ \|\dot I^\sharp\|_+\le C\varepsilon^5 .
\]
No \(\ell_b^1\) bound on the unstructured part of \(\partial_t|z'|^2\) is required. Fix \(k\le L\), sum first over any finite subset of \(\{|j|\ge k\}\), and integrate the coordinate derivatives of \(I^\sharp\). The triangle inequality costs \(C\varepsilon\) at each endpoint and \(C\varepsilon^5|t-t'|\) in the integral. Exhaust the tail and then maximize over \(k\). This gives
\[
 \|I(t)-I(t')\|_+\le C(2\varepsilon+\varepsilon^5|t-t'|).
\]

By \eqref{actions:mixed} and the reverse triangle inequality each weighted angle value is Lipschitz in \(I\) with constant at most \(20\). Thus for a nonempty finite angle set the minimum is continuous and on a closed interval satisfying our assumptions,
\[
 |\mathfrak m(t)-\mathfrak m(0)|
 \le 20\|I(t)-I(0)\|_+
 \le 20 C(2\varepsilon+\varepsilon^5|t|).
\]
First choose \(0<c\le\gamma/(160(1+C))\) and then \(0<\varepsilon_0\le\gamma/(160(1+C))\) satisfying the preceding smallness conditions. Suppose on a closed interval within the target window the solution satisfies the strong bound and first reaches \(\mathfrak m=2\gamma\) from zero in one time direction. Apply the estimate between zero and this time. The initial lower bound gives
\[
 \mathfrak m(t)\ge3\gamma-20C(2\varepsilon_0+c)>3\gamma-3\gamma/8>5\gamma/2,
\]
a contradiction. Excluding first hits separately in both directions now allows the increment estimate for arbitrary \(t,t'\) over the entire intersection. An empty angle set requires no first-hit argument. This proves Proposition~\ref{actions:main}.

\subsection{From a finite initial data test to full-spectrum bounds}\label{actions:initial}

We now pass from the physical test to the actual initial actions. Set \(J_j=|a_j|^2\), \(J^{[N]}=\Pi_{\le N}J\) and suppose that for all \(\nu\in\mathfrak N_L\),
\[
 k_\nu^d|D_\nu(J^{[L^2]})|\ge4\gamma .
\]
For balanced data \(g(0)=\varepsilon\mathcal L a,\ \mathcal L_j=2|j|^{5/4}\) with \(\|a\|_{R+5/4}\le B_0\) the strong ball condition is immediate. By \(\mathrm d\Upsilon(0)=\mathcal L^{-1}\) and weak differentiability in Section~\ref{actions:weak}, \(z(0)=a+O_s(\varepsilon)\). Hence
\[
 \|I(0)-J\|_+\le C\varepsilon L^{1073},\ \|J-J^{[L^2]}\|_+\le B_0^2 L^d(L^2)^{3-2(R+5/4)}
                   =B_0^2L^{d+1-4R}.
\]
Both terms vanish in the limit, giving \(\mathfrak m(0)\ge3\gamma\).

For physical data take \(a^\natural=w(0)/\varepsilon=\Pi_{\le L^2}a+b_{\rm in}+f\) with the bounds and supports in Theorem~A.
Take \(\delta\le1\), so \(\|a^\natural\|_{r_p}\le2B_0+1\). The physical graph estimate gives \(\|g(0)\|_R\le C_R B_0\varepsilon\). To track nonlinear return of the untested tail to low modes, temporarily denote the prefix length by \(J_0=L^2\) and put \(a_{\rm lo}=a^\natural-f\) and \(R_\varepsilon(x)=T_{\le5}(\varepsilon x)/\varepsilon-x\). The kernel bounds of Section~\ref{actions:weak} hold for independent inputs. Since \(r-128=s_+\), telescoping yields
\[
\|R_\varepsilon(a^\natural)\|_{s_+}\le C\varepsilon,\ \|R_\varepsilon(a^\natural)-R_\varepsilon(a_{\rm lo})\|_{s_+}\le C\varepsilon\|f\|_r\le C\varepsilon J_0^{-15/4}.
\]
Put \(E(x)=|x+R_\varepsilon(x)|^2-|x|^2\). By \(\|\bar x y\|_+\le L^{b-2s_+}\|x\|_{s_+}\|y\|_{s_+}\) we get
\[
 \|E(a^\natural)\|_+\le C\varepsilon L^{305},\ \|E(a^\natural)-E(a_{\rm lo})\|_+
       \le C\varepsilon L^{305}J_0^{-15/4}.
\]
The first term bounds \(I(0)-|a^\natural|^2\) in the slow norm. The second includes cancellations among high frequencies yielding arbitrarily low outputs, uniformly in the upper support limit. Both bounds apply to the shorter prefix below. Prefix and tail supports are disjoint. For \(1\le k\le L\),
\[
\begin{aligned}
 &k^d\!\!\sum_{k\le |j|\le L^2}|j|^3
 \big||a_j+(b_{\rm in})_j|^2-|a_j|^2\big|\le k^{d+3-2r_p}(2B_0+1)\|b_{\rm in}\|_{r_p},\\
 &k^d\!\!\sum_{|j|>L^2}|j|^3|f_j|^2\le B_0^2 L^{d+6-4r_p}.
\end{aligned}
\]
Here \(d+3-2r_p=83/2,\ d+6-4r_p=41-2R<0\). Choose \(\delta\le\gamma/[80(2B_0+1)]\), then \(\varepsilon_0\) small enough that the combined tail and weak-coordinate divisor errors are below \(\gamma/2\). By \eqref{actions:mixed} and the initial margin \(4\gamma\) this gives \(\mathfrak m(0)\ge3\gamma\) uniformly over all untested tails.

The same proof allows simultaneous replacement of \(L^2\) in the test and support conditions by
\[
 N_L=\min\{L^2,\lceil K_0 L^{d/q}\rceil\},\ q=2r_p-3,\ K_0=\max\{1,(80B_0^2/\gamma)^{1/q}\}.
\]
For \(N_L<L^2\) the tail divisor error is at most \(20B_0^2 L^d N_L^{-q}\le\gamma/4\). The prefix perturbation comparison is unchanged and the weak-coordinate error can be reduced to \(\gamma/4\). Untested data require no assumption on phases, sparse support or independence from the center. The quadratic and higher-order terms in \(T_{\le5}\) can couple two untested high frequencies to produce a low-frequency output. The bound on \(R_\varepsilon\) therefore uses the full input.
\section{Quintic and sextic terms in the low-frequency energy}\label{source:sec}

A quadratic substitution in a quintic term contributes at degree six. We therefore compute the two degrees together, retaining the orientation of each monomial until after substitution. Proposition~\ref{source:out} identifies the terms that survive. For nonzero shifts, Proposition~\ref{source:shape} separates the common principal symbol from the next term, which changes sign between the two branches. Section~\ref{low:sec} uses both terms.

\subsection{Inputs and oriented coefficients}\label{source:assume}

Fix \(R=100000,\ s=99486,\ A=a_0\varepsilon^{-4}\ge1\) and \(L=\lfloor\varepsilon^{-1/2048}\rfloor\). Here \(x\) denotes the conformal parameter. Expand states in the orthonormal basis \(e^{ikx}/\sqrt{2\pi}\) and coefficient functions in ordinary exponentials. A state label \((k,\sigma)\) represents \(g_{\sigma k}^{\sigma}\), where \(z^+=z,\ z^-=\bar z\). Thus \(k\) is the incoming momentum, and \(j=\sigma k\) is the physical mode index. Total momentum is the sum of all \(k\), and the temporal phase is \(\Phi=\sum\sigma\sqrt{|k|}\). States have no constant mode. Set
\[
 \mathcal L_j=2|j|^{5/4},\ P_L(n)=n^{2R}(1-\theta(n/A)),\ D=n\partial_n,\ \mathcal D=D+\tfrac52,\ h=n^{-1/2}.
\]
Here \(a_0>0\) is fixed independently of \(\varepsilon\). The variable \(n>0\) denotes the carrier frequency, and \(D\) now denotes logarithmic differentiation in \(n\). The subscript in \(P_L\) denotes the low region. The transition is at scale \(A\), while \(L\) bounds the low slots. The smooth cutoff \(0\le\theta\le1\) vanishes on \([0,1]\) and equals one on \([2,\infty)\). All three inputs below hold on the same closed interval, uniformly in \(A,L\) and the upper frequency bound.

\begin{enumerate}
\item Write \(g=\varepsilon u\in C H^R\cap C^1H^{R-1}\) with
\(\sup\|u\|_R\le B_*\). We use \eqref{balanced:data} and the same
paraproduct and rotation as in Section~\ref{balanced:sec}.
To distinguish the conformal derivative from the actions and the
balancing coefficient from the cutoff, write
\(Z=1+W,\ \zeta_0=\sqrt{1+a},\ \lambda=\zeta_0/|Z|\),
\(A_b=Z/(\bar Z\lambda)\) and \(U_b=T_{A_b}\Lambda V\).
Here \(\Lambda=|D_x|^{1/2}\), and \(D_t=\partial_t+b\partial_x\) gives

\begin{equation}\label{source:water}
 D_t W=\bar V_x-b_x Z,\ ZD_t V=i(W-a).
\end{equation}
Write the actual rotated field as \(\mathcal V=\sum_{d\ge1}\mathcal V_d\). At fixed degree the kernel of \(\mathcal V_d\) is bounded by a constant times the largest input magnitude. In \(\mathcal V=-T_b\partial_xg-iT_\lambda\Lambda g+\mathcal R\) the maps \(b,\lambda-1,\mathcal R\) are analytic on \(H^R\) without loss, and \(\mathcal R\) starts at degree two. We specify the kernel with one high input below.

\item Use the normalized \(z=T_{\le5}(w)/\varepsilon\) of
\eqref{actions:two}, so that \(\|z\|_{s+384}\lesssim1\).
The resonant \(Z_4,Z_5,Z_6\) have kernel exponent at most \(128\)
by \eqref{actions:powers}. Here \(I_j=|z_j|^2\).

Let \(\mathcal Z=[T\circ\Upsilon]_{\le5}\) be the unscaled coordinate polynomial of Section~\ref{normal:sec}. At fixed labels it transforms the full vector field into \(X_{H_2}+X_{Z_4}+X_{Z_5}+X_{Z_6}\) through degree five. Denote its formal inverse by \(\Gamma(v)=\mathcal L v+P_2^{\rm inv}(v)+\cdots\). Graph reconstruction is differentiated at lower regularity as in Proposition~\ref{bracket:bridge}.

\item Set \(\mathfrak G_d=\{Z_d,I\}\). Under the full-spectrum denominator condition we use two estimates for the action correction \(C_*\) in a strongly weighted norm. With \(|x|_b=\sum_j |j|^b |x_j|\) and \(b=2R+45\), these are
\begin{equation}\label{source:slow}
 |C_*|_b\lesssim\varepsilon,\ |\dot C_*+\varepsilon^3\mathfrak G_5+\varepsilon^4\mathfrak G_6|_b
 \lesssim\varepsilon^5 .
\end{equation}
Except as a weight index in \eqref{source:slow}, the symbol \(b\) always denotes velocity.
\end{enumerate}

We carry out the oriented recursion on complex-valued scalar polynomials. We differentiate along real states, using both temporal signs after complexification. We take the real part only at the final energy level. Individual \(E_c,G_c,F_c\) need not be conjugation invariant. Starting with \(E_2=\sum P_L(|j|)|g_j|^2\), set
\begin{equation}\label{source:rec}
 G_c=\sum_{r=2}^{c-1}\mathrm dE_r[\mathcal V_{c+1-r}],\ E_c=(G_c-F_c)/(i\Phi),\ 3\le c\le6 .
\end{equation}
At \(\Phi=0\) set \(E_c=0,\ F_c^0=G_c\). For \(c=5,6\) we also retain shifted terms. Let \(m\) be the third largest magnitude. Take high momenta \(n,-n-Q\) with \(n>0\), temporal signs \(\tau,-\tau\), low momentum sum \(Q\ne0\) and signed low root sum \(\mu=0\). On this branch set
\[
 F_c^{\rm sh}=\chi_cG_c,\ \chi_c=\theta\big(n/(C_c m^{p_c})\big),\ p_3=p_4=p_5=5,\ p_6=18.
\]
Extend each projection by zero elsewhere and set \(F_c=F_c^0+F_c^{\rm sh}\). Choose the \(C_c\) successively large. On the support require \(|Q|/n\le1/32,\ |\Phi|<1/2\) and at degree six also \(|\Phi|<(3/2-\sqrt2)/2\). Since the high roots differ by at most \(4m/\sqrt n\), this constrains only fixed constants. At degree five \(|Q|\le3m\), so \(C_5\ge576\) also gives \(n\ge64Q^2\). Conjugation changes the first carrier to \(n+Q\). Keep both orientations until taking real parts, combining them as in Lemma~\ref{substitution:real}.

For a multiset \(B\) of low incoming labels use the net angle
\(\alpha_B=\sum_{(k,\sigma)\in B}\sigma e_{\sigma k}\) and set
\[
 Q_B=\sum_{(k,\sigma)\in B} k,\ \mu_B=\sum_{(k,\sigma)\in B}\sigma\sqrt{|k|},\ m_B=\max_{(k,\sigma)\in B}|k|,\ Z_B=\prod_{(k,\sigma)\in B}z_{\sigma k}^{\sigma}.
\]
Write \(T,V_0\) for triples and quadruples, respectively. Use only \(\mu_B=0,\ Q_B\ne0,\ m_B\le L\), counting multiplicities. Choose a smooth cutoff \(\zeta\) equal to one on \([0,3]\) and zero on \([4,\infty)\). Denote the collected coefficient of \(G_c\) at the prescribed high pair and low group \(B\) by \(\Gamma^{(c)}_{B,\tau}(n)\) and set
\[
 F^{(c)}_{B,\tau}(n)
   =\zeta(n/A)\chi_c\,\Gamma^{(c)}_{B,\tau}(n)
                           \prod_{(k,\sigma)\in B}\mathcal L_k,\ F_{T,\tau}=F^{(5)}_{T,\tau}.
\]
Write \(U_{\tau,n}=u_{\tau n}^\tau,\ U_{\tau,Q}(n)=U_{\tau,n}\overline{U_{\tau,n+Q}}\). The sums below run over positive integer carriers.

\begin{proposition}\label{source:out}
There exists a real-valued function \(\mathcal B=\sum P_L(|j|)|u_j|^2+O(\varepsilon)\) satisfying
\begin{equation}\label{source:output}
\dot{\mathcal B}=\Re\sum_{\tau,T,n}\varepsilon^3 Z_T F_{T,\tau}(n)U_{\tau,Q_T}(n)
 +\Re\sum_{\tau,V_0,n}\varepsilon^4 Z_{V_0}
     F^{(6)}_{V_0,\tau}(n)U_{\tau,Q_{V_0}}(n)+O(\varepsilon^5).
\end{equation}
The coefficients extend smoothly to \(n\ge1\) and satisfy, for \(0\le j\le12\),
\[
 |D^j F_{T,\tau}|\lesssim n^{2R}m_T^{804},\ |D^j F^{(6)}_{V_0,\tau}|\lesssim n^{2R}m_{V_0}^{4006}.
\]
Both carriers use the actual balanced variable. The total shift cutoff need only equal one on \(|Q|/n\le1/16\).
\end{proposition}

\subsection{Homological identities for the full vector field}\label{source:kernels}

\paragraph{Mixed derivatives.}
Give each slot a distinct label. For a polynomial \(p\), let \(p^\circ\) denote its mixed derivative at zero, taken once in each labelled direction. In \(G_c\) fix \(d=c+1-r\). The corresponding kernel is
\begin{equation}\label{source:subset}
 \sum_{\substack{|B|=d\\k_B\ne0}}\ \sum_{\eta=\pm1}
 E_r^\circ((k_B,\eta),B^c)\,
 (\mathcal V_d)^\circ_{(k_B,\eta)}(B),\ k_B=\sum_{i\in B} k_i .
\end{equation}
Indeed, extracting the product of all labels in the coefficient of \(t\) in \(E_r(g+t\mathcal V_d(g))\) gives the factor \(r(r-1)!\,d!/(r!\,d!)=1\) for each subset. There is a useful check in ordinary coefficients. Let \(M\) count the final signed labels, \(B\le M\) the inputs of the field, \(\xi=(k_B,\eta)\) its output, and \(A=M-B+e_\xi\) the old counts. Write \(M!=\prod_\xi M_\xi!\) and similarly for \(A,B\). For \(k_B\ne0\) the contribution is
\[
 \binom{M}{B}\frac{A!\,B!}{M!}\,[g^A]E_r\,[g^B]\mathcal V_d^\xi
   = A_\xi [g^A]E_r\,[g^B]\mathcal V_d^\xi .
\]
Here \(g^A\) denotes the product of the signed factors with counts \(A\). In particular the output can coincide with an untouched label. This calculation converts the whole subset sum, so the multiplicity is used only once. Omit zero state outputs but keep constant coefficients. In an ordered product distribute the labels among the factors, allowing empty sets for constants. In a composition group them into nonempty blocks as in Lemma~\ref{substitution:blocks}.

Three-wave nonresonance gives \(F_3^0=0\). The derivative of \(E_2\circ\mathcal L\circ\mathcal Z\) vanishes through degree four by conservation of the actions under the quartic flow. Its cubic term is necessarily \(E_3\), hence \(F_4^0=0\).

\paragraph{Tracking the two high slots.}
Mark the two high slots in \eqref{source:subset}. Before excluding
zero outputs, a subset \(B\) of size \(d\) that contains \(j=0,1,2\)
marked slots occurs in \(\binom{2}{j}\binom{c-2}{d-j}\) ways.
A descent \(c=c_0>\cdots>c_s=2\) thus has
\(\prod_{i<s}\binom{c_i}{c_i+1-c_{i+1}}\) choices before signs
or exclusions. This counts field insertions only.

The following rules apply to every entry. For the current list \(C\) write \(C'=\{(k_B,\eta)\}\cup B^c\) and \(\Delta_B=\sum_{i\in B}\sigma_i\sqrt{|k_i|}-\eta\sqrt{|k_B|}\). The phases satisfy \(\Phi(C')=\Phi(C)-\Delta_B\). In the separated regime, write the current high labels as \((n,\sigma),(-n-Q,\delta)\), allowing equal temporal signs. Let \(D_B\) denote the low slots in \(B\) and put \(l=k_{D_B}\). For \(k_B\ne0\) evaluate each row once for each \(\eta=\pm1\).
\[
\begin{array}{c|c|c|c}
 B\text{\ high slots}&k_B&C'\text{\ high slots}&C'\text{\ other slots}\\\hline
 \varnothing &l&(n,\sigma),(-n-Q,\delta)&
       \text{other lows},(l,\eta)\\
 +& n+l&(n+l,\eta),(-n-Q,\delta)&\text{other lows}\\
 -&-n-Q+l&(n,\sigma),(-n-Q+l,\eta)&\text{other lows}\\
 +,-&-Q+l&\text{neither}&\text{other lows},(-Q+l,\eta)
\end{array}
\]
Here \(+,-\) denote momentum directions. Pair the middle rows for the same \(D_B\). Branch preservation uses \(\eta=\sigma,\delta\) respectively, and a branch change reverses the corresponding sign. We specify the negative endpoint convention after \eqref{source:matrix}. In both rows the previous shift is \(Q-l\), and the previous first carriers are \(n+l,n\), respectively. The first row uses the previous shift \(Q\). In the last row reorder \(C'\). Without separation always reorder \(C'\), breaking ties by label index. A nonzero shift cutoff requires strict separation of the high pair from all other slots, so ties cannot affect its value.

Set \(\chi_r=0\) wherever the shift cutoff is unspecified. For \(r\ge3\) the exact multiplier of the previous source is
\[
 \mathfrak e_r(C')=
 \begin{cases}
  0,&\Phi(C')=0,\\
  (1-\chi_r(C'))/(i\Phi(C')),&\Phi(C')\ne0 .
 \end{cases}
\]
At degree two use one \(P_L\) for opposite temporal signs and zero otherwise. Read a path backwards from the final list, replacing the chosen subset by its signed output at each step. Reading the replacements in reverse gives exactly the successive terms of \eqref{source:subset}. Even disjoint insertions retain their order since the intermediate phases may differ. Multiply the field kernels, the intervening \(\mathfrak e_r\) and the terminal weight. Keep \(1-\chi_5\) at an intermediate quintic division. At the outermost level take the exact projection or multiply by the current \(\chi_c\) off resonance. Constants inside coefficients, including the mean of \(a\), survive with the prescribed zero-mode conventions.
\paragraph{The two endpoints in the separated region.}
Let \(X\) be the largest magnitude. Fix the low slots and take \(n\) larger than a sufficiently large multiple of \(m^{p_c}\). Ordering positive spatial frequencies as \((g_n,\bar g_{-n})\), the kernel with a single high input on branch \(\gamma\) and output on branch \(\eta\) is
\begin{equation}\label{source:matrix}
\begin{aligned}
 &-i(nb+\gamma\sqrt n\,\lambda)\mathbf1_{\eta=\gamma}
        +\mathsf R_{\eta\gamma}+h\mathsf T_{\eta\gamma}+O(m^2 h^2),\\
 &\mathsf R_{\eta\gamma}=\tfrac12(-b_x+\eta\gamma\bar q_0),\ q_0=D_t\log A_b-\tfrac12 b_x-B_{\rm div},\ B_{\rm div}=V_x/\bar Z+\bar V_x/Z,\\
 &\mathsf T_{\eta\gamma}=\tfrac12(\gamma\bar c_0+\eta\bar d_0),\ c_0=-\lambda_x-\tfrac12\lambda(\log A_b)_x,\ d_0=-\tfrac12\lambda_x+\tfrac12\lambda(\log A_b)_x .
\end{aligned}
\end{equation}
Indeed, at positive momentum the input and output vectors in the
conjugate of \eqref{balanced:expansion} are
\(e_\gamma=(1,\gamma)^{\rm t}/\sqrt2\) and \(e_\eta^{\rm t}\).
The exchange matrix has eigenvalue \(\gamma\) on \(e_\gamma\).
The diagonal and off-diagonal matrices of orders zero and
\(-1/2\) give \(\mathsf R,\mathsf T\) by multiplication, using
\(C=\lambda A_b,\ D=\lambda/A_b\). For negative momentum conjugate
the formula at \((-\eta,-\gamma)\) and reflect coefficient frequencies.
This preserves the sign product in \(\mathsf R\) and reverses the
linear signs in \(\mathsf T\). Theorem~\ref{balanced:main} bounds the
rest by \(O(m^2/n)\) with any fixed number of logarithmic derivatives.

Suppose \(B\) contains exactly one new high slot. Write the low momentum sums inside \(B\) and outside it as \(l\) and \(q\) respectively. Let \(p_{\sigma\delta}(n)\) denote the previous kernel at momenta \(n,-n-q\) and signs \(\sigma,\delta\). The new high pair is \(n,-n-q-l\). For each fixed low subset, add the contributions of the two possible high slots. Writing \(p=p_{\sigma\delta}\), the transport and half-order terms give exactly
\begin{equation}\label{source:endpoints}
-i b_l\{n[p(n+l)-p(n)]-(q+l)p(n)\},\ -i\lambda_l\{\sigma\sqrt n\,p(n+l)+\delta\sqrt{n+q+l}\,p(n)\}.
\end{equation}
The symbols \(b_l,\lambda_l\) include the mixed coefficients of the same low subset. Reflection followed by conjugation at the negative endpoint makes the two coefficients identical. The four order-zero contributions are
\[
(\mathsf R_{\sigma\sigma})_l p_{\sigma\delta}(n+l)
   +(\overline{\mathsf R_{\delta\delta}})_l p_{\sigma\delta}(n)
 +(\mathsf R_{-\sigma,\sigma})_l p_{-\sigma,\delta}(n+l)
   +(\overline{\mathsf R_{-\delta,\delta}})_l p_{\sigma,-\delta}(n).
\]
For \(\sigma=-\delta\) the last two involve the previous kernel at equal temporal signs. The loss of one logarithmic derivative comes from
\[
 n[p(n+l)-p(n)]=l\int_0^1 \frac n{n+tl}(Dp)(n+tl)\,dt .
\]
For opposite signs the half-order sum is bounded by \(C m h\) times a common bound for the previous kernel and its first derivative. For equal signs the previous energy kernel gains \(h\) and the quadratic kernel vanishes.

\paragraph{Regions and low-frequency powers in the induction.}
The table lists the admissible powers of \(m\) beyond \(X^{2R}\). The source and energy admit \(18-c\) logarithmic derivatives on \(n>\mathfrak a_c m^{p_c}\) and \(n>\mathfrak b_c m^{p_c}\) respectively, with an extra \(h\) for equal signs in the energy.
\[
\begin{array}{c|rrrr}
 c&3&4&5&6\\\hline
 G_c&200&500&800&4000\\
 E_c&300&600&900&4000
\end{array}
\]
Set \(\mathfrak b_2=1,\ p_2=5\) and successively choose \(\mathfrak a_c>100\max_{r<c}6^{p_r}\mathfrak b_r\). After merging, the previous third largest magnitude is at most \(6m\). Unless the two high slots merge in the same subset, the previous kernel is available throughout \([n-6m,n+6m]\). Choose \(\mathfrak b_c>\mathfrak a_c\) sufficiently large and at degrees five and six impose \(\mathfrak b_c>4C_c,\ C_c>2\mathfrak a_c\) as well. Thus the source extension is available before the new cutoff becomes active. In the nonseparated region \(X\lesssim m^{p_c}\) use the field bound \(O(X)\) and the bound \((c\sqrt X)^{2^c-1}\) for the reciprocal of a nonzero root sum, obtained from the norm of an algebraic integer. First apply the global pointwise bound on the previous energy to each term. The previous largest and third largest magnitudes are bounded by \(6X\) and \(6m\) respectively, since merging low slots gives only \(O(m)\) and merging both high slots leaves only low slots. Relative to the previous energy exponent, the increases are at most \(p_c\) for the source and \(\lceil p_c(1+(2^c-1)/2)\rceil\) for the energy.

In particular the four sextic contributions in \eqref{source:subset} use one \(E_r\) each, \(2\le r\le5\), with maximum previous exponent \(900\). On \(X\lesssim m^{18}\) the source and the energy obtained by dividing its unretained part by the phase satisfy respectively
\[
 X^{-2R}|G_6^\circ|\lesssim_R m^{900}X
                          \lesssim_R m^{918},\ X^{-2R}|E_6^\circ|\lesssim_R m^{900}X(6\sqrt X)^{63}
                          \lesssim_R m^{1485}.
\]
The second bound uses \(900+18(1+63/2)=1485\). Set the energy correction to zero at exact resonances. Both entries \(4000\) in the table are deliberately nonsharp. In particular one does not add \(567\) to the relaxed source exponent in the second bound. On \(\mathfrak a_c m^{p_c}<n\le\mathfrak b_c m^{p_c}\) the separated-region argument below still gives the source derivative bounds, while the algebraic estimate suffices for the energy values. We need no sharp estimate of the residual small phase where \(0<\chi_5<1\). At the next step any difference of the previous energy lies entirely beyond the previous threshold \(\mathfrak b_r\).

In the separated region, if both high slots enter \(B\), all previous energy inputs are bounded by \(6m\) and independent of \(n\). Each internal field momentum is fixed and low or has the form \(\pm n+O(m)\). Projections and paraproduct cutoffs are fixed. With one high slot on either side of a paraproduct, coefficient momentum \(l\) and input \(k\) have opposite signs and \(|l|/|k+l/2|>1/16\), so the paraproduct vanishes. If both cancel inside the coefficient first, use the usual cutoff on the resulting low frequency. For identically zero internal momentum, strict projections, half-constant projections and zero state outputs retain their prescribed values independently of the real parameter \(n\). The fixed-degree field kernels and their derivatives are bounded by \(C n^{64}\). Indeed each nonidentity substitution in the inverse balancing map raises degree. Apart from roots and inverse roots, it uses only products and projections. The combined kernel of \(a\), namely \(\min(j,k)/\sqrt{jk}\), gives constant bounds for each fixed-degree inverse kernel and its logarithmic derivatives. The partial time derivative requires at most one more spatial derivative, one positive root and one field substitution in differentiating \(A_b\), so the stated exponent suffices. Thus \(C_R m^{2R+900}n^{64}\lesssim_R n^{2R-2}\), using \(n\gtrsim m^{p_c}\) to absorb the powers from merging both high slots. The factor \(n^{64}\) here is absorbed by the terminal weight.

Consider the insertions with at most one high slot in \(B\). With the low labels fixed, set
\[
 \mathfrak p_j(p;n)=\max_{0\le i\le j}\ \sup_{|x-n|\le6m}
          x^{-2R}|(x\partial_x)^i p(x)| .
\]
Use this notation only when the previous entry is defined on the indicated segment. In a one-high insertion the low arguments of the field have total magnitude at most \(6m\). The coefficient bounds in the proof of Lemma~\ref{gain:coarse}, in particular \eqref{limits:time}, give
\[
 |b_l|+|\lambda_l|\lesssim1,\ |\mathsf R_l|+|\mathsf T_l|\lesssim m
\]
for their mixed coefficients. The finite number of labels absorbs the conversion from symmetric kernels to mixed derivatives. When a high label enters the coefficient of a paraproduct, its cutoff vanishes. With the high label on the carrier the cutoff is one. For the remainder in \eqref{source:matrix}, Lemma~\ref{gain:gain} applies before any final projection. Expanding \(D^j\) as a linear combination of \(n^a\partial_n^a\), \(0\le a\le j\), gives \(O_j(m^2/n)\) at either endpoint, also after translating the carrier by \(O(m)\). Here the separation constants can be increased to ensure \(n-6m>512\cdot6m\).

Take \(j=18-c\). Suppose \(\mathfrak p_{j+1}(p;n)\lesssim m^b h^a\), with \(a=0\) for opposite temporal signs and \(a=1\) for equal signs. This is available since \(r<c\), and the equal-sign quadratic entry is zero. After removal of \(n^{2R}\), the transport and root terms in \eqref{source:endpoints} are bounded through \(j\) logarithmic derivatives by
\[
 C_R m^{b+1}h^a,\ C_R\begin{cases}
 m^{b+1}h^{a+1},&\sigma=-\delta,\\
 m^bh^{a-1},&\sigma=\delta .
 \end{cases}
\]
Indeed the integral difference costs one derivative. For opposite signs write the root expression as a multiple of \(\sqrt n[p(n+l)-p(n)]\) plus a root difference times \(p(n)\). Rationalizing the latter gives \(O_j(mh)\) even if \(q+l=0\). For equal signs use the sum of the two bounds. All translated derivatives use \(D_n=(n/x)D_x\) at \(x=n+\text{constant}\), with bounded derivatives of the prefactor. The remaining matrix entries, including branch changes, cost at most \(C_R m^{b+2}\) after using the bound of the corresponding previous entry. The same bound covers a purely low insertion by the coarse field estimate. Consequently in the separated region the source powers \(2,302,602,902\) suffice at degrees \(3,4,5,6\), respectively, before phase division. These bounds cover the full field in each row of \eqref{source:subset}, including all four contributions to \(G_6\).

For equal temporal signs, the inverse phase is \(O(h)\). For opposite signs the phase is \(\mu+O(mh)\). For \(\mu\ne0\) apply the signed-root polynomial bound of Section~\ref{normal:identity} to the \(d\) low slots alone. This gives
\[
 |\mu|^{-1}\le(d\sqrt m)^{2^{d-1}-1}.
\]
This costs \(m^{3/2}\) for three low slots and \(m^{7/2}\) for four. Increasing the separation constants successively thus makes the high root difference at most \(|\mu|/2\). The estimates persist under logarithmic differentiation. For opposite signs and \(\mu=0\) the quintic and sextic terms are retained in full throughout the energy extension region. Thus at degree six there, division for equal signs yields the required \(h\). Opposite signs with \(\mu\ne0\) cost at most \(m^{902+7/2}\le m^{906}\), and for \(\mu=0\) no energy division occurs. At degree four only \(Q\ne0\) remains.

\paragraph{Small quartic phases.}
Let \(\mathfrak J\) reverse the two high temporal signs. For opposite signs, the transport and order-zero diagonal terms of \eqref{source:endpoints} are unchanged. After division by \(n^{2R}\) the odd part of \(G_3\) thus costs at most \(C m^2h\). The phases are \(\mu\pm u\), with \(|\mu|\ge1\) and \(u=O(mh)\) through fifteen logarithmic derivatives. The difference of their inverses is \(-2u/(\mu^2-u^2)\), so the odd part of \(E_3\) costs \(O(m^3h)\). For equal signs \(E_3\) gains \(h\) directly. In \(G_4-\mathfrak JG_4\), a low merger, transport or unchanged diagonal branch uses the preceding odd part, a branch change uses the equal-sign estimate, and the root difference and lower-order terms supply their own \(h\). The direct insertion into \(E_2\) has the cubic cancellation, and a joint merger of both high slots gains two orders. The bounds above give \(C_R m^{310}n^{2R}h\) through fourteen logarithmic derivatives. On the integer lattice \(g_j\mapsto\bar g_{-j}\) preserves momentum and reverses temporal signs. By \eqref{source:water} it reverses the field, so \(G_4\) is odd. When the two low roots cancel but their momenta do not, the low momenta coincide and the temporal signs are opposite. Sign reversal just interchanges them. Thus \((G_4-\mathfrak JG_4)/2\) extends the numerator to real frequencies on this branch. Division by \(i\sigma(\sqrt n-\sqrt{n+Q})\) costs at most \(C\sqrt n/|Q|\), completing the induction. The two numerators are identified only at integer points.

\paragraph{Differentiation at fixed cutoff and uniform estimates.}
Fix \(A\) and expand down to the single terminal factor \(P_L\), bounded by \((2A)^{2R}\). Internal frequencies are subset sums of the external inputs. At most four field factors and four phase divisions occur, giving the kernel bound \(C_{R,A}X^{384}\). Thus the polynomials are continuous on \(H^{R-1}\) and differentiable along the actual solution. For uniform bounds use the table above. Momentum forces the second largest magnitude to be at least \(X/(c-1)\). Once the other slots are fixed, either of the top two determines the other, so a kernel \(X^{2R}m^b\) requires only two \(H^R\) norms and \(\ell_b^1\) for the remaining slots. Here \(\|f\|_{\ell_b^1}=\sum [j]^b|f_j|\lesssim\|f\|_{b+1}\) and \([j]=\max(1,|j|)\).

After recursive cancellation the remaining field tail is \(\sum_{c=2}^6\mathrm d E_c[\mathcal V_{\ge j}],\ j=8-c\). Insert \(\mathcal R_{\ge j}\) directly since in \(H^R\) it is \(O(\varepsilon^j)\). Treat \(b_{\ge j-1},(\lambda-1)_{\ge j-1}\) as independent coefficient slots \(l\) with \(H^R\) norms \(O(\varepsilon^{j-1})\). On the final \(c+1\) slots define \(m=\max(1,\text{third largest magnitude})\). If \(X\lesssim m^{18}\), differentiation of the carrier costs at most \(m^{18}\). Otherwise \(|l|\le2|k|/31\). Were \(l\) among the two largest, the remaining low slots could not cancel it together with the carrier \(k\), so \(l\) is low. A low carrier costs at most \(m\) upon differentiation. For a high carrier use \eqref{source:endpoints} on the same final partition. If \(c=2,\ l=0\), both contributions are purely imaginary diagonal terms and cancel directly. Enlarging the separation constants to cover all previous intervals gives the total kernel bound \(C_R X^{2R}m^{4018}\). Approximate coefficients and states separately by trigonometric polynomials. Absolute domination after pairing gives \(O(\varepsilon^{c+j-1})=O(\varepsilon^7)\), while the original derivatives at individual endpoints require only continuity for fixed \(A\). Thus
\begin{equation}\label{source:before}
 \varepsilon^{-2}\frac d{dt}\sum_{c=2}^6 E_c(g)
   =\varepsilon^3F_5(u)+\varepsilon^4 F_6(u)+O(\varepsilon^5).
\end{equation}
In a shifted source with \(n\ge3A\), if the two high slots reach separate terminal slots, the terminal magnitude is at least \(n-4m>2A\) and the weight vanishes. Otherwise the terminal weight is at most \(C_R m^{2R}\) and even after multiplication by \(X^{384}\) is bounded by \(C_R X^{2R-2}\). Thus inserting \(\zeta(n/A)\) costs only \(O(\varepsilon^3 A^{-2})\). For fixed \(a_0\) this is \(O(a_0^{-2}\varepsilon^{11})\). We may later take \(\varepsilon^6\le a_0^2\) so that the cost is bounded by a constant times \(\varepsilon^5\).

\subsection{Exact projection and substitution in the original low slots}\label{source:return}

\paragraph{Comparison at lower regularity.}
Denote the reconstructed physical complex variable by \(w=\Upsilon(g)\). For a real graph component \(f_{\rm ph}\) satisfying \(f_{\rm ph}(x+\xi(x))=f(x)\),
\[
 ij(f_{\rm ph})_j=(2\pi)^{-1/2}\int f'(x)e^{-ij(x+\xi(x))}\,dx .
\]
Expand the final exponential to first order and divide by \(ij\). On nonzero modes, the remainder is
\[
 \int_0^1(1-t)\partial_x\!
 \left[\left(\frac{f'\xi^2}{1+t\xi'}\right)
                    \circ(\mathrm{Id}+t\xi)^{-1}\right]dt .
\]
Graph reconstruction and the change of variables at integer regularity bound \(f',\xi\) in \(H^R\) by \(O(\varepsilon)\). Thus the remainder in \(H^{R-2}\) is \(O(\varepsilon^3)\). Allowing one derivative for the physical multiplier, \(128\) for the weak transformation and two for \(\mathcal L\) yields \(\mathcal L z=u+\varepsilon B_2'(u)+O_{H^{R-133}}(\varepsilon^2)\). The quadratic homological identity also bounds the quadratic kernel directly. For output sign \(\eta\) and inputs \(k_i,\sigma_i\) set \(\Delta=\sum_{i=1}^2\sigma_i\sqrt{|k_i|}-\eta\sqrt{|k_1+k_2|}\). For nonzero output,
\[
 (B_2')_{\rm ker}=(\mathcal V_2)_{\rm ker}/(i\Delta),
\ |\Delta|\ge2-\sqrt2 .
\]
This is the quadratic part of the conjugacy identity for \(\mathcal L\mathcal Z\). The lower bound follows by the triangle inequality, since the sum of the two square roots minus the square root of the sum of their radicands is minimized when both radicands equal one. Hence \(B_2'\) loses only one derivative. Assign the kernel power and output weight to the largest input and sum the other absolutely. Substitution slot by slot gives
\begin{equation}\label{source:replace}
 u=\mathcal L z+\varepsilon P_2^{\rm inv}(z)+O_{H^s}(\varepsilon^2),
\ P_2^{\rm inv}(z)=-B_2'(\mathcal L z).
\end{equation}
By \eqref{transition:Pi} the kernel of \(P_2^{\rm inv}\) grows
by at most four powers of the largest frequency, even in absolute
value. We use \eqref{source:replace} to evaluate the sources without
differentiating its remainder.

\paragraph{Two orders of exact projection.}
Let \(B_j=[(E_2+\cdots+E_5)\circ\Gamma]_j\), where \([\,\cdot\,]_j\) extracts a homogeneous part and \(I_j(v)=|v_j|^2\). Set \(\omega_j=4|j|^{5/2}P_L(|j|)\). On fixed labels, differentiating along the field before composing with \(\Gamma\) gives the respective quintic and sextic terms
\[
 F_5(\mathcal L v),\ G_6(\mathcal L v)+\mathrm dF_5(\mathcal L v)[P_2^{\rm inv}(v)] .
\]
Composing first gives \(B_2=\omega\cdot I,\ B_3=0,\ \{H_2,B_4\}=0\) by three-wave nonresonance and conservation of \(B_2\) under the quartic flow. Differentiation then gives the quintic and sextic terms
\[
 \{H_2,B_5\}+\omega\cdot\mathfrak G_5,\ \{H_2,B_6\}+\{Z_4,B_4\}+\omega\cdot\mathfrak G_6 .
\]
A state remainder of degree six is multiplied by at least one further factor in the scalar derivative and hence does not affect this comparison. Substituting a quadratic term in any original quintic slot adds \(\Delta\) to the old temporal phase. Thus every oriented contribution satisfies
\begin{equation}\label{source:gap}
 |\Phi_{\rm new}|\ge 2-\sqrt2-1/2=3/2-\sqrt2>0 .
\end{equation}
Consequently exact projection annihilates all sextic coefficients from one quadratic substitution. It also annihilates \(\{H_2,B_6\}\) since every coefficient contains its own linear phase. In the first case the phase stays away from zero and in the second it vanishes, so the projection must be specified first. Comparing exact parts successively at degrees five and six gives
\begin{equation}\label{source:exact}
 F_5^0(\mathcal L v)=\omega\cdot\mathfrak G_5,\ F_6^0(\mathcal L v)=\omega\cdot\mathfrak G_6+\{Z_4,B_4^{\rm nt}\}.
\end{equation}
Here \(B_4^{\rm nt}\) is the part of \(B_4\) left after removing pure action terms. It remains linearly resonant, even after adjoining an action pair.

\paragraph{Recovering oriented kernels from normal coordinates.}
Applied label by label, this comparison yields the shifted coefficients without using the field kernel recursion \eqref{source:subset}. Set
\[
 A_c=[\,E_2\circ\mathcal L\mathcal Z\,]_c,\ B_c^-=[(E_2+\cdots+E_{c-1})\circ\Gamma]_c .
\]
Here \(\mathcal Z\) is graph reconstruction followed by the physical Hamiltonian transformation of Section~\ref{normal:identity}. Solve for its inverse degree by degree, starting with linear inverse \(\mathcal L\). Quartic conservation gives \(E_3=A_3,\ E_4=A_4-\Pi_{\Phi=0}A_4\). Comparing the two orders as above but stopping at \(E_4\) in the quintic calculation yields
\[
 G_5(\mathcal L v)=\{H_2,B_5^-\}+\omega\cdot\mathfrak G_5 .
\]
Off resonance this gives
\(E_5^\circ(C)=-(1-\chi_5(C))(B_5^-)^\circ(C)/
\prod_{\ell\in C}\mathcal L_{k_\ell}\).
At degree six use \(B_6^-=B_6\). The bracket with \(Z_4\) is
resonant, and \eqref{source:gap} excludes
\(\mathrm d F_5[P_2^{\rm inv}]\) on the sextic shift support.
Thus on either shift branch
\[
 G_c^\circ(C)\prod_{\ell\in C}\mathcal L_{k_\ell}
 =-i\Phi(C)(B_c^-)^\circ(C),\ c=5,6 .
\]
The next lemma makes the correspondence for the individual substitutions
precise. Real frequency derivatives will be estimated in the balanced
variables.

\begin{lemma}\label{substitution:blocks}
Set \(w'=\mathcal L v\), \(\widehat\Gamma(w')=\Gamma(\mathcal L^{-1}w')\) and \(N(w')=\mathcal L(X_{H_2}+\sum_{d=4}^6 X_{Z_d})(\mathcal L^{-1}w')\). Here \(\widehat\Gamma_1=\mathrm{Id}\). For a nonempty labelled list \(D'\) and an unordered partition \(\pi\), assign to each block \(B\) the label \(\xi_B=(k_B,\eta_B)\) and write \(D'_\pi=(\xi_B)_{B\in\pi}\), \(h_\pi=\prod_{B\in\pi} \widehat\Gamma^\circ_{\xi_B}(B)\). Below \(\sum'\) omits partitions containing a zero-momentum block and sums over all \((\eta_B)\). Starting from physical coordinates define recursively
\[
\begin{aligned}
 &V^\circ_{\xi}(D')=(\mathrm d\widehat\Gamma[N])^\circ_{\xi}(D')
   -\sideset{}{'}\sum_{|\pi|<|D'|} V^\circ_{\xi}(D'_\pi)h_\pi,\ 1\le |D'|\le5,\ k_\xi=k_{D'}\ne0,\\
 &b_j(C)=\sideset{}{'}\sum_{2\le|\pi|<j}
              e_{|\pi|}(C_\pi)h_\pi,\ 3\le j=|C|\le6,\ k_C=0 .
\end{aligned}
\]
Set \(e_2=E_2^\circ,\ \chi_3=\chi_4=0\). For \(3\le j\le5\) set \(e_j=-(1-\chi_j)b_j\) off resonance and zero at exact resonances. Then \(e_j=E_j^\circ\) and \(V^\circ=\mathcal V^\circ\). In particular the contribution to \eqref{source:subset} of a single \(B,\eta\) is precisely \(e_r(C')V^\circ_{(k_B,\eta)}(B)\). On the quintic and sextic shift branches we also have \(G_c^\circ(C)=-i\Phi(C)b_c(C)\).
\end{lemma}
\begin{proof}
On distinctly labelled inputs use commuting variables \(t_i\)
with \(t_i^2=0\). Write \(G=[\mathcal L T\Upsilon]_{\le5}\).
Composition on the right by \(\widehat\Gamma\) acts on scalar or
vector coefficients by
\[
 (\mathsf C p)(D')=\sideset{}{'}\sum_\pi p(D'_\pi)h_\pi .
\]
Here \(p\) denotes the mixed derivatives of the map. Each factor
receives a nonempty block, and their permutations cancel the Taylor
factorial. The singleton partition is the identity, so
\(\mathsf C-\mathrm{Id}\) strictly increases degree. In particular
\(G\circ\widehat\Gamma=\mathrm{Id}\) determines the inner coefficients
successively, the one-block term being \(\widehat\Gamma^\circ(D')\).

By Lemma~\ref{analytic:jets}, \(\mathcal V\circ\widehat\Gamma
=\mathrm d\widehat\Gamma[N]\) through degree five. The coefficient
on the right is
\[
 \sum_{\substack{\emptyset\ne A\subseteq D'\\ k_A\ne0}}
 \ \sum_{\theta=\pm1}
 \widehat\Gamma^\circ_\xi((k_A,\theta),D'\setminus A)
 N^\circ_{(k_A,\theta)}(A).
\]
Moving all but the singleton partition to the right gives the
first recurrence, including the one-block term at degrees above one.
This determines the actual field. For the energy the same triangular
operator gives \(b_j=(B_j^-)^\circ/\prod_{\ell\in C}\mathcal L_{k_\ell}\).
At degrees three and four the full compositions have no nonresonant
part. At degree five use the preceding division formula. The zero
choice at exact resonance is common to both recursions.

For a fixed \(B,\eta\) in \eqref{source:subset}, first contract \(B\),
then partition the old list, distinguishing the block containing
\((k_B,\eta)\). Equivalently partition the original list, mark a block
containing \(B\) and contract \(B\) inside it. Expansion of the marked
block reverses the construction, even for coincident frequencies.
This gives the stated product for every subset. The identity with
\(-i\Phi b_c\) uses their sum. The finite identities hold as polynomial identities in the cutoff
values. Use one variable per transition argument, shared by the
balancing map and its inverse. Phase divisors are fixed.
An oriented cutoff is still evaluated at its own first carrier.
\end{proof}
\begin{lemma}\label{substitution:real}
Split one slot in a retained quintic source into two or, conversely, merge two slots on a nonzero sextic shift branch. For nonzero internal momentum the respective bounds are
\[
\begin{array}{c|c|c}
 \text{given}&\text{phase relation}&\text{lower bound at other end}\\\hline
 F_5\longrightarrow\text{six slots}&\Phi_6=\Phi_5+\Delta&
 |\Phi_6|\ge3/2-\sqrt2\\
 F_6^{\rm sh}\longrightarrow\text{five slots}&\Phi_5=\Phi_6-\Delta&
 |\Phi_5|\ge 2-\sqrt2-(3/2-\sqrt2)/2>1/2 .
\end{array}
\]
Both rows hold for all temporal signs. For each orientation of \eqref{source:output} write \(w_c(n,m)=\zeta(n/A)\chi_c(n,m)\). At fixed \(B,n,\tau\) the real part admits the equivalent cutoff
\[
 \frac{w_c(n,m_B)+w_c(n+Q_B,m_B)}2
\]
where both reverse contributions still occur in the sum.
\end{lemma}
\begin{proof}
Both rows use \(|\Delta|\ge2-\sqrt2\) and require only nonzero momenta for the split slot and its two replacements, regardless of whether either new magnitude exceeds the old carriers. Write \(\bar C\) for the list obtained by reversing every momentum and temporal sign and putting the positive high slot first. At degree five the actual field, quadratic energy and cubic and quartic homological identities respect this conjugation. Since \(\Phi(\bar C)=-\Phi(C)\), division also respects it, giving \(G_5^\circ(\bar C)=\overline{G_5^\circ(C)}\). At degree six, if \(\chi_6\) is nonzero in either direction, the phase magnitudes agree. The second lower bound then excludes the previous \(F_5\) in both directions. This proves \(G_6^\circ(\bar C)=\overline{G_6^\circ(C)}\) at the required slots only. We make no such assertion for general unretained sextic slots.

Write \(\bar B\) for the reversed low group. The map \((B,n,\tau)\mapsto(\bar B,n+Q_B,\tau)\) is an involution preserving multiplicity factorial products and low linear multipliers, and conjugating the product of the low factors and both carriers. Denote the entire summand of \eqref{source:output} except the cutoff by \(z_C\). Then
\[
 \Re\{w_c(n,m_B)z_C+w_c(n+Q_B,m_B)\overline{z_C}\}
   =\{w_c(n,m_B)+w_c(n+Q_B,m_B)\}\Re z_C .
\]
This is trivial when neither cutoff contributes. Thus the average is valid in the real sum retaining both directions. Below we keep the original oriented weights, so there is no transfer of the reverse upper cutoff to the current carrier or omission of the cutoff difference.
\end{proof}
\paragraph{Absolute majorants with strong weights.}
Set \(s_{\rm ex}=s-1000=98486,\ h_0=s_{\rm ex}-1=98485\). In an exact resonance of four to six slots, if \(X>100m^2\), the high pair must be a conjugate pair of the same physical mode. The proof of Lemma~\ref{actions:three} also applies at degree four, with just two remaining roots. This excludes such quintic terms and non-action quartic terms. At degree six the pair has zero net angle, so the flux weight uses only low slots and the kernel is bounded by
\[
 C X^{128}m^{2R+5/2}\le C_R X^{2h_0}.
\]
In the other case \(X\le100m^2\) use the common bound
\begin{equation}\label{source:weight}
 X^{2R+5003}\lesssim_R X^{2h_0}m^{16066},
\ 16066=2(2R+5003-2h_0)<h_0 .
\end{equation}
This includes the kernel of \(B_4^{\rm nt}\). Indeed the cubic graph reconstruction kernel uses at most two output frequencies in the exponential formula above and the physical multiplier adds at most one derivative. After composition with the weak transformation, every quadratic and cubic kernel admits \(X^{140}\). Through degree three the inverse uses at most two such kernels and five factors \(\mathcal L\). Substituting in \(E_2,E_3,E_4\) adds at most \(600\) to the low exponent in the energy table, within \eqref{source:weight}. For a quartic net angle \(\nu\) we have \(\sum i\nu_i=0\), so
\[
 \pi(\nu\cdot\mathsf B)_l
  =\sum_i\nu_i i l(\min(|i|,|l|)-|l|)
                 -\tfrac12\nu_l |l|^3=O(|l|^3).
\]
In \(\{Z_4,B_4^{\rm nt}\}\) the extra pair may have arbitrary index \(l\). Use \(\sum |l|^3|f_l g_l|\) for this pair and \(\ell^1_{h_0}\) for the original four slots. These estimates allow independent \(H^{s_{\rm ex}}\) inputs in every slot. First combine the fluxes in \eqref{source:exact}. Taking absolute values with strong weights at both ends of a neutral pair would lose the improvement in the separated region.

Regard \(F_c^0\) as \(F_c^0\circ\mathcal L\) evaluated at \(\mathcal L^{-1}u\). By \eqref{source:replace}, retain one quadratic substitution as well at degree five and only the leading term at degree six. The former adds \(\mathcal C^{\rm ex}_6=\mathrm dF_5^0(\mathcal L z)[P_2^{\rm inv}(z)]\). Dividing each contribution by \(i\Phi_{\rm new}\) yields \(J_6\). By \eqref{source:gap} and the positive majorants above, \(J_6\) admits an independent \(H^s\) direction in any slot and \(\mathrm dJ_6[X_{H_2}]=-\mathcal C^{\rm ex}_6\). Indeed, denote by \(|P^{\rm inv}_2|\) the positive convolution obtained by taking the absolute values of the quadratic kernel and both inputs termwise. By \(s-s_{\rm ex}>4\) and the fourth-order kernel bound,
\[
 \|\mathcal L^{-1}|P^{\rm inv}_2|(|x|,|y|)\|_{s_{\rm ex}}
        \le C\|x\|_s\|y\|_s .
\]
Insert this nonnegative sequence into the combined quintic flux. The new inverse phase is bounded by \((3/2-\sqrt2)^{-1}\) even when both new magnitudes exceed all the original ones and the momenta nearly cancel. Thus add to the energy in \eqref{source:before} the correction
\begin{equation}\label{source:add}
 \omega\cdot C_*-\varepsilon^2 B_4^{\rm nt}(z)+\varepsilon^4J_6(z).
\end{equation}
The identification of the first term can be made before estimating the two remaining corrections. For \(d=5,6\), the action flux denoted by \(G_d\) in Proposition~\ref{actions:main} is \(\mathfrak G_d=\mathrm d I[X_{Z_d}]\) here. We reserve \(G_c\) in this section for the scalar source in \eqref{source:rec}. Combining \eqref{source:exact} with \eqref{actions:cstar} gives
\[
 \left|\varepsilon^3 F_5^0(\mathcal Lz)+\varepsilon^4 F_6^0(\mathcal Lz)
       +\omega\cdot\dot C_*-\varepsilon^4\{Z_4,B_4^{\rm nt}\}(z)\right|
 \le 4\left|\dot C_*+\varepsilon^3 \mathfrak G_5(z)+\varepsilon^4 \mathfrak G_6(z)\right|_b .
\]
Indeed \(|\omega_j|\le4|j|^{2R+5/2}\) and \(b=2R+45\). The norm on the right is taken along the lower truncation \(z\). The extra degree in \(z'\) was used in the proof of the action increment. No comparison of \(|z'|^2\) and \(|z|^2\) in the strong weight \(b\) is needed here. The quadratic insertion in the quintic source is outside this exact projection.

The second term of \eqref{source:add} vanishes along the linear field, cancels \(\varepsilon^4\{Z_4,B_4^{\rm nt}\}\) along the quartic flow and contributes \(O(\varepsilon^5)\) from the remaining fields. The last term cancels \(\varepsilon^4\mathcal C^{\rm ex}_6\) along the linear field and otherwise gives \(O(\varepsilon^6)\). These differentiations require only \(\dot z\in H^s\).

\paragraph{Keeping the two original carriers fixed.}\label{carriers:old}
Treat the carriers and low slots of \(F_c^{\rm sh}\) as independent inputs. For a fixed original orientation a typical term has the form
\[
 \chi_c\Gamma^{(c)}_{B,\tau}(n)\,
 U^{(1)}_{\tau,n}\overline{U^{(2)}_{\tau,n+Q_B}}
 \prod_{i=1}^{c-2}(w_i)^{\sigma_i}_{\sigma_i k_i},
\ B=((k_i,\sigma_i))_i ,
\]
where \(k_i\) is the incoming momentum of slot \(i\) and \(U^{(a)}_{\tau,n}=(u^{(a)})_{\tau n}^{\tau}\). Fix the original low group and extend by zero at inadmissible carriers. Then
\[
 \sum_{n,n+Q_B>0}n^R|U^{(1)}_{\tau,n}|
        (n+Q_B)^R|U^{(2)}_{\tau,n+Q_B}|
 \le\|u^{(1)}\|_R\|u^{(2)}\|_R .
\]
Since \(n+Q_B\asymp n\), the kernel table bounds the absolute sum of all terms by
\[
 C_R\|u^{(1)}\|_R\|u^{(2)}\|_R
             \prod_i\|w_i\|_{\ell^1_{4000}}.
\]
Restricting to \(m>L\) and replacing \(4000\) by \(8096\) gains the additional factor \(L^{-4096}\) on the right. The majorant allows arbitrary termwise factors of modulus at most one. More generally insert in one slot a momentum-preserving multilinear state kernel \(M_i\) of exponent \(u_i\ge0\) with momenta \(a_t\) and inputs \(x_t\). Taking absolute values of the kernel and inputs and summing at the original output index \(k_i=\sum_t a_t\) gives a positive majorant \(M_i^+\) satisfying
\[
 \|M_i^+(x_1,\ldots,x_v)\|_{\ell^1_b}
 \le C\sum_{t=1}^v\|x_t\|_{\ell^1_{b+u_i}}
                   \prod_{t'\ne t}\|x_{t'}\|_{\ell^1_0},
\ b=4000,\ 8096 .
\]
Group by the largest \(|a_t|\) and use \(|k_i|\le v\max_t|a_t|\). Combining this majorant with the original carrier bound proves the multilinear estimate after composition. In particular a quadratic kernel costs only four additional derivatives uniformly in \(\max|a_t|/n\). Even multiplying each new group first by the inverse phase allowed by \eqref{source:gap} costs only another factor \((3/2-\sqrt2)^{-1}\) on the right. Thus discarding \(m>L\) in the original low slots costs \(O(\varepsilon^3 L^{-4096})=O(\varepsilon^5)\). Next apply \eqref{source:replace} there, keeping linear substitutions and exactly one quadratic substitution at degree five and only linear ones at degree six. Denote the sum of quadratic substitutions in the quintic source by \(C_6^{\rm sh}\), omitting the outer factor \(\varepsilon^4\). For a signed slot \(\xi\) of multiplicity \(t_\xi\) in \(T\), and child counts \(d\) of size two with its momentum, the coefficient is \(t_\xi F_{T,\tau}(n)[z^d](P_2^{\rm inv})^\xi/\mathcal L_{k_\xi}\). Remove only the replaced linear factor and keep both old cutoffs. Divide by \(i\Phi_{\rm new}\) to obtain \(J_6^{\rm sh}\). Fix the original low group, replaced slot and new inputs. The new maximum \(m'\) of the four low magnitudes can far exceed both original carriers, but the old \(m\le2m'\) and the original total momentum \(Q\) is unchanged. Only the high root difference in the phase depends on \(n\). By \eqref{source:gap} and nesting of the cutoff regions, the coefficient \(a_*(n)\) with input values removed extends by zero off its support and satisfies
\[
 |D^j a_*(n)|\lesssim_R (1+m')^{5000} n^{2R},\ 0\le j\le2 .
\]
This allows for exponent \(800\) of the quintic source, four powers for the quadratic inverse, two linear multipliers and slot moments. Compute each temporal phase and denominator in the original orientation without reselecting carriers according to \(m'\).

For low derivatives use \(\dot z-X_{H_2}(z)=O_{H^s}(\varepsilon^2)\). In differentiating carriers insert \(\mathcal R(g)/\varepsilon=O_{H^R}(\varepsilon)\) directly. For transport and real square-root terms fix the coefficient frequency \(l\), with final carriers \(n,k=n+Q+l\). The kernel values at the positive and negative endpoints are \(a_*(n+l)\) and \(a_*(n)\) respectively. If \(|l|\le n/256\) and either endpoint contributes, the other carrier stays positive and both paraproduct cutoffs equal one. Apply the first difference and root difference in \eqref{source:endpoints} even if an endpoint crosses the boundary of the support of \(a_*\). If \(|l|>n/256\), each contributing endpoint gives \(k\asymp n\) since its paraproduct input and output are comparable and the old \(|Q|\) is at most \(1/32\) times the previous first carrier. Use \(n<256|l|\) directly. Both regions admit the kernel bound
\[
 C_R (1+m')^{5001}(1+|l|)n^R k^R .
\]
Fix the four low slots and \(l\), sum first in squares over the carriers, then use the first absolute coefficient moment \(O(\varepsilon)\) and \(\ell^1_{5001}\) for the four weak slots. The sum of the two new momenta determines the old slot, with only two old temporal signs, hence no extra frequency sum. For fixed \(A\) only finitely many undifferentiated carrier frequencies occur, and absolute low estimates allow the chain rule in \(C^1 H^s\). Thus adding \(\varepsilon^4J_6^{\rm sh}\) cancels \(\varepsilon^4 C_6^{\rm sh}\) and nonlinear differentiation gives \(O(\varepsilon^5)\). Taking real parts of all energies yields \eqref{source:output}. The total change in the energy is \(O(\varepsilon)\). The source kernel table multiplied by \(8m_T^{15/4}\) or \(16m_{V_0}^{5}\) gives the two logarithmic derivative bounds. This proves Proposition~\ref{source:out}.

\subsection{A common principal symbol and opposite half-order terms}\label{source:principal}

On the low background define
\[
\begin{aligned}
 &y_0=x+\partial_x^{-1}(W+\bar W+|W|^2+a),\ K=(y_0)_x,\ J=\lambda/(1+a),\\
 &p^0=J^{-1}K^{-5/2}P_L(n/K),\ \rho=\lambda^{-1}\Im(V_x/\bar Z).
\end{aligned}
\]
Normalize primitives to have zero mean. Time differentiation of background coefficients in \(D_t\) always uses the actual partial time derivative. Let \(D_0\) denote differentiation along the linear background field, multiplying each low monomial by \(-i\mu\). Write \(f_2\) for the quadratic solution
\begin{equation}\label{source:f2}
 D_0 f_2=\partial_x[a]_2,\ [f_2]_{\mu=0}=0 .
\end{equation}
Indeed the two linear inputs of \(a\) lie on opposite spatial half-axes. If \(\mu=0\) their momenta sum to zero and the right-hand side vanishes. Elsewhere \(|\mu|^{-1}\le2\sqrt m\). Set
\[
 \mathscr S=(D_t+\tfrac12 b_x)f_2-K^{-1/2}\partial_x(\lambda\sqrt K).
\]
At \(g=\mathcal L z\), let \([H]_T\) denote the ordinary coefficient of \(Z_T e^{iQ_Tx}\) in \(H\). Equivalently, take the mixed differential at zero on the labeled slots and divide once by \(\prod_a m_a!\), where \(m_a\) is the multiplicity of each distinct signed low slot \(a\) in \(T\). Put
\[
 v_T=[D_t y_0]_T,\ C_T(n)=[\mathscr S]_T\mathcal D P_L(n)-\tfrac{iQ_T}{2}[p^0]_T(n).
\]

\par\ifdim\dimexpr\pagegoal-\pagetotal\relax<6\baselineskip\newpage\fi
\begin{proposition}\label{source:shape}
For \(0\le j\le12,\ n\ge1\) the same extension as in Proposition~\ref{source:out} can be chosen so that
\[
\begin{aligned}
 &|D^j C_T(n)|\lesssim m_T^{150} n^{2R}\mathbf1_{n\le2A},\\
 &\left|D^j\big(F_{T,\tau}+iQ_Tv_T\mathcal D P_L-\tau h C_T\big)\right|\lesssim m_T^{2000} n^{2R-1}\mathbf1_{n\le4A}.
\end{aligned}
\]
In particular, dropping \(\tau h C_T\) leaves a remainder \(O(m_T^{2000} n^{2R-1/2}\mathbf1_{n\le4A})\).
\end{proposition}

For each label group we first compute a matrix through order \(h\). Lemma~\ref{shift:compare} then compares it with the kernel determined by \eqref{source:rec}. All matrices below use oriented coefficients of the two high slots before any distribution of real parts between orientations.
\paragraph{Matrix formula with lower-order offsets.}
Fix the three low labels and take \(n>Cm^5\) with \(C\) large enough for the lower cutoff to equal one and all intermediate differences to lie in the previous extension regions. For a matrix kernel \(P_{\alpha\delta}(n,x)\) consider its term multiplying \(U_{\alpha,n}\overline{U_{\delta,n+q}}\), with background frequency \(q\). Thus the high temporal signs are \(\alpha,-\delta\). Write
\[
 r=\mathsf R_{\tau,-\tau}=\tfrac12(-b_x-\bar q_0),\ r_d=\mathsf R_{\tau\tau}=\tfrac12(-b_x+\bar q_0),\ \mathcal H=D_t+b_x+2\Re r_d-b_xD .
\]
Both are independent of \(\tau\). Read the identities below degree by degree through cubic order in the background. Use the test matrix
\[
p^1=\rho p^0+f_2\mathcal D p^0,\ P_{\tau\tau}=p^0+\tau h p^1,\ P_{\tau,-\tau}=h\,\frac{(r+\bar r)p^0}{2i\tau\lambda}.
\]
Write \(\mathcal X(P)\) for differentiation of the background and
both carriers, including the linear field. Besides
\(D_g P[\mathcal V(g)]\) there are precisely two placements for each
fixed subset of low labels attached to one carrier. Write \(L_l(x')\)
for the resulting field matrix on the positive carrier of magnitude
\(x'\) at shift \(l\), and \(P_q\) for the test on the remaining labels.
The two placements at \(k=n+q+l\) give
\[
 L_l(n)^{\rm t}P_q(n+l)+P_q(n)\overline{L_{-l}(k)} .
\]
In the second term conjugate the field before extracting the specified
low labels. The transpose in the first term follows from the product
\(U_n^{\rm t}P_q\bar U_{n+q}\). Thus no symmetry factor is needed.
A subset containing both carriers will be estimated separately.
By \eqref{source:endpoints} transport gives
\(b\partial_xP+b_x(1-D)P\) with error \(O(m^2h^2)\) times the test
bound through two logarithmic derivatives. On the diagonal the real
square-root term is
\[
 \tau h\big(\tfrac12\lambda\partial_x p^0
                       -\lambda_x Dp^0+\tfrac12\lambda_x p^0\big)
\]
up to \(O(h^2)\) times \(n^{2R}\) and a fixed low power.
Indeed the multiplier after extracting \(-i\tau h\lambda_l\)
is \(lDp_q^0-(q+l)p_q^0/2\) by Taylor expansion at \(n\).
Off the diagonal the leading term \(-2i\tau\lambda
P_{\tau,-\tau}/h\) cancels \((r+\bar r)p^0\). At order zero the
two placements give \(\mathsf R^{\rm t}P+P\overline{\mathsf R}\)
up to a shift error of order \(h^2\). Their cross terms on the diagonal
sum to
\[
 r P_{-\tau,\tau}+\bar r P_{\tau,-\tau}
        =-\tau h\,\frac{\Im(r^2)}{\lambda}p^0.
\]
The matrix of order minus one-half gives \(2\Re\mathsf T_{\tau\tau}=-3\tau\lambda_x/2\). Since \(D h=-h/2\), the terms combine to give
\begin{equation}\label{source:X}
\begin{aligned}
 &\mathcal X(P)_{\tau,-\tau}=O(h),\\
 &\mathcal X(P)_{\tau\tau}=\mathcal H p^0+\tau h\left\{
    (\mathcal H+\tfrac12 b_x)p^1
       +\tfrac12\lambda\partial_x p^0-\lambda_x(D+1)p^0
       -\tfrac{\Im(r^2)}{\lambda}p^0\right\}+O(h^2).
\end{aligned}
\end{equation}
The suppressed factors involve only \(n^{2R}\) and low-frequency powers. We include them below.

\paragraph{Three scalar identities.}
By \eqref{source:water},
\[
 D_t\log|Z|=B_{\rm div}/2-b_x,\ b_x+2\Re r_d=D_t\log J-\tfrac52 b_x,\ D_t K=\partial_x(D_t y_0)-b_x K .
\]
Differentiating the formula for \(y_0\) gives the first identity
\begin{equation}\label{source:scalar}
 \mathcal H p^0=-J^{-1}K^{-7/2}\partial_x(D_t y_0)
                              (\mathcal D P_L)(n/K).
\end{equation}
The second follows from \(V_x/\bar Z=v_0+iu_0\) with real \(v_0,u_0\). Differentiate the second equation of \eqref{source:water} in space and use the first to differentiate the denominator. In the quotient derivative, \([D_t,\partial_x]=-b_x\partial_x\) cancels the contribution of \(-b_x\bar Z\) in \(D_t\bar Z\). Also \(D_t\log Z=v_0-iu_0-b_x\), so \eqref{source:matrix} gives \(q_0=-2iu_0-D_t\log\lambda-b_x/2-2v_0\). Thus
\[
D_t(v_0+iu_0)=i\lambda^2(Z_x/Z-2\partial_x\log\zeta_0)-(v_0+iu_0)^2,\ r=\tfrac12(v_0+D_t\log\zeta_0+b_x/2)-iu_0 .
\]
In particular
\[
 D_tu_0=-\lambda^2\partial_x\log(\lambda\zeta_0)-2v_0u_0,\ \Im(r^2)=-u_0(v_0+D_t\log\zeta_0+b_x/2).
\]
Divide the first identity by \(\lambda\) and use \(D_t\log\lambda=D_t\log\zeta_0-v_0+b_x\) to obtain
\[
 (D_t+\tfrac12 b_x)\rho
     =-\lambda_x-\lambda\partial_x\log\zeta_0+\Im(r^2)/\lambda .
\]
Finally use \(\partial_xp^0=-(\partial_x\log J)p^0-(\partial_x\log K)\mathcal D p^0\), \(\log J=\log\lambda-2\log\zeta_0\) and \([\mathcal H,\mathcal D]=0\). In the braces in \eqref{source:X}, the term \(\Im(r^2)p^0/\lambda\) from the equation for \(\rho\) cancels its negative. The remaining spatial terms are
\[
\begin{aligned}
 &-(\lambda_x+\lambda\partial_x\log\zeta_0)p^0
     +\tfrac12\lambda\partial_xp^0-\lambda_x(D+1)p^0
\\
 &=-\big(\lambda_x+\tfrac12\lambda\partial_x\log K\big)\mathcal Dp^0
       =-K^{-1/2}\partial_x(\lambda\sqrt K)\mathcal Dp^0 .
\end{aligned}
\]
Together with the derivative of \(f_2\) these give the third identity
\begin{equation}\label{source:bracket}
 \{\cdots\}=(\rho+f_2\mathcal D)\mathcal H p^0+\mathscr S\,\mathcal Dp^0 .
\end{equation}

To identify the lowest degrees set \(F=P(V/\bar Z-\bar V/Z)\). By \(W_t=-\partial_x(FZ)\) and \(\Re\langle FZ\rangle=0\),
\[
 D_t(x+\partial_x^{-1}(W+\bar W))=V+\bar V-b .
\]
At degree two the linear time derivative of \(\partial_x^{-1}(|W|^2+a)\) is \(-b_\times+\langle b_\times\rangle\), where \(b_\times=P(V\bar W)+\bar P(\bar VW)\) uses only linear inputs. In this two-slot calculation we suppress the common factor \(1/(2\pi)\) from the orthonormal modes. Take input frequencies \(-j,k\), \(j,k>0\), and write \(m_0=\min(j,k)\). By \(W_t=-V_x,\ V_t=iW\) the contribution of this pair to \(D_0[|W|^2+a]_2\) is
\[
i(j-m_0)V_{-j}\overline{W_{-k}}-i(k-m_0)W_{-j}\overline{V_{-k}} ,
\]
where each bar conjugates the indicated Fourier coefficient. After division by \(i(k-j)\) the result is \(-V_{-j}\overline{W_{-k}}\) for \(j>k\) and \(-W_{-j}\overline{V_{-k}}\) for \(j<k\). At \(j=k\) the numerator vanishes and the primitive has zero mean, accounting for the mean correction. Thus \(D_t y_0\) vanishes at first degree and is spatially constant at second degree. Also,
\[
 K=|Z|^2+a-\langle |W|^2+a\rangle,\ \lambda\sqrt K
   =1+[a]_2-\tfrac12[\langle|W|^2+a\rangle]_2+O_{\ge3}.
\]
By \eqref{source:f2}, \(\mathscr S\) starts at degree three. Thus \eqref{source:scalar} and \eqref{source:bracket} vanish at degrees one and two, with cubic terms \(-\partial_x[D_t y_0]_3\mathcal D P_L\) and \([\mathscr S]_3\mathcal D P_L\) respectively. Throughout we use only finite Taylor coefficients.

\begin{lemma}\label{shift:compare}
Fix a low triple \(T\) with zero signed root sum and \(Q_T\ne0\). On \(n>Cm_T^5\) let \(P_j^{\rm tr}\) denote the coefficient of background degree \(j\) in the test matrix and \(A_j^{\rm rec}\) the high-pair matrix of \(E_{j+2}\) at the same slots. Both use background \(g\) and are compared label by label. Write
\[
 \mathfrak U_{b,a}^{(d)}(n,m)=m^b n^{2R} h^a
\ \text{as a common bound on }D^i\text{ for }0\le i\le d.
\]
With \(m=m_T\), the recursion below visits only the following cases. The last column gives bounds up to constants.
\[
\begin{array}{c|c|c|c}
 j&\text{entry}&\text{inverse phase}&A_j^{\rm rec}-P_j^{\rm tr}\\\hline
 0&\text{all}&\text{none}&0\\
 1&\text{diagonal}&O(1)&\mathfrak U_{300,2}^{(14)}\\
 1&\text{off-diagonal}&O(h)&\mathfrak U_{300,2}^{(14)}\\
 2&\text{diagonal},\ \mu\ne0&O(\sqrt m)&\mathfrak U_{650,2}^{(13)}\\
 2&\text{off-diagonal}&O(h)&\mathfrak U_{650,2}^{(13)}
\end{array}
\]
For the target quintic diagonal source set \(\Phi_T=\tau(\sqrt n-\sqrt{n+Q_T})\). Then
\[
 \left|D^i\left(G_5^\circ-
       [\mathcal X(P)]^\circ_{3,\tau\tau}
           -i\Phi_T(P_3^{\rm tr})^\circ_{\tau\tau}\right)\right|
 \lesssim m^{1000}n^{2R}h^2,\ 0\le i\le12 .
\]
All real-variable extensions here are those constructed in Section~\ref{source:kernels}.
\end{lemma}
\begin{proof}
Represent each low slot encountered from \(c=5\) back to \(r=2\) by a block of original labels. Its magnitude is at most \(3m\) and its temporal sign comes from the corresponding earlier field. Along paths keeping the two high slots separate, the first carrier equals \(n\) plus a subset sum of original low momenta. Choose \(C\) large enough that all previous kernels and the entire segments joining their endpoint evaluations lie in \(n'>\mathfrak b_r(m')^{p_r}\) with \(n'\asymp n\). One may increase intermediate separation constants recursively, first for background degree one, then two, then three. After a shift, \(D\) becomes \((n/n')D_{n'}\) with bounded prefactor and fixed-order logarithmic derivatives.

At any step let \(\mathcal T_{jr}\) denote the part of nonlinear differentiation from a matrix of background degree \(r\) (energy degree \(r+2\)) to background degree \(j\) involving subsets with zero or one high slot. It uses a field of degree \(j+1-r\), \(0\le r<j\). Write \(H_j^{\rm both}\) for the remaining sources with both high slots in the subset. By \eqref{source:subset} and the linear derivative \(-i\Phi\) we have label by label
\[
 G_{j+2}^\circ=H_j^{\rm both}+\sum_{r<j}\mathcal T_{jr} A_r^{\rm rec},\ [\mathcal X(P)]^\circ_j=-i\Phi P_j^{\rm tr}
           +\sum_{r<j}\mathcal T_{jr}P_r^{\rm tr}.
\]
Matrices here denote their labelled coefficients. When both high slots merge, the previous weight moves to a low slot. The bound of Section~\ref{source:kernels} by \(m^{2R+900}n^{64}\) gives \(H_j^{\rm both}=O_R(n^{2R-2})\) through the required derivatives. Off resonance for \(j=1,2\), subtraction gives
\[
 i\Phi(A_j^{\rm rec}-P_j^{\rm tr})
 =H_j^{\rm both}+[\mathcal X(P)]^\circ_j
    +\sum_{r<j}\mathcal T_{jr}(A_r^{\rm rec}-P_r^{\rm tr}).
\]

First check the small phases. In the quintic source, \(E_4\) admits only a quadratic field insertion. After merging one high and one low slot, the previous two low roots sum to minus the removed low root. When two low slots \((k_a,\sigma_a),(k_b,\sigma_b)\) merge, the previous low root sum is
\[
 \eta\sqrt{|k_a+k_b|}
       -\sigma_a\sqrt{|k_a|}-\sigma_b\sqrt{|k_b|}.
\]
Zero momentum gives no state output. Otherwise the magnitude is at least \(2-\sqrt2\). Merging both high slots was estimated directly. Thus the quadratic diagonal branch \(\mu=0\) is absent from the comparison table. We need neither a small difference there nor smooth frequency inversion. This exclusion is specific to the prescribed low triple. Quartic small phases encountered in sextic sources still use the sign reversal estimate of Section~\ref{source:kernels}.

For \(j=1,2\) let \(\mathcal I_j\) divide by the local \(i\Phi\) and write \(\mathcal Z^{\rm err}_j=H_j^{\rm both}+[\mathcal X(P)]^\circ_j\). Since the discrepancy at \(j=0\) is zero, the diagonal difference in the conclusion is the \((\tau,\tau)\) entry of
\[
 H_3^{\rm both}
 +\mathcal T_{31}\mathcal I_1 \mathcal Z^{\rm err}_1
 +\mathcal T_{32}\mathcal I_2
    (\mathcal Z^{\rm err}_2+\mathcal T_{21}\mathcal I_1 \mathcal Z^{\rm err}_1).
\]
In a product the leftmost operator first selects its subset and intermediate sign. Every operator to its right uses the resulting list and shifted carrier. Thus the two orders of disjoint insertions use their own intermediate divisions. Merging both carriers ends the comparison at that level. Degree two in the background can occur only on the first descent from three, so the exclusion just proved covers every \(\mathcal I_2\).

The fixed-degree kernels of \(b,\lambda-1,K-1,J-1\) are bounded. The factors \(\rho,r,r_d\) cost \(Cm\), \(f_2\) costs \(Cm^{3/2}\), and a field or spatial derivative costs \(Cm\). Hence \(m^{10}n^{2R}\) bounds the test through any fixed number of logarithmic derivatives. The errors in \eqref{source:X} cost \(m^{30}n^{2R}\) times \(h,h^2\), respectively, using two more test derivatives for transport. By \eqref{source:scalar} and \eqref{source:bracket} the leading diagonal terms vanish at degrees one and two. Off the diagonal the inverse phase is \(O(h)\). On the diagonal a single low root has magnitude at least one. A nonzero sum of two low roots has reciprocal at most \(2\sqrt{3m}\) and dominates twice the high root difference on the whole segment. The same inverse bounds hold for logarithmic derivatives by rationalization. This proves the degree-one estimates.

For a difference bounded by \(\mathfrak U_{b,2}^{(d)}\) write
\(W=m^b n^{2R}\). A low merger or either order-zero matrix costs
\(O(mWh^2)\), also when the matrix changes a branch. Transport costs
the same through \(d-1\) derivatives by the integral difference
following \eqref{source:endpoints}. The paired roots cost
\(O(mWh^3)\) on the diagonal and \(O(Wh)\) off it. Lower orders cost
\(O(m^2Wh^3)\) separately. Thus the only loss of \(h^{-1}\) occurs
off the diagonal, where division restores \(h\). The diagonal inverse
costs at most \(C\sqrt m\). This proves the second step since
\(300+2+1<650\), with thirteen derivatives left. At the third step
only the diagonal source is required. It retains \(h^2\) through
twelve derivatives and \(650+2<1000\). Each estimate uses the old
arguments in the displayed composition, including the old phase.
\end{proof}

\begin{proof}[Proof of Proposition~\ref{source:shape}]
For explicit coefficient extraction let \(d_j=[y_0-x]_j,\ b_j=[b]_j\) denote homogeneous parts. Since \(\mu_T=0\), the linear derivative of \(d_3\) vanishes at \(T\). Thus
\[
\begin{aligned}
 v_T&=[D_g d_1[\mathcal V_3]+D_g d_2[\mathcal V_2]
             +b_3+b_2\partial_xd_1+b_1\partial_xd_2]_T,\\
 [\mathscr S]_T&=[D_g f_2[\mathcal V_2]+(b_1\partial_x+\tfrac12 b_{1,x})f_2
          -K^{-1/2}\partial_x(\lambda\sqrt K)]_T,\\
 [p^0]_T&=\sum_{j=0}^3[J^{-1}(-\log K)^j]_T\,\mathcal D^j P_L/j! .
\end{aligned}
\]
The last line is Taylor expansion in \(\log K\). Distribute the three labels first and divide once by their multiplicity factorials. Equations \eqref{source:scalar} and \eqref{source:bracket} supply \(-iQ_T v_T\mathcal D P_L+\tau h[\mathscr S]_T\mathcal D P_L\). Lemma~\ref{shift:compare} restores \(i\Phi_T P_3^{\rm tr}\), absent from the nonlinear differentiation. Since \(\Phi_T=-\tau Q_T h/2+O(m_T^2h^3)\), it adds \(-i\tau Q_T h[p^0]_T/2\) through half order, giving precisely \(\tau h C_T\) in total at that order.

The product of the three linear low weights is at most \(8m_T^{15/4}\), so we may relax the low error exponent from \(1000+4\) to \(2000\). The explicit formulas for \(v_T,C_T\) allow low exponents \(100,150\) respectively. Since each background coefficient of the test kernel involves only \(P_L\) and finitely many derivatives, the upper cutoff \(\zeta(n/A)\) leaves both leading terms unchanged. On \(n\le Cm_T^5\) apply Proposition~\ref{source:out} directly, charging \(n\le Cm_T^5\) to the low slots to gain a full order. All extensions vanish for \(n>4A\).
\end{proof}

\section{The three-slot equation for low-frequency shifts}\label{low:sec}

The field and the energy test both contribute to a given list of three final slots. We first add the terms with a common phase. Only after division by that phase can we take the difference at the two high frequencies. The labels held fixed in these operations differ. The estimates below include zero total shift, two high inputs in the same field and the case of only one endpoint in the support.

\paragraph{Inputs and conclusion.}
Keep the parameters, solution interval and bounds of
Section~\ref{source:assume}, including the divisor bounds needed for
\(\mathcal B\) in Proposition~\ref{source:out}. We use
\eqref{actions:two} and the quintic tail estimate from
Section~\ref{actions:sec} on this same interval.

Write \(G_{\alpha,n}=g_{\alpha n}^{\alpha}\) with \(n>0,\ \alpha=\pm1\), a negative superscript denoting conjugation. Set \(G_n=(G_{+,n},G_{-,n})^{\rm t}\), \(U=G/\varepsilon,\ u=g/\varepsilon\), with \({\rm t}\) denoting transpose. For a matrix \(B(x,n)\) let \(B_r(n)\) be its coefficient of \(e^{irx}\). States use the orthonormal basis. Let
\[
 [B]=\sum_{n,k>0}\vartheta_{\rm L}((k-n)/n)\,U_n^t B_{k-n}(n)\overline{U_k},
\ \mathcal U_{\tau,q}(f)=[e^{iqx}f(n)\mathsf E_\tau],
\]
Here \(\mathsf E_\tau\) is the diagonal matrix projecting onto branch \(\tau\).
The smooth cutoff \(\vartheta_{\rm L}\) equals one on \([-1/16,1/16]\)
and is supported in \([-1/8,1/8]\). Put
\(\partial_*=n\partial_n,\ h=n^{-1/2},\ p=(\partial_*+5/2)P_L\).
The two triples \(T,S\) and the quadruple \(V_0\) use the incoming
labels and products \(Z_B\) of Section~\ref{source:assume}.
In both sums \(m_B\le L,\ Q_B=Q_{\alpha_B}\ne0,\ \mu_B=0\).
In this notation \eqref{source:output} reads

\begin{equation}\label{low:in}
\begin{aligned}
 &\mathcal B=\textstyle\sum_{j\ne0}P_L(|j|)|u_j|^2+O(\varepsilon),\\
 &\dot{\mathcal B}=\Re\sum_{\tau,T}\mathcal U_{\tau,Q_T}(\varepsilon^3Z_TF_{T,\tau})
   +\Re\sum_{\tau,V_0}\mathcal U_{\tau,Q_{V_0}}(\varepsilon^4 Z_{V_0}F^{(6)}_{V_0,\tau})
   +O(\varepsilon^5).
\end{aligned}
\end{equation}
Write \(m\) for the largest magnitude in a group. In the norm
\[
 \|f\|_{[j]}=\max_{i\le j}\sup_{n>0} n^{-2R}|\partial_*^i f(n)|,
\]
the coefficients, supported in \(n\le4A\), satisfy
\begin{equation}\label{low:shape}
\begin{aligned}
 &\|F_{T,\tau}\|_{[12]}\lesssim m^{804},\ \|F^{(6)}_{V_0,\tau}\|_{[12]}\lesssim m^{4006},\\
 &|\partial_*^i(F_{T,\tau}+iQ_Tv_Tp)|\lesssim m^{2000} n^{2R-1/2}
\ (n\ge1,\ i\le12),\ |v_T|\lesssim m^{100}.
\end{aligned}
\end{equation}
The quintic source is supported in \(n\ge C_5 m^5\) and the sextic in \(n\ge C_6m^{18}\). As in the oriented construction, take the constants large enough that \(|Q|/n\le1/32\) and, on the quintic branch, \(n\ge64 Q^2\).

\begin{lemma}\label{shift:transfer}
Under the assumptions of Section~\ref{source:assume}, fix \(a_0>0\) and take the amplitude sufficiently small. For \(c=5,6\), given a low multiset \(B\) and original carriers forming the list
\[
 C=((n,\tau),(-n-Q_B,-\tau),B),\ \mu_B=0,\ Q_B\ne0,\ m_B\le L ,
\]
let \(r(B)\) be the product of factorials of multiplicities of identical signed low slots. Then the coefficients entering \eqref{low:in} are termwise
\[
\begin{aligned}
 &\frac{\zeta(n/A)\chi_c(n,m_B)}{r(B)}\!
 \prod_{(k,\sigma)\in B}\!\mathcal L_k
\\
 &\ \ {}\times\sum_{r=2}^{c-1}
\ \sum_{\substack{U\subset C,\ |U|=c+1-r\\ k_U\ne0}}
 \sum_{\eta=\pm1} E_r^\circ((k_U,\eta),C\setminus U)
                          (\mathcal V_{c+1-r})^\circ_{(k_U,\eta)}(U).
\end{aligned}
\]
The two original carriers use \(U_{\tau,n},\overline{U_{\tau,n+Q_B}}\). In the sum \(U\subset C\) denotes only a subset of labels. Both families satisfy \eqref{low:shape}. All omitted terms in the derivative are uniformly \(O(\varepsilon^5)\) on the closed interval under consideration. For transport, this assertion holds only after combining the endpoints.
\end{lemma}
\begin{proof}
Add to the energy on the left of \eqref{source:before} the terms \eqref{source:add} and \(\varepsilon^4J_6^{\rm sh}\) and take real parts at the end. The table lists all paths through degree six by projection and original slot. Linear and quadratic low slots mean \(\mathcal L z\) and \(P_2^{\rm inv}(z)\) respectively. The degree column includes \(\varepsilon^{-2}\).
\[
\begin{array}{c|c|c|l}
 \text{source}&\text{quadratic substitution}&\varepsilon\text{\,power}&\text{contribution}\\\hline
 F_5^0&\text{none}&3&\omega\cdot\mathfrak G_5\\
 F_5^0&\text{any of five}&4&\mathcal C_6^{\rm ex}\text{\,cancelled by\,}J_6\text{\,}\\
 F_6^0&\text{none}&4&\omega\cdot\mathfrak G_6+\{Z_4,B_4^{\rm nt}\}\\\hline
 F_5^{\rm sh}&\text{none}&3&Z_T F_{T,\tau}\text{\,times original pair}\\
 F_5^{\rm sh}&\text{any original low slot}&4&C_6^{\rm sh}\text{\,cancelled by\,}J_6^{\rm sh}\text{\,}\\
 F_6^{\rm sh}&\text{none}&4&Z_{V_0} F^{(6)}_{V_0,\tau}\text{\,times original pair}
\end{array}
\]
A degree-\(a\) substitution increases the degree by \(a-1\).
After normalization only the linear terms and one quadratic insertion
at degree five can contribute below order five. On the exact part
combine equal labels before applying \eqref{source:exact}.
Equation~\eqref{source:slow} cancels the weighted fluxes and
\(-\varepsilon^2B_4^{\rm nt}\) cancels the quartic bracket.
The bound \eqref{source:weight} and the neutral-pair estimate allow
independent \(H^{s_{\rm ex}}\) inputs after \(\mathcal L^{-1}\),
or two \(H^s\) inputs for a quadratic slot. The state error is used
only in value, and \eqref{source:gap} bounds the inverse phase of
the new sextic term by \((3/2-\sqrt2)^{-1}\).

On the shifted part the two carriers stay fixed. Each labelled subset
in \eqref{source:subset} contributes once by Lemma~\ref{substitution:blocks}.
Evaluate \(\zeta,\chi_c\) at the first carrier of each orientation
before taking real parts. The carriers are distinct, so only \(r(B)\)
remains in the factorial denominator. If an old low
slot \(\xi\) of multiplicity \(t_\xi\) is split, replace exactly one
linear factor by \(P_2^{\rm inv}\). Relative to the displayed product
of linear weights the factor is \(t_\xi/\mathcal L_{k_\xi}\).
The new momenta determine the old one, with both old time signs tested.
Only the old slot is tested against \(L\). By Lemma~\ref{substitution:real}
the resulting phase cannot be a retained sextic shift.
Section~\ref{source:return} bounds the two truncation errors by
\(C\varepsilon^3(L^{-4096}+A^{-2})\) and the divided term by
\(C\|u_1\|_R\|u_2\|_R\prod_{i=1}^4\|w_i\|_{\ell^1_{5001}}\).
Here the four \(w_i\) are the new low inputs regardless of size.
A nonlinear weak derivative gains \(\varepsilon^2\), a carrier
remainder \(\varepsilon\). For transport and dispersion add the two
placements at \(n,n+Q_B+l\) before summing
\(\sum_l(1+|l|)(|b_l|+|(\lambda-1)_l|)=O(\varepsilon)\).
The resulting majorant is summable for each solution.
The final shift cutoff equals one since \(|Q_B|/n\le1/32\).

For fixed original low labels take \(\Gamma^{(c)}\) from the real extension on \(n>\mathfrak a_c m^{p_c}\). This interval contains a neighborhood of the entire lower transition since \(C_c>2\mathfrak a_c\). Multiply there by both \(\chi_c\) and \(\zeta(n/A)\), then extend by zero. For a cutoff \(\psi(n/B)\), \(\partial_*^j\psi(n/B)=(x\partial_x)^j\psi(x)|_{x=n/B}\), bounded independently of \(B\). Leibniz' rule therefore preserves the twelve derivative bounds even if the two transitions intersect or the product vanishes identically. No derivative of an integer ordering or of an indicator of low resonance occurs. The low linear factors cost at most \(8m^{15/4}\) or \(16m^5\), so the powers in the kernel table give \(800+15/4\le804\) and \(4000+5\le4006\). By Proposition~\ref{source:shape}, dropping the explicit half-order coefficient still gives \eqref{low:shape}. Its precise value thus plays no role in closing the shift estimates.
\end{proof}
\begin{proposition}\label{low:main}
For each net angle \(\alpha\) used below let \(Q_\alpha=\sum_j j\alpha_j\) and write
\[
 \nu_\alpha=\alpha\cdot\mathsf B I,\ I=|z|^2,\ M(I)=\pi^{-1}\sum_j j|j| I_j,\ D_\alpha(I)=\nu_\alpha-Q_\alpha M(I).
\]
Choose \(D_{\max}\ge1\) so that \(|D_\alpha(I)|\le D_{\max}\) for all angles of length at most eight and take \(\sqrt{a_0}\le [64(1+D_{\max})]^{-1}\). Then there exists a real modified energy \(E_L\) satisfying
\[
 \Big|E_L-\sum_{j\ne0}P_L(|j|)|u_j|^2\Big|\lesssim\varepsilon,\ |\partial_t E_L|\lesssim\varepsilon^5 .
\]
The constants are independent of \(L,A\), the highest carrier frequency and the length of the closed interval. They may depend on the fixed ball, the stated estimate constants, \(a_0\), the regularity and the fixed smooth cutoffs.
\end{proposition}

\keepheading
\subsection{Sufficient conditions for the three-slot homological equation}

Fix an integer \(q\). Here a pair \((j,\sigma)\) uses the physical mode \(j\). Its incoming label in Section~\ref{source:assume} is \((\sigma j,\sigma)\). The three slots are signed factors \(g_j^\sigma\) of the actual balanced variable, each with spatial momentum \(\sigma j\) and temporal root \(\sigma\sqrt{|j|}\). Their total momentum is \(-q\) and their temporal root sum is \(\Phi\). Define \(\mathscr I_3\) by termwise division by \(i\Phi\) for these slots alone, freezing all other multipliers, weak variables and detunings. Denote by \(\delta_1,\delta_{\rm nl}\) the derivatives inserting the actual linear field and the entire remaining field respectively into these three slots. Put \(Q_*=1+q^2\).

\begin{lemma}\label{low:tri}
Let \(B=\varepsilon^{-2}\sum b\,g_{j_1}^{\sigma_1}g_{j_2}^{\sigma_2}g_{j_3}^{\sigma_3}\). Here \(b\) labels a scalar kernel coefficient, distinct from the transport velocity. Suppose every nonzero coefficient satisfies \(|\Phi|\ge c_0>0\) and the expression splits into sums of the following two types. The number of contributions to any final list of labels is uniformly bounded. They may be combined before decomposition.
\begin{enumerate}
\item The magnitudes in decreasing order are \(N,N_2,N_3\), with \(N_2\gtrsim N\) and
\[
 |b|\le B_1(Q_*+N_3)^4 N^{2R-2}.
\]
\item The slots are \(g_j^\sigma G_{\alpha,n}\overline{G_{\delta,n+d}}\), where \(l=\sigma j,\ d=q+l,\ M_l=Q_*+|l|\). The coefficient \(a(n)\) admits a real-variable \(C^1\) extension supported in \(n\ge C M_l\) with
\[
 |a(n)|+|\partial_* a(n)|\le B_1 M_l^2 n^{2R}.
\]
Here \(\partial_*=n\partial_n\), so this controls the ordinary derivative with one less power of \(n\). Take \(C\) sufficiently large. The derivative bound must persist across the support boundary.
\end{enumerate}
Then
\[
 |B|+|\mathscr I_3B|+\varepsilon^{-1}|\delta_{\rm nl}\mathscr I_3B|
 \lesssim Q_*^4 B_1\varepsilon,\ \delta_1\mathscr I_3 B=-B .
\]
If the coefficients also depend on time and their explicit derivatives are continuous and satisfy the same bounds with constant \(B_2\), then along the actual solution
\[
 \frac{d}{dt}\mathscr I_3 B
 =-B+O\big(Q_*^4(\varepsilon^2 B_1+\varepsilon B_2)\big).
\]
The explicit derivative term requires only the coefficient value bounds above, with no frequency derivatives.
\end{lemma}

\begin{proof}
\emph{Before phase division.}
For the first sum fix the third slot, ordering and temporal signs. A single momentum relation then connects the other two slots. Break ties by label index. Split \(N^{2R-2}\) between two \(H^{R-1}\) inputs, sum in squares, then use \(\sum_j(Q_*+|j|)^4|v_j|\lesssim Q_*^4\|v\|_5\). This gives a continuous trilinear bound on three independent \(H^{R-1}\) inputs. Division costs at most \(c_0^{-1}\). Any slot may be replaced by \(\mathcal V_{\ge2}=O_{R-1}(\varepsilon^2)\) with arbitrary internal frequencies. Insert the entire field value after ordering the three slots, without reordering even for internal frequencies far above \(N\). Ordering indicators are evaluated only at integers and never differenced. For the second sum fix \(l\). Since \(n+d\asymp n\), sum both carriers in squares in \(H^R\) and use \(\sum_j M_l^2|g_j|\) for the third slot.

\emph{Values and extension after phase division.}
For the first sum the gap at each label suffices. For the second the actual phase is
\[
 \phi=\sigma\sqrt{|l|}+\alpha\sqrt n-\delta\sqrt{n+d}.
\]
Write \(r_d=\sqrt{n+d}-\sqrt n=d/(\sqrt{n+d}+\sqrt n)\). Then \(\partial_*r_d=-\sqrt n\,r_d/(2\sqrt{n+d})\). Take \(C\ge 2^{14}\) in the support condition. Since \(d^2\le 2M_l|l|\), for \(x\ge CM_l/2\) we have \(2|d|\le\sqrt{x|l|}\) and \(2\sqrt{|l|}\le\sqrt{x}\). Throughout the real separated region, if \(\alpha=\delta\), the high root difference and its first logarithmic derivative are \(O(|d|/\sqrt n)\). Since \((|q|+|l|)/\sqrt n\le 2C^{-1/2}\sqrt{|l|}\), the phase magnitude is at least \(\sqrt{|l|}/2\). If \(\alpha\ne\delta\), its magnitude is at least \(\sqrt n\) and its first logarithmic derivative at most \(C'\sqrt n\). Thus \(a^\circ=a/(i\phi)\) extends by zero off the support with
\begin{equation}\label{low:off}
 |a^\circ|+|\partial_*a^\circ|
 \lesssim B_1 M_l^2 n^{2R}
 \begin{cases}1,&\alpha=\delta,\\ n^{-1/2},&\alpha\ne\delta.\end{cases}
\end{equation}
Divide on an open neighborhood of the coefficient support and set the quotient to zero elsewhere. At the boundary \(a\) and its first derivative already match the zero extension. Continue to sum the carriers in squares in \(H^R\). In explicit time differentiation \(\phi\) stays fixed and only a value bound is needed on the new numerator.

\emph{Second endpoint pairing after nonlinear differentiation.}
Use \(H^{R-1}\) for the nonlinear derivative of a low slot and, for a same-regularity carrier remainder \(O_R(\varepsilon^2)\), use \(H^R\). The remaining field is \(-T_b\partial_x-iT_{\lambda-1}\Sigma\Lambda\), \(\Sigma=\operatorname{diag}(1,-1)\). Fix field coefficient frequency \(r\) with final positive magnitudes \(n,k=n+d+r\). Let
\[
 \chi_+=\chi(r/|n+r/2|),\ \chi_-=\chi(r/|k-r/2|).
\]
Evaluate the first path only if \(n+r>0\), the second only if \(k-r>0\), and assign zero to an inadmissible path. The second cutoff uses the midpoint \(k-r/2\), whereas \(k-r\) is the intermediate carrier. Indeed \(k-r>0\) implies \(k-r/2>0\) since \(k>0\). If \(k-r\le0<k-r/2\), then \(r/(k-r/2)\ge2\), so the cutoff vanishes. Since \(b,\lambda-1\) are real, take frequency \(-r\) and then conjugate at the second endpoint. Factoring out \(-i\) and the corresponding field coefficients gives exactly
\[
 n\chi_+a^\circ(n+r)-k\chi_-a^\circ(n),\ \alpha\sqrt n\,\chi_+a^\circ(n+r)-\delta\sqrt k\,\chi_-a^\circ(n).
\]
For \(|r|+|d|\le n/512\) both field cutoffs equal one. If either old coefficient is nonzero, then \(\max(n,n+r)\ge CM_l\), so the entire segment between them lies above \(CM_l/2\). Subtract and add \(n a^\circ(n)\) in transport. Use the analogous difference for same-branch roots and the half order in \eqref{low:off} for both cross-branch terms. With \(x=n+\theta r\) the needed transport difference is
\[
 n\big(a^\circ(n+r)-a^\circ(n)\big)
 =r\int_0^1\frac{n}{x}\partial_*a^\circ(x)\,d\theta .
\]
Since \(511/512\le x/n\le513/512\), the integral is bounded by \(C_R B_1M_l^2 n^{2R}\) by \eqref{low:off}, even when the segment crosses the support boundary.
For \(|r|+|d|>n/512\), estimate each contributing endpoint separately. On the first path \(x=n+r\) satisfies \(32|x-n|\le x+n\), while \(k=x+d\) and \(|d|\le x/C\). On the second path \(x=n\), \(|d|\le x/C\) and \(32|r|\le k+(k-r)\), where \(k-r=x+d\). Thus on either path the paraproduct compares frequencies within a factor \(33/31\) and \(x^{2R}\lesssim_R n^Rk^R\). Use \(n<512(|r|+|d|)\) for the remaining carrier factor. Thus the sum of the two absolute values is bounded by
\[
 C_R B_1 M_l^2(1+|r|+|d|)n^R k^R .
\]
Sum in squares over \(n\), then use for \(r\) the bound \(\sum_r(1+|r|)(|b_r|+|(\lambda-1)_r|)\lesssim\varepsilon\) and for \(l\) the bound \(\sum_j M_l^3|g_j|\lesssim Q_*^3\|g\|_4\). Restoring \(\varepsilon^{-2}\) gives the required bound on \(\delta_{\rm nl}\mathscr I_3B\). The three linear derivatives together give \(-i\Phi\), yielding the indicated minus sign.

The two types may overlap. Estimate them separately and add. In particular the first type needs no continuous extension or difference bound. To justify differentiation multiply the second sum first by \(\kappa(n/D)\), with \(0\le\kappa\le1\) smooth, compactly supported and one near zero. For fixed \(D\) the condition \(n\ge CM_l\) leaves only finitely many choices of all three external slots. The positive and negative endpoints in the derivative carry \(\kappa((n+r)/D)\) and \(\kappa(n/D)\) respectively. Apply the same estimate to the whole quotient with its cutoff. The additional logarithmic derivative is bounded by \(\sup_{y>0}y|\kappa^{\prime}(y)|\) independently of \(D\), even if one endpoint vanishes.

For a fixed solution on a compact time interval, \(g,\mathcal V_{\ge2},\mathcal R\) are continuous into \(H^R,H^{R-1},H^R\) respectively, and the coefficients are continuous in the first absolute moment norm. Truncate each independent input on the right of the paired estimate to a finite Fourier sum. Compactness of the images gives uniform decay of the tail norms, and telescoping the product over slots gives an error uniform in \(D\). For finite inputs the original sum and paired derivative involve finitely many labels and converge uniformly as \(D\to\infty\). Use uniform bounds on the explicit coefficients over the closed interval, taking suprema of \(B_1,B_2\). Approximate the first sum likewise by trilinear continuity on \(H^{R-1}\). Passing to the limit in the integral identity gives the derivative along the solution. Convergence is asserted only for this trajectory, while the resulting derivative bound is independent of its high-frequency distribution.
\end{proof}

A scalar example shows why the endpoints must be paired. Take
\(q=l=r=1,\ \sigma=\alpha=\delta=1\), \(a(n)=n^{2R}\) for large
\(n\) with a smooth lower cutoff as above, and \(v_n=n^{-R-1}\).
Then \(v\in H^R\), but \(n|a^\circ(n+1)v_n v_{n+3}|\asymp n^{-1}\).
Here \(\phi(n)=1+\sqrt n-\sqrt{n+2}\). Since \(1/\phi(n)=1+O(n^{-1/2})\) has first difference
\(O(n^{-3/2})\), the paired coefficient
\(n a^\circ(n+1)-(n+3)a^\circ(n)\) is \(O_R(n^{2R})\),
giving an absolutely summable product.

\keepheading
\subsection{The actual background and differentiation of frozen tests}

To reconstruct the first shifted source use the holomorphic coordinates \(W,V\) of the physical graph in Section~\ref{balanced:sec} and set
\[
 D_t=\partial_t+b\partial_x,\ J=\lambda/(1+a),\ y_0=x+\partial_x^{-1}(W+\bar W+|W|^2+a).
\]
Set the zero mode of the primitive to zero. By \(W_t=-\partial_x(F(1+W))\) with \(F=P(V/(1+\bar W)-\bar V/(1+W))\),
\[
 D_t(x+\partial_x^{-1}(W+\bar W))=V+\bar V-b.
\]
Indeed \(F\) and \(W\) have no positive frequencies, \(W\) has no zero frequency and the mean of \(F\) is purely imaginary. Thus the real part acquires no additional integration constant. At frequencies \((-j,k)\) set \(u_0=\min(j,k)\), \(j,k>0\). The linear part of the time derivative of \(\partial_x^{-1}(|W|^2+a)\) gives, for \(j\ne k\),
\[
\frac{(j-u_0)V_{-j}\overline{W_{-k}}+(u_0-k)W_{-j}\overline{V_{-k}}}
 {2\pi(k-j)} .
\]
This is exactly the negative of the nonconstant quadratic part of \(V+\bar V-b\). For \(j=k\) the primitive contributes nothing and the linear balancing rotation gives the remaining mean
\[
 F_2(g)=\frac{1}{4\pi}\sum_{j>0}
     \frac{|g_j|^2-|g_{-j}|^2}{\sqrt j}=M(|\mathcal L^{-1}g|^2),
\ \mathcal L_j=2|j|^{5/4}.
\]
Write \(F_3(g)=[D_t y_0]_3\) and recall from Section~\ref{source:sec} the quadratic comparison \(\varepsilon\mathcal Lz=g+\mathcal B_2(g)+O_{1000}(\varepsilon^3)\), where \(\mathcal B_2=B'_2\) is the quadratic term from \(g\) to \(\varepsilon\mathcal Lz\). Thus \(F_2(g)=\varepsilon^2M(I)-DF_2(g)[\mathcal B_2(g)]+O(\varepsilon^4)\). Divide each nonzero temporal phase term of \(F_3-DF_2[\mathcal B_2]\) by \(i\Phi\) and sum to obtain \(B_3\). Set \(y=y_0+B_3,\ K=y_x\). Linear differentiation cancels these terms. Since \(DF_2[\mathcal B_2]\) has only zero spatial frequency and there are no three-wave space-time resonances, it leaves \(v_T\) unchanged. We obtain
\[
 D_t y=\varepsilon^2 M(I)
       +\varepsilon^3\sum_S v_S Z_S e^{iQ_S x}
       +O_{C^{12}_x}(\varepsilon^4).
\]
Here \(v_S=[D_t y_0]_S\) is the ordinary coefficient at \(g=\mathcal Lz\) defined in Section~\ref{source:sec}. The construction of \(B_3\) follows from the reciprocal bound \(\le(3\sqrt m)^7\) for nonzero three-root sums and the quadratic kernel bound. Even allowing the kernel of \(\mathcal B_2\) to lose \(240\) derivatives, \(B_3\) and one field insertion remain bounded in \(H^{1000}\). When inserting \(\varepsilon\mathcal Lz\) compare only cubic values. The resonant tail is bounded using \(|v_S|\lesssim m^{100}\) and \(z\in H^s\) by \(O_{C^{12}}(\varepsilon^3 L^{-50000})\). We never differentiate the norm remainder of the weak comparison.

Use the full field decomposition of Section~\ref{balanced:sec}
\[
 \partial_tG=\mathfrak L(g)G+\mathcal Y(g),\ \mathfrak L=-T_b\partial_x-iT_\lambda\Sigma\Lambda+T_{\mathsf R},
\ \|\mathcal Y_{\ge p}(g)\|_{R+1/2}\lesssim_p \|g\|_R\|g\|_3^{p-1}.
\]
Here \(p\ge2\) denotes homogeneous degree and \(\mathcal Y\) includes a paraproduct of order minus one-half. Its coefficient is analytic from a small ball in \(H^3\) into \(H^2\) and admits a zeroth absolute moment. The cutoff makes carrier and output comparable, \(\Lambda^{-1}\) gains half an order and \eqref{balanced:kernel} handles the rest. Use
\(\mathsf R,q_0\) from \eqref{source:matrix} and write
\(r_0=\mathsf R_{\tau\tau}=(\bar q_0-b_x)/2\).
For a test \(f=f(t,n)\) set
\[
\begin{aligned}
 &P_f=J^{-1}K^{-5/2}e^{iqy} f(n/K)\mathsf E_\tau,\ \mathscr R(P_f)=\mathsf R^tP_f+P_f\overline{\mathsf R},\\
 &(S_f)_{\alpha\delta}=\frac{\mathscr R(P_f)_{\alpha\delta}}{i(\alpha-\delta)\lambda}
\ (\alpha\ne\delta),\ (S_f)_{\alpha\alpha}=0,\ \mathcal O_q(f)=[P_f+hS_f].
\end{aligned}
\]
Work on each branch separately and suppress \(\tau\). Denote by \(P_j(f), S_j(f)\) the terms obtained by freezing \(f\) and expanding in the background \(g\) to degree \(j\). Assume \(f\) smooth and compactly supported on the positive real axis, allowing a common compact support at fixed amplitude. Choose nonnegative constants \(D_f,D'_f\) so that
\[
 W_f(n)=n^{2R}\min(D_f,D'_f\sqrt n),\ |\partial_*^j f|\le W_f\ (0\le j\le9).
\]
Here \(D_f\) and \(D'_f\) control the same derivatives. The prime distinguishes the envelope with the extra factor \(\sqrt n\).
In the explicit time derivative in Lemma~\ref{low:tri} only values of the differentiated kernel enter. The nonlinear insertion uses the frequency derivative of the combined quotient across the support boundary. Accordingly the constants for \(\dot f\) are needed only through order four. All tests in this section are continuously differentiable in time.

\begin{lemma}\label{low:mother}
Set
\[
\begin{aligned}
 &\Omega_q=\tau(\sqrt n-\sqrt{n+q}),\ \mathcal D_q=\partial_t-i\Omega_q+iq\varepsilon^2 M(I),\\
 &\mathcal J_q(f)=\delta_2[P_0(f)]+\delta_1[P_1(f)+hS_1(f)],\ C_{f,S}=i\varepsilon^3 v_S Z_S
 \{q f-Q_S(\partial_*+5/2)f\}.
\end{aligned}
\]
Here \(\delta_2\) inserts the full quadratic field at both endpoints, while \(\delta_1\) acts simultaneously on all three slots. Evaluate the root difference only on the required support. Then
\begin{equation}\label{low:identity}
\begin{aligned}
 &\partial_t\mathcal O_q(f)
 ={}\mathcal U_{\tau,q}(\mathcal D_q f)+\mathcal J_q(f)
       +[P_1(\dot f+iq\varepsilon^2M(I)f)]
 +\sum_S\mathcal U_{\tau,q+Q_S}(C_{f,S})+\mathcal E_f,\\
 &|\mathcal E_f|\lesssim{}Q_*^4(\varepsilon^2 D'_f+\varepsilon^4 D_f+
       \varepsilon^2D_{\dot f}+\varepsilon D'_{\dot f}).
\end{aligned}
\end{equation}
A bound using only one background difference also applies for \(q=0\) and for tests failing \(n\ge64q^2\),
\begin{equation}\label{low:rough}
 |\mathcal O_q(f)|\lesssim Q_*^4D_f,\ |\partial_t\mathcal O_q(f)-\mathcal U_{\tau,q}(\mathcal D_q f)|
 \lesssim Q_*^4(\varepsilon D'_f+\varepsilon^3 D_f+\varepsilon D_{\dot f}).
\end{equation}
\end{lemma}

First estimate the endpoint discretization errors separately. Along \(a_\rho=\rho g,\ 0\le\rho\le1\) freeze \(U,f\) and evaluate the matrix \(B=P_f+hS_f\) at \(a_\rho\). Write \([B](v,w)\) for the test with its two carriers \(U\) replaced by \(v,w\). Set
\[
\begin{aligned}
 &Y_\rho=\mathcal Y(a_\rho)/(\varepsilon\rho),\ V_\rho=\mathfrak L(a_\rho)U+Y_\rho,\\
 &X_\rho=[B](V_\rho,U)+[B](U,V_\rho)+[D_g B(a_\rho)[\mathcal V(a_\rho)]].
\end{aligned}
\]
Extend at zero by the analytic series. The degree-\(p\) remainder field has coefficient \(\rho^{p-1}\mathcal Y_p(g)/\varepsilon\), giving \(\|\partial_\rho^iY_\rho\|_{R+1/2}\lesssim\varepsilon^{\max(1,i)}\) for \(i\le2\). In particular \(V'_0\) includes the full quadratic remainder field. Take
\[
 M_\rho=\big[D_gP_f[\mathcal V]+
   (b\partial_x+b_x-b_x\partial_*)P_f+\mathscr R(P_f)
     -i\lambda(\Sigma S_f-S_f\Sigma)\big].
\]
Apply a single total cutoff after all multiplications. We state the estimates separately to distinguish the two original operator cutoffs from the cutoff of the principal term.

\begin{lemma}\label{shift:radial}
With \(X_\rho,M_\rho\) as above and the actual state and test fixed, for all \(0\le\rho\le1\),
\[
 |\partial_\rho^i(X_\rho-M_\rho)|\lesssim Q_*^4\varepsilon^i D'_f,
\ i=0,1,2 .
\]
Constants depend only on the fixed regularity, cutoffs and state ball. Radial derivatives leave the carriers \(U\) and external test parameters fixed and act on \(Y_\rho\) as defined. More precisely let \(T_0=P_f,S_f\) denote either term and set \(T_1=D_g T_0(a_\rho)[\mathcal V(a_\rho)]\). For \(0\le a\le4,\ 0\le i,j\le2,\ e=0,1\),
\[
 |\partial_x^a\partial_\rho^i\partial_*^j T_e(x,n)|
 \lesssim_R (1+|q|)^{a+i+e}\varepsilon^i W_f(n),
\ \text{test order at most\,}a+i+j+e\le9 .
\]
\end{lemma}
\begin{proof}
Let \(r\) be the test shift and \(l\) the field coefficient shift. For \(i,j\le2\),
\[
 \sum_r(1+|r|)^2
 \sup_{n>0}\frac{|\partial_\rho^i\partial_*^j(P_f,S_f)_r(n)|}{W_f(n)}
 \lesssim Q_*^4\varepsilon^i .
\]
Interpret the ratio as zero where the envelope vanishes. To prove this, continue to denote the background functions at \(a_\rho\) by \(K,J,y,\lambda\). In \(C^6_x\) the quantities \(K-1,J-1,y-x,\lambda-1,\mathsf R\) and their first and second radial derivatives are respectively \(O(\varepsilon),O(\varepsilon),O(\varepsilon^2)\). This follows from analyticity of the actual field and the finite kernel bounds of \(B_3\), using \(H^R\) for inputs and \(H^{R-1}\) for one field insertion, since the output needs only fixed regularity below \(H^{1000}\). For \(D_g S_f[\mathcal V]\) we may also differentiate in the background first and then insert the field. At radial order zero a field value vanishing at the origin occurs. Distributing radial derivatives of total order \(i\ge1\) by the product rule supplies one \(g\) per derivative. Each spatial or radial derivative of \(f(n/K)\) adds at most one \(\partial_*\) with the corresponding derivative of \(\log K\). The functions \(K,J,\lambda\) stay away from zero and \(W_f(n/K)\lesssim_R W_f(n)\). To check the maximum simultaneous order write the insertion for \(e=1\) as \(\partial_t T_0(a_\rho+t\mathcal V(a_\rho))|_{t=0}\), with \(t\) merely a real parameter. Make this substitution throughout \(K,J,y,\lambda,\mathsf R\). Apply \(a,i,j,e\) derivatives of the respective types in succession. Each term contains one test factor \((\partial_*^b f)(n/K)\) and each derivative raises \(b\) by at most one. Other factors are derivatives of the backgrounds or their inverses and \(e^{iqy}\). Only differentiation of the exponential adds a factor \(q\), and \(\partial_*\) leaves it unchanged. A background factor receiving \(i'\) radial derivatives contains at least \(i'\) directions \(g\), including derivatives distributed to \(\mathcal V(\rho g)\). This follows from analyticity at high regularity and the chain rule at lower regularity with at most one field insertion, so the product gains at least \(\varepsilon^i\). This proves the multi-index estimate, including \(a=4,i=j=2,e=1\). The applications require only the following orders
\[
\begin{array}{c|ccc|c}
 &\partial_x&\partial_\rho&\partial_*&
       \text{max. test order}\\\hline
 P_f,S_f&4&2&2&8\\
 D_g S_f[\mathcal V]&4&2&0&7\\
 P_{\dot f}\text{\,second difference}&2&2&0&4\\
 S_{\dot f}\text{\,first difference}&2&1&0&3
\end{array}
\]
In the first two rows \(e^{iqy}\) costs at most \((1+|q|)^7\). For each \(r\) integrate by parts four times in space, estimating frequency zero directly. This gives \(C\varepsilon^i Q_*^4(1+|r|)^{-4}W_f(n)\), so we may take the supremum in \(n\) before the second moment in \(r\). The field coefficients \(b,\lambda,\mathsf R\) also admit second absolute moments without factors of \(q\). The last two rows require only zeroth absolute moments when restoring the explicit test derivative.

At the final slots \(n,k=n+r+l\) write
\[
 B_+=\chi(l/|n+l/2|)\vartheta_{\rm L}(r/(n+l))B_r(n+l),\ B_-=\chi(l/|k-l/2|)\vartheta_{\rm L}(r/n)B_r(n).
\]
Set inadmissible slots to zero. Expanding both endpoints of \(\mathfrak L\) gives the matrix
\[
 -ib_l(nB_+-kB_-)
 -i\lambda_l(\sqrt n\,\Sigma B_+-\sqrt k\,B_-\Sigma)
 +\mathsf R_l^tB_++B_-\overline{\mathsf R_{-l}} .
\]
Set \(d'=|r|+|l|\). If \(d'\le n/256\), every cutoff equals one. The table gives the losses after subtracting \(M_\rho\), up to the corresponding coefficient moments and matrix envelopes.
\[
\begin{array}{c|l|l}
 &\text{removed term, common coefficient omitted}&\text{error}\\\hline
 \text{transport on\,}P_f&l\partial_* P_{f,r}-(r+l)P_{f,r}&(d')^2/n\\
 \text{transport on\,}hS_f&0&d'h\\
 \text{half order on\,}P_f&0&d'h\\
 \text{half order on\,}hS_f&\Sigma S_{f,r}-S_{f,r}\Sigma&d'/n\\
 \text{order zero on\,}P_f&\text{both at\,}n\text{\,}&d'/n\\
 \text{order zero on\,}hS_f&0&h
\end{array}
\]
The first row uses \(n l^2\int_0^1(1-t)P_{f,r}''(n+tl)\,dt\), primes denoting ordinary frequency derivatives. The second requires only one difference. The third uses \(\Sigma P_f=P_f\Sigma\), differencing kernels first and then roots. The fourth uses \(\sqrt n\,h(n+l)=1+O(d'/n)\) and \(\sqrt k\,h(n)=1+O(d'/n)\). Also \(h D_g S_f[\mathcal V]\) directly gains half an order.

If \(d'>n/256\), call the corresponding term of \(M_\rho\) the principal term, with cutoff \(\vartheta_{\rm L}((r+l)/n)\). The common term \(D_gP_f[\mathcal V]\) has already been subtracted. Use \(1,0\) to indicate whether the frequencies and cutoffs permit or exclude evaluation of an original endpoint or of the principal term, respectively. Put \(C_d=C(n+1+d')\) and \(C'_d=C(1+d')\). The first column lists the positive and negative endpoints in that order. The last two columns give bounds without and with the principal term, respectively.
\begingroup\setlength{\arraycolsep}{3pt}
\[
\begin{array}{c|c|c|cc}
 (+,-)&\text{active endpoint}&\text{principal term}&\text{without}&\text{with}\\\hline
 (1,1)&n\asymp n+l\asymp k\asymp k-l&|r+l|\le n/8&C_d&C_d\\
 (1,0)&n\asymp n+l\asymp k&|r+l|\le n/8&C_d&C_d\\
 (0,1)&n\asymp k-l\asymp k&|r+l|\le n/8&C_d&C_d\\
 (0,0)&\text{none}&|r+l|\le n/8&0&C'_d
\end{array}
\]
\endgroup
The bounds use admissible evaluations. Even if \(r+l=0\) and both original endpoints are inadmissible, the last cell still counts the subtracted principal term. Indeed, at the positive endpoint \(\chi\) gives \(n\asymp n+l\) and its \(\vartheta_{\rm L}\) gives \(n+l\asymp k\). At the negative endpoint \(\chi\) first gives \(k\asymp k-l\). Each invalid endpoint vanishes outside its own domain. The principal term uses no intermediate frequency and spatial differentiation costs at most \(|r|+|l|\). This proves the table. Since \(n\ge1,\ d'>n/256\),
\[
 n+1+d'\lesssim (1+d')^2 h,\ (1+d')^2\le(1+|r|)^2(1+|l|)^2 .
\]
The same bound holds in the small-shift table. At every nonzero evaluation replace \(W_f\) by \(C_R W_f(n)\). For a radial split \(i_1+i_2=i\) the field and matrix moments give \(\varepsilon^{i_1}\varepsilon^{i_2}\). Using \(hW_f(n)\le D'_f n^{2R}\), fix \(r,l\), sum over \(n,k=n+r+l\) in squares in \(H^R\), then take the two second moments above. For the \(Y_\rho\) term we need only \(|r|\le n/8\). Use \(W_f(n)\le D'_f n^{2R+1/2}\) to assign half an order to \(Y_\rho\), whose radial derivatives were bounded after its definition.
\end{proof}

\begin{proof}[Proof of Lemma~\ref{low:mother}]

By \(b_x+2\Re r_0=D_t\log J-5b_x/2\) and \(D_tK=\partial_xD_ty-b_x K\), the definition of \(S_f\) cancels the branch-changing terms, so
\[
 M_\rho=\left[J^{-1}K^{-5/2}e^{iqy}\mathsf E_\tau
   \left\{iq(D_ty) f-\frac{\partial_xD_ty}{K}(\partial_*+5/2)f\right\}(n/K)\right].
\]
Since \(D_ty\) starts at degree two, \(M_0=M'_0=0\).
At zero \(X_0=\mathcal U_{\tau,q}(-i\Omega_q f)\) and
\(X'_0=\mathcal J_q(f)\). Indeed \((V'_0)_{\tau,v}=(\mathcal V_2(g))_{\tau v}^\tau/\varepsilon\) acts on either endpoint of \(P_0\). The derivative of \(B\) gives the linear field at either endpoint of \(P_1+hS_1\), and the last summand of \(X_\rho\) gives it on the background slot. The factor \(\rho^{-1}\) in \(Y_\rho\) leaves one power of \(\rho\) at quadratic order. Lemma~\ref{shift:radial} with
\(i=2\) bounds the integral remainder, giving
\[
 X_1=M_1^{\rm full}+\mathcal U_{\tau,q}(-i\Omega_q f)
       +\mathcal J_q(f)+O(Q_*^4\varepsilon^2 D'_f),
\ M_1^{\rm full}=M_\rho|_{\rho=1}.
\]
In \(M_1^{\rm full}\) insert the expansion of \(D_t y\). Multiply the quadratic constant by \(P_0+P_1\) and the cubic velocity by the zeroth background term, with remainder \(O(Q_*^4\varepsilon^4D_f)\). Two spatial integrations by parts, at most two background differences and one frequency derivative suffice. The outer \(|q|\) is included in \(Q_*^4\). To restore \(\mathcal O_q(\dot f)\) take the zeroth and first background terms of \(P_{\dot f}\). The second difference requires two spatial integrations by parts and two background derivatives, hence only order four. The term \(h S_{\dot f}\) contains one background factor and contributes at most \(\varepsilon D'_{\dot f}\). This gives \eqref{low:identity}. Taking just one difference of \(X_\rho-M_\rho\), retaining only the quadratic constant times the zeroth background term in \(M_1^{\rm full}\) and estimating the entire first difference upon restoring \(\dot f\) by \(D_{\dot f}\) gives \eqref{low:rough}. At fixed amplitude \(K\) is bounded and carriers are comparable, so the original test involves only finitely many carriers. The absolute moments above or the analytic remainder bounds control internal field sums.
\end{proof}

\subsection{All quadratic field insertions in the homological equation}

\begin{proposition}\label{low:inv}
Suppose \(q\ne0\) and let \(f\) be supported in \(n\ge64q^2\). For \(B=\mathcal J_q(f)\) and \(B=[P_1(f)]\), Lemma~\ref{low:tri} applies with \(B_1=C_R D'_f\) and \(B_1=C_R D_f\) respectively. Thus both primitives cost at most \((1+q^2)^4\lesssim m_T^8\) when \(q=Q_T\). Bounds on primitive values and explicit coefficient derivatives require only four logarithmic test derivatives.
\end{proposition}

\begin{proof}
Write \(Y_{\tau,v}=(\mathcal V_2(g))_{\tau v}^{\tau}\). Let \(p_{\alpha\delta,j,\sigma}(n)\) be the coefficient in \(P_1(f)+hS_1(f)\) at matrix entry \((\alpha,\delta)\) corresponding to \(g_j^\sigma e^{i(q+l)x}\), where \(l=\sigma j\). More precisely,
\begin{align}
 \varepsilon^2\mathcal J_q(f)
 ={}&\sum_v\vartheta_{\rm L}(q/v) f(v)
 \big(Y_{\tau,v}\bar G_{\tau,v+q}+G_{\tau,v}\bar Y_{\tau,v+q}\big)
 \nonumber\\
 &-i\sum_{n,\alpha,\delta,j,\sigma}
 \vartheta_{\rm L}((q+l)/n)\,\phi\,p_{\alpha\delta,j,\sigma}(n)
 g_j^\sigma G_{\alpha,n}\bar G_{\delta,n+q+l} .\label{low:three}
\end{align}
Require all positive magnitudes to be admissible. The phase \(\phi\) in the second line is precisely that of Lemma~\ref{low:tri}. For \([P_1(f)]\) keep only the second-line diagonal \(p\) and remove \(-i\phi\).

Label the three actual slots. For a pair with momentum sum \(s>0\) in the first line, use \(Y_{\tau,s}\) and the remaining slot \((-s-q,-\tau)\) in incoming notation. For \(s<0\) use \(\bar Y_{\tau,-s}\) and the slot \((-s-q,\tau)\). Thus \(v=s\) or \(v=-s-q\), respectively. Test both \(v,v+q>0\) before using \(\vartheta_{\rm L}(q/v)\). Drop \(s=0\). The mixed field on the pair includes both orders. In the second line choose the background slot \((l,\sigma)\). The remaining labels must be \((n,\alpha),(-n-q-l,-\delta)\) with both magnitudes positive and the displayed momentum signs. Use the cutoff at this \(n\). There are at most three choices per line. Divide by the multiplicity factorials of the three actual slots only, keeping the weak factors frozen. All terms share the phase of the final triple.

\paragraph{Phase gap.}
In the first line, the root difference of the original carriers has magnitude at most \(|q|/\sqrt v\le1/8\). Splitting either endpoint produces a three-root increment of magnitude at least \(2-\sqrt2\). Indeed, among the two field inputs and their output, the largest magnitude is bounded by the sum of the other two. Thus the increment has magnitude at least \(\sqrt a+\sqrt b-\sqrt{a+b}\ge2-\sqrt2\), where \(a,b\) are the smaller magnitudes. Hence \(|\Phi|\ge2-\sqrt2-1/8\). The final three slots have total momentum \(-q\), with no zero-momentum assumption. In the second line \(|q+l|\le n/8,\ n\ge64q^2\) gives \(|l|\le9n/64\). On the same branch the root difference is at most \(1/8+3\sqrt{|l|}/8\), while across branches the high root sum minus the low root still exceeds \(\sqrt n\). Both sources have a fixed gap. Estimating the cross-branch primitive by the same-branch bound would lose a necessary gain in subsequent half-order field differentiation.

\paragraph{Partition by final slots.}
Each old carrier \(v\) or \(n\) is the magnitude of one actual slot or of a two-slot sum. The support condition gives \(64q^2\le2N\), hence \(N\ge32q^2\). Total momentum gives \(N\le2N_2+|q|\), hence \(N_2\ge31N/64\). When the two large momenta have opposite signs and the smallest slot is unique, denote the large positive momentum by \(n\) and the smallest slot by \(l\). The other momentum is \(-n-q-l\). Only when the large slots lie at separate original endpoints do we extract the common factor
\[
 \eta\big(n/(C M_l)\big),\ M_l=Q_*+|l|=1+q^2+|l|,
\]
Here \(\eta=0\) on \([0,1]\), \(\eta=1\) on \([2,\infty)\), and
\(C\ge2^{14}\) exceeds four times the single-high separation constants.
Keep both large inputs in one \(Y\) in the complement. Otherwise,
when \(N\gg Q_*+N_3\) the high momenta are opposite and the
small slot is unique. In the second line the test imposes
\(|l|\le9n/64,\ 7n/8\le n+q+l\le9n/8\), so the small slot
must be the background. In the first line the old positive
carrier is \(n+l\) or \(n\) according to the endpoint of insertion.

Use the same final labels and factor \(\eta\) for both paths.
Retain each old cutoff inside its own smooth test, extended by zero.
On the support of \(\eta\), the shifted carriers are positive and
comparable to \(n\). Thus these cutoffs and their logarithmic derivatives
obey the original bounds even when only one path contributes.
The high pair is unordered, so exchanging its magnitudes introduces
no jump. Treat \(1-\eta\) and ties at \(N_2=N_3\) by the first kernel
bound below, since \(N\lesssim_C Q_*+N_3\) there.

\paragraph{Uniform bound on the complement.}
Write \(M_3=Q_*+N_3\). The ordered kernel bound of Section~\ref{balanced:sec} gives \(|(\mathcal V_2)_{\rm ker}|\lesssim N\) at degree two. In the second line \(P_1\) uses at most one \(\partial_*\) and one \(|q|\), the low matrix of \(S_1\) costs at most \(N\), and \(|\phi|\lesssim\sqrt N\). Since \(n\le N,\ h(n)\le1,\ |q|\le N\), both lines for \(N\lesssim_C M_3\) are bounded by
\[
 C_R B_f N^{2R+2}\lesssim_R B_f M_3^4 N^{2R-2},
\ B_f=D'_f\ \text{or}\ D_f .
\]
If both large slots enter \(Y\) or \(\bar Y\), the other endpoint is the third slot, hence \(v\le |q|+N_3\). The two inputs of the quadratic field may be arbitrarily large compared with \(M_3\). It suffices to bound
\[
 M_3^{2R+1/2}N
 = N^{2R-2}M_3^{7/2}(M_3/N)^{2R-3}
 \lesssim_R N^{2R-2}M_3^4 .
\]
In fact two of the three signed momenta have the same sign, so \(2N_3\le N+|q|\). Since \(q\ne0\) and \(N\ge32q^2\), we have \(Q_*\le N/16\) and \(M_3\le37N/64\). The first kernel bound of Lemma~\ref{low:tri} therefore applies after the merger. Its trilinear bound sums the three final slots, independently of the frequencies inside any further field insertion.

\paragraph{Full coefficient for separate endpoints.}
Fix a low slot \((j,\sigma)\) and let \(\chi_j^0,b_j^0,\lambda_j^0\) denote its ordinary exponential coefficients in \(K_1,b_1,\lambda_1\) respectively. By the linear rotation, \(W_t^{(1)}=-V_x\) and \(\lambda_1=-K_1/2\),
\[
 \chi_j^0=(4\pi)^{-1/2},\ \sigma\sqrt{|l|}\chi_j^0=l b_j^0,\ \lambda_j^0=-\chi_j^0/2 .
\]
Let \(R^+\) extract this label from \(\mathsf R_1\) and \(R^-\) the same label from \(\overline{\mathsf R}_1\). By \((q_0)_1=-3V_x^{(1)}-\bar V_x^{(1)}\),
\[
 R^\pm_{\beta\gamma}
 =-\frac{il b_j^0}{2}\big(1+\beta\gamma(2\pm\operatorname{sgn}l)\big),
\ R^+_{\tau\tau}+R^-_{\tau\tau}=-3il b_j^0.
\]
Set \(d=q+l,\ k=n+d\). Write \(B^+_{\tau\alpha}(n)\) for the mixed coefficient in \(Y_{\tau,n+l}\) of the low label and \(G_{\alpha,n}\), and \(B^-_{\tau\delta}(k)\) for that in \(\bar Y_{\tau,k-l}\) of this label and \(\bar G_{\delta,k}\). The matrix with one high input gives
\[
\begin{aligned}
 &B^+_{\tau\alpha}(n)= -i\mathbf1_{\tau=\alpha}(n b_j^0+\tau\sqrt n\,\lambda_j^0)
      +R^+_{\tau\alpha}+O(|l|^2 h),\\
 &B^-_{\tau\delta}(k)= i\mathbf1_{\tau=\delta}(k b_j^0+\tau\sqrt k\,\lambda_j^0)
      +R^-_{\tau\delta}+O(|l|^2 h).
\end{aligned}
\]
Here is the coefficient calculation, including the shifts in the inner multipliers. Keep \(l\) fixed and take \(\iota=1\) on the positive carrier and \(\iota=-1\) on its negative partner. Set
\[
 r_0=(1+\iota\operatorname{sgn}l)/2,\ z_0=-i\iota,\ m=\iota l,\ c_0=\chi_j^0,\ B_1=il b_j^0 .
\]
The local \(J\) and its conjugate have variations \(r_0 c_0,(1-r_0)c_0\) with time derivatives \(-r_0 B_1,-(1-r_0)B_1\). By \eqref{balanced:data},
\[
 \begin{aligned}
 &C_1=(2r_0-1)c_0,\ A_1=(2r_0-1/2)c_0,\ E_1=-A_1,\\
 &D_1=-2r_0c_0,\ (A_t)_1=(1/2-2r_0)B_1,\ C_1+E_1=A_1+D_1=\lambda_j^0 .
\end{aligned}
\]
Take \((x,\gamma)=(n,\alpha)\) for \(\iota=1\) and
\((x,\gamma)=(k,\delta)\) for \(\iota=-1\). Put
\(w=\sqrt{1+m/x}-1\). Let \(L^{[1]}\) denote the coefficient of this
low label in \eqref{balanced:matrix}, conjugating the matrix on the
positive carrier and keeping the signed low frequency \(l\) fixed.
In \(L_{12}\) a mark on \(C\) passes through \(R_1\), while one on
\(E\) passes through \(R_1R_-=R_+\). In \(L_{22}-A_tE\) the mark
must fall on \(b\) or \(B\), since both vanish at zero. Thus
\[
\begin{aligned}
 &L_{11}^{[1]}=z_0(x+m)b_j^0,\ L_{12}^{[1]}=z_0\sqrt{x}\big[(1+m/x)C_1+(1+w)E_1\big],\\
 &L_{21}^{[1]}=z_0\sqrt{x}\big[A_1+(1+w)D_1\big],\ L_{22}^{[1]}=(A_t)_1+z_0x(1+w)b_j^0-(1+w)B_1 .
\end{aligned}
\]
The input and output rotations give
\[
 B^\iota_{\tau\gamma}(x)
 =\tfrac12\big(L_{11}^{[1]}+\gamma L_{12}^{[1]}
                    +\tau L_{21}^{[1]}+\tau\gamma L_{22}^{[1]}\big).
\]
The order-zero contribution is
\[
 \tfrac12\big[z_0 m b_j^0+\tau\gamma((A_t)_1+z_0m b_j^0/2-B_1)\big]
 =-\tfrac12 il b_j^0\big(1+\tau\gamma(2+\iota\operatorname{sgn}l)\big).
\]
Using \(xw-m/2=-xw^2/2\), the remaining error is exactly
\[
 \frac{z_0\sqrt x}{2}\{\gamma[(m/x)C_1+wE_1]+\tau wD_1\}
 -\frac{\tau\gamma}{2}\{z_0 x b_j^0 w^2/2+w B_1\}.
\]
Since \(|w|+x|w'|\lesssim |l|/x\) for \(x\ge512|l|\), both the error and its logarithmic derivative are \(O(|l|^2/\sqrt x)\). On the second path \(n\partial_n=(n/k)k\partial_k\) and \(k\asymp n\) on the common support.

For comparison let \(B^{\iota,\mathrm{par}}_{\tau\gamma}\) be the same
coefficient of \eqref{balanced:P} and its conjugate. For \(x\ge512|l|\)
the cutoff equals one on the low coefficient and high input, since
\(|l|/|\iota x+l/2|\le2/1023\). With the roles reversed the ratio
is at least \(512/257\), so the cutoff vanishes. The transport term
contributes \(z_0xb_j^0\) to each diagonal entry, and
\(-T_{b_\alpha}\) contributes \(z_0mb_j^0=-B_1\) to the first.
The term of order \(-1/2\) contributes
\[
 -\frac{il}{2\sqrt{x}}\big\{\gamma(C_1+E_1/2)+\tau D_1/2\big\}.
\]
Consequently, using \(w-m/(2x)=-w^2/2\),
\[
 B^\iota_{\tau\gamma}-B^{\iota,\mathrm{par}}_{\tau\gamma}
 =-\frac{z_0\sqrt{x}\,w^2}{4}(\gamma E_1+\tau D_1)
  -\frac{\tau\gamma}{2}\big(z_0 x b_j^0 w^2/2+w B_1\big)
 =O(|l|^2/x).
\]
The same bound holds after applying \(x\partial_x\), by the estimate
on \(w\) above and \(|b_j^0|=c_0/\sqrt{|l|}\).
For \(\iota=\sigma=\tau=\gamma=l=1\) the imaginary part is
\(c_0(-7\sqrt x\,w^2/8+xw^2/4-w/2)<0\) since \(xw^2=w/(2+w)\).
Thus the order \(-1\) error must be retained.

Using \(J_1=-K_1/2\) and \((y-x)_1=\partial_x^{-1}K_1\), at the only nonzero diagonal entry we obtain
\[
 p_{\tau\tau,j,\sigma}=\chi_j^0[(q/l-2)f-\partial_* f].
\]
Off the diagonal,
\[
 p_{\alpha\delta,j,\sigma}=
 \frac{h f}{i(\alpha-\delta)}
   (\mathbf1_{\delta=\tau}R^+_{\tau\alpha}
    +\mathbf1_{\alpha=\tau}R^-_{\tau\delta}).
\]
On the support of the common cutoff, all shift cutoffs in \eqref{low:three} equal one. Apart from the common \(\eta\) the sum is exactly
\begin{equation}\label{low:pair}
 \mathbf1_{\delta=\tau} f(n+l)B^+_{\tau\alpha}(n)
 +\mathbf1_{\alpha=\tau} f(n)B^-_{\tau\delta}(k)
 -i\phi\,p_{\alpha\delta,j,\sigma}(n) .
\end{equation}
Put \(\varpi=\sigma\sqrt{|l|}\), \(f_+=f(n+l)\) and \(f_0=f(n)\).
The product of the two indicators in \eqref{low:pair} selects
\((\tau,\tau)\), their complements together select the zero entry
\((-\tau,-\tau)\), and their difference is nonzero precisely across
branches. In the first case extract \(f_0+l\partial_* f_0/n\)
from \(f_+\) in transport and \(f_0\) in the order-zero term.
The root terms combine into
\[
 -i\tau\lambda_j^0\{\sqrt n(f_+-f_0)
                  +(\sqrt n-\sqrt k)f_0\}.
\]
They are \(O((|l|+|d|)hW_f(n))\). Using \(\varpi\chi_j^0=l b_j^0\)
and \(R^+_{\tau\tau}+R^-_{\tau\tau}=-3il b_j^0\), the terms of
order zero sum to
\[
 -ib_j^0(l\partial_* f-df)-3il b_j^0 f
        -il b_j^0[(q/l-2)f-\partial_*f]=0 .
\]
The other diagonal entry vanishes. Across branches set \(R_+^0=\mathbf1_{\delta=\tau}R^+_{\tau\alpha}\), \(R_-^0=\mathbf1_{\alpha=\tau}R^-_{\tau\delta}\) locally and \(r_d=\sqrt{n+d}-\sqrt n\). Recall that the half-order factor in \(p\) is \(h=n^{-1/2}\) at the unshifted carrier, so \(h\sqrt n=1\). As \(\phi=(\alpha-\delta)\sqrt n+\varpi-\delta r_d\), the cancellation is exact,
\[
 R_+^0 f_+ +R_-^0f_0-i\phi\,p_{\alpha\delta,j,\sigma}
 =R_+^0(f_+-f_0)
 -\frac{h(\varpi-\delta r_d)}{\alpha-\delta}(R_+^0+R_-^0)f_0 .
\]
Here \(|R_\pm^0|\lesssim\sqrt{|l|}\). The first term on the right and its first logarithmic derivative are bounded by \(C_R |l|^2 W_f(n)/n\). The second gives the last row below. The bounds include one logarithmic derivative and must be multiplied by \(W_f(n)\).
\begingroup\setlength{\arraycolsep}{3pt}
\[
\begin{array}{c|l}
 \text{source}&\text{bound}\\\hline
 \text{second-order transport error}& C |l|^2/n\\
 \text{same-branch half-order kernel and root differences}& C(|l|+|d|)h\\
 \text{order-zero matrix shift and field error}& C |l|^2(1/n+h)\\
 \text{root difference in same-branch test}& C |d|(1+|q|/|l|)h\\
 \text{cross-branch test error}& C |l|(\sqrt{|l|}+|d|h)h
\end{array}
\]
\endgroup
For instance the first row uses \(n l^2\int_0^1(1-t) f''(n+tl)\,dt\) and its logarithmic derivative. Along the segment the envelope is comparable to \(W_f(n)\) even if only one endpoint meets the test support. The remaining rows follow from the two root differences and matrix value bounds above. Since \(l\ne0\), we have \(|d|\le |q|+|l|\le M_l\) and \(1+|q|/|l|\le 1+|q|\le M_l\). Thus the total loss is at most \(C_R M_l^2 h\). Multiplication by \(W_f\) gives the second kernel bound of Lemma~\ref{low:tri}. For \([P_1(f)]\) alone use \(p_{\tau\tau,j,\sigma}\) and \(W_f(n)\le D_f n^{2R}\) directly. The common multiplier \(\eta\) has bounded logarithmic derivative and preserves both conclusions.

The two differentiations use different phases. In \eqref{low:pair}
one divides the sum for a fixed final triple by its common \(i\phi\).
When differentiating this primitive, fix also the field shift \(r\)
and the new pair \(n,k=n+d+r\). The old pairs \((n+r,k)\) and
\((n,k-r)\) have the same displacement \(d\), but their phases are
\(\phi(n+r)\) and \(\phi(n)\). Thus the transport difference acts on
the entire quotient \(a^\circ\), including its cutoff. A nonpositive
old frequency gives zero before evaluation. With the two low lists
fixed, swapping the receiving end preserves the marked multiplicity.
Use one logarithmic derivative for transport, the difference of roots
on a common branch and \eqref{low:off} across branches, also when
\(d=0\). The first kernel bound takes two \(H^{R-1}\) inputs directly.
This gives the hypotheses of Lemma~\ref{low:tri} with \(C_R D'_f\)
for \(\mathcal J_q(f)\) and \(C_R D_f\) for \([P_1(f)]\).

\end{proof}

\subsection{Closing the two shifts from the full derivative}

\begin{proof}[Proof of Proposition~\ref{low:main}]
For a multiset \(B\) write \(D_B=D_{\alpha_B}\),
\(\nu_B=\nu_{\alpha_B}\) and likewise for \(\Psi_B\) below.
Since all angles in the calculation have length at most eight,
Section~\ref{actions:angle} gives \(|D_{\alpha,j}|\lesssim |j|^3\).
The weak equation gives

\[
 \dot z=X_{H_2}+\varepsilon^2X_{Z_4}+\varepsilon^3 e,\ \|z\|_s+\|e\|_s\lesssim1,\ \|\dot I\|_{\ell^1_3}\lesssim\varepsilon^3 .
\]
Thus \(|\nu_\alpha|\lesssim1+|Q_\alpha|\) and \(|D_\alpha(\dot I)|\lesssim\varepsilon^3\). On \(n\le4A,\ 0<|q|\le n/4,\ q=Q_\alpha\) put \(\Psi_\alpha=\Omega_q+\varepsilon^2D_\alpha(I)\). The root difference has magnitude at least \(|q|/(3\sqrt n)\) and detuning at most \(2\sqrt{a_0}D_{\max}/\sqrt n\), allowing division on a slightly larger neighborhood of the support. For fixed \(j\le12\),
\begin{equation}\label{low:inv-time}
 |\partial_*^j\Psi_\alpha^{-1}|\lesssim\sqrt n/|q|,\ |\partial_*^j(\dot\Psi_\alpha/\Psi_\alpha)|
 \lesssim\varepsilon^5\sqrt n/|q|\lesssim\varepsilon^3 .
\end{equation}
Write the root difference as \(-\tau q/(\sqrt n+\sqrt{n+q})\) and keep \(q\) fixed in \(\partial_*\). More precisely, on the enlarged region \(n<5A,\ 0<|q|<n/3\) we still have
\[
 |\Psi_\alpha|\ge
  \left(\tfrac13-\sqrt{5a_0}D_{\max}\right)|q|/\sqrt n
  \ge |q|/(4\sqrt n).
\]
For \(u=q/n\) let \(F(u)=(1+\sqrt{1+u})^{-1}\). For each \(j\ge1\),
\[
 \partial_*^j\Omega_q=-\tau q\,n^{-1/2}
    (-\tfrac12-u\partial_u)^j F(u),\ \partial_*^j(\Psi_\alpha^{-1})=-\Psi_\alpha^{-1}\sum_{a=1}^j\binom ja
        (\partial_*^a\Omega_q)\,\partial_*^{j-a}(\Psi_\alpha^{-1}).
\]
The factors involving \(F\) are bounded on \(|u|\le1/3\). The second identity follows by differentiating \(\Psi_\alpha\Psi_\alpha^{-1}=1\), since the detuning is independent of \(n\). Induction gives the first bound in \eqref{low:inv-time}. Multiplication by \(\dot\Psi_\alpha=\varepsilon^2 D_\alpha(\dot I)=O(\varepsilon^5)\) gives the second.

Divide first on this open set, then extend the numerator with all original cutoffs and the quotient by zero elsewhere. For the second shift below let \(q_a\) denote the new total shift, and take a smooth cutoff \(\chi_{\rm sh}\) equal to one on \([-1/8,1/8]\) and supported in \([-1/4,1/4]\). Apply \(\chi_{\rm sh}(q_a/n)\) to this total shift. Even if \(q_a\) differs from \(Q_T\), both divisions require only an open neighborhood of the intersection of the original supports. When \(\mathcal O_q\) evaluates at \(n/K\), apply the argument to the actual test variable. We neither impose the carrier bound \(4A\) directly on \(Kn\) nor evaluate undefined roots in the zero extension.

\paragraph{First shift.}
Take \(q=Q_T\) and set
\[
 f_T=\frac{\varepsilon^3 Z_T F_{T,\tau}}{i\Psi_T},\ E_T=\dot f_T+i\varepsilon^2\nu_T f_T,\ d_T=D_T(I).
\]
Let \(W_T^+\) be \(|Z_T|\) plus the sum of nonnegative products obtained by replacing the absolute value in one weak slot at a time by \(|e_j|\). The vanishing low root sum gives \(|\dot Z_T+i\varepsilon^2\nu_T Z_T|\le\varepsilon^3 W_T^+\). Insert the kernel of Lemma~\ref{shift:transfer} into the first test. On the original support, for \(0\le j\le 10\),
\[
 n^{-2R}|\partial_*^j f_T(n)|
   \lesssim \varepsilon^3 |Z_T|m_T^{804}\frac{\sqrt n}{|Q_T|}
   \lesssim |Z_T|m_T^{804}\min(\varepsilon^3\sqrt n,\varepsilon).
\]
The first bound uses a single scale for all derivatives of \(\Psi_T^{-1}\) and the second uses \(n\le4A\). Both envelopes follow from these estimates. Differentiating the old denominator in \(E_T\) gains \(\varepsilon^5 \sqrt n/|Q_T|\lesssim \varepsilon^3\), while the numerator uses the preceding phase-corrected derivative bound. Suppressing the common factor \(C m_T^{810}W_T^+\), with frequency derivatives through order ten, we obtain
\[
 \begin{array}{c|cc}
 &D&D'\\\hline
 f_T&\varepsilon&\varepsilon^3\\
 \dot f_T&\varepsilon^3&\varepsilon^5\\
 E_T&\varepsilon^4&\varepsilon^6
 \end{array}
\]
In the first row \(|Z_T|\) may replace \(W_T^+\). The exponent \(810\) includes the extra \(|\nu_T|\lesssim1+m_T\) in the second row, with \(804+1\le810\). The bound in the second row does not suffice for the third. We avoid bounding all low triples by \(L^{804}\) in advance. Indeed, for any \(b\le s-1\) assign \(m_T^b\) to a largest slot to obtain
\[
 \sum_T m_T^b W_T^+\lesssim
 \big(\|z\|_{\ell^1_{s-1}}+\|e\|_{\ell^1_{s-1}}\big)^3 .
\]
Thus no further amplitude condition involving powers of \(L\) is needed.

Define the first low-frequency correction by
\begin{equation}\label{low:first}
 \mathcal C_{\rm L}=\Re\sum_{\tau,T}\Big(
 \mathcal O_q(f_T)+
 \mathscr I_3\{\mathcal J_q(f_T)-i\varepsilon^2 d_T[P_1(f_T)]\}\Big).
\end{equation}
In \eqref{low:identity} we have \([P_1(\dot f_T+iq\varepsilon^2 M f_T)]=[P_1(E_T)]-i\varepsilon^2 d_T[P_1(f_T)]\). The linear derivative of the primitives cancels the last term together with \(\mathcal J_q(f_T)\) exactly.

To check the two terms separately set \(B_J=\mathcal J_q(f_T)\), \(B_D=-i\varepsilon^2d_T[P_1(f_T)]\) and \(K_J=D'_{f_T},\ K_D=\varepsilon^2|d_T|D_{f_T}\). Proposition~\ref{low:inv} and Lemma~\ref{low:tri} give \(\delta_1\mathscr I_3 B_\iota=-B_\iota\) for each \(\iota=J,D\). Let \(\partial_t^{\rm ext}\) act only on frozen parameters. The table bounds absolute values, suppressing \(C_R Q_*^4\).
\[
\begin{array}{c|c|c|l}
 \iota&\mathscr I_3 B_\iota&\delta_{\rm nl}\mathscr I_3 B_\iota&
       \partial_t^{\rm ext}\mathscr I_3 B_\iota\\\hline
 J&\varepsilon K_J&\varepsilon^2 K_J&\varepsilon D'_{\dot f_T}\\
 D&\varepsilon K_D&\varepsilon^2 K_D&
      \varepsilon^3(|d_T|D_{\dot f_T}+|\dot d_T|D_{f_T})
\end{array}
\]
In the first row apply \eqref{low:pair} before taking the primitive to gain \(D'_{f_T}\). The second uses only diagonal entries and retains the outer factor \(\varepsilon^2d_T\). For nonlinear derivatives both rows repeat the endpoint pairing of Lemma~\ref{low:tri}. The first pairing with one frequency derivative on the error uses at most three test derivatives. The second uses only that already estimated first derivative. Explicit differentiation involves no further frequency difference, so four derivatives of \(\dot f_T\) suffice in both rows. Adding both derivative errors and the remainder of the original symbol and suppressing the common \(C_R Q_*^4\), leaves
\[
\begin{aligned}
 &\varepsilon^2D'_{f_T}+\varepsilon^4D_{f_T}
 +\varepsilon^2D_{\dot f_T}+\varepsilon D'_{\dot f_T}
 +\varepsilon D_{E_T}
\\
 &\ \ {}+\varepsilon^2\big(D'_{f_T}+\varepsilon^2|d_T|D_{f_T}\big)
 +\varepsilon\big(D'_{\dot f_T}
       +\varepsilon^2|d_T|D_{\dot f_T}
       +\varepsilon^2|\dot d_T|D_{f_T}\big).
\end{aligned}
\]
The first five terms come from differentiation of the original symbol and from \([P_1(E_T)]\). The last two groups come from differentiating the primitives with respect to the three actual slots and to the frozen coefficients, respectively. The table bounds each term by \(C\varepsilon^5 m_T^{818}W_T^+\) since \(Q_*^4=(1+q^2)^4\lesssim m_T^8\) and \(810+8=818\). Controlling weak inputs and \(e\) in \(\ell^1_{s-1}\) gives total \(O(\varepsilon^5)\). Likewise \(\mathcal C_{\rm L}=O(\varepsilon)\). Thus
\[
 \dot{\mathcal C_{\rm L}}=
 \Re\sum_{\tau,T}\mathcal U_{\tau,q}(\mathcal D_q f_T)
 +\Re\sum_{\tau,T,S}\mathcal U_{\tau,Q_T+Q_S}(C_{f_T,S})
 +O(\varepsilon^5).
\]
The only shift cutoff in the second term uses \(Q_T+Q_S\). Neither of \(T,S\) receives a separate \(\vartheta_{\rm L}\) before multiplication.

\paragraph{Terms remaining after removal of the quintic source.}
Adding the first source of \eqref{low:in} gives the termwise identity
\[
 \mathcal D_q f_T+\varepsilon^3 Z_T F_{T,\tau}
 =\frac{\varepsilon^3 F_{T,\tau}}{i\Psi_T}
       (\dot Z_T+i\varepsilon^2\nu_T Z_T)
   -\frac{\varepsilon^2 D_T(\dot I)}{\Psi_T}\,f_T.
\]
In each weak slot of the first term replace the phase-corrected derivative by \(\varepsilon^3 X_{Z_{5,L}}\) with error in \(H^s\) of size \(O(\varepsilon^4)\). In the second take \(\dot I=\varepsilon^3 G_{5,L}+O_{\ell^1_3}(\varepsilon^4)\). Here \(Z_{5,L}\) keeps terms with all five magnitudes at most \(L\), and \(G_{5,L}=\mathrm d I[X_{Z_{5,L}}]\). Both estimates follow from \eqref{actions:tail} with tail \(\varepsilon^3 L^{-40000}\) and the fourth-order error in the weak equation. For the first error take a new input in the unit ball of \(H^s\) in each slot in turn. After division by \(n^{2R}m_T^{804}\) the kernel is bounded by \(C\varepsilon^7\sqrt n/|Q_T|\). Denote the second error by \(E_I\). Its full contribution is
\[
 -\frac{\varepsilon^5 Z_T F_{T,\tau}D_T(E_I)}{i\Psi_T^2},
\ \left|\frac{\varepsilon^5D_T(E_I)}{\Psi_T^2}\right|
 \lesssim\varepsilon^9 \frac{n}{|Q_T|^2}
 \le 4a_0\varepsilon^5 .
\]
Here we use \(|D_T(E_I)|\lesssim\|E_I\|_{\ell^1_3}\) and retain both old inverse factors. The preceding bound also gives, by \(n\le4A\), an error \(O(\varepsilon^5)\). Sum first in squares over the original carriers and then use the absolute moment of the low modes with weight \(m_T^{804}\). Both errors are uniformly \(O(\varepsilon^5)\) on the closed interval and will not be differentiated again.

Let \(Y=c_Y Z_Y\) be a term of \(Z_{5,L}\) with net angle \(\alpha_Y\). The complexified Hamiltonian field satisfies \(DI[X_Y]=i\alpha_Y c_Y Z_Y\). Index contributions on each branch by \(a\). The table gives the tests \(B_a\) for all nonzero shifts, listing the kernel exponent of the largest magnitude last.
\[
\begin{array}{c|c|c|r}
 B_a&\alpha_a&q_a&\text{power}\\\hline
 \varepsilon^4 Z_{V_0} F^{(6)}_{V_0,\tau}&\alpha_{V_0}&Q_{V_0}&4006\\
 \varepsilon^6 F_{T,\tau} DZ_T[X_Y]/(i\Psi_T)&\alpha_T+\alpha_Y&Q_T&932\\
 -i\varepsilon^5 D_T(\alpha_Y)c_Y Z_Y f_T/\Psi_T&
       \alpha_T+\alpha_Y&Q_T&935\\
 C_{f_T,S}\ (Q_T+Q_S\ne0)&\alpha_T+\alpha_S&Q_T+Q_S&955
\end{array}
\]
All rows have zero low root sum. To identify the ordinary coefficients, let \(t_j^\pm,y_j^\pm\) count the two signs at physical mode \(j\) in \(T,Y\) and put \(\kappa_j=t_j^+y_j^- -t_j^-y_j^+\). Write \(Z^{(j)}\) for \(Z_T Z_Y\) with one pair \(z_j,\bar z_j\) deleted, omitting impossible deletions. Differentiating a positive or negative slot gives \(-i\) or \(i\) times the opposite Hamiltonian derivative. Thus \(DZ_T[X_Y]=-ic_Y\sum_j\kappa_j Z^{(j)}\). The two action derivatives instead combine to \(i\alpha_Y c_Y Z_Y\). Hence rows two and three are respectively
\[
 -\frac{\varepsilon^6 c_Y F_{T,\tau}}{\Psi_T}\sum_j\kappa_j Z^{(j)},\
 -\frac{\varepsilon^8 c_Y F_{T,\tau}}{\Psi_T^2}D_T(\alpha_Y) Z_T Z_Y .
\]
The latter removes no pair. Row one already includes all descents through \(E_5\) and those bypassing it. In row four \(T\) carries the old denominator and \(S\) the velocity. Reversing their roles gives the other ordering when distinct. We handle zero total shift below.

The reciprocal here is \(\Psi^{-1}=(\Omega+\varepsilon^2D)^{-1}\), controlled by the carrier root difference. Pure action reciprocals are estimated separately by the smallest magnitude of the net angle. Write \(H_q=\sqrt n/|q|\). The next table bounds the test coefficients in the same row order, suppressing \(n^{2R}\), the previous low powers and all weak inputs. The old shift is \(q=Q_T\).
\begingroup\setlength{\arraycolsep}{3pt}
\[
\begin{array}{c|c|c|c}
 &\text{old inverses}&
 \text{through nine log derivatives}&\text{time derivative factor}\\\hline
 1&0&\varepsilon^4&0\\
 2&1&\varepsilon^6 H_q&O(\varepsilon^5 H_q)\\
 3&2&\varepsilon^8 H_q^2&O(2\varepsilon^5 H_q)\\
 4&1&\varepsilon^6 H_q&O(\varepsilon^5 H_q)
\end{array}
\]
\endgroup
In row three the prefactor of order three multiplies the derivative of the shift, of order \(2+3\) in amplitude. The two inverse factors thus require \(\varepsilon^8 n/|q|^2\lesssim\varepsilon^4\). In row four \(\partial_*\) acts on all of \(f_T\) including both cutoffs and the old denominator. Although \(\partial_*\Psi_T^{-1}=-(\partial_*\Omega_q)\Psi_T^{-2}\), every positive-order derivative of the root difference is \(O(H_q^{-1})\), so a single factor \(H_q\) suffices. In general, taking \(p\) old inverse factors with \(a\) logarithmic derivatives and \(e\) time derivatives, \(e=0,1\), gives terms of the form
\[
 C\Psi_T^{-p-j-e}
    \big(\varepsilon^2D_T(\dot I)\big)^e
    \prod_{\lambda=1}^j \partial_*^{r_\lambda}\Omega_q,
\ r_\lambda\ge1,\ \sum_{\lambda=1}^j r_\lambda=a .
\]
The empty product corresponds to \(a=j=0\). The total bound is \(C H_q^p(\varepsilon^5H_q)^e\). This gives the cost of time differentiation of \(\partial_* f_T\) in row four and accounts for the product rule on two identical inverse factors in row three. On the old support all last-column entries are \(O(\varepsilon^3)\). Low powers in rows two and three come from \(804+128\) and \(804+128+3\) respectively, with the final three powers due to \(|D_T(\alpha_Y)|\lesssim m_Y^3\). Row four allows exponent \(955\) for \(m_T^{804}\), \(m_S^{100}\) and one shift together. Indeed \(|Q_T|+|Q_S|\le6\max(m_T,m_S)\), so \(804+100+1=905\) suffices here.

Let \(m_a\) denote the largest magnitude among original labels and put
\[
 b_a=\|B_a\|_{[9]}+
       \varepsilon^{-3}\|\dot B_a+i\varepsilon^2\nu_{\alpha_a}B_a\|_{[4]}.
\]
Only the leftmost ninth moment below is needed for summation. We include a stronger estimate for comparison with other regularity bounds,
\begin{equation}\label{low:ba}
 \sum_a(1+|q_a|)^9 b_a
 \lesssim \sum_a m_a^{44768} b_a\lesssim\varepsilon^4 .
\end{equation}

To exhibit time dependence, for any factor with net angle \(\alpha\) write \(\nabla_\alpha=\partial_t+i\varepsilon^2\nu_\alpha\). Since \(\nu_{\alpha+\beta}=\nu_\alpha+\nu_\beta\),
\[
 \nabla_{\alpha+\beta}(fg)=(\nabla_\alpha f)g+f\nabla_\beta g,
\ [\nabla_\alpha,\partial_*]=0 .
\]
These identities involve only first derivatives and require no time derivative of \(\nu_\alpha\). In each row the product of all weak slots has zero linear root sum. The remaining action of \(\nabla_\alpha\) is precisely the sum replacing one slot at a time by \(\varepsilon^3e\) or its conjugate. The two ends of a removed internal edge contribute zero total net angle and root sum. All cutoffs and \(F_{T,\tau},F^{(6)}_{V_0,\tau},v_S,c_Y,D_T(\alpha_Y)\) are time independent. The old reciprocal has zero angle, so by \eqref{low:inv-time},
\[
 \partial_t\Psi_T^{-p}=-p\varepsilon^2 D_T(\dot I)\Psi_T^{-p-1},
\ p=1,2 .
\]
In row four set \(\mathcal A_S=q-Q_S(\partial_*+5/2)\). Then exactly
\[
 \nabla_{\alpha_T+\alpha_S} C_{f_T,S}
  =i\varepsilon^3v_S
       \big((\nabla_{\alpha_S} Z_S)\mathcal A_S f_T
                    +Z_S\mathcal A_S E_T\big).
\]
Here \(E_T\) already includes the time derivative of the old denominator. Thus the phase-corrected derivatives in all four rows gain \(\varepsilon^3\) relative to the respective row bounds, using at most ten frequency derivatives of \(F_{T,\tau}\). This relative gain concerns coefficient envelopes. Take absolute values of weak products and add the terms replacing successive slots by \(|e_j|\), without dividing by possibly vanishing inputs.

\paragraph{External slots and summation.}
Let \(m_{\rm out}\) denote the largest magnitude among final weak factors, retaining neutral pairs and the slot replaced by \(e\) under phase-corrected differentiation. The table gives the weight exponents required in \eqref{low:ba} and the margin relative to \(s-1=99485\).
\[
\begin{array}{c|c|c|r|r}
 &\text{external slots}&m_a\text{\,bound}&44768+\text{kernel power}&\text{margin}\\\hline
 1& V_0\ (4)&m_{\rm out}&48774&50711\\
 2& T\text{\,two left},\ Y\text{\,four left}&4m_{\rm out}&45700&53785\\
 3& T,Y\ (8)&m_{\rm out}&45703&53782\\
 4& T,S\ (6)&m_{\rm out}&45723&53762
\end{array}
\]
The first row has no internal edge. The two removed slots in row two are conjugates and contribute zero total net angle, momentum and root sum. The quintic Hamiltonian field output momentum is the sum of its four input momenta. Together with the field sign this recovers the removed slot, so even removal of the original largest slot leaves no free sum. In row three \(D_T(\alpha_Y)\) is a number computed from two lists of labels and removes no slot. Row four imposes only a nonzero final shift without contraction. Thus given the final external labels, each row admits only boundedly many choices of slots, signs and permutations. Assign the tabulated weight to a largest external slot and sum every input including one replacement in \(\ell^1_{s-1}\). Since \(z,e\in H^s\) this is uniform in \(L\) and all internal frequency limits, proving \eqref{low:ba}.

\paragraph{Nonzero total shift.}
Using the cutoff \(\chi_{\rm sh}\) fixed above, set
\[
 F_a=\frac{\chi_{\rm sh}(q_a/n) B_a}{i\Psi_{\alpha_a}} .
\]
By \eqref{low:inv-time}, \(D_{F_a}\lesssim\varepsilon^{-2}b_a\), \(D'_{F_a}\lesssim b_a\) and
\[
 \|\mathcal D_{q_a} F_a+\chi_{\rm sh} B_a\|_{[4]}
 =\|\dot F_a+i\varepsilon^2\nu_{\alpha_a}F_a\|_{[4]}
 \lesssim\varepsilon b_a,\ \|\dot F_a\|_{[4]}\lesssim(1+|q_a|)b_a .
\]
Indeed \(\nabla_{\alpha_a}\) applied to \(B_a\) gives the fourth-order bound \(\varepsilon^3 b_a\) and acting on the new reciprocal gains the relative factor \(\varepsilon^5 H_{q_a}\lesssim\varepsilon^3\). For instance row three adds one new reciprocal to the old square. Omitting weak products, low powers and \(n^{2R}\), differentiation of all inverse factors contributes at most
\[
 C\varepsilon^8 H_q^2 H_{q_a}
      \big(2\varepsilon^5 H_q+\varepsilon^5 H_{q_a}\big)
 \lesssim_{a_0}\varepsilon^5 .
\]
Even for identical shifts the old and new detunings use the respective angles \(\alpha_T,\alpha_T+\alpha_Y\). Here \(H_{q'},H_q\le 2\sqrt{a_0}\varepsilon^{-2}\) on the old support whenever \(q'=q_a\ne0\). In general the new reciprocal has magnitude at most \(C\varepsilon^{-2}\), giving \(C\varepsilon b_a\) in total. This includes differentiation of the old square and of the new denominator without differentiating a weak equation remainder twice. Only at the end, in \(\mathcal U_{\tau,q_a}\), use \(\vartheta_{\rm L}(q_a/n)\chi_{\rm sh}(q_a/n)=\vartheta_{\rm L}(q_a/n)\) since the first cutoff is supported in the closed interval where the second equals one. This identity concerns only the new total shift. Before combination a large old shift can yield a small total shift, so the cancellation cannot be applied to individual old factors. Since \(|q_a|\le8m_a\), formula \eqref{low:rough} bounds each source plus the derivative of its correction \(\mathcal O_{q_a}(F_a)\) by \(C\varepsilon(1+|q_a|)^9 b_a\). The required ninth moment is exactly the first term of \eqref{low:ba}. The total error is \(O(\varepsilon^5)\) and the corrections sum to \(O(\varepsilon^2)\) in value.

\paragraph{Zero total shift.}
The only remaining contribution comes from \(C_{f_T,S}\) with \(q=Q_T=-Q_S\). The following operations apply only to this contribution, leaving unchanged \(f_T\), which will be differentiated again. Set
\[
 \psi_T=-\frac{\tau q}{2\sqrt n}+\varepsilon^2D_T(I),\ f_T^0=-\frac{\varepsilon^3 q v_T Z_T p}{\psi_T}.
\]
The tangent denominator on \(1/2<n\le4A\) satisfies the bounds of \eqref{low:inv-time} without requiring \(|q|\le n/4\). For \(|q|\le n/4\) we have \(\Omega_q+\tau q/(2\sqrt n)=O(q^2 n^{-3/2})\) and the reciprocals differ by \(O(n^{-1/2})\), both through one logarithmic derivative. By \eqref{low:shape} in this region,
\[
 \max_{j\le1}|\partial_*^j(f_T-f_T^0)|
 \lesssim \varepsilon^3 m_T^{2003}|Z_T|n^{2R}\ (n\ge1).
\]
For \(|q|>n/4\) we have \(f_T=0\) and the same bound follows directly from \(\sqrt n\lesssim\sqrt{m_T}\). Both vanish beyond the upper cutoff. Thus the total substitution error in the original zero-shift source is \(O(\varepsilon^6)\).

At the same integer \(n\) average the orderings \(T,S\) and \(S,T\). Both test cutoffs equal \(\vartheta_{\rm L}(0)=1\). Using \(\psi_T+\psi_S=\varepsilon^2(\nu_T+\nu_S)\) and observing \(q-Q_S(\partial_*+5/2)=q(\partial_*+7/2)\) gives
\[
\tfrac12(C_{f_T^0,S}+C_{f_S^0,T})=i\varepsilon^2(\nu_T+\nu_S) H_{TS},\ H_{TS}=-\tfrac12\varepsilon^6 q^2 v_Tv_SZ_TZ_S
        (\partial_*+7/2)\frac{p}{\psi_T\psi_S}.
\]
Here \(\psi_T+\psi_S\) is independent of \(n\). Henceforth multiply \(H_{TS}\) by a fixed smooth cutoff equal to one for \(n\ge1\) and zero for \(n\le1/2\). The operator \(\mathcal O_0\) also evaluates this factor at \(n/K\). Zero total shift must be distinguished from zero total angle. The identity also holds when the total angle vanishes, since it does not divide by \(\nu_T+\nu_S\). Put \(N_0=p/(\psi_T\psi_S)\) and \(d_*=\dot\psi_T/\psi_T+\dot\psi_S/\psi_S\). Then \(\max_{j\le5}|\partial_*^j d_*|\lesssim\varepsilon^3\) and
\[
 \partial_t\big((\partial_*+7/2)N_0\big)
 =-d_*(\partial_*+7/2)N_0-(\partial_*d_*)N_0 .
\]
Using \(q^2/|\psi_T\psi_S|\lesssim n\) and \(\varepsilon^6 n\lesssim\min(\varepsilon^2,\varepsilon^4\sqrt n)\) and summing over all ordered pairs gives
\[
 \sum D_{H_{TS}}\lesssim\varepsilon^2,\ \sum D'_{H_{TS}}\lesssim\varepsilon^4,\ \sum\|\dot H_{TS}+i\varepsilon^2(\nu_T+\nu_S)H_{TS}\|_{[4]}
 \lesssim\varepsilon^5.
\]
In the last formula the low slots need only the weight \(\max(m_T,m_S)^{400}(W_T^+|Z_S|+W_S^+|Z_T|)\). Also \(|\nu_T+\nu_S|\le2D_{\max}\), hence \(\sum\|\dot H_{TS}\|_{[4]}\lesssim\varepsilon^4\). By \eqref{low:rough} differentiation of the correction \(\mathcal O_0(H_{TS})\) cancels the preceding average with total remainder \(O(\varepsilon^5)\). No step divides by \(\nu_T+\nu_S\), so the argument includes its zero set.

To conclude set
\[
 E_L=\mathcal B+\mathcal C_{\rm L}+
 \Re\sum_\tau\left(
 \sum_{a:q_a\ne0}\mathcal O_{q_a}(F_a)+
 \sum_{T,S:Q_T+Q_S=0}\mathcal O_0(H_{TS})\right).
\]
The first correction is \(O(\varepsilon)\), the last two types are \(O(\varepsilon^2)\) and the remaining derivatives sum to \(O(\varepsilon^5)\). This proves both estimates.
\end{proof}

\section{High-frequency energy and moving resonant intervals}\label{high:sec}

There are two cancellations in the energy derivative. The phase
difference cancels the term carrying the opposite branch weight.
For the term on the same branch, the amplitude equation supplies the
density derivative. Proposition~\ref{high:main} treats prescribed scalar
weights, and Proposition~\ref{weights:scalar} constructs them.
Coercivity uses both frequency regions.

\subsection{From negative-frequency components to actual carriers}\label{high:input}

Fix \(R=100000\), \(0<\varepsilon\le1\),
\[
 b_{\rm W}=2R+5/2,\ L=\lfloor\varepsilon^{-1/2048}\rfloor,
\ \rho=\frac{L^{-10}}{64b_{\rm W}},\ A=a_0\varepsilon^{-4}.
\]
We divide all plateau radii by the fixed weight exponent \(b_{\rm W}\). This keeps the equivalence of the principal weights independent of that exponent. Constants for derivatives may depend on the fixed regularity \(R\).
First fix \(0<a_0\le1\) and then take the amplitude sufficiently small that \(A\ge4\) and \(\varepsilon/\rho\le1\). Indeed \(\varepsilon/\rho\le64b_{\rm W}\varepsilon^{1019/1024}\). On a closed interval \(\mathcal I\) containing zero within the lifespan of the solution, assume \(g=\varepsilon u\in C H^R\cap C^1 H^{R-1}\) and \(\|u\|_R\le B_*\). The notation \(\lesssim\) allows dependence on fixed \(a_0\). To track constants at the interface write \(\lesssim_{\rm u}\) for bounds uniform in \(0<a_0\le1\), still allowing the amplitude threshold to depend on \(a_0\). Both conventions allow dependence on the fixed regularity, cutoffs, strong ball and weak equation constants. Here \(x\) denotes the conformal parameter. Expand states in \(e^{ijx}/\sqrt{2\pi}\) and coefficient functions in \(e^{ijx}\). For positive integers \(n\) define the two-component columns
\[
 U_n=(u_n,\overline{u_{-n}})^{\rm t},
\ \|U\|_R^2=\sum_{n>0} n^{2R}|U_n|^2=\|u\|_R^2 .
\]
In this section \(U_n\) is a normalized carrier. We write
\(U^{\rm b}\) for the second balanced component of Section~\ref{balanced:sec}.

\paragraph{From the balanced equation to the carrier matrix.}
Reserve \(W\) for a weight and \(J\) for a density. With
\(\mathbf W\) denoting the interface perturbation in
\eqref{balanced:data}, set
\[
\begin{aligned}
 &Z=1+\mathbf W,\ \zeta=\sqrt{1+a},\ \lambda=\zeta/|Z|,\ C=Z/\bar Z,\\
 &D=\zeta^2/Z^2,\ A_b=C/\lambda,\ J=(\zeta|Z|)^{-1}.
\end{aligned}
\]
Use \(b,a,V\) as in \eqref{balanced:data}, so
\(D_t=\partial_t+b\partial_x\), \(D_t Z=\bar V_x-b_x Z\)
and \(D_t V=i(1-\zeta^2/Z)\). Here
\(U^{\rm b}=T_{A_b}|D_x|^{1/2}V\).
For the matrix entries we use \(q_0,c_0,d_0,B_{\rm div}\) from
\eqref{source:matrix}, abbreviating \(c_0,d_0\) to \(c,d\).
Indeed \(CE=A_bD=\lambda\) for \(E=A_b^{-1}\), and
\((A_b)_tE-bA_b E_x=D_t\log A_b\).
Thus the four orders \(1,1/2,0,-1/2\) in \eqref{balanced:expansion}
give precisely \eqref{balanced:P}. Theorem~\ref{balanced:main}
controls the remaining terms for the full state.
For arbitrary carriers retain the paraproduct cutoff \(\chi\) of
Section~\ref{balanced:sec}.

Conjugation and rotation give
\(\varepsilon U_{\alpha,n}=((\overline{\mathbf W})_n+
\alpha(\overline{U^{\rm b}})_n)/\sqrt2\) for \(\alpha=\pm1\).
In particular \((\overline{\mathbf W})_n=\overline{\mathbf W_{-n}}\).
The branch indices \(\alpha,\delta,\tau\) take values \(\pm1\) in
that order of coordinates. Put \(h=n^{-1/2}\), \(\ell=\log n\),
\(\partial_\ell=n\partial_n\) and \(\Sigma=\operatorname{diag}(1,-1)\).
At a fixed balanced state \(c_*\) use the operator

\begin{equation}\label{high:operator}
\begin{aligned}
 &(\mathcal L_{c_*} f)_m=\sum_{n>0,\ r=m-n}
       \chi\big(r/(n+r/2)\big)\,L_r(n) f_n,\ m>0,\\
 &L_r(n)=-in b_r\,{\rm Id}-i\sqrt n\,\lambda_r\Sigma
                 +\mathsf N_r(n),\ \mathsf N=\mathsf R+h\mathsf T,\\
 &\mathsf R_{\alpha\delta}=(-b_x+\alpha\delta\bar q_0)/2,\ \mathsf T_{\alpha\delta}=(\delta\bar c+\alpha\bar d)/2 .
\end{aligned}
\end{equation}
Evaluate all coefficients at \(c_*\). The actual equation and required remainder bounds are
\begin{equation}\label{high:forcing}
 \dot U=\mathcal L_g U+F\ \text{in\,}H^{R-1},\ F\in C H^{R+1},\ \|F\|_{R+1}\le C\varepsilon\|U\|_R^2 .
\end{equation}
Here \(F\) is the two-branch representation of the original remainder gaining one derivative, divided by \(\varepsilon\). Precisely, \(\|F\|_{R+1}=\varepsilon^{-1}\|\mathcal R_{+1}(g)\|_{R+1}
\le C\varepsilon\|U\|_R\|U\|_3\). For a fixed background, the operator in \eqref{high:operator} is linear in the carrier. Taking the Fr\'echet derivative of the entire nonlinear field in \(g\) would add coefficient derivatives absent from carrier differentiation of the energy.

\paragraph{Coefficients and scalar inputs.}
Unless the full background is specified, take \(g_b=\Pi_{\le L}g\) and differentiate along the actual solution. To compute \(q_0\) first evaluate at the state \(g_b\) its own field \(\mathcal V(g_b)\) and then differentiate the resulting state function in time. Set \(\eta_*=\varepsilon L^{-50000}\). The strong ball and lower-regularity analytic estimates for the actual field \(H^r\to H^{r-1}\) give
\[
\begin{aligned}
 &\|\dot g_b-\mathcal V(g_b)\|_{40}\le \|\Pi_{>L}\mathcal V(g)\|_{40}
       +C\|g-g_b\|_{41}\lesssim\eta_*,\\
 &\|\dot g\|_{41}+\|\ddot g\|_{40}\lesssim\varepsilon,\ \ddot g=D\mathcal V(g)[\mathcal V(g)] .
\end{aligned}
\]
The estimate for \(\dot g_b-\mathcal V(g_b)\) uses \(R-41>50000\). For \(\ddot g\) apply the chain rule once to the map from \(H^{41}\) to \(H^{40}\). The coefficients
\[
 b,\ \lambda-1,\ \zeta-1,\ J-1,\ \mathbf W,\ V_x,\ \mathsf R,\ \mathsf T
\]
as state functions \(H^{40}\to H^{39}\) are \(O_{C_x^{12}}(\varepsilon)\) on both backgrounds through two time derivatives. Their values differ by \(O_{C_x^{12}}(\eta_*)\). Replacing the actual time derivative of \(g_b\) by \(\mathcal V(g_b)\) in any first derivative identity below is allowed an additional error \(O_{C_x^{12}}(\eta_*)\). We never differentiate this error again.
Each state function \(F\) in this list vanishes at zero.
Lemma~\ref{gain:coarse} and Proposition~\ref{analytic:series} at \(r=40\)
bound its first two differentials into \(H^{39}\) on a sufficiently small
\(H^{40}\) ball. In particular the derivative of the pressure entering
\(q_0\) is taken by \eqref{limits:time}. For \(w=g,g_b\) use
\[
 \partial_t^2 F(w)=\mathrm d^2 F(w)[\dot w,\dot w]
                     +\mathrm dF(w)[\ddot w].
\]
Both derivatives of \(w\) have \(H^{40}\) norm \(O(\varepsilon)\).
Integration of the first differential along the segment from \(g_b\)
to \(g\) costs \(O(\varepsilon L^{40-R})\).
The embedding \(H^{39}\subset C^{12}\) gives the asserted bounds,
uniformly in the frequency support.

Keep \(P_L\) and \(\theta\) from Section~\ref{source:assume}. Let \(W\) be a positive real weight satisfying \(e^{-C_{\rm eq}}e^{b_{\rm W}v}\le W(t,v)\le e^{b_{\rm W}v}\) with equality at the upper bound for \(v\le\log(16A)\). Write
\[
 W_H(t,v)=W(t,v)-e^{5v/2}P_L(e^v),\ P_H(t,n)=n^{-5/2}W_H(t,\log n).
\]
Set \(M_j^\rho=\rho^{-(j-1)_+}\). The scalar inputs are the real functions \(\xi_\tau(t,x,\ell)\) and \(W_H\) with the following bounds. For \(n=e^\ell\ge A/2,\ 0\le j\le11\) require
\begin{equation}\label{high:scalar}
\begin{aligned}
 &|\partial_v^j W_H(t,v)|\le C_j e^{b_{\rm W}v}M_j^\rho,\ \|\xi_\tau-\ell\|_{C^{11}_{x,\ell}}\lesssim\varepsilon,\\
 &\mathcal T=\partial_t+b\partial_x-b_x\partial_\ell,\ \mathfrak D_\tau=\mathcal T+\tau h(\lambda\partial_x/2-\lambda_x\partial_\ell),\\
 &n^{-b_{\rm W}}\|\mathfrak D_\tau[W_H(t,\xi_\tau)]\|_{C_x^2}\lesssim\varepsilon^5 .
\end{aligned}
\end{equation}
Assume \(\xi_\tau,W_H\) continuously differentiable in time. The last line includes the explicit derivative \((W_H)_t\). Require the constants in the first two bounds to be independent of \(a_0\). Denote the supremum of the last left-hand side over \(\mathcal I,\tau,n\) by \(\delta_{\rm sc}\). We retain this error in deriving the quadratic form and never differentiate it again.

\begin{proposition}\label{high:main}
Under \eqref{high:operator}--\eqref{high:scalar} and the coefficient bounds above use the same \(\theta(n/A)\) in both regions. Here choose a smooth even midpoint cutoff \(0\le\vartheta_{\rm H}\le1\) independent of the low-frequency cutoff, equal to one on \([-1/64,1/64]\) and supported in \([-1/32,1/32]\). Use the exact amplitude \(a_*=\Im(V_x/\bar Z)/\lambda\). With the two cross-branch corrections of Lemma~\ref{weights:matrix} construct a Hermitian matrix \(p\) and write
\[
 \mathcal P_t(f,k)=\sum_{n,m>0}f_n^{\rm t}\,
  \vartheta_{\rm H}((m-n)/X)p_{m-n}(X)\bar k_m,\ X=(n+m)/2,\ E_H=\Re\mathcal P_t(U,U).
\]
As in Section~\ref{low:sec}, \(p_q(X)\) is the coefficient of \(e^{iqx}\) in \(p(t,x,\log X)\), while \(f_n,k_m\) use the orthonormal basis. We have \(E_H\in C^1(\mathcal I)\). For \(X>0\) write \(\mathfrak t_X(f)=\|\Pi_{\ge X/8}f\|_R\) and \(\mathfrak t_X=\mathfrak t_X(U)\). Then
\[
\left|E_H-\sum_{j\ne0}P_H(t,|j|)|u_j|^2\right|\le C\varepsilon \mathfrak t_A^2,\ |\dot E_H|\le C\varepsilon^5(\mathfrak t_A^2+\|U\|_R^2 \mathfrak t_A)
             \le C(1+B_*)\varepsilon^5\|U\|_R^2 .
\]
More precisely, define
\[
\mathfrak e=\delta_{\rm sc}+\eta_*
   +\varepsilon A^{-1}+(\varepsilon A^{-2}+A^{-5/2})\rho^{-2}+A^{-5}.
\]
Then the constant in the value bound can be taken independent of \(a_0\) and
\begin{equation}\label{weights:master}
 |\dot E_H|\lesssim_{\rm u}\mathfrak e\,(\mathfrak t_A^2+\|U\|_R^2 \mathfrak t_A).
\end{equation}
For fixed bounds on the scalar inputs, the constants are independent of the frequency cutoff, interval length, number of moving centers and overlap multiplicity. The passage to the limit in Section~\ref{high:limit} uses compactness along each trajectory. No common rate of convergence of carrier tails on a Sobolev ball is required.
\end{proposition}

\subsection{Determination of the principal operator by two integer paths}\label{high:pair}

Initially take \(p(t,x,\ell)\) to be a test matrix continuously differentiable in time, vanishing smoothly for \(n<A/2\). The last argument of \(p_q(X)\) is the frequency \(X\), with \(\partial_\ell p_q(X)\) denoting \(X\partial_X p_q(X)\). Write
\[
 [p]_{a,j}=\sup_{n>0}n^{-2R}\|\partial_\ell^j p\|_{C_x^a}.
\]
For estimates gaining an extra factor \(h\) put the reciprocal power of \(h\) inside the brackets. Assume first that for \(0\le j\le3\),
\begin{equation}\label{high:size}
 [p]_{8,j}+\varepsilon^{-1}
       \max_{\alpha=\pm1}[h^{-1}p_{\alpha,-\alpha}]_{8,j}
       \le C M_j^\rho .
\end{equation}
For two finitely supported carriers define
\[
 \mathcal Q_{c_*,t}(f,k)=\mathcal P_{\partial_t p,t}(f,k)
   +\mathcal P_t(\mathcal L_{c_*} f,k)
   +\mathcal P_t(f,\mathcal L_{c_*} k).
\]
The first term differentiates only the test matrix in \(\mathcal P_t\). For a kernel \(K=(K_{nm})\) use
\[
 \|K\|_{\triangle,R}=\sum_{d'\in\mathbb Z}
  \sup_{m-n=d',\,n,m>0}\frac{\|K_{nm}\|_{\rm op}}{n^Rm^R}
\]
to bound forms linear in the first argument and conjugate linear in the second. At fixed \(d'\) we have \(\sum_{m-n=d'}n^R|f_n|m^R|k_m|\le\|f\|_R\|k\|_R\). Denote by \({\rm Op}(p)\) the kernel of \(\mathcal P_t\). The frequencies are comparable on the cutoff support and two spatial derivatives give summable decay, hence \(\|{\rm Op}(p)\|_{\triangle,R}\lesssim_{\rm u}[p]_{2,0}\). Let \(H_+^r\) be the two-component \(H^r\) space on the positive half-axis. The form pairs by \(\sum_{n,m} f_n^{\rm t} K_{nm}\bar k_m\) and the associated operator is \((\mathcal K f)_m=\sum_n K_{nm}^{\rm t} f_n\). After moving the Sobolev weights into the matrix, each diagonal acts by a partial shift with blocks \(K_{nm}^{\rm t}/(n^Rm^R)\). Its \(\ell^2\) operator norm equals the supremum of the block norms. Thus a finite diagonal norm gives convergence of the series of shifts in operator norm and
\begin{equation}\label{weights:schur}
 \|\mathcal K\|_{H_+^R\to H_+^{-R}}
 \le\|K\|_{\triangle,R},\ \|K\|_{\triangle,R}\le\sum_{q,r\in\mathbb Z}
             \sup_{m-n=q+r}\frac{\|K_{nm}^{q,r}\|_{\rm op}}{n^R m^R}
\end{equation}
when \(K_{nm}=\sum_{q+r=m-n}K_{nm}^{q,r}\). The latter estimate allows one to fix a pair of shifts and combine both endpoints before taking absolute values. One transport endpoint generally fails the finite kernel bound needed in the first estimate.
For \(q=0,\ m=n+r,\ X=n+r/2\) and \(p(s)=s^{2R}\mathrm{Id}\),
the two transport terms have the common cutoff \(\chi(r/X)\).
Their normalized sum is
\(-i b_r\chi(r/X)n[(1+r/n)^R-(1+r/n)^{1-R}]\).
For \(|r|\le n/2\), the factor after the cutoff is
\((2R-1)r+O_R(|r|^3/n^2)\) since the second derivatives of the
two powers agree at zero.
If \(p\) is pointwise Hermitian, \(p_{-q}=p_q^*\) and the real even cutoff \(\vartheta_{\rm H}\) then give \(\mathcal P_t(f,k)=\overline{\mathcal P_t(k,f)}\).

\begin{lemma}\label{high:discrete}
Assume that in \eqref{high:size} the constant \(C\) is independent of \(a_0\). At \(g_b\) define the following matrix operator
\begin{equation}\label{high:principal}
\begin{aligned}
 &\mathcal M(p)=(\mathcal T+b_x)p+\mathsf N^{\rm t}p
                         +p\overline{\mathsf N}+\mathcal Jp,\\
 &(\mathcal Jp)_{\tau\tau}=\tau h(\lambda\,\partial_xp_{\tau\tau}/2
          -\lambda_x\partial_\ell p_{\tau\tau}+\lambda_xp_{\tau\tau}/2),\\
 &(\mathcal Jp)_{\alpha\delta}=-\Delta_{\alpha\delta}p_{\alpha\delta}/h,\ \Delta_{\alpha\delta}=i(\alpha-\delta)\lambda\ (\delta=-\alpha).
\end{aligned}
\end{equation}
Then
\[
\begin{aligned}
 &\|\mathcal Q_{g_b,t}-{\rm Op}(\mathcal M(p))\|_{\triangle,R}\lesssim_{\rm u} \varepsilon A^{-2}\rho^{-2}+A^{-5/2}\rho^{-2}
 +\varepsilon A^{-2}\rho^{-1}+\varepsilon A^{-1}+A^{-5},\\
 &\|\mathcal Q_{g,t}-\mathcal Q_{g_b,t}\|_{\triangle,R}\lesssim_{\rm u}\eta_* .
\end{aligned}
\]
Here and below the same notation denotes forms and kernels. Every difference kernel and the original test kernel are supported in \(n,m\ge A/8\) and \(1/2\le m/n\le2\).
\end{lemma}

\begin{proof}
Fix final inputs \(n,m>0\). Let \(r\) be the equation shift at the first endpoint, \(q=m-n-r\). The total distance \(d_{\Sigma}=|q|+|r|\) may be large even when the net shift \(d^{\prime}=q+r=m-n\) is zero. Acting on \(n\) at the first endpoint gives intermediate frequency \(n+r\), while acting in reverse on \(m\) at the second gives \(m-r\). Thus the endpoint cutoff factors and the total shift factor are respectively
\[
\begin{aligned}
 &\eta_+=\chi\big(r/(X-q/2)\big)\vartheta_{\rm H}\big(q/(X+r/2)\big),\\
 &\eta_-=\chi\big(-r/(X+q/2)\big)\vartheta_{\rm H}\big(q/(X-r/2)\big),\ \eta_0=\vartheta_{\rm H}\big((q+r)/X\big).
\end{aligned}
\]
Set an endpoint with nonpositive intermediate frequency to zero without evaluating its cutoff, symbol or denominator. Carrier differentiation at fixed \(q,r\) gives exactly
\begin{equation}\label{high:exact}
 \eta_+ L_r(n)^{\rm t}p_q(X+r/2)
    +\eta_- p_q(X-r/2)\overline{L_{-r}(m)} .
\end{equation}
For example at fixed final branches \(\alpha,\delta\) the two terms sum to
\[
 \sum_{\gamma=\pm1}\left[
 \eta_+(L_r(n))_{\gamma\alpha}(p_q(X+r/2))_{\gamma\delta}
 +\eta_-(p_q(X-r/2))_{\alpha\gamma}
       \overline{(L_{-r}(m))_{\gamma\delta}}\right].
\]
The four terms include pairings changing branches through off-diagonal entries, with no extra symmetry factor. Write \(p_q^\pm=p_q(X\pm r/2)\), omitting evaluations at invalid endpoints. For each admissible path the table lists all four entries after removing its own \(\eta_\pm\). Here \(L_{\gamma\alpha}=(L_r(n))_{\gamma\alpha}\) and \(L'_{\gamma\delta}=\overline{(L_{-r}(m))_{\gamma\delta}}\). Each \(\tau=\pm1\) gives two entries in each column.
\[
\begin{array}{c|cc}
(\alpha,\delta)&n\longmapsto n+r&m\longmapsto m-r\\\hline
(\tau,\tau)&L_{\tau\tau}p^+_{q,\tau\tau}
         +L_{-\tau,\tau}p^+_{q,-\tau,\tau}
       &p^-_{q,\tau\tau}L'_{\tau\tau}
         +p^-_{q,\tau,-\tau}L'_{-\tau,\tau}\\
(\tau,-\tau)&L_{\tau\tau}p^+_{q,\tau,-\tau}
          +L_{-\tau,\tau}p^+_{q,-\tau,-\tau}
       &p^-_{q,\tau,-\tau}L'_{-\tau,-\tau}
          +p^-_{q,\tau\tau}L'_{\tau,-\tau}
\end{array}
\]
Even when \(q+r=0\) retain every \(q=-r\) separately. In the diagonal rows in particular the two branch changes use opposite-branch weights at distinct midpoints. We first estimate the cost of moving both midpoints to \(X\) and only then apply feedback to products at a common point. The explicit time derivative \(\eta_0(\partial_t p)_{m-n}(X)\) occurs once per final frequency pair. Subtracting the quantization of \eqref{high:principal} from the original kernel cancels it in full, without copying it to individual paths.

\paragraph{Common support and expansion region.}
If the first endpoint contributes, \(|r|\le (X-q/2)/16,\ |q|\le (X+r/2)/32\). For the second endpoint, reverse both signs on the right. Either gives \(16\max(|r|,|q|)\le X+\max(|r|,|q|)/2\), hence \(|r|,|q|\le2X/31\). Since \(n,m\) lie at distance \(|q+r|/2\) from \(X\) and \(n+r,m-r\) at distance \(|q-r|/2\) from \(X\), all four lie in \([29X/31,33X/31]\). Also \(X\pm r/2\le32X/31\), so a nonzero test requires \(X\ge31A/64\). If only \(\eta_0\) contributes, \(n,m\in[63X/64,65X/64]\) by the restriction on \(q+r\) alone. Each term of the principal kernel contains \(p_q(X)\) or its logarithmic derivative, both zero for \(X<A/2\) by the smooth support condition. Thus \(X\ge A/2\) whenever this term is nonzero, regardless of the individual sizes of \(q,r\). This gives the stated support. If only one endpoint contributes, the intermediate frequency of the other path is positive and comparable, but its cutoff need not equal one. We first take differences in the small-shift region, where all cutoffs equal one. Elsewhere we retain each path's own cutoff.

For \(d_{\Sigma}\le X/128\) all five cutoffs equal one. The actual endpoint denominators are at least \(255X/256\) and all ratios have magnitude at most \(2/255<1/64\). Set \(a'=(q+r)/(2X),\ u'=r/(2X)\), \(P(s)=(p_{\alpha\delta})_q(s)\) and
\[
 f_\beta(t)=X^\beta(1-ta')^\beta P(X(1+tu')),\ -1\le t\le1 .
\]
Since \(b,\lambda\) are real, in \eqref{high:exact} the transport part is \(-ib_r(f_1(1)-f_1(-1))\) and the half-order part is \(-i\lambda_r(\alpha f_{1/2}(1)-\delta f_{1/2}(-1))\). Use the two identities with integral remainders
\[
\begin{aligned}
 &f(1)-f(-1)=2f'(0)+\tfrac12\int_{-1}^1(1-|t|)^2 f'''(t)\,dt,\\
 &f(1)+f(-1)=2f(0)+\int_{-1}^1(1-|t|) f''(t)\,dt .
\end{aligned}
\]
The odd difference has linear term \(2f_\beta'(0)=X^{\beta-1}(r\partial_\ell P(X)-\beta(q+r)P(X))\) and the even sum has constant term \(2X^\beta P(X)\). Thus transport and the same-branch half-order term give respectively
\[
 b\partial_xp+b_xp-b_x\partial_\ell p,\ \tau h(\lambda\partial_xp_{\tau\tau}/2
       +\lambda_xp_{\tau\tau}/2-\lambda_x\partial_\ell p_{\tau\tau}) .
\]
Across branches use the even sum, keeping \(-2i\alpha\lambda p_{\alpha,-\alpha}/h\) even at \(q=r=0\). Finally move both \(\mathsf N\) factors and tests to \(X\) to obtain exactly \(\mathsf N^{\rm t}p+p\overline{\mathsf N}\). Convolution in \(r+q\) and addition of the explicit derivative give \eqref{high:principal}.

Write \(\langle q\rangle=(1+q^2)^{1/2}\). For an ordinary exponential coefficient, integration by parts gives
\[
 \langle j\rangle^8|\widehat F(j)|
 \le 16\max(\|F\|_\infty,\|\partial_x^8 F\|_\infty),
\]
using the value bound at zero. Thus the coefficients at \(r\) of \(b,\mathsf R,\mathsf T\) and the corresponding conjugate coefficients at \(-r\) have size \(\lesssim_{\rm u}\varepsilon\langle r\rangle^{-8}\) at \(g_b\). For \(\lambda\) we use \(|\lambda_r|\lesssim_{\rm u}\langle r\rangle^{-8}\) to include its constant term. Apply the same estimate separately to each test derivative. With \(D_s=s\partial_s\), on an off-diagonal entry we have
\[
 D_s^j p=s^{-1/2}(D_s-\tfrac12)^j(s^{1/2}p).
\]
Since \(M_k^\rho\le M_j^\rho\) for \(k\le j\), the change of weight preserves the derivative bounds in \eqref{high:size}. Finally \(s^j\partial_s^j\) is a polynomial of degree \(j\) in \(D_s\). On \(X/2\le s\le2X\), including the smooth zero extension, we obtain
\[
 |P^{(j)}(s)|\lesssim
 X^{2R-j}M_j^\rho\langle q\rangle^{-8}
 \begin{cases}
 1,&\delta=\alpha,\\
 \varepsilon X^{-1/2},&\delta=-\alpha ,
 \end{cases}
\ 0\le j\le3 .
\]
This estimate holds on the entire segment, even across resonant regions and boundaries of the zero extension. Each derivative of \(f_\beta\) in \(t\) produces \(a'\) or \(Xu'\partial_s\), so for \(0\le k\le3,\ \beta\in\{1,1/2\}\),
\[
 \frac{\sup_{|t|\le1}|f_\beta^{(k)}(t)|}{n^Rm^R}
 \lesssim_{\rm u} X^\beta (d_{\Sigma}/X)^k M_k^\rho \langle q\rangle^{-8}
 \begin{cases}1,&\alpha=\delta,\\
 \varepsilon X^{-1/2},&\alpha\ne\delta.\end{cases}
\]
The absence of a quadratic transport error can also be seen directly. Put \(P_\pm=P(X\pm r/2)\), \(a=(q+r)/2\) and \(j=rP^{\prime}(X)\). Then
\[
 nP_+-mP_--(Xj-2aP(X))
 = X(P_+-P_--j)-a(P_++P_--2P(X)).
\]
The even remainder gains its third power of the shift from \(a\). For each lower-order path write \(N(z)=A_1+T_1/\sqrt z\) for the corresponding matrix entry and \(Q\) for its test entry. With \((z,y)=(n,X+r/2)\) or \((m,X-r/2)\), use
\[
 N(z)Q(y)-N(X)Q(X)
 =N(z)(Q(y)-Q(X))+T_1(z^{-1/2}-X^{-1/2})Q(X).
\]
This uses only one derivative of \(Q\), even when the path changes branch. Set \(w_{qr}=\langle q\rangle^{-8}\langle r\rangle^{-8}\). After division by \(n^R m^R w_{qr}\) the errors satisfy the entrywise bounds
\[
\begin{array}{c|c|c|l}
 \text{equation term}&\text{difference}&\text{frequency derivatives}&\text{bound}\\ \hline
 -in b &\text{odd, both branches}&3&C\varepsilon d_{\Sigma}^3X^{-2}\rho^{-2}\\
 -i\sqrt n\,\lambda\Sigma&\text{odd, same branch}&3&C d_{\Sigma}^3X^{-5/2}\rho^{-2}\\
 -i\sqrt n\,\lambda\Sigma&\text{even, cross-branch}&2&C\varepsilon d_{\Sigma}^2X^{-2}\rho^{-1}\\
 \mathsf R&\text{first difference}&1&C\varepsilon d_{\Sigma}X^{-1}\\
 h\mathsf T&\text{first difference}&1&C\varepsilon d_{\Sigma}X^{-3/2}
\end{array}
\]
The radius losses in rows one to three are \(M_3^\rho,M_3^\rho,M_2^\rho\) respectively. The cross-branch even sum also uses \(\sqrt X\cdot\varepsilon X^{-1/2}=\varepsilon\). In the last two rows moving the test needs only \(M_1^\rho=1\). Moving \(\mathsf N\) needs only \(|n^{-1/2}-X^{-1/2}|+|m^{-1/2}-X^{-1/2}|
\lesssim d_{\Sigma} X^{-3/2}\). Both half-order rows allow the constant one in \(\lambda_0\). In particular for \(q=-r\) and \(2|r|\le X/128\) the cross-branch root sum error is
\[
 -i\tau\lambda_r\sqrt X
 \big(P(X+r/2)+P(X-r/2)-2P(X)\big),\ P=(p_{\tau,-\tau})_q .
\]
The second difference bound is precisely row three. Zero total shift alone cannot replace the two changes of midpoint, and the common-point feedback of \(\mathsf S_1\) cannot be applied directly at different midpoints. For the total error one can also use
\[
 2\varepsilon t^2/\rho\le\varepsilon t+\sqrt X\,t^3/\rho^2,
\ t=d_{\Sigma}/X,\ X\ge1,\ 0<\varepsilon\le1.
\]
This follows by expanding \(t(\sqrt\varepsilon-t/\rho)^2\). We retain the second-order contribution in the table to identify its origin.

\paragraph{Large shifts and distinct cutoffs.}
Denote the two terms in \eqref{high:exact} including their own cutoffs by \(K_+,K_-\), setting invalid endpoints to zero. The corresponding principal term \(K_0\) excludes the explicit time derivative. To specify the subtraction for large shifts set \(p_q=p_q(X),\ d'=q+r,\ \mathsf N_r=\mathsf N_r(X)\). Only where \(\eta_0\ne0\) do we evaluate
\[
\begin{aligned}
 &K_0=\eta_0\left\{ i b_r(d'p_q-r\partial_\ell p_q)
 +\mathsf N_r^{\rm t}p_q+p_q\overline{\mathsf N_{-r}}+J_{qr}\right\},\\
 &(J_{qr})_{\tau\tau}=i\tau X^{-1/2}\lambda_r
       \left(\tfrac{d'}2p_q-r\partial_\ell p_q\right)_{\tau\tau},\ (J_{qr})_{\tau,-\tau}
 =-2i\tau\sqrt X\,\lambda_r(p_q)_{\tau,-\tau}.
\end{aligned}
\]
For \(d_{\Sigma}>X/128\) keep the actual values of the three cutoffs. For each contributing original endpoint, \(n,m,X\pm r/2\asymp X\) and we use the bounds
\[
 \|L_r(n)\|_{\rm op},\ \|L_{-r}(m)\|_{\rm op}
 \lesssim_{\rm u} X\langle r\rangle^{-8},\ \|p_q(X\pm r/2)\|_{\rm op}\lesssim_{\rm u} X^{2R}\langle q\rangle^{-8}.
\]
The principal term requires only \(n,m\asymp X\), without assuming smallness of \(r\) or \(q\) relative to \(X\). Here \(\partial_\ell p_q(X)\) and \(p_q(X)\) have the same bound since \(M_1^\rho=1\), and \(|d'|,|r|\le d_{\Sigma}\). Hence after division by \(n^Rm^R\) the three operator norms are bounded respectively by
\[
 C_R w_{qr}(X+d_{\Sigma})\le C'_R w_{qr}d_{\Sigma}^6 X^{-5}=:\mathfrak b_{qr}.
\]
In fact \(X+d_{\Sigma}\le129\cdot128^5 d_{\Sigma}^6 X^{-5}\). If \(\nu\) of the three paths contribute, then
\[
 \frac{\|K_++K_--K_0\|_{\rm op}}{n^Rm^R}
   \le \nu\,\mathfrak b_{qr},\ 0\le\nu\le3 .
\]
This accounts for all eight support patterns without evaluating a symbol on an invalid path.
For instance if \(q=-r=X,\ n=m=X\) the first intermediate frequency vanishes and the second endpoint is cut off, leaving \(-K_0\). An undefined original term cannot be multiplied by \(\eta_+-\eta_0\). A single contributing endpoint is also possible at integer frequencies. Set \(\sigma=\sup\{s>0:\chi(s)\ne0\}\in[1/32,1/16]\). By continuity and the definition of the supremum choose rational \(s\in(255\sigma/257,\sigma)\) with \(\chi(s)\ne0\). Let
\[
 q=X/128,\ r=257sX/256,\ n=X-(q+r)/2,\ m=X+(q+r)/2 .
\]
Take \(X\) a sufficiently large multiple of a common denominator so all four numbers are positive integers. Then \(r/(X-q/2)=257s/255>\sigma\) whereas \(r/(X+q/2)=s\). Also \(q/(X-r/2)<1/64\) and \(319/8192<(q+r)/X<289/4096\), giving \((\eta_+,\eta_-,\eta_0)=(0,\chi(s),0)\). This concerns cutoff values alone, regardless of whether the Fourier coefficients vanish.
\paragraph{Summing the large shifts.}
For every contributing term \(X\ge31A/64\), while \(X<128d_{\Sigma}\) in this region. The elementary identity
\[
 \langle q\rangle^2\langle r\rangle^2-d_{\Sigma}^2=(|qr|-1)^2
\]
allows all six powers of \(d_{\Sigma}\) in \(\mathfrak b_{qr}\) to be absorbed with constant one. Indeed \(X+d_{\Sigma}\le 129\cdot128^5d_{\Sigma}^6X^{-5}\). Thus for fixed \(q,r\), after restricting the three kernels to the large-shift region,
\[
 \sup_{m-n=q+r}\frac{\|K_++K_--K_0\|_{\rm op}}{n^Rm^R}
 \le \frac{C_R A^{-5}}{\langle q\rangle^2\langle r\rangle^2}.
\]
The bound includes all transitions and allows \(q=-r\) of arbitrary size. For \(J\ge1\) integral, \(\sum_{|j|>J}\langle j\rangle^{-2}\le2/J\) by comparison with \(1/(j(j-1))\) on the positive half-axis. The sum over all \(j\) is at most five. By \eqref{weights:schur} the contribution of \(\max(|q|,|r|)>J\) to the large-shift norm is at most \(20 C_R A^{-5}/J\). This is uniform even when the carriers vary. The full contribution is \(O_R(A^{-5})\).

For the small shifts use \(1+d_{\Sigma}\le(3/2)\langle q\rangle\langle r\rangle\).
For \(d_{\Sigma}\ge2\) this follows from \(1+d_{\Sigma}\le3d_{\Sigma}/2\) and the
preceding identity, with equality at \(|q|=|r|=1\).
For \(d_{\Sigma}=0,1\) the ratios are \(1,\sqrt2\), respectively.
Thus for \(0\le i\le6\),
\[
 \sum_{q,r} w_{qr}(1+d_{\Sigma})^i
 \le (3/2)^6\left(\sum_{j\in\mathbb Z}\langle j\rangle^{-2}\right)^2 .
\]
At fixed \(n,m,q,r\) with \(m-n=q+r\), write \(K_{qr}(g_b)\) for the sum of the two terms in \eqref{high:exact} and \(K_{0,qr}\) for their principal approximation \(K_0\) above. Set
\[
 E^{q,r}_{nm}=K_{qr}(g_b)-K_{0,qr}.
\]
The explicit time derivative cancels once at the final shift. Each entry of this difference is bilinear in the field coefficients at \(r,-r\) and the test at \(q\). The bounds above hold separately for each such choice with uniform constants. Combining the small and large shifts and using \(X\ge31A/64\ge1\) on the support gives
\[
 \sup_{m-n=q+r}\frac{\|E^{q,r}_{nm}\|_{\rm op}}{n^Rm^R}
 \lesssim_{\rm u}
 \frac{(\varepsilon A^{-2}+A^{-5/2})\rho^{-2}
       +\varepsilon A^{-2}\rho^{-1}+\varepsilon A^{-1}+A^{-5}}
      {(1+q^2)(1+r^2)} .
\]
For each final difference \(d'\), apply the triangle inequality to the sum over \(q\) with \(r=d'-q\), then take the supremum over the positive carriers on that diagonal. The substitution \((d',q)\mapsto(q,d'-q)\) is a bijection of \(\mathbb Z^2\). Summation of the displayed majorant proves the first kernel bound of the lemma. No coefficient or midpoint needs to be held fixed across different shifts.

Absolute convergence here concerns the errors \(E^{q,r}_{nm}\) after the two endpoints have been added and the principal term has been subtracted at the same shifts. Let \(F_n,G_m\) be the norms of the input Fourier vectors multiplied by \(n^R,m^R\), respectively, extended by zero at nonpositive indices. At fixed \(q,r\),
\[
 \sum_n F_nG_{n+q+r}\le\|F\|_{\ell^2}\|G\|_{\ell^2}.
\]
Consequently, with \(m=n+q+r\),
\[
 \sum_{q,r\in\mathbb Z}\ \sum_{\substack{n>0\\m>0}}
 \big|f_n^{\rm t}E^{q,r}_{nm}\bar k_m\big|
 \le \|f\|_R\|k\|_R
       \sum_{q,r\in\mathbb Z}\sup_{m-n=q+r}
          \frac{\|E^{q,r}_{nm}\|_{\rm op}}{n^Rm^R}<\infty .
\]
Restricting one input to any tail replaces its norm by the corresponding tail norm with the same constant. Regrouping these errors by \(q+r\) is therefore legitimate.

The raw endpoint series need not converge absolutely even at the flat state. Take \(q=r=0\), use a single branch and choose \(p(n)=n^{2R}\) there for all sufficiently large \(n\), with a smooth lower cutoff. Set \(f_n=k_n=n^{-R-3/4}\) on that branch. The squared norm is \(\sum_{n>0} n^{-3/2}\), whereas either half-order endpoint has absolute tail \(\sum_{n\gg1} n^{-1}\). The two terms cancel at every frequency.

\paragraph{Actual background.}
Set \(P_\pm=\eta_\pm P(X\pm r/2)\), with invalid endpoints zero. The mean value theorem for small shifts and \(1<128d_{\Sigma}/X\) for large ones give
\[
 \frac{|P_+|+|P_-|}{n^R m^R}\lesssim\langle q\rangle^{-8},
\ \frac{|P_+-P_-|}{n^R m^R}\lesssim\langle q\rangle^{-8}d_{\Sigma}/X.
\]
Across branches we can gain an extra \(\varepsilon X^{-1/2}\). The differences of real coefficients lead to the following expressions for \(\beta=1,1/2\), corresponding to transport and same-branch roots, respectively. If either endpoint contributes, \(n,m\asymp X\), hence
\[
 \frac{|n^\beta P_+-m^\beta P_-|}{n^R m^R}
 \le\frac{n^\beta |P_+-P_-|+|n^\beta-m^\beta||P_-|}{n^R m^R}
 \lesssim_{\rm u}\langle q\rangle^{-8}d_{\Sigma} X^{\beta-1}.
\]
When neither contributes the difference vanishes. For cross-branch root sums the off-diagonal factor absorbs \(\sqrt X\) even at zero shift. Thus the normalized background difference is bounded termwise by
\[
 C\langle q\rangle^{-8}
 \left((1+d_{\Sigma})(|\delta b_r|+|\delta\lambda_r|)
    +\sum_{\pm}(\|\delta\mathsf R_{\pm r}\|+\|\delta\mathsf T_{\pm r}\|)\right).
\]
The \(C_x^8\) estimate for the difference of the backgrounds gives \(C\eta_* w_{qr}(1+d_{\Sigma})\). The factor \(1\) covers both the cross-branch root sum at \(q=r=0\) and the order-zero matrix. Both expressions keep \(p,\partial_t p\) fixed, so no time derivative of a background difference occurs.
\end{proof}

\subsection{Exact diagonal identities and two cross-branch corrections}\label{high:feedback}

First derive identities for the full field and then specify errors on the truncated background. Define the real functions \(p_0,u_0\) and complex quantities \(r_*,t_*\) by
\[
 p_0+iu_0=V_x/\bar Z,\ r_*=(-b_x-\bar q_0)/2,\ t_*=(\bar d-\bar c)/2 .
\]
Here \(p_0\) is the real part of the velocity ratio, independent of the matrix \(p\). By \(D_t\log Z=p_0-iu_0-b_x\), \(\log A_b=2i\arg Z-\log\lambda\) and \(B_{\rm div}=2p_0\),
\begin{equation}\label{high:density}
\begin{aligned}
 &D_t\log\lambda=D_t\log\zeta-p_0+b_x,\ q_0=-2iu_0-D_t\log\zeta-p_0-\tfrac32 b_x,\\
 &r_*=\tfrac12(p_0+D_t\log\zeta+b_x/2)-iu_0,\\
 &b_x+2\Re\mathsf R_{\tau\tau}=D_t\log J-\tfrac52 b_x,\ 2\Re\mathsf T_{\tau\tau}=-\tfrac32\tau\lambda_x .
\end{aligned}
\end{equation}
Use the continuous branch of \(\arg Z\) near \(Z=1\).

\begin{lemma}\label{high:exactamp}
Set \(\mathcal E=\lambda_x+\lambda(\log\zeta)_x\). On the actual untruncated background \(a_*=u_0/\lambda\) satisfies
\[
 (D_t+b_x/2)a_*=-\mathcal E+\frac{\Im(r_*^2)}{\lambda}.
\]
On \(g_b\) the errors in \eqref{high:density} and the amplitude equation above are \(O_{C_x^2}(\eta_*)\).
\end{lemma}
\begin{proof}
Since \(D_t V_x=\partial_xD_t V-b_xV_x\), quotient differentiation gives
\[
 D_t\left(\frac{V_x}{\bar Z}\right)
 =\frac{i}{\bar Z}\left(\frac{\zeta^2 Z_x}{Z^2}
                      -\frac{2\zeta\zeta_x}{Z}\right)
       -\left(\frac{V_x}{\bar Z}\right)^2 .
\]
Specifically the denominator derivative contributes \(+b_x V_x/\bar Z\), cancelling the commutator. Taking imaginary parts gives
\[
 D_t u_0=\lambda^2\partial_x\log|Z|
       -2\lambda^2\partial_x\log\zeta-2p_0 u_0
       =-\lambda\mathcal E-2p_0u_0 .
\]
After division by \(\lambda\) the coefficient of \(a_*\) is \(-2p_0-D_t\log\lambda+b_x/2=-(p_0+D_t\log\zeta+b_x/2)\). By \eqref{high:density} this gives exactly \(\Im(r_*^2)/\lambda\).

On \(g_b\) the coefficient identities involve just one field insertion, covered by the preceding lower-regularity difference bound.
\end{proof}

\begin{lemma}\label{weights:matrix}
Under the assumptions of Proposition~\ref{high:main} there exists, supported in \(n\ge A/2\), a Hermitian matrix \(p\) satisfying \eqref{high:size} uniformly in \(a_0\) and
\begin{equation}\label{high:bounded}
[\mathcal M(p)]_{2,0}\lesssim_{\rm u}\delta_{\rm sc}+\eta_*+\varepsilon A^{-1},\ [p-P_H{\rm Id}]_{2,0}\lesssim_{\rm u}\varepsilon .
\end{equation}
\end{lemma}
\begin{proof}
\emph{Feedback from the first correction.}
The two-branch left symbols in \eqref{high:operator} before spatial Fourier expansion are
\[
 -in b\,{\rm Id}
 +\begin{pmatrix}
 -i\sqrt n\,\lambda+r_0+h t_0&r_*+h t_*\\
 r_*-h t_*&i\sqrt n\,\lambda+r_0-h t_0
 \end{pmatrix},
\ r_0=\frac{-b_x+\bar q_0}{2},\ t_0=\frac{\bar c+\bar d}{2}.
\]
Here \(r_*,t_*\) were defined at the start of this subsection. For \(n\ge A/2\) put
\[
 G_\tau=n^{-5/2}J^{-1}W_H(t,\xi_\tau),\ p_\tau=G_\tau(1+\tau h a_*),\ P=\operatorname{diag}(p_+,p_-).
\]
Since \(\xi_\tau-\ell=O(\varepsilon)\), for \(A/2\le n\le3A/4\) and sufficiently small amplitude the quantity \(W_H(t,\xi_\tau)\) vanishes identically, so extension by zero below is smooth. For \(\alpha\ne\delta\) take
\[
 (\mathsf S_1)_{\alpha\delta}
 =\frac{h}{\Delta_{\alpha\delta}}
 \left(\mathsf N_{\delta\alpha}p_\delta
            +p_\alpha\overline{\mathsf N_{\alpha\delta}}\right),
\ (\mathsf S_1)_{\tau\tau}=0 .
\]
Interchanging \(\alpha,\delta\) conjugates both numerator and denominator. Fix a branch \(\tau\) and abbreviate \(u_*=\mathsf N_{-\tau,\tau}\), \(v_*=\mathsf N_{\tau,-\tau}\) and \(\iota=h/(2i\tau\lambda)\). By \eqref{high:principal} the first correction contributes exactly the diagonal term
\[
\begin{aligned}
 &u_*(\mathsf S_1)_{-\tau,\tau}+
 \bar u_*(\mathsf S_1)_{\tau,-\tau}=-\iota u_*(\bar u_*p_{-\tau}+v_*p_\tau)
   +\iota\bar u_*(u_*p_{-\tau}+\bar v_*p_\tau)\\
 &=\iota\big[(|u_*|^2-|u_*|^2)p_{-\tau}
           +(\bar u_*\bar v_*-u_*v_*)p_\tau\big].
\end{aligned}
\]
Here we use \(\bar\iota=-\iota\). Inserting \(u_*=r_*-\tau h t_*,\ v_*=r_*+\tau h t_*\) gives
\begin{equation}\label{high:feed}
\mathcal M(\mathsf S_1)_{\tau\tau}=2\Re\big(\mathsf N_{-\tau,\tau}
          \overline{(\mathsf S_1)_{\tau,-\tau}}\big)
 =-\frac{\tau h}{\lambda}
       \Im(\mathsf N_{-\tau,\tau}\mathsf N_{\tau,-\tau})\,p_\tau
 =-\frac{\tau h}{\lambda}\Im(r_*^2-h^2t_*^2)\,p_\tau .
\end{equation}
Thus even if \(p_{-\tau}\) and \(p_\tau\) lie at different plateau boundaries, there is no difference of weights to estimate. This holds for any two real weights before using the amplitude equation.

In the diagonal part denote \(b_x+2\Re\mathsf N_{\tau\tau}\) by \(\kappa_\tau\). By \eqref{high:density} and \(\mathfrak D_\tau\ell=-b_x-\tau h\lambda_x\) the coefficient corresponding to density \(n^{-5/2}J^{-1}\) is
\[
\begin{aligned}
 &\mathfrak D_\tau\log(n^{-5/2}J^{-1})
        +\kappa_\tau+\tau h\lambda_x/2
\\
 &\ =\tau h\left(\tfrac32\lambda_x-\tfrac12\lambda(\log J)_x\right)
       +O_{C_x^2}(\eta_*)
 =\tau h\mathcal E+O_{C_x^2}(\eta_*).
\end{aligned}
\]
We take logarithms only of the strictly positive density, never of \(W_H\) or \(p_\tau\). Also
\[
\mathfrak D_\tau(\tau h a_*)
=\tau h(D_t+b_x/2)a_*
+\tfrac12 h^2\partial_x(\lambda a_*).
\]
To check individual errors put
\[
B_\tau^\circ=1+\tau h a_*,\ H^\circ=\mathcal E-\Im(r_*^2)/\lambda,\ F_\tau^\circ=n^{-5/2}J^{-1}\mathfrak D_\tau[W_H(t,\xi_\tau)] .
\]
Without dividing by the weight, substitute \eqref{high:feed} into the differentiated product above to obtain
\begin{equation}\label{high:diag}
\begin{aligned}
 &\mathcal M(P+\mathsf S_1)_{\tau\tau}=\tau h G_\tau\left[(D_t+b_x/2)a_*
                +\mathcal E-\Im(r_*^2)/\lambda\right]+\mathcal E_\tau,\\
 &n^{-2R}\|\mathcal E_\tau\|_{C_x^2}\lesssim_{\rm u}\delta_{\rm sc}+\eta_*+\varepsilon h^2 .
\end{aligned}
\end{equation}
Apart from the projection error \(O_{C_x^2}(n^{2R}\eta_*)\), the remainder equals
\[
 B_\tau^\circ F_\tau^\circ+
G_\tau\left\{h^2\left[a_* H^\circ+
\tfrac12\partial_x(\lambda a_*)\right]
       +\frac{\tau h^3}{\lambda}B_\tau^\circ\Im(t_*^2)\right\}.
\]
By \eqref{high:scalar} the first term after normalization is at most \(C\delta_{\rm sc}\). The remaining terms need only the bound on \(G_\tau\) below. Lemma~\ref{high:exactamp} annihilates the brackets in the first identity in \eqref{high:diag}, leaving only \(O_{C_x^2}(\eta_*)\) on the truncated background. Omitting the amplitude factor by taking \(p_\tau=G_\tau\) would leave \(\tau h G_\tau H^\circ\), generally bounded after normalization only by \(C\varepsilon h\). The exact amplitude reduces the cost to \(C(\eta_*+\varepsilon h^2)\) with \(h^2\le 2/A\). Keeping the linear amplitude cancellation but dropping only the quadratic term corresponding to \(\Im(r_*^2)/\lambda\) gives by degree counting just \(C\varepsilon^2h\), which near \(n\asymp A\) is \(O(a_0^{-1/2}\varepsilon^4)\). This quadratic term need not vanish. For example take \(\mathbf W=0,\ V=\delta e^{-ix}\) with sufficiently small real \(\delta\). Then \(p_0=-\delta\sin x,\ u_0=-\delta\cos x,\ b_x=2p_0\) and \(D_t\log\zeta=O(\delta^2)\), hence \(\Im(r_*^2)=-2\delta^2\sin x\cos x+O(\delta^3)\). This tests the symbol itself and asserts no lower bound for an energy derivative of that order.

\paragraph{Cost of frequency differentiation.}
By \eqref{high:scalar}, for \(a\le8,j\le3\),
\[
 [G_\tau]_{a,j}+[p_\tau]_{a,j}\lesssim M_j^\rho,\ [p_\tau-P_H]_{8,0}\lesssim\varepsilon .
\]
If \(k\) derivatives hit the outer weight then at least \((k-j)_+\) inner factors carry spatial derivatives, each gaining \(\varepsilon\). Thus \(M_k^\rho\varepsilon^{(k-j)_+}\lesssim M_j^\rho\). When \(j=0\) and \(k>0\) we retain another \(\varepsilon\). The zeroth difference uses one outer weight derivative and \(\xi_\tau-\ell=O(\varepsilon)\). By the above and \eqref{high:diag}, writing \(\mathfrak r_\tau=(\mathcal T+\kappa_\tau)p_\tau\), we have
\[
n^{-2R}\|\mathfrak r_\tau\|_{C_x^2}
     \lesssim_{\rm u}\varepsilon h+\delta_{\rm sc}+\eta_* .
\]
Indeed subtract from \(\mathcal M(P+\mathsf S_1)_{\tau\tau}\) the terms \eqref{high:feed} and \((\mathcal JP)_{\tau\tau}\). In the latter \(\partial_x p_\tau\) already carries \(\varepsilon\) while \(\lambda_x\partial_\ell p_\tau\) uses only \(M_1^\rho=1\).

\paragraph{Second correction.}
Fix \((\alpha,\delta)\) with \(\delta=-\alpha\) and write \(\Delta=\Delta_{\alpha\delta}\), \(\kappa_{\alpha\delta}=b_x+\mathsf N_{\alpha\alpha}
                               +\overline{\mathsf N_{\delta\delta}}\). For \(\nu=\pm1\) define on these branches
\[
\begin{aligned}
 &C_\nu=\frac{h}{\Delta}
  \left(\mathbf1_{\nu=\delta}\mathsf N_{\delta\alpha}
    +\mathbf1_{\nu=\alpha}\overline{\mathsf N_{\alpha\delta}}\right),\ \mathcal A_\nu f=\mathcal T f+(\kappa_{\alpha\delta}-\kappa_\nu)f,\ B_\nu=\frac{h}{\Delta}\mathcal A_\nu C_\nu,\\
 &(\mathsf S_1)_{\alpha\delta}=\sum_\nu C_\nu p_\nu,\ (\mathsf S_2)_{\alpha\delta}=\sum_\nu B_\nu p_\nu,\ (\mathsf S_2)_{\tau\tau}=0,\ p=P+\mathsf S_1+\mathsf S_2.
\end{aligned}
\]
Exchanging branches conjugates both coefficients \(C_\nu,B_\nu\), so \(p\) is Hermitian. Since \(\lambda\ge1/2\) gives \(|\Delta|\ge1\) and \(\mathcal T(h^j f)=h^j(D_t f+jb_x f/2)\) for frequency-independent \(f\), these coefficients are finite polynomials in \(h\). Termwise for \(0\le j\le3\),
\[
 \|\partial_\ell^j C_\nu\|_{C_x^8}\lesssim\varepsilon h,\ \|\partial_\ell^j B_\nu\|_{C_x^8}
           +\|\mathcal A_\nu B_\nu\|_{C_x^2}\lesssim\varepsilon h^2 .
\]
Up to two time derivatives in \(\mathcal A_\nu B_\nu\) fall on the background coefficients controlled in Section~\ref{high:input}. We keep \(\mathfrak r_\nu=(\mathcal T+\kappa_\nu)p_\nu\) intact. This proves \eqref{high:size}. For any zero-diagonal matrix \(S\) we have \(\mathcal M(S)_{\alpha\delta}
   =(\mathcal T+\kappa_{\alpha\delta}-\Delta/h) S_{\alpha\delta}\) since there are only two branches. First \(-\Delta\mathsf S_1/h\) cancels the cross-branch part of \(\mathcal M(P)\), then \(-\Delta\mathsf S_2/h\) cancels \(\sum_\nu(\mathcal A_\nu C_\nu)p_\nu\), leaving the exact remainder
\[
 \mathcal M(p)_{\alpha\delta}
   =\sum_\nu(C_\nu+B_\nu)\mathfrak r_\nu+\sum_\nu(\mathcal A_\nu B_\nu)p_\nu .
\]
To compute the diagonal contribution of the second correction take \((\alpha,\delta)=(\tau,-\tau)\) with \(u_*,v_*,\iota\) as above. Then \(C_\tau=\iota\bar v_*\) and \(C_{-\tau}=\iota u_*\), hence
\[
 \mathcal M(\mathsf S_2)_{\tau\tau}
 =2\Re\!\left\{u_*\,\overline{\iota
       \mathcal A_\tau(\iota\bar v_*)}\right\}p_\tau
  +2\Re\!\left\{u_*\,\overline{\iota
       \mathcal A_{-\tau}(\iota u_*)}\right\}p_{-\tau}.
\]
Both coefficients are \(O(\varepsilon^2 h^2)\).
No comparison of the centers for \(p_+\) and \(p_-\) is needed.
Put \(d_s=\delta_{\rm sc}+\eta_*\). After division by \(n^{2R}\),
the bound for \(\mathfrak r_\nu\) above controls the two cross-branch sums by
\(O(\varepsilon h(\varepsilon h+d_s))\) and \(O(\varepsilon h^2)\)
in \(C_x^2\), respectively. The diagonal costs
\(O(d_s+\varepsilon h^2+\varepsilon^2h^2)\).
This gives \eqref{high:bounded}. In particular we never differentiate
\(\mathfrak r_\nu\), so only one time derivative of the outer weight,
characteristics and actions is needed.

\end{proof}

\subsection{Limit at strong regularity by smoothing only the carriers}\label{high:limit}
\begin{lemma}\label{kernel:kernel}
Under the assumptions of Proposition~\ref{high:main} take the matrix of Lemma~\ref{weights:matrix} denoted by \(p\). Define a nonnegative sequence
\[
  \Xi(d')=\sum_{q+r=d'}\frac{(1+|q|+|r|)^6}
                       {\langle q\rangle^8\langle r\rangle^8}.
\]
Then \(\|\Xi\|_{\ell^1}<\infty\). Write \(K^H_{nm}=\mathbf1_{n=m}P_H(t,n){\rm Id}\). For \(n,m>0\),
\[
\|(\mathcal P_t-K^H)_{nm}\|_{\rm op}\lesssim_{\rm u}\varepsilon\,n^Rm^R\Xi(m-n),\ \|(\mathcal Q_{g,t})_{nm}\|_{\rm op}\lesssim_{\rm u}\mathfrak e\,n^Rm^R\Xi(m-n).
\]
Both left-hand sides are supported in \(n,m\ge A/8,\ 1/2\le n/m\le2\). In particular the two kernel norms \(\|\cdot\|_{\triangle,R}\) are bounded respectively by \(C\varepsilon,C\mathfrak e\). For \(f,k\in H^R_+\) the absolute pairing sums are bounded respectively by \(C\varepsilon \mathfrak t_A(f)\mathfrak t_A(k),\ C\mathfrak e \mathfrak t_A(f)\mathfrak t_A(k)\).
\end{lemma}
\begin{proof}
The term \(q=d',r=0\) gives \(\Xi(d')\ge\langle d'\rangle^{-2}\) and summability follows from the sixth absolute moment in Section~\ref{high:pair}. For \(d'=m-n\) retain \(K_{qr}(c_*)\) and \(K_{0,qr}\) from Lemma~\ref{high:discrete}. Only \(L_r\) and its conjugate counterpart vary with the background in \(K_{qr}(c_*)\), and \(K_{0,qr}\) is always evaluated at \(g_b\). The kernel identity by shifts is
\[
(\mathcal Q_{g,t})_{nm}=\eta_0\big(\mathcal M(p)\big)_{d'}(X)
 +\sum_{q+r=d'}\big(K_{qr}(g_b)-K_{0,qr}\big)
       +\sum_{q+r=d'}\big(K_{qr}(g)-K_{qr}(g_b)\big).
\]
Indeed the first term equals \(\eta_0(\partial_t p)_{d'}(X)+\sum_{q+r=d'}K_{0,qr}\). If \(\eta_0=0\) take the entire term to be zero. At fixed frequencies spatial smoothness gives absolute convergence of the principal convolution, while the original paths use only finitely many integer shifts. This decomposition retains exactly one explicit time derivative.

For the first term use \eqref{high:bounded}, where the diagonal feedback at a common point has already been combined by \eqref{high:feed} and the remainders from both cross-branch corrections remain in \(\mathcal M(p)\). Two spatial derivatives give the normalized bound \(C(\delta_{\rm sc}+\eta_*+\varepsilon A^{-1})\langle d'\rangle^{-2}\). Likewise the normalized \(\mathcal P_t-K^H\) is bounded by \(C\varepsilon\langle d'\rangle^{-2}\). For each \(q,r\) the two tables of Lemma~\ref{high:discrete} bound the first difference by
\[
 \frac{\|K_{qr}(g_b)-K_{0,qr}\|_{\rm op}}
      {n^Rm^R w_{qr}(1+d_{\Sigma})^6}
 \lesssim_{\rm u}
 \begin{cases}
   (\varepsilon A^{-2}+A^{-5/2})\rho^{-2}+\varepsilon A^{-1},
                &d_{\Sigma}\le X/128,\\
   A^{-5},& d_{\Sigma}>X/128 .
 \end{cases}
\]
The background replacement costs \(C\eta_*\) with the same
normalization. This proves the two entry bounds, including the case
when only one endpoint contributes.
By the sixth moment estimate in Section~\ref{high:pair},
the summand of \(\Xi\) is bounded by
\((3/2)^6\langle q\rangle^{-2}\langle r\rangle^{-2}\).
For \(|q+r|>B\) one of \(|q|,|r|\) exceeds \(B/2\), so
\(\sum_{|d'|>B}\Xi(d')\lesssim B^{-1}\) for every real \(B\ge1\).
Cauchy--Schwarz at each shift gives
\[
 \sum_{\substack{n,m\ge A/8\\m-n\in E}}
 n^R|f_n|m^R|k_m|\Xi(m-n)
 \le\mathfrak t_A(f)\mathfrak t_A(k)\sum_{d'\in E}\Xi(d')
\ (E\subseteq\mathbb Z).
\]
Taking all shifts proves the lemma. By \eqref{weights:schur},
discarding \(|m-n|>B\) costs \(O(\mathfrak e/B)\) in the operator
norm of \(\mathcal Q_{g,t}:H_+^R\to H_+^{-R}\).
The diagonal still contains arbitrarily large carriers. Its control
in the smoothing limit will use continuity of the trajectory.
\end{proof}

\begin{proof}[Proof of Proposition~\ref{high:main}]
Lemma~\ref{kernel:kernel} first gives the claimed comparison of \(E_H\) with its diagonal part and
\[
 \|\mathcal P_t\|_{\triangle,R}\lesssim_{\rm u}1,\ \|\mathcal Q_{g,t}\|_{\triangle,R}\lesssim_{\rm u}\mathfrak e .
\]
Thus both forms extend uniquely by continuity to \(H^R_+\times H^R_+\). The kernel of \(\mathcal P_t\) restricts each endpoint to \(n\ge A/8\), including the principal multiplier. On this support \(n^R\le(8/A)n^{R+1}\), so \eqref{high:forcing} gives
\[
 \|\Pi_{\ge A/8}F\|_R\le(8/A)\|F\|_{R+1}
 \lesssim_{\rm u}\varepsilon A^{-1}\|U\|_R^2 .
\]
Only the output of the remainder is projected. The two solution slots of \(\mathcal Q_{g,t}\) each supply a factor \(\mathfrak t_A\). Each forcing term has one such slot, and its other slot supplies the preceding bound with \(\varepsilon A^{-1}\le\mathfrak e\). Thus
\[
\mathcal D(t)=\Re\{\mathcal Q_{g,t}(U,U)+
                \mathcal P_t(F,U)+\mathcal P_t(U,F)\},\ |\mathcal D(t)|\lesssim_{\rm u}\mathfrak e\,(\mathfrak t_A^2+\|U\|_R^2 \mathfrak t_A).
\]
Since \(\mathfrak t_A\le\|U\|_R\le B_*\), the last factor
is at most \((1+B_*)\|U\|_R^2\).
The cross-branch cost \(\varepsilon A^{-2}\rho^{-1}\) is absorbed
by \(\varepsilon A^{-2}\rho^{-2}\), and the diagonal feedback
\(\varepsilon^2 A^{-1}\) by \(\varepsilon A^{-1}\).
For \(x=\varepsilon^{-1/2048}\) and \(L\ge2\),
\(L\le x<L+1\le L^2\), hence
\(\eta_*/\varepsilon^5=x^{8192}L^{-50000}\le L^{-33616}\).
Using \(A=a_0\varepsilon^{-4}\) and \(\rho^{-1}=64b_{\rm W}L^{10}\)
in the definition of \(\mathfrak e\) now gives

\begin{equation}\label{weights:cost}
 \frac{\mathfrak e}{\varepsilon^5}\lesssim_{\rm u}
 \frac{\delta_{\rm sc}}{\varepsilon^5}+1+
a_0^{-1}
 +a_0^{-2}\varepsilon^{4-20/2048}
 +a_0^{-5/2}\varepsilon^{5-20/2048}+a_0^{-5}\varepsilon^{15}.
\end{equation}
For fixed \(a_0\) the last three terms tend to zero.
The matrix shift, the corrected \(h^2\) remainder and the projected
forcing contribute \(\varepsilon A^{-1}=a_0^{-1}\varepsilon^5\).
This coefficient enters the lifespan constant in Section~\ref{lifespan:fix}.

To prove \(\dot E_H=\mathcal D\) take a smooth real cutoff \(S_{K_{\rm sm}}=\varphi(|D_x|/{K_{\rm sm}})\) with \(\varphi=1\) on \([0,1]\), \(\varphi=0\) on \([2,\infty)\) and \(0\le\varphi\le1\). Only here \({K_{\rm sm}}\ge1\) is a smoothing parameter. Keeping all backgrounds, weights and the trajectory fixed, put \(U_{K_{\rm sm}}=S_{K_{\rm sm}}U\) and \(E_{K_{\rm sm}}=\Re\mathcal P_t(U_{K_{\rm sm}},U_{K_{\rm sm}})\). The smoothed equation is
\[
 \dot U_{K_{\rm sm}}=\mathcal L_g U_{K_{\rm sm}}+S_{K_{\rm sm}}F+\mathcal C_{K_{\rm sm}},\ \mathcal C_{K_{\rm sm}}=[S_{K_{\rm sm}},\mathcal L_g]U .
\]
Differentiating the finite sum \(E_{K_{\rm sm}}\) gives
\[
\begin{aligned}
 &\dot E_{K_{\rm sm}}=\Re\big\{\mathcal Q_{g,t}(U_{K_{\rm sm}},U_{K_{\rm sm}})+\mathcal P_t(S_{K_{\rm sm}}F,U_{K_{\rm sm}})
      +\mathcal P_t(U_{K_{\rm sm}},S_{K_{\rm sm}}F)\\
 &{}+\mathcal P_t(\mathcal C_{K_{\rm sm}},U_{K_{\rm sm}})+\mathcal P_t(U_{K_{\rm sm}},\mathcal C_{K_{\rm sm}})\big\}.
\end{aligned}
\]
The commutator satisfies the following bound for each \(f\in H_+^R\),
\(\|[S_{K_{\rm sm}},\mathcal L_g]f\|_R\lesssim\varepsilon\mathfrak t_{K_{\rm sm}}(f)\).
Indeed, for order \(\beta\in\{1,1/2,0,-1/2\}\) and coefficient \(c\),
distinct cutoff values force \(\max(n,n+r)>{K_{\rm sm}}\),
\(\min(n,n+r)<2{K_{\rm sm}}\). The paraproduct ratio is between \(31/33\)
and \(33/31\), so both frequencies lie in \((31{K_{\rm sm}}/33,66{K_{\rm sm}}/31)\).
The mean value theorem bounds the kernel by
\(C|c_r||r|{K_{\rm sm}}^{\beta-1}\). Translate the weighted \(\ell^2\)
sequence at fixed \(r\) and sum using \({K_{\rm sm}}^{\beta-1}\le1\) and
\(\sum_r|r c_r|\lesssim\varepsilon\), valid also for \(\lambda\)
since its mean drops out. Midpoint support puts the other endpoint
above \(31{K_{\rm sm}}/66>{K_{\rm sm}}/8\). Thus the last two terms cost
\(C\varepsilon\mathfrak t_{K_{\rm sm}}^2\).

Compare the three remaining kernels with \(\mathcal D\). The multiplier in the difference is \(\varphi(n/{K_{\rm sm}})\varphi(m/{K_{\rm sm}})-1\). Its modulus is at most one. Wherever nonzero, one endpoint exceeds \({K_{\rm sm}}\) and the other exceeds \({K_{\rm sm}}/8\) by comparability. For \(\mathcal Q_{g,t}\) use \(\mathfrak t_{K_{\rm sm}}\) at both endpoints. In the remainder term still restrict the output at the \(F\) endpoint to frequencies above \(A/8\). Hence
\[
 |E_{K_{\rm sm}}-E_H|\lesssim_{\rm u} \mathfrak t_{K_{\rm sm}}^2,\ |\dot E_{K_{\rm sm}}-\mathcal D|\lesssim_{\rm u}(\varepsilon+\mathfrak e)\mathfrak t_{K_{\rm sm}}^2
                   +\varepsilon A^{-1}\|U\|_R^2 \mathfrak t_{K_{\rm sm}} .
\]
For fixed \(a_0\), \eqref{high:scalar} and \eqref{weights:cost}
give \(\mathfrak e=O(\varepsilon^5)\).
Fix the amplitude, solution and closed interval \(\mathcal I\),
even if it ends at a first hit. Compactness of \(U(\mathcal I)\)
gives \(b_{K_{\rm sm}}=\sup_{\mathcal I}\mathfrak t_{K_{\rm sm}}(U(t))\to0\) by applying
the projections to a finite net. Thus \(E_{K_{\rm sm}}\to E_H\) and
\(\dot E_{K_{\rm sm}}\to\mathcal D\) uniformly. Passing to the limit in the
fundamental theorem of calculus gives \(E_H\in C^1\) with
\(\dot E_H=\mathcal D\). The resulting bound \eqref{weights:master}
is uniform over the family, although \(b_{K_{\rm sm}}\) need not be.
For instance, fix a time with \(b_r\ne0\), \(r\ne0\). Choose
\(1<y<2\) with \(\varphi'(y)\ne0\), put \(N=\lfloor y K_{\rm sm}\rfloor\)
and take \(f_n=\mathbf1_{n=N}N^{-R}(1,0)^{\rm t}\).
At output \(N+r\) the paraproduct cutoff is eventually one. After
weighting, terms of order at most \(1/2\) cost \(O_r(K_{\rm sm}^{-1/2})\)
by the cutoff difference, whereas transport has limiting magnitude
\(|ry b_r\varphi'(y)|>0\) by the mean value theorem.
Thus \([S_{K_{\rm sm}},\mathcal L_g]\) need not tend to zero in
operator norm on \(H^R\).
\end{proof}

\begin{corollary}\label{weights:coercive}
For any \(f\in H^R_+\),
\[
(e^{-C_{\rm eq}}-C\varepsilon)\|f\|_R^2
 \le \sum_{n>0}P_L(n)|f_n|^2+\mathcal P_t(f,f)
 \le (1+C\varepsilon)\|f\|_R^2,
\]
where \(C\) is independent of \(a_0\).
\end{corollary}
\begin{proof}
The second estimate in \eqref{high:bounded} and \eqref{weights:schur} bound the nonprincipal terms by \(C\varepsilon\|f\|_R^2\). The principal multiplier at each mode is \(n^{-5/2}W(t,\log n)\), so apply both bounds on \(W\). More explicitly, the subscript of \(P_L\) indicates the low-region weight, whereas \(\Pi_{\le L}\) applies to the background and original slots. On \(L<n\le A\) we still have \(P_L(n)=n^{2R}\) and \(P_H(t,n)=0\), while on \(A<n\le2A\) their sum is \(n^{2R}\). Thus the low principal weight directly controls the strong norm on \(L<n\le A\) without recovering \(R\) derivatives from the weak variable.
\end{proof}

\subsection{Inputs for scalar characteristics and the quartic velocity}\label{high:transport}

We now deduce from the weak equation, initial margin and increment constraints of Section~\ref{actions:sec} the estimate \eqref{high:scalar}, independently of the preceding discrete pairing. Write \(s=99486,\ s_1=s+384,\ d_{\rm wt}=2R+42,\ b_{\rm wt}=d_{\rm wt}+3\). Below \(d_{\rm wt}\) denotes the denominator exponent \(d\) of Theorem~A, distinct from the coefficient of order minus one-half. Along the same solution use the normalized variable from the quintic state transformation of Section~\ref{normal:sec}, denoted by \(z\) with \(I_j=|z_j|^2\). The weak dynamics are
\begin{equation}\label{high:weak}
\begin{aligned}
 &\dot z_j={}-i(\sqrt{|j|}+\varepsilon^2(\mathsf B I)_j)z_j
                    +\varepsilon^3(X_5)_j+(V_*)_j,\\
 &V_*={}\varepsilon^4 X_6+r_5,\ \|z\|_{s_1}\lesssim_{\rm u}1,\ \|V_*\|_s\lesssim_{\rm u}\varepsilon^4,\ \|r_5\|_{s+256}\lesssim_{\rm u}\varepsilon^5 .
\end{aligned}
\end{equation}
For \(d=5,6\) the resonant Hamiltonians \(Z_5,Z_6\) have fields \(X_d=-i\partial_{\bar z}Z_d\), with ordered kernels bounded by \(C N^{128}\) for maximum magnitude \(N\). Recall the slot convention of Section~\ref{actions:weak} and \(Q_\alpha,M(I),D_\alpha(I)\) from Section~\ref{actions:angle}. Write \(D_{\alpha,j}\) for the coefficient of \(I_j\) in the divisor. For a nonzero angle \(\alpha\), let \(k_\alpha,m_\alpha\) be the minimum and maximum magnitudes in its support. The set \(\mathfrak H_L\) consists of the following angles with \(Q_\alpha\ne0\), using only slots with \(0<|j|\le L\).
\begin{itemize}
 \item Three or four slots with zero temporal root sum.
 \item The sum of the net angles of two triples, each with zero temporal root sum.
 \item The sum of the net angles of a triple with zero temporal root sum and an exactly resonant quintuple.
\end{itemize}
Count slots with multiplicity, allowing cancellation in the total angle. Each angle satisfies \(m_\alpha\le L,\ 0<\|\alpha\|_1\le8\). We impose lower bounds only for \(\alpha\in\mathfrak H_L\), but measure increments between times on the full action sequence. Precisely, require
\begin{equation}\label{high:slow}
k_\alpha^{d_{\rm wt}}|D_\alpha(I)|\ge2\gamma,\ \|I(t)-I(t')\|_+\lesssim_{\rm u}\varepsilon+\varepsilon^5|t-t'|,\ \|x\|_+=\max_{1\le k\le L}
       k^{d_{\rm wt}}\sum_{|j|\ge k}|j|^3|x_j| .
\end{equation}
Column \(D_{\alpha,j}\) vanishes for \(|j|<k_\alpha\). For the remaining columns the summands with \(|i|<|j|\) have normalized size \(x(1-x)\le1/4\), \(x=|i|/|j|\), per unit of mass after dividing by \(|j|^3\). The diagonal costs \(1/2\) and uses disjoint mass. For the root-balanced angles here we have the sharper bound
\[
 \frac{\pi|D_{\alpha,j}|}{|j|^3}
 \le \tfrac14\sum_{|i|<|j|}|\alpha_i|+\tfrac12|\alpha_j|\le\tfrac72 .
\]
Indeed any active \(|i|>|j|\) uses at least one of the eight units and contributes zero. Otherwise root balance gives \(|\alpha_j|\le\sum_{i\ne j}|\alpha_i|\), so \(|\alpha_j|\le4\) and the right side is at most three. The value \(7/2\) is attained at \(j=1\) by \(7e_1-e_{49}\) in the larger class of all root-balanced angles of length at most eight. We need only the upper bound on \(\mathfrak H_L\). Thus
\[
 \left|D_\alpha(I)\right|\le\tfrac{7}{2\pi}\|z\|_{3/2}^2,\ k_\alpha^{d_{\rm wt}}|D_\alpha(x)|\le\tfrac{7}{2\pi}\|x\|_+ .
\]
The first gives an upper bound independent of \(L\), denoted by \(D_{\max}\), useful for large \(|Q_\alpha|\). We have combined \(\alpha\cdot\mathsf BI\) and \(-Q_\alpha M(I)\) column by column. The second controls increments between times without assuming uniform boundedness of \(\|I(t)\|_+\).

The constants in \eqref{high:weak} and \eqref{high:slow} are fixed before \(a_0\) is chosen.
On the prescribed strong ball the weak estimates of Section~\ref{actions:weak}
and Proposition~\ref{actions:main} with \(K=L\) require no choice of the interface \(A\).

\begin{proposition}\label{weights:scalar}
In addition to the strong ball, \eqref{high:weak} and \eqref{high:slow}, use the linear graph identification, three derivatives of graph reconstruction at weak regularity and the quadratic field elimination identity of Sections~\ref{balanced:sec} and \ref{normal:sec}. Suppose \(D_{\max}\ge1\) bounds all \(|D_\alpha(I)|,\ \alpha\in\mathfrak H_L\) uniformly on the interval. Take
\[
 0<\sqrt{a_0}\le\frac1{64(1+D_{\max})},\ \Delta_A=1+\sqrt{2/a_0}.
\]
Then for sufficiently small \(\varepsilon\) there exist weights and characteristics satisfying \eqref{high:scalar} with
\begin{equation}\label{weights:scalarcost}
 \|\xi_\tau-\ell\|_{C^{11}_{x,\ell}}\lesssim_{\rm u}\varepsilon,\ \delta_{\rm sc}\lesssim_{\rm u}\Delta_A\varepsilon^5.
\end{equation}
The weight equivalence constant can be taken as \(C_{\rm eq}=4b_{\rm W}S_*=4/5\), where \(S_*=1/(5b_{\rm W})\) is fixed before choosing the strong ball radius.
\end{proposition}

Henceforth take \(\varepsilon\le(1+\sqrt{2/a_0})^{-1}\), so \(\Delta_A\varepsilon\le1\). This and the smallness conditions in \eqref{weights:cost} are imposed after fixing \(a_0>0\). We first construct coordinates before either division, then prove a separate result on moving plateaus and sum the denominator bounds. Section~\ref{high:second} completes the proof of Proposition~\ref{weights:scalar}.
\paragraph{Quadratic constant and inverse substitution.}
Let \(r=\mathcal U(\mathbf W,\Lambda V)\) denote the state obtained by removing \(T_{A_b}\), where \(\mathcal U\) is the same isometric rotation defining \(g\). Write \(r_b=r(g_b)\) and denote the unbalanced partial time field by \(X^{\rm r}\). We need one more background comparison at higher regularity. By \(\dot g_b=\Pi_{\le L}\mathcal V(g)\) and analyticity of the full vector field from \(H^{20003}\to H^{20002}\),
\[
\begin{aligned}
 &\|g-g_b\|_{20003}\le L^{-(R-20003)}\|g\|_R,\\
 &\|\dot g_b-\mathcal V(g_b)\|_{20002}\le L^{-(R-20003)}\|\mathcal V(g)\|_{R-1}
        +C\|g-g_b\|_{20003}.
\end{aligned}
\]
Both lines are \(O(\eta_*)\) since \(R-20003>50000\). On the same strong ball the map \(r(\cdot)\) undoing the balancing is differentiable with uniformly bounded differential at both regularities. By \(X^{\rm r}(r_b)=\mathrm dr(g_b)[\mathcal V(g_b)]\),
\[
 \|r_b-r\|_{20003}\le C\|g_b-g\|_{20003},\ \|\dot r_b-X^{\rm r}(r_b)\|_{20002}\le C\|\dot g_b-\mathcal V(g_b)\|_{20002}.
\]
The projected background need not solve the autonomous equation.

With the estimated error retained, a single field insertion below may use the original equations. The higher-order error follows directly from the strong ball tail. Let \(\Pi\) remove the mean and set \(\partial_x^{-1}\) to zero on constants. Write
\[
 B=|\mathbf W|^2+a,\ \beta_1=\partial_x^{-1}(\mathbf W+\bar{\mathbf W}),
\ y_0=x+\beta_1+\partial_x^{-1}B.
\]
The identity \(bZ=\bar V+ZP(V/\bar Z-\bar V/Z)\) gives \(\Re\langle bZ\rangle=0\) since the second term has mean only from the half zero mode of \(P\). Thus \(D_t(x+\beta_1)=V+\bar V-b\). Use subscripts for homogeneous degree. In \(r\) the quantity \(B\) is quadratic and
\[
 [D_ty_0]_j=\mathcal C_j=-b_j+
      \partial_x^{-1}DB[X^{\rm r}_{j-1}]+b_{j-2}\Pi B,\ j\ge2,
\ b_0=0 .
\]
In particular \(DB\) takes the partial time field, since \(b\Pi B\) already includes transport. For negative and positive frequencies \((-j,k)\) with \(j,k>0\), the coefficient in \(a\) of \(V_{-j}\overline{V_{-k}}\) after removing basis factors is \(\mu=\min(j,k)\). For \(j\ne k\) the quadratic primitive term is
\[
 \frac{(j-\mu)V_{-j}\overline{\mathbf W_{-k}}
            +(\mu-k)\mathbf W_{-j}\overline{V_{-k}}}{k-j}.
\]
For \(k>j\) this equals \(-\mathbf W_{-j}\overline{V_{-k}}\) and for \(k<j\) it equals \(-V_{-j}\overline{\mathbf W_{-k}}\), cancelling the respective terms of \(-b_2\). At equality the primitive vanishes. Thus
\[
 \mathcal C_2(r)=\frac{1}{2\pi}\Re\sum_{j>0}V_{-j}\overline{\mathbf W_{-j}}
      =M(|\mathcal L^{-1}r|^2),\ \mathcal L_j=2|j|^{5/4}.
\]
With inputs \((\mathbf W,\Lambda V)\) the kernels of \(b_j,B\) are bounded by \(C^j\) since \(\mu/\sqrt{jk}\le1\). In \(X^{\rm r}_j\) the term \(V_x\) loses at most half a derivative and applying \(\Lambda\) loses another half. The interface equation thus loses at most one derivative. The kernel of \(\mathcal C_j\) is bounded by \(C^j\) times the sum of input magnitudes, and in \(H^{20003}\to H^{20002}\) summation over \(j\ge5\) gives \(O(\varepsilon^5)\).

Write \(G_1=\mathcal L\Pi_{\le L}z\). At zero the composition of graph reconstruction with the weak coordinate change gives \(\varepsilon\mathcal L z=r+P_2^{\rm r}(r)+O_{H^{80000}}(\varepsilon^3)\). Here \(P_2^{\rm r}\) takes the unbalanced state \(r\) as input and maps from \(r\) toward the weak variable. The remainder uses a third-order Taylor bound from \(H^{90000}\) to \(H^{80000}\). Each derivative of the graph Fourier integral adds at most one output frequency. Returning to real coordinates and integrating by parts with \(X_c'^{-1}\partial_x\) allows a third directional derivative amplitude in \(H^{89996}\). This leaves room for the total loss from physical multipliers, finite kernels and \(\mathcal L\) of \(1+128+2\) derivatives. Quadratic elimination in the composed field gives
\[
 DP_2^{\rm r}(r)[-i\Lambda r]+i\Lambda P_2^{\rm r}(r)=-X^{\rm r}_2(r).
\]
Three-wave momentum conservation forces the largest magnitude to equal the sum of the other two, so \(\Phi=\sigma_1\sqrt{|j_1|}+\sigma_2\sqrt{|j_2|}-\sqrt{|j|}\) at a nonzero state output satisfies \(|\Phi|\ge2-\sqrt2\). Thus \(G_2=-P_2^{\rm r}(G_1)\) results from dividing the terms of \(X^{\rm r}_2(G_1)\) by \(-i\Phi\). Its kernel is bounded by \(Cm^{7/2}\) for largest input magnitude \(m\). First use \(r-\varepsilon\mathcal L z=O(\varepsilon^2)\) in the quadratic term, then \(s_1>20003+50000+4\) to truncate the high input tail, obtaining
\[
 r_b=\varepsilon G_1+\varepsilon^2G_2+O_{H^{20003}}(\varepsilon^3).
\]
We leave the quadratic output untruncated and never differentiate the last error.

\paragraph{Change of point before temporal integration.}
Define the following functions of an independent spatial variable
\[
\begin{aligned}
 &U_3=\mathcal C_3(G_1)+D\mathcal C_2(G_1)[G_2],\\
 &U_4^\circ=\mathcal C_4(G_1)+D\mathcal C_3(G_1)[G_2]
                 -\beta_1(G_1)\partial_x\mathcal C_3(G_1),\ U_4=\Pi U_4^\circ,\\
 &d_{\rm av}=\mathcal C_2(r_b)-\varepsilon^2 M(I)
      -\varepsilon^3 D\mathcal C_2(G_1)[G_2]
      +\varepsilon^4\langle U_4^\circ\rangle .
\end{aligned}
\]
Here \(d_{\rm av}\) is a spatial constant of size \(O(\varepsilon^4)\). The value bound on the quadratic velocity alone absorbs the unknown cubic inverse substitution. By \(y_0-x=\varepsilon\beta_1(G_1)+O(\varepsilon^2)\), evaluating at \(y_0\) the term \(U_3\) adds exactly what cancels the last term of \(U_4^\circ\). This gives
\[
 D_t y_0=\varepsilon^2 M(I)+d_{\rm av}
           +\varepsilon^3 U_3(t,y_0)+\varepsilon^4 U_4(t,y_0)
           +O_{C_x^{24}}(\varepsilon^5).
\]
The cubic and quartic velocity kernels have exponents at most \(19/4,7\), respectively. The direct cubic exponent is \(1+3\cdot5/4\). The other cubic term uses the bounded quadratic kernel of \(\mathcal C_2=M(|\mathcal L^{-1}r|^2)\) and costs at most \(5/4+7/2\). For the quartic terms without a change of point, with quadratic substitution and with one change of point the respective exponents are \(1+4\cdot5/4,\ 1+2\cdot5/4+7/2,\ 5/4+1+1+3\cdot5/4\). Each internal frequency is the sum of the signed momenta of the original slots contributing to it.

Let \(R_j\) be the temporal resonance projection of \(U_j\) and \(B_j\) the remaining terms divided by \(i\Omega\), with \(\Omega\) the temporal root sum of each term and \(j=3,4\). The norm of an algebraic integer gives \(|\Omega|^{-1}\le(j\sqrt m)^{2^j-1}\), so both primitive kernel exponents are at most \(15\). At a fixed spatial argument \(\partial_t B_j=-(U_j-R_j)+O_{C^{30}}(\varepsilon^2)\) since \(\dot z+i\Lambda z=O_{H^s}(\varepsilon^2)\). Set
\[
 y=y_0+\varepsilon^3 B_3(t,y_0)+\varepsilon^4 B_4(t,y_0),\ K=y_x .
\]
Thus \(K>1/2,\ y-x=O_{C^{24}}(\varepsilon)\) and
\[
 D_ty=\varepsilon^2M(I)+d_{\rm av}
       +\varepsilon^3 R_3(t,y)+\varepsilon^4 R_4(t,y)+O_{C_x^{24}}(\varepsilon^5).
\]
Below \(R_3,R_4\) denote only these two resonant velocities.

\paragraph{Half-order characteristics.}
Let \(v=\ell-\log K\). In the \(y\) coordinate, regard \(B^\natural=D_t y,\ L^\natural=\lambda\sqrt K\) as functions of \(y\). Directly from \(D_t K=\partial_x D_t y-b_x K\),
\[
 \mathfrak D_\tau y=B^\natural+\tfrac12\tau e^{-v/2}L^\natural,\ \mathfrak D_\tau v=-\partial_y B^\natural
                          -\tau e^{-v/2}\partial_y L^\natural .
\]
Since \(K=|Z|^2+a-\langle B\rangle+O_{C^{20}}(\varepsilon^3)\), we have \(L^\natural=1+a-\langle B\rangle/2+O_{C^{20}}(\varepsilon^3)\) in \(x\). Thus the latter formula acquires \(-\tau h a_x+O_{C^{14}}(h\varepsilon^3)\). The quadratic expression \(a\) takes inputs with opposite spatial signs. When the temporal root sum vanishes, the derivative \(\partial_x\) already annihilates the term. Divide the remaining terms of \(a_x\) by \(-i\Omega\) to obtain \(Q_2\) with reciprocal at most \(2\sqrt m\). By the actual equation for \(r_b\) we have \(Q_2=O_{C^{20}}(\varepsilon^2)\) and \(\partial_t Q_2=a_x+O_{C^{20}}(\varepsilon^3)\). Set \(v_0=v+\tau hQ_2\) and \(\omega(v)=\varepsilon^2M(I)+\tau e^{-v/2}/2\). On \(n\ge A/2\) we have \(h\le\Delta_A\varepsilon^2\le\varepsilon\). The two errors at this step are bounded, through fourteen spatial and logarithmic frequency derivatives, by
\[
 \varepsilon^4+h\varepsilon^2+h^2\varepsilon^2
 \lesssim_{\rm u}\Delta_A\varepsilon^4,\ \varepsilon^5+h\varepsilon^3+h^2\varepsilon^2
 \lesssim_{\rm u}\Delta_A\varepsilon^5 .
\]
In the second bound use \(h^2\varepsilon^2\le(\Delta_A\varepsilon^2)\varepsilon\cdot\varepsilon^2\), since \(\Delta_A\varepsilon\le1\). Here differentiation along characteristics uses \(\mathfrak D_\tau h=h(b_x+\tau h\lambda_x)/2\). Hence
\[
\begin{aligned}
 &\mathfrak D_\tau y=\omega(v_0)+\varepsilon^3R_3(t,y)+O(\Delta_A\varepsilon^4),\\
 &\mathfrak D_\tau v_0=-\varepsilon^3 R_{3,y}(t,y)
                    -\varepsilon^4R_{4,y}(t,y)+O(\Delta_A\varepsilon^5).
\end{aligned}
\]
Both \(O\) constants are independent of \(a_0\). The derivative \(\partial_\ell\) acts only on \(h\) or exponentials containing \(hQ_2\) and preserves the existing powers of \(h\).

\subsection{Actual denominators, moving plateaus and the first division}\label{high:inverse}

\paragraph{Instantaneous flux of the uncorrected actions.}
Use the uncorrected actions of Section~\ref{actions:sec}, namely \(I=|z|^2\), and write \(\mathcal G_j=\mathrm dI[X_j]=G_j\), \(|x|_a=\sum |k|^a |x_k|\). The subscript \(L\) restricts all original Hamiltonian slots. To distinguish the transport velocity \(b\), we denote by \(b_{\rm wt}\) the weight exponent of Section~\ref{actions:sec} written there as \(b\). The first division must retain the third-order flux of the uncorrected actions. Only the second uses time-averaged actions. First deduce from \eqref{actions:tail} estimates for both divisions,
\begin{equation}\label{high:flux}
\begin{aligned}
 &|\mathcal G_5|_{b_{\rm wt}}+|\mathcal G_6|_{b_{\rm wt}}
  +L^{40000}|\mathcal G_5-\mathcal G_{5,L}|_{b_{\rm wt}}
  +\|X_5\|_{s+3000}+L^{2048}\|X_5-X_{5,L}\|_s\lesssim1,\\
 &\|\dot I-\varepsilon^3\mathcal G_{5,L}\|_+\lesssim\varepsilon^4 .
\end{aligned}
\end{equation}
For a quintic or sextic exact resonance with largest magnitude \(N\), momentum gives a second magnitude of at least \(N/4\) or \(N/5\), respectively. By Lemma~\ref{actions:three}, if the third magnitude \(m\) is below \(\sqrt N/10\), the two leading positions form a neutral pair. This can happen only at degree six, and the resulting flux is supported at magnitudes at most \(m\).

Explicitly, for a monomial \(c\,z^a\bar z^{a'}\) the two action derivatives combine into flux \(i(a-a')c\,z^a\bar z^{a'}\). Set \(s_{\rm hi}=s-1=99485\). If the third magnitude is not small, after assigning weight \(s_{\rm hi}\) to each of the first two slots the third needs only \(2(b_{\rm wt}+128+40000-2s_{\rm hi})=82406<s_{\rm hi}\). For a large neutral pair use \(m^{b_{\rm wt}}N^{40128}\le N^{2s_{\rm hi}}m^{s_{\rm hi}}\). Each slot admits \(\ell^1_{s_{\rm hi}}\) controlled by \(H^s\). For \(X_5\), removing the output still leaves inputs reaching \(N/4,\sqrt N/10\). Sum the largest input in squares with weight \(s\) and another absolutely with weight \(2(3000+128)=6256<s_{\rm hi}\). Signed momentum convolution yields the gain for the field. For the truncation error use \(N>L\) to extract \(L^{-2048}\). The second slot then needs weight only \(2(2048+128)\). The two estimates use that slot separately and combine to give the first bound.

For \(a+c\ge3\), Cauchy--Schwarz on each tail gives
\[
 \|DI(z)[v]\|_+\le 2L^{(b_{\rm wt}-a-c)_+}\|z\|_a\|v\|_c .
\]
First estimate the entire sextic flux in \eqref{high:weak} and use \((a,c)=(s_1,s+256)\) only on \(r_5\). The second bound is then bounded by \(C(\varepsilon^3 L^{-40000}+\varepsilon^4+\varepsilon^5 L^{433})\). The loss \(433=b_{\rm wt}-s_1-(s+256)\) is independent of \(R\), as are \(1073=b_{\rm wt}-2s\) and \(689=b_{\rm wt}-s_1-s\). Treating all of \(V_*\) as a remainder in \(H^s\) would give \(\varepsilon^4 L^{689}\), insufficient for the uniform fourth-order bound here.

\paragraph{Motion of the centers.}
Extend \(I\) to \(I^{\rm e}\) by nearest-point projection onto the
closed time interval. For an even nonnegative \(\varphi\in C_c^\infty((-1,1))\)
of integral one, set
\[
 I^\circ(t)=\int \varphi(a)I^{\rm e}(t-\varepsilon^{-4}a)\,da.
\]
Projection onto the closed interval does not increase time distances. By \eqref{high:slow},
\[
\begin{aligned}
 &\|I^\circ-I^{\rm e}\|_+\lesssim_{\rm u}\int\varphi(a)(\varepsilon+\varepsilon|a|)\,da
 \lesssim_{\rm u}\varepsilon,\\
 &\|\dot I^\circ\|_+\le\varepsilon^4\int|\varphi'(a)|
  \|I^{\rm e}(t-\varepsilon^{-4}a)-I^{\rm e}(t)\|_+\,da
 \lesssim_{\rm u}\varepsilon^5 .
\end{aligned}
\]
For \(\dot I^\circ\) differentiate only the convolution kernel and use the zero integral of its derivative. This works even on a singleton or an interval shorter than \(\varepsilon^{-4}\). For shift angles of \eqref{high:slow} set
\[
 c_\alpha(J')=2\log\frac{|Q_\alpha|}
             {2\varepsilon^2|D_\alpha(J')|},\ r_\alpha=\frac{m_\alpha^{-10}}{64b_{\rm W}},\ \widetilde c_\alpha=c_\alpha(I^\circ).
\]
\begin{lemma}\label{pairing:difference}
For every \(\alpha\in\mathfrak H_L\) and all times,
\[
k_\alpha^{d_{\rm wt}}|D_\alpha(I^{\rm e})|\ge2\gamma,\ k_\alpha^{d_{\rm wt}}|D_\alpha(I^\circ)|\ge\gamma,\ k_\alpha^{d_{\rm wt}}|D_\alpha(I^\circ-I^{\rm e})|\lesssim_{\rm u}\varepsilon,\ k_\alpha^{d_{\rm wt}}|D_\alpha(\dot I^\circ)|\lesssim_{\rm u}\varepsilon^5 .
\]
The centers differ by \(O(\varepsilon)\) and \(|\dot{\widetilde c}_\alpha|\le V_{\rm c}=C_0\varepsilon^5\), uniformly in \(a_0\).
\end{lemma}
\begin{proof}
Nearest-point extension of \eqref{high:slow} gives the first lower bound. Taking \(k=k_\alpha,\ x=I^\circ-I^{\rm e}\), the triangular column estimate gives
\[
 k^{d_{\rm wt}}|D_\alpha(x)|
 \le \tfrac{7}{2\pi} k^{d_{\rm wt}}
             \sum_{|j|\ge k}|j|^3|x_j|
 \le\tfrac{7}{2\pi}\|x\|_+
 \lesssim_{\rm u}\varepsilon .
\]
Here \(k\le L\) and the tail sum itself extends beyond \(L\). Likewise take \(x=\dot I^\circ\) for the fifth-order bound. Make the difference bound at most \(\gamma\) times the corresponding power. The two values of \(D_\alpha\) then have the same sign and the whole segment between them has magnitude at least \(\gamma k^{-d_{\rm wt}}\). Integrating \((\log|s|)'=1/s\) along it gives the center difference. In differentiating the averaged center the same \(k^{-d_{\rm wt}}\) cancels the factor in \(|D_\alpha(\dot I^\circ)|\).
\end{proof}
Nonnegative averaging also gives the bound \(D_{\max}\) for \(|D_\alpha(I^\circ)|\). Both centers satisfy
\[
 e^{c_\alpha(J')}\ge (4\varepsilon^4D_{\max}^2)^{-1}\ge64A .
\]
Here we use \(|Q_\alpha|\ge1\) and the upper denominator bound. For fixed \(\varepsilon,Q_\alpha\) decreasing \(|D_\alpha|\) moves the center only to the right. The preceding lower bound serves separately to estimate center differences and speeds.

\paragraph{Counting the radii.}
Cancel neutral pairs before counting. Every \(\alpha\in\mathfrak H_L\) has zero temporal root sum and \(0<\|\alpha\|_1\le8\). Write \(A_m\) for the number of distinct such net angles with \(m_\alpha=m\). If \(m\le3\), rational independence of \(1,\sqrt2,\sqrt3\) gives \(\alpha_j=-\alpha_{-j}\) for all \(j\). Indeed a rational expression for \(\sqrt3\) as \(a+b\sqrt2\) would force \(ab=0\) on squaring, and neither \(3\) nor \(3/2\) is a rational square. Hence \(|\alpha_j|\le4\), with \(\alpha_m\ne0\), so \(A_m\le8\cdot9^{m-1}\).

For \(m\ge4\) mark one slot of magnitude \(m\) and pad to eight slots with blanks. The mark has four possible sign pairs. The remaining seven slots form a multiset on \(4m+1\) symbols, including the blank. Each such description determines one net angle, and every angle admits a description. Thus
\[
  A_m\le4\binom{4m+7}{7},\ m^{-7}\binom{4m+7}{7}
    =\frac1{7!}\prod_{i=1}^7(4+i/m)\le4^{-7}\binom{23}{7}.
\]
Since \(m_\alpha\le L\), \(b_{\rm W}\rho=L^{-10}/64\le b_{\rm W}r_\alpha\).
Using \(\sum_{m\ge4}m^{-3}\le\int_3^\infty x^{-3}\,dx=1/18\) gives
\[
 b_{\rm W}\sum_\alpha r_\alpha
 \le\frac18\sum_{m=1}^3\frac{9^{m-1}}{m^{10}}
       +\frac{\binom{23}{7}}{16\cdot18\cdot4^7}
 =\frac{68118901}{382205952}<\frac15 .
\]
Thus \(\sum_\alpha r_\alpha\le S_*:=1/(5b_{\rm W})\) for all cutoffs, independently of the strong ball and center positions. Compared with radii \(m_\alpha^{-10}/64\), each inverse radius to power \(j\) now costs a factor \(b_{\rm W}^j\). This changes constants at each fixed derivative order but no power of the frequencies or the amplitude.

\begin{proposition}\label{weights:plateau}
Given any finite family of real centers \(\widetilde c_\alpha(t)\ge\log(64A)\) defined for all times with Lipschitz constants at most \(V_{\rm c}>0\) and fixed radii \(0<\rho\le r_\alpha\le1/64,\ \sum_\alpha r_\alpha\le S_*\), there is a smooth real function \(\psi_*\) satisfying the following three estimates and \(\psi_*=v\) for \(v\le\log(16A)\).
\[
\begin{array}{ll}
 \mathrm{(P1)}& \partial_v\psi_*=0\ \text{on\,}\bigcup_\alpha\{(t,v):|v-\widetilde c_\alpha(t)|\le r_\alpha\},\\
 \mathrm{(P2)}& |\partial_t\psi_*|\le V_{\rm c},\ |\partial_v\psi_*|\le1,\\
 \mathrm{(P3)}& v-4S_*\le\psi_*(t,v)\le v .
\end{array}
\]
Set \(W=e^{b_{\rm W}\psi_*}\). By \(\mathrm{(P3)}\) we have \(e^{-4b_{\rm W}S_*}e^{b_{\rm W}v}\le W\le e^{b_{\rm W}v}\). Subtract the low weight as in Section~\ref{high:input} to obtain \(W_H\). Then for \(j\ge0\),
\[
\begin{aligned}
 &|\partial_v^jW_H|\le C_j e^{b_{\rm W}v} M_j^\rho,\ |\partial_v^j\partial_t W_H|\le C_j e^{b_{\rm W}v} V_{\rm c}\rho^{-j},\\
 &\partial_v W_H=0\ \text{whenever some\,}\alpha\text{\,satisfies\,}
           |v-\widetilde c_\alpha(t)|\le r_\alpha .
\end{aligned}
\]
The constants \(C_j\) depend only on \(j,b_{\rm W}\), the low cutoff and the smooth kernels.
\end{proposition}
\begin{proof}
In the \((t,v)\) plane consider paths of finitely many axis-parallel segments. A horizontal step costs \(|\Delta v|\) and a time step costs \(V_{\rm c}|\Delta t|\). A horizontal step at fixed time contained in some \([\widetilde c_\alpha-2r_\alpha,\widetilde c_\alpha+2r_\alpha]\) may be assigned that label at zero cost. Every path of total cost \(P\) satisfies \(|v_{\rm end}-v_{\rm start}|\le P+4S_*\). Number the steps in traversal order. Take the label \(\alpha\) of the first free step and group all steps from it through the last free step of this label, inclusive. For a single occurrence this group is just one horizontal step. Its initial and final horizontal coordinates lie within \(2r_\alpha\) of \(\widetilde c_\alpha\) at their respective times, so their absolute difference is at most
\[
 4r_\alpha+V_{\rm c}|t_{\rm end}-t_{\rm start}|
 \le 4r_\alpha+V_{\rm c}\sum_{\text{time steps in group}}|\Delta t|.
\]
Resume immediately after that last occurrence. Each group removes
at least one step and its chosen label never recurs on the suffix.
Thus the groups are disjoint, their chosen radii sum to at most
\(S_*\), and ungrouped horizontal steps are charged. This proves the
bound even for interlaced labels and time reversals.

Allow zero-length paths and arbitrary starts. For paths ending at \((t,v)\) take the infimum of \(v_{\rm start}+P\) and denote it by \(\psi(t,v)\). Then \(v-4S_*\le\psi\le v\). Appending one step gives Lipschitz constants in \(v,t\) of \(1,V_{\rm c}\) respectively, and constancy on each free interval. For endpoints with \(v\le\log(32A)\) replace the second coordinate of the entire path by \(\min(v,\log(32A))\). Every free step now has length zero. Neither other costs nor the initial coordinate increase. Thus the original starting coordinate plus cost is at least the endpoint coordinate and \(\psi=v\) here. Choose a nonnegative smooth even kernel supported on \([-1,1]\), denoted by \(\varphi\), with integral one and define
\[
 \psi_*(t,v)=
 \iint\varphi(u)\varphi(w)
    \psi\!\left(t-\frac{\rho u}{8V_{\rm c}},\,v-\frac{\rho w}{8}\right)\,du\,dw .
\]
The original Lipschitz bounds and first moment of the even kernel give \(\mathrm{(P2)}\) and \(\mathrm{(P3)}\). For \(v\le\log(16A)\), the shifted frequency is at most \(\log(32A)\) since \(\rho/8<\log 2\). The convolution then returns \(v\). If \(|v-\widetilde c_\alpha(t)|\le r_\alpha\), then whenever \(|v'-v|\le\rho/4\) throughout the convolution support we have
\[
 \left|v'-\frac{\rho w}{8}
       -\widetilde c_\alpha\!\left(t-\frac{\rho u}{8V_{\rm c}}\right)\right|
 \le r_\alpha+\frac\rho4+\frac\rho8+\frac\rho8<2r_\alpha .
\]
Thus for each \(u,w\) the integrand is independent of \(v'\). This holds separately for every label covering \((t,v)\) with the same neighborhood even at overlap boundaries. No maximum is differentiated and no multiplicity summed. This proves \(\mathrm{(P1)}\). Taking \(W=\exp(b_{\rm W}\psi_*)\) gives \(C_{\rm eq}=4b_{\rm W}S_*\) and for \(v\le\log(16A)\) we have \(W=e^{b_{\rm W}v}\). To track derivative costs under overlap write \(a_t=\rho/(8V_{\rm c})\) and \(a_v=\rho/8\). Put the time derivative on the kernel and use \(\int\varphi'=0\) to obtain
\[
\partial_t\partial_v^j\psi_*=a_t^{-1}a_v^{-j}
    \iint\varphi'(u)\varphi^{(j)}(w)
 \cdot\big[\psi(t-a_tu,v-a_vw)-\psi(t,v-a_vw)\big]\,du\,dw .
\]
The brackets are bounded by \(V_{\rm c}a_t|u|\). For derivatives in \(v\) alone subtract \(\psi(t-a_tu,v)\), leaving a difference at most \(a_v|w|\). Hence
\[
 |\partial_v^j\psi_*|\le C_j\rho^{1-j}\ (j\ge1),\ |\partial_v^j\partial_t\psi_*|\le C_j V_{\rm c}\rho^{-j}\ (j\ge0).
\]
Only the convolution kernel is differentiated. Neither the number of connected components of the union at a given time nor motion of their endpoints enters. When differentiating \(W\) a total of \(j\ge1\) times in \(v\), a product containing \(k\ge1\) positive-order derivatives of \(\psi_*\) costs at most \(\rho^{k-j}\) in radius factors. With an additional \(t\) derivative the time-differentiated factor is bounded by \(C_aV_{\rm c}\rho^{-a}\), where \(a\) counts its \(v\) derivatives. The remaining product is bounded by \(C_j\rho^{-(j-a)}\). The time-independent low subtraction \((1-\theta(e^v/A))e^{b_{\rm W}v}\) is supported in \(e^v\le2A\) with derivative of order \(j\) bounded by \(C_j e^{b_{\rm W}v}\). Since every positive derivative of \(\theta\) occurs on \(1\le e^v/A\le2\) the constants are independent of \(A\).
\end{proof}

Applying this proposition with \(V_{\rm c}=C_0\varepsilon^5\) from the averaged path yields
\begin{equation}\label{high:W}
 \begin{aligned}
 &W_H(t,v)=\exp(b_{\rm W}\psi_*(t,v))-
                      e^{b_{\rm W}v}\big(1-\theta(e^v/A)\big),\ |\partial_v^j W_H|\lesssim_j e^{b_{\rm W}v}\rho^{-(j-1)_+},\\
 &|\partial_v^j (W_H)_t|\lesssim_j e^{b_{\rm W}v}\varepsilon^5\rho^{-j},
\ W'_H=0\ (|v-\widetilde c_\alpha|\le r_\alpha).
\end{aligned}
\end{equation}
Thus the sum of the radii controls the equivalence of weights,
while the speed of the centers controls their time variation.
For \(j=0\) there is no inverse radius in the time bound.
The derivative at fixed \(v\) in \eqref{high:W} must be distinguished
from the term \(W_H'\dot v\) along a characteristic. The latter
vanishes on every protected interval, including overlaps.

\paragraph{Exact differentiation of a cutoff reciprocal.}
For \(\alpha\in\mathfrak H_L\) with \(Q_\alpha\ne0\) fix a branch \(\tau\). Set
\[
\begin{aligned}
 &\beta(v)=\tau e^{-v/2}/(2\varepsilon^2),\ U_\alpha(J',v)=D_\alpha(J')-Q_\alpha\beta(v),\\
 &G_\alpha(J',v)=
 \frac{\chi_{\rm res}((v-c_\alpha(J'))/r_\alpha)}{U_\alpha(J',v)} .
\end{aligned}
\]
Take a separate smooth real even cutoff \(\chi_{\rm res}\), zero for \(|x|\le1/4\), one for \(|x|\ge1/2\) and strictly between zero and one in the transition. Extend the quotient by zero near zeros of the denominator. If the cutoff or any derivative is nonzero, then \(|v-c_\alpha|\ge r_\alpha/4\). Set \(r=r_\alpha,\ X=\exp(|v-c_\alpha|/2)\ge1+r/8\). When \(D_\alpha\) and \(Q_\alpha\beta\) have the same sign,
\[
 \frac{|U_\alpha|}{|D_\alpha|+|Q_\alpha\beta|}
 =\frac{X-1}{X+1}\ge\frac{r}{16+r}\ge\frac r{17}.
\]
For opposite signs the ratio is one. This lower bound uses only the stated distance condition.
In the following computation write \(D'=D_\alpha(J')\) for the action part of the denominator. At fixed \(v\) we have the global identity
\begin{equation}\label{high:inverseidentity}
 \partial_t G_\alpha=\frac{\partial_t D'}{D'}(2\partial_v-1)G_\alpha .
\end{equation}
Indeed \(G_\alpha=(D')^{-1} f(Q_\alpha\beta/D')\) with \(f(x)=\chi_{\rm res}(-2\log|x|/r_\alpha)/(1-x)\), extended by zero near \(x=1\). Set \(f(0)=1\). Near zero \(f(x)=1/(1-x)\), while near \(x=1\) it vanishes. The profile is smooth on the whole real line. With \(x=Q_\alpha\beta/D'\), define \(f_0=f,\ f_{j+1}(x)=-xf_j'(x)/2\). Then \(\partial_v^j G_\alpha=f_j(x)/D'\). Since \(\partial_t x=-x\partial_tD'/D'\), each of these derivatives satisfies the same identity \eqref{high:inverseidentity}, including in the transition region. On the cutoff support \(|\partial_v^j U_\alpha|\le C_j |Q_\alpha\beta|\) for \(j\ge1\), so each additional \(v\) derivative costs at most one inverse radius. Also by \eqref{high:flux} and the averaged path bound, \(|\partial_t D'/D'|\lesssim_{\rm u}\eta(J')\). Hence
\[
|\partial_v^jG_\alpha|\lesssim_j k_\alpha^{d_{\rm wt}}r_\alpha^{-1-j},\ |\partial_t\partial_v^jG_\alpha|\lesssim_j
          \eta(J')k_\alpha^{d_{\rm wt}}r_\alpha^{-2-j},\ \eta(I)=\varepsilon^3,\ \eta(I^\circ)=\varepsilon^5 .
\]
The constants are independent of \(a_0\). In particular we never bound the numerator separately by \(\sup |\beta|\). Where the cutoff is identically one, \eqref{high:inverseidentity} reduces to \(\partial_tG_\alpha=-G_\alpha^2D_\alpha(\dot J')\). In particular for \(t\in\mathcal I\) and arbitrary \(v\), Lemma~\ref{pairing:difference} gives
\begin{equation}\label{pairing:paid}
 \left|D_\alpha(I^\circ-I)\,\partial_v^jG_\alpha(I^\circ,v)\right|
   \lesssim_{\rm u,j}\varepsilon\,r_\alpha^{-1-j}.
\end{equation}
No factor \(k_\alpha^{d_{\rm wt}}\) remains on the right. We retained the difference between actual and averaged actions without assuming a uniform strong tail norm for either action.

\paragraph{First division for three slots.}
Expand \(R_3=\sum_T R_T\) in ordered slots, with \(R_T=c_T Z_T e^{iQ_T y}\) and \(Z_T\) the corresponding low triple product. Three-wave space-time nonresonance gives \(Q_T\ne0\). Set
\[
\begin{aligned}
 &G_T=G_{\alpha_T}(I,v),\ \Phi=i\sum_T G_T R_T,\ \mathcal D_0=\partial_t+\omega(v)\partial_y,\ \omega(v)=\varepsilon^2(M(I)+\beta(v)),\\
 &\mathscr G=i\sum_T\left(G_T D_zR_T[X_{5,L}]
                  -R_TG_T^2D_T(\mathcal G_{5,L})\right).
\end{aligned}
\]
Where all first denominator cutoffs equal one,
\begin{equation}\label{high:firstdivision}
 \mathcal D_0\Phi=\varepsilon^2 R_3+\varepsilon^3 \mathscr G+O_{C^6_{y,v}}(\varepsilon^4).
\end{equation}
To specify the expression also in the cutoff transitions put
\[
\begin{aligned}
 &\chi_T=\chi_{\rm res}\big((v-c_{\alpha_T}(I))/r_{\alpha_T}\big),\ B_T^{\rm cut}=\partial_tG_T+G_T^2 D_T(\dot I),\\
 &E_z=\varepsilon^3(X_5-X_{5,L})+V_*,\ E_I=\dot I-\varepsilon^3\mathcal G_{5,L}.
\end{aligned}
\]
Here \(k_T,m_T,r_T,D_T\) correspond to net angle \(\alpha_T\). Since the three roots of \(R_T\) sum to zero, the quartic diagonal term plus spatial transport equals \(-i\varepsilon^2 U_{\alpha_T}(I,v)R_T\). Multiply by \(iG_T\) and split \(\partial_t G_T\) by definition to obtain globally
\[
\mathcal D_0\Phi=\varepsilon^2\sum_T\chi_T R_T+\varepsilon^3 \mathscr G
       +i\sum_T R_T B_T^{\rm cut}
 +i\sum_T\big(G_T D_zR_T[E_z]-R_TG_T^2 D_T(E_I)\big).
\]
The term \(B_T^{\rm cut}\) is supported only in \(r_T/4\le |v-c_{\alpha_T}(I)|\le r_T/2\). By \eqref{high:inverseidentity} and \(|D_T(\dot I)|\lesssim_{\rm u}\varepsilon^3 k_T^{-d_{\rm wt}}\),
\[
 |\partial_v^j B_T^{\rm cut}|
 \lesssim_{{\rm u},j}\varepsilon^3 k_T^{d_{\rm wt}}r_T^{-2-j}.
\]
Thus where all first cutoffs equal one only the last sum remains to estimate. By \eqref{high:flux} and \(L^{-2048}\lesssim\varepsilon\) we have \(\|E_z\|_s+\|E_I\|_+\lesssim_{\rm u}\varepsilon^4\). Since \(|D_T(E_I)|\lesssim_{\rm u}\varepsilon^4 k_T^{-d_{\rm wt}}\), the squared reciprocal costs only one power of the minimum magnitude. Each \(v\) derivative costs at most \(r_T^{-1}\) more. All three magnitudes are at least \(k_T\) and \(3(s_{\rm hi}-3000)>d_{\rm wt}\). Distribute \(k_T^{d_{\rm wt}}\) among the three slots, reserving \(3000\) derivatives per slot for velocity, differentiation and radii. This bounds the last sum in \(C^6\) by \(O(\varepsilon^4)\). Likewise the third term in \(C^6\) is globally \(O(\varepsilon^3)\). For the global cutoff quotient, differentiation at fixed \(y,v\) still cancels the three roots and the quartic frequency shift is at most \(C\varepsilon^2 m_T\). Hence
\[
 \|\Phi\|_{C^{16}}+\varepsilon^{-2}
  \|\partial_t\Phi\|_{C^{11}}+\|\mathscr G\|_{C^6}\lesssim_{\rm u}1 .
\]
Here for \(\mathscr G\) we use \(|D_T(\mathcal G_{5,L})|\lesssim k_T^{-d_{\rm wt}}\) only before division by the second denominator.

Define \(\mathscr G\) for all \(v\) by the displayed formula. For explicit time differentiation of the square already present in \(\mathscr G\) always use \eqref{high:inverseidentity}.

\subsection{The second division and final composition}\label{high:second}

\paragraph{Spatial derivative of the second source.}
For independent variables \(y,v\) define
\[
 P_1=-\Phi-\Phi_v,\ L_1=\Phi_y,\ \mathcal A=P_1\partial_y+L_1\partial_v,\ \mathcal B_1=R_3\partial_y-R_{3,y}\partial_v .
\]
At \((y,v_0)\) evaluate the following right-hand sides
\[
 Y=y+\varepsilon P_1,\ v_1=v_0+\varepsilon L_1,\ v_2=v_1+\tfrac12\varepsilon^2\mathcal A L_1.
\]
To track every composition, for arbitrary \(C=(C_1,C_2)(t,x,\ell)\) write \([B]_C=B(t,C_1,C_2)\). The chain rule gives
\[
 \mathfrak D_\tau[B]_C=[\mathcal D_0 B]_C+
 \big(\mathfrak D_\tau C_1-\omega(C_2)\big)[B_y]_C+
       (\mathfrak D_\tau C_2)[B_v]_C .
\]
First take \(C=(y,v_0)\) and finally \(C=(Y,v_1)\). For partial derivatives in the independent variables,
\[
 \mathcal D_0(\partial_y^a\partial_v^b B)
 =\partial_y^a\partial_v^b(\mathcal D_0B)
  -\sum_{j=1}^{b}\binom bj\omega^{(j)}
                  \partial_y^{a+1}\partial_v^{b-j}B .
\]
For clarity, distinguish the occurrences in a list \(D\) of \(x,\ell\) derivatives and at most one \(t\) derivative. Let \(E\) be empty or consist of the time label if present. For a partition \(\pi\) of the remaining labels assign \(\gamma(A)\in\{1,2\}\) to each block, with \(\partial_1=\partial_y,\ \partial_2=\partial_v\). Then
\[
 \partial^D[B]_C=\sum_{E,\pi,\gamma}
 \left[\partial_t^{|E|}\Big(\prod_{A\in\pi}\partial_{\gamma(A)}\Big) B\right]_C
       \prod_{A\in\pi}\partial^A C_{\gamma(A)} .
\]
Indeed the next derivative joins one block, starts a singleton or acts explicitly in time. Deleting its label recovers a unique predecessor. In products distribute labels to the factors first. Apply this rule at both compositions, with explicit time differentiation at fixed \(y,v\). Work where the first cutoffs equal one. By \eqref{high:firstdivision},
\[
\mathcal D_0 L_1=\varepsilon^2R_{3,y}+\varepsilon^3 \mathscr G_y+O(\varepsilon^4),\ \mathcal D_0 P_1=-\varepsilon^2R_3+\omega'L_1
                 -\varepsilon^3(\mathscr G+\mathscr G_v)+O(\varepsilon^4).
\]
For a generator \(f\) put \(\mathcal A_f=-(f+f_v)\partial_y+f_y\partial_v\), so \(\mathcal A=\mathcal A_\Phi\). In the commutator the term \(\omega'L_1\) cancels \(-\mathcal A\omega\) exactly. Hence
\[
 [\mathcal D_0,\mathcal A]=\mathcal A_{\mathcal D_0\Phi}
 =-\varepsilon^2\mathcal B_1+\mathcal A_{\mathcal D_0\Phi-\varepsilon^2R_3}
 =-\varepsilon^2\mathcal B_1+O(\varepsilon^3),
\]
where \(R_3\) depends only on \(t,y\). The characteristic equations for \(y,v_0\) describe the action of \(\mathfrak D_\tau=\mathcal D_0+\varepsilon^3\mathcal B_1+
 O(\Delta_A\varepsilon^4)\cdot\nabla_{y,v}\) at the composition point \((y,v_0)\). All errors below hold in \(C_x^2\) with constants in \(O\) independent of \(a_0\). Since \(\omega''(v_0+O(\varepsilon))=O(\Delta_A\varepsilon^2)\) and \(\Delta_A\varepsilon\le1\), substitution gives
\[
\begin{aligned}
 &\mathfrak D_\tau Y=\omega(v_1)+O(\Delta_A\varepsilon^4),\ \mathfrak D_\tau v_1=\varepsilon^4(-R_{4,y}+\mathscr G_y+\mathcal B_1 L_1)
                             +O(\Delta_A\varepsilon^5),\\
 &\mathfrak D_\tau(\mathcal A L_1)=\varepsilon^2(\mathcal A R_{3,y}-\mathcal B_1 L_1)+O(\varepsilon^3).
\end{aligned}
\]
To see the cancellation, hold \(t\) fixed. The velocity \(R_3=R_3(t,y)\) has no independent \(v\) argument. The reciprocal in \(\Phi\) does. For an arbitrary smooth \(R=R(y,v)\) the product rule gives
\[
(R\partial_y-R_y\partial_v)L_1+\mathcal A R_y
                      -\partial_y(R L_1+P_1 R_y)
 =L_1 R_{yv}-R_y(\partial_yP_1+\partial_vL_1+L_1).
\]
The parentheses vanish by commutation of the mixed derivatives of \(\Phi\). Substitution of \(R_3\) also cancels the first term, giving \(\mathcal B_1 L_1+\mathcal A R_{3,y}=\partial_y(R_3 L_1+P_1R_{3,y})\). Define
\begin{equation}\label{high:F}
 \mathcal F=\partial_y\left[-R_4+\mathscr G+\tfrac12(R_3 L_1+P_1R_{3,y})\right],
\ \mathfrak D_\tau v_2=\varepsilon^4\mathcal F(Y,v_1)+O_{C_x^2}(\Delta_A\varepsilon^5).
\end{equation}
The last change of point uses the uniform third-order bound on \(\mathcal F\). Apply the outer derivative first at independent \(y\) to remove every term of zero total shift. Substituting \(Y(t,x,\ell)\) before taking the mean in \(x\) would invalidate this inference.

\paragraph{Ordered contributions and individual inverse factors.}
Here \(\lambda\) indexes individual terms. The list \(B=((j_a,\sigma_a))_{a=1}^d\) uses physical mode labels \(j_a\), so the incoming momenta of Section~\ref{source:assume} are \(k_a=\sigma_a j_a\). Write
\[
 Z_B=\prod_{a=1}^d z_{j_a}^{\sigma_a},\ z_j^+=z_j,\ z_j^-=\bar z_j,\ \alpha_B=\sum_a\sigma_a e_{j_a},\ Q_B=\sum_a\sigma_a j_a .
\]
Write \(R_T=c_T Z_T e^{iQ_T y}\), \(R_S=c_S Z_S e^{iQ_S y}\) and \(R_B=c_B Z_B e^{iQ_B y}\) for ordered terms of \(R_3,R_3,R_4\) respectively, and \(c_{Y_5}Z_{Y_5}\) for one ordered term of \(Z_{5,L}\). At degree \(d\) the coefficient is the mixed differential divided by \(d!\). Multiplicities \(m_a\) give \(d!/\prod_a m_a!\) orderings. Count differentiated slots inside their original groups. For a second copy of \(R_3\), \(T\) carries the old denominator.

Thus \(3!c_T/\prod_a m_a!=v_T\). The linear inputs agree and
\(\mathcal C_2\) takes values in the constants, so its variation
drops out at \(Q_T\ne0\). To obtain \(c_B\), first polarize
\(U_4^\circ\) on four labels. Besides its direct quartic derivative
there are six choices of a pair for \(G_2\) and four choices of a
singleton for \(\beta_1\). The first sum uses both time signs at the
nonzero momentum of the pair. The second multiplies by \(-i\) times
the momentum of the complementary triple. These are all choices
since the quadratic state substitution and the change of spatial
variable each raise the degree by one. Project to nonzero momentum and zero temporal
sum and divide by \(4!\) for the ordered coefficient.

\begin{lemma}\label{pairing:sources}
In the independent variables \(y,v\),
\[
 \mathcal F=\sum_\lambda \mathcal F_\lambda,\ \mathcal F_\lambda=iQ_\alpha A_\lambda Z_{E_\lambda^0}e^{iQ_\alpha y},
\ \alpha=\alpha_{E_\lambda^0}.
\]
Here \(E_\lambda^0\) is the surviving list in the table and \(\sqcup\) denotes concatenation. Take only \(Q_\alpha\ne0\). Row numbers match the counting table below and \(G_T=G_{\alpha_T}(I,v)\).
\[
\begin{array}{c|l|l}
 &E_\lambda^0&A_\lambda\\\hline
 1,5&B&-c_B\\
 2&T\sqcup S&
 \tfrac12 c_Tc_S\big[(Q_S-Q_T)G_T+Q_S\partial_vG_T\big]\\
 3&(T\setminus a)\sqcup(Y_5\setminus b)&
 \sigma_a c_T c_{Y_5}G_T\\
 4&T\sqcup Y_5&c_T c_{Y_5}G_T^2D_T(\alpha_{Y_5})
\end{array}
\]
Row three sums over all choices \(a\in T,\ b\in Y_5\) with \(j_b=j_a,\ \sigma_b=-\sigma_a\). Row four has no contraction. Rows one and five separate lists \(B\) according to whether a coordinate occurs with opposite signs.
\end{lemma}
\begin{proof}
Use the four summands inside the derivative in \eqref{high:F}.
The first gives rows one and five. The term \(iG_T R_T\) of
\(\Phi\) contributes \(-Q_TG_TR_T\) to \(L_1\) and
\(-i(G_T+\partial_v G_T)R_T\) to \(P_1\). Multiply by \(R_S\) and
\(iQ_S R_S\), respectively, and divide the sum by two. This gives
row two, including \(T=S\).

For the remaining term write \(Y=c_{Y_5}Z_{Y_5}\). With \(a\sim b\)
denoting the matching condition in the statement, Hamilton's equation
gives
\[
 \mathrm d Z_T[X_Y]=-i c_{Y_5}\sum_{a\sim b}\sigma_a
        Z_{T\setminus a} Z_{Y_5\setminus b},
 \ \mathrm d I[X_Y]=i\alpha_{Y_5}Y .
\]
The first product has six slots and the second, after multiplication
by \(Z_T\), has eight. Multiplication by \(iG_T\) and application of
\(-iG_T^2D_T\), respectively, give the two positive signs in rows
three and four. A deleted pair has zero momentum and phase, and the
remaining four Hamiltonian slots determine its momentum up to the
prescribed sign. There is no free internal sum. In row four the
column is evaluated on the net angle only after combining the two
action derivatives. This uses the definition of \(\mathscr G\) also
in the transition region, where the separate term \(B_T^{\rm cut}\)
does not enter \(\mathcal F\). Finally \(\partial_y\) acts on the
entire product at fixed \(v\), removing all zero shifts.
\end{proof}

Only in row five replace the pair \(z_j\bar z_j\) by \(I_j^\circ\). Denote the resulting terms by \(\mathcal F_\lambda^\flat\) and leave the other four rows unchanged. Take
\[
 H=\sum_\lambda\mathcal F_\lambda^\flat G_\alpha(I^\circ,v)/i .
\]
The list \(\mathcal K\) records minimum magnitudes with multiplicity. Here \(p\) counts old denominator factors and \(k_T\) uses \(T\) before deletion, with \(k'=k_\alpha\). Each row also has one new denominator. Count only simultaneously selectable disjoint neutral pairs, retaining both external slots of each pair.
\begingroup\setlength{\arraycolsep}{3pt}
\[
\begin{array}{c|l|c|c|c|c}
 &\text{source}&p&\text{slots in}\to\text{out}
    &\text{max. pairs}&\mathcal K\\ \hline
 1&-R_4\ \text{no neutral pair}&0&4\to4&0&k'\\
 2&R_3L_1,\ P_1R_{3,y}&1&3+3\to6&2&k_T,k'\\
 3&G_TD_z R_T[X_{5,L}]&1&3+5\to 2+4&2&k_T,k'\\
 4&R_TG_T^2D_T(\mathcal G_{5,L})&2&3+5\to8&3&k_T,k_T,k'\\
 5&-R_4\ \text{with neutral pair}&0&4\to 2+2&1&k'
\end{array}
\]
\endgroup
In row two \(T\) labels the group carrying \(G_T\) or \(\partial_vG_T\). By \(|\partial_v U_{\alpha_T}|\le C |Q_T\beta|\), even when \(\partial_vG_T\) contains \(U_{\alpha_T}^{-2}\) we need only one \(k_T^{d_{\rm wt}}\) and two \(r_T^{-1}\). In row four \(G_T^2\) arises by one time derivative of the same old denominator and costs two factors \(k_T^{d_{\rm wt}}\). Even when distinct contributions have identical net angles and frequencies, count both factors for each and retain only terms with \(D_T(\alpha_{Y_5})\ne0\). The old triple angle always belongs to \(\mathfrak H_L\). The new angle comes from four slots, two triples or a triple and quintuple, so belongs to the same set. Evaluate angles before substituting \(Y,v_1\). The quotient coefficients are real. Keeping physical modes \(j\) fixed and reversing all temporal signs reverses incoming momenta and net angles. The sign change of \(G_\alpha\) compensates conjugation of \(i\), so both compositions preserve reality.

\begin{lemma}\label{high:count}
For rows one through four keep the list \(\mathcal K\) with multiplicities. In row four require only \(D_T(\alpha_{Y_5})\ne0\), already imposed by denominator differentiation without further restrictions on initial data. Let \(j_e\) be the coordinate of each surviving external slot, including both slots of any subsequent neutral pair. Then
\begin{equation}\label{high:slope}
 \prod_{k\in\mathcal K} k^{d_{\rm wt}}
     \le C_R\prod_e |j_e|^{2d_{\rm wt}/5}
     \le C_R\prod_e |j_e|^{80017}.
\end{equation}
\end{lemma}
\begin{proof}
For a real threshold \(t\ge1\) put
\[
 b(t)=\#\{k\in\mathcal K:k\ge t\},\ a(t)=\#\{e:6|j_e|\ge t\}.
\]
Both counts include multiplicities. Write \(u=\mathbf1_{k_T\ge t}\) and \(w=\mathbf1_{k'\ge t}\). In row three first remove the contracted edge. In each row, pair opposite time signs at each signed frequency until no such pair remains. Let \(c\) be the number of disjoint pairs so obtained. Pairing identifies the support of \(\alpha\) but retains both positions of each pair in \(a(t)\). The table gives lower bounds for all cases with \(b(t)>0\). An asterisk allows every possible value of \(c\).
\[
\begin{array}{c|cc|c|c|c}
 \text{row}&u&w&c& b(t)&a(t)\text{\,at least}\\\hline
 1&-&1&0&1&4\\
 2&1&0&*&1&3\\
 2&0&1&0,1\ \text{or}\ 2&1&4\\
 2&1&1&*&2&6\\
 3&1&0&*&1&3\\
 3&0&1&0,1\ \text{or}\ 2&1&4\\
 3&1&1&*&2&6\\
 4&1&0&*&2&5\\
 4&0&1&0,1,2\ \text{or}\ 3&1&4\\
 4&1&1&*&3&8
\end{array}
\]
At coordinate \(j\) exactly \(|\alpha_j|\) positions are unpaired. Each has magnitude at least \(k'\), including when other occurrences of the same coordinate have been paired. A root-balanced triple has no internal pair, since the third root would have to vanish. The same exclusion holds for a resonant quintuple by Lemma~\ref{actions:three}. Thus every pair in rows two through four crosses between the two groups. If \(k_T,k'\ge t\), all external positions have magnitude at least \(t\). Indeed the triple already has this property, and any smaller slot of the other group could neither be paired nor remain unpaired.

Since the total momentum is nonzero, at least two positions remain unpaired. If only two positions remain unpaired, root balance gives opposite time signs and equal magnitudes \(k'\). Their physical frequencies are opposite, since equal frequencies would yield zero total momentum. Their combined momentum therefore has magnitude \(2k'\).

\begin{enumerate}
\item Four slots without a neutral pair. For \(k'\ge t\) all four reach the threshold.
\item Two triples. If \(k_T\ge t\), the first triple contributes three positions. If \(k'\ge t\) and \(c\le1\), there are at least four unpaired positions. For \(c=2\), each triple has one unpaired position of magnitude \(k'\). Its two other magnitudes \(p,q\) satisfy \(\sqrt{k'}\le\sqrt p+\sqrt q\), so each triple contributes a second position of magnitude at least \(k'/4\).
\item A triple and a quintuple with one contraction. If \(k_T\ge t\), the two surviving triple positions reach \(t\). The four surviving quintuple positions balance the deleted momentum, so at least one reaches \(t/4\).

Suppose \(k'\ge t\). The six external positions comprise two from the triple and four from the quintuple. For \(c=0\) all six are unpaired. For \(c=1\) the unpaired positions consist of one from the triple and three from the quintuple. In either case at least four have magnitude at least \(t\).

For \(c=2\) both surviving triple positions are paired. The two unpaired quintuple positions carry the entire momentum \(Q_T\), since the original quintuple has zero momentum and the contraction removes opposite momenta. Let \(M\) be the larger of the two surviving triple magnitudes. Root balance in the original triple bounds the deleted magnitude by \((2\sqrt M)^2=4M\). Consequently
\[
 2k'=|Q_T|\le 4M+2M,\ M\ge k'/3 .
\]
The position attaining \(M\) and its partner are disjoint from the two unpaired positions. These four positions all meet the threshold.
\item A triple and a quintuple without contraction. If \(k'\ge t\) and \(c\le2\), at least four positions are unpaired. For \(c=3\), \(|Q_T|=2k'\) forces one triple position and its partner to reach \(2t/3\) in addition to the two unpaired positions. If \(k_T\ge t\), count the old denominator twice. Since \(D_T(\alpha_{Y_5})\ne0\) and columns below \(k_T\) vanish, the largest quintuple magnitude \(N\) reaches \(k_T\). A second one reaches \(N/4\) by momentum. Together with the triple these give five positions.
\end{enumerate}
In particular, equality \(k_T=k'=k\) gives six qualifying positions in rows two and three and eight in row four for \(1\le t\le k\). At \(t=k\) the denominator counts are respectively two, two and three.

For a bound sufficient for the summation, the table alone yields
\(5b(t)\le2a(t)\) for every \(t\ge1\). Integrating with respect to
\(dt/t\), with repetitions on both sides, gives
\[
 \sum_{k\in\mathcal K}\log k
 \le \frac25\sum_e\log(6|j_e|).
\]
Exponentiation gives \eqref{high:slope} with
\(C_R=6^{16d_{\rm wt}/5}\), since there are at most eight slots
and \(\lceil 2d_{\rm wt}/5\rceil=80017\).
\end{proof}
Only the bound with exponent \(2/5\) is used below.

\paragraph{Multiplicity and nonzero columns.}
To check the counts we specify only slots, without requiring nonzero velocity coefficients. In row one take \(z_1^2\bar z_{-1}^2\). In row two \(z_1^2\bar z_4,\ \bar z_1^2z_{-4}\) gives \(k'=4\) after cancelling two pairs, still retaining all six factors. In both rows three and four take \(T=\bar z_1^2 z_4,\ Y_5=z_1^2 z_{16}\bar z_9^2\), where the quintuple angle is \(\alpha_{Y_5}=2e_1+e_{16}-2e_9\) with zero momentum. Both rows have the same final angle \(\alpha'=\alpha_T+\alpha_{Y_5}=e_4+e_{16}-2e_9\), hence \(k_T=1,\ k'=4,\ Q_{\alpha'}=2\). Coordinate \(1\) admits \(2\cdot2=4\) contractions, each with \(\sigma_a=-1\). Hence in row three the signed factor of \(c_T c_{Y_5}G_T\) is \(-4\) and one pair remains after deleting the other. Row four retains both pairs. The columns \(\pi D_{T,j}\) at \(j=1,16,9\) are \(1,-288,-36\), respectively. The first is purely diagonal. Thus \(\pi D_T(\alpha_{Y_5})=2-288+72=-214\). Specifically set \(Z'=z_4 z_{16}\bar z_9^2\) and \(G=G_{\alpha'}(I^\circ,v)\). These two contributions to \(H\) are respectively
\[
 -8c_Tc_{Y_5} I_1 Z'e^{2iy}G_TG,\ -\tfrac{428}{\pi} c_Tc_{Y_5} I_1^2 Z'e^{2iy}G_T^2G .
\]
In both formulas \(I_1\) abbreviates only the original product \(z_1\bar z_1\) without the averaging of row five. There are \(3\cdot30\) orderings of the two groups. With collected coefficients in the low region the same data give \(-\kappa_1=4\) and \(-D_T(\alpha_{Y_5})=214/\pi\) before the respective tests and products. No ordering multiplier remains there.

The nonzero column condition in row four is essential. Take the triple \(z_m^2\bar z_{4m}\) and quintuple \(z_1^2 z_{16}\bar z_9^2\) with \(m>96\). The actual quintic coefficient is nonzero by Appendix~\ref{resonance:sec}. At \(t=m\) there are two old denominator factors but only three external slots reach \(t/6\). Here \(D_T(\alpha_{Y_5})=0\), so denominator differentiation itself excludes this term.

\begin{lemma}\label{pairing:transport}
For any contribution of Lemma~\ref{pairing:sources} evaluate the old reciprocal at \(I\) and take the new reciprocal \(G=G_\alpha(I^\circ,v)\), denoting its cutoff numerator by \(\chi_\alpha\). Set
\[
 \mathcal R_\lambda=(\mathcal D_0+i\varepsilon^2U_\alpha(I,v))
          \mathcal F_\lambda^\flat,\ H_\lambda=\mathcal F_\lambda^\flat G/i,\ E_\lambda=\mathcal D_0 H_\lambda+\varepsilon^2\chi_\alpha\mathcal F_\lambda^\flat .
\]
Throughout all cutoff regions, including the extension at denominator zeros,
\begin{equation}\label{high:secondtransport}
\mathcal D_0(\mathcal F_\lambda^\flat G/i)
                   +\varepsilon^2\chi_\alpha\mathcal F_\lambda^\flat
 =\varepsilon^2 D_\alpha(I^\circ-I)G\mathcal F_\lambda^\flat
      +(\mathcal R_\lambda G+\mathcal F_\lambda^\flat\partial_t G)/i .
\end{equation}
In the first term on the right \(D_\alpha(I^\circ-I)G\) and its frequency derivatives satisfy \eqref{pairing:paid}. In the last term \(\partial_tG\) uses the fifth-order bound on the averaged center.
\end{lemma}
\begin{proof}
The product rule gives a term \(-\varepsilon^2 U_\alpha(I,v)G\mathcal F_\lambda^\flat\). By \(U_\alpha(I^\circ,v)G=\chi_\alpha\) and \(U_\alpha(I^\circ,v)-U_\alpha(I,v)=D_\alpha(I^\circ-I)\), adding the second term on the left gives \eqref{high:secondtransport}. The other two bounds follow from \eqref{pairing:paid} and \eqref{high:inverseidentity} respectively.
\end{proof}
Below \(C^j\) counts total order in the independent variables \(y,v\). Although \(\beta(v)\) occurs, it cancels exactly in
\[
 \mathcal R_\lambda
 =(\partial_t+i\varepsilon^2\alpha\cdot\mathsf B I)\mathcal F_\lambda^\flat
\]
since \(\partial_y\) only multiplies by \(iQ_\alpha\). To display the remainder in each row, let \(P\) be the list of surviving unaveraged labels and set \(\zeta_\lambda=I_j^\circ\) in row five, \(\zeta_\lambda=1\) otherwise. Put \(W_*=\varepsilon^3X_5+V_*\) with the same conjugation convention as for \(z^\pm\). Then
\[
\begin{aligned}
 &\mathcal F_\lambda^\flat= iQ_\alpha e^{iQ_\alpha y}A_\lambda \zeta_\lambda Z_P,\\
 &\frac{e^{-iQ_\alpha y}}{iQ_\alpha}\mathcal R_\lambda=\big((\partial_t A_\lambda)\zeta_\lambda
         +A_\lambda\dot\zeta_\lambda\big) Z_P
   +A_\lambda\zeta_\lambda\sum_{a\in P}
       (W_*)_{j_a}^{\sigma_a} Z_{P\setminus a}.
\end{aligned}
\]
Indeed \(P\) still has zero temporal root sum and net angle \(\alpha\), so the diagonal terms of \eqref{high:weak} cancel against the frequency shift in the operator on the left. The five lengths \(|P|\) are \(4,6,6,8,2\). In row three insert only at the two and four slots surviving the contraction. The internal edge no longer carries a state. The numbers of old reciprocals in \(A_\lambda\) are \(0,1,1,2,0\). The one in row two may already have a \(v\) derivative, and row four uses \(\partial_t(G_T^2)=2G_T\partial_tG_T\). Forming \(H_\lambda\) multiplies each row by one new reciprocal and \(1/i\). Its time derivative occurs only in the last term of \eqref{high:secondtransport}.
\begin{lemma}\label{kernel:ordinary}
For the ordered labels in rows one through four,
\[
 \sum_{\lambda}
 \left(\|H_\lambda\|_{C^{14}}
    +\varepsilon^{-2}\|\partial_tH_\lambda\|_{C^9}
    +\varepsilon^{-3}\|E_\lambda\|_{C^2}\right)\lesssim_{\rm u}1 .
\]
\end{lemma}
\begin{proof}
Let \(m\) be the largest surviving magnitude. The internal edge is bounded by \(4m\). Two occurrences of the same old reciprocal cost two factors \(k_T^{d_{\rm wt}}\). In \eqref{high:inverseidentity} we have \(|\partial_tD'/D'|\lesssim_{\rm u}\eta(J')\), so explicit differentiation of a reciprocal adds just one inverse radius and no further minimum magnitude factor. The \(v\) derivative in \(P_1\) obeys the same rule. Take \(a\) derivatives in \(y\) and \(b\) in \(v\), writing \(\iota=1\) for one explicit time derivative and \(\iota=0\) for none. After extracting \(\prod_{k\in\mathcal K}k^{d_{\rm wt}}\) estimate powers of \(m\) as follows, with \(b\le30,\ \iota\le1\) in the radius column.
\[
\begin{array}{c|c|c|c|c}
 \text{row}&\text{kernel powers}&\text{inverse radii}
   &\text{radius cost}&\text{eligible slots}\\ \hline
 1&150&1+b+\iota&320&4\\
 2&100+100&2+1+b+\iota&340&6\\
 3&100+128&2+b+\iota&330&6\\
 4&100+128+3&3+b+\iota&340&8
\end{array}
\]
The power \(3\) in row four comes from the triangular column. Of the \(39\) additional powers we need at most \(30+1+1+1\). These account for \(a\le30\) derivatives in \(y\), the outer derivative, one spatial derivative of a velocity and the quartic frequency shift, respectively. Here \(|Q_\alpha|\le8m\) and \(|\alpha\cdot\mathsf BI|\le |D_\alpha(I)|+|Q_\alpha M(I)|\lesssim m\). Thus the additional exponent is at most \(231+340+39<700\). To check all derivatives of the squared reciprocal write in row four
\[
 H_\lambda=Q_\alpha c_T c_{Y_5}D_T(\alpha_{Y_5})\,
      Z_{T\sqcup Y_5} e^{iQ_\alpha y} G_T G_T G .
\]
Each \(\partial_y\) supplies only \(iQ_\alpha\). For \(b_1+b_2+b_3=b\) write \(D_1=D_2=G_T,\ D_3=G\). Then \(\partial_v^b\) gives
\[
 \sum_{b_1+b_2+b_3=b}
 \binom{b}{b_1,b_2,b_3}\prod_{j=1}^3\partial_v^{b_j}D_j .
\]
If one time derivative hits factor \(j\), set \(J_j=I\ (j=1,2)\), \(J_3=I^\circ\) and \(\gamma_j=\alpha_T\ (j=1,2),\ \gamma_3=\alpha\) and replace that factor by
\[
 \frac{D_{\gamma_j}(\dot J_j)}{D_{\gamma_j}(J_j)}
       (2\partial_v^{b_j+1}-\partial_v^{b_j})D_j .
\]
The two old time derivatives give equal sums by interchanging \(b_1,b_2\). They need not agree at a fixed allocation. Including cutoff derivatives gives the bound \(k_T^{2d_{\rm wt}}(k')^{d_{\rm wt}}(C m^{10})^{3+b+\iota}\), with a further \(C\varepsilon^3\) or \(C\varepsilon^5\) for time differentiation. On the weak product there are eight choices and the linear roots cancel first. For \(p\) old factors and one new factor, the \((p+1)^b\) assignments of labelled derivatives give \(\binom{b+p}{p}\) vectors of orders, each weighted by \(b!/\prod_j b_j!\). In row two the summand with \(\partial_v G_T\) increases only the old order by one, at no further cost in minimum magnitude. Set \(\ell_0=1\) for that summand and zero otherwise. The inverse radius exponent is at most
\[
 (p+1)+\ell_0+b+\iota .
\]
The constant part is thus \(1,3,2,3\) at worst in rows one through four. In the differentiated summand of row two the third inverse radius comes from a derivative, while row four has three actual factors. This accounts for the entire product rule also at cutoff boundaries.

By \eqref{high:slope}, for any row and slot inputs \(f_e\) before or after one substitution,
\[
 \sum_{\text{labels in row}} m^{700}\prod_{k\in\mathcal K}k^{d_{\rm wt}}
                 \prod_e |(f_e)_{j_e}|
 \lesssim_{\rm u}
 \prod_e \sum_{j\ne0}|j|^{80017+700}|(f_e)_j|
 \lesssim_{\rm u}\prod_e\|f_e\|_s .
\]
First fix the grouping and signs of surviving slots and the contracted slots, with boundedly many choices. Drop all constraints among surviving slots, including neutral-pair equalities. Assign \(m^{700}\) to one slot of maximum magnitude. Increasing the other powers to \(80017+700<s-1\) only enlarges the bound. Apply Cauchy--Schwarz with \(\sum_{j\ne0}|j|^{-2}<\infty\) in each slot. More precisely, restricting to \(m\ge D\ge1\), choose any slot attaining \(m\) and increase its exponent to \(s-1\) to gain a factor \(C D^{-18768}\) on the right, since \(s-1-80017-700=18768\). If only the original internal edge reaches \(D\), use \(m\ge D/4\). This changes the constant by at most \(4^{18768}\) and leaves the exponent unchanged. Here \(f_e\) may be an entire infinite sequence. For instance the inserted \(X_5\) includes high inputs contributing at lower outputs.

The value bound is therefore independent of \(L\). In explicit time derivatives the quartic frequency shift costs at most \(C\varepsilon^2\) after allowing for the factor \(m\) above, the substitutions at most \(C(\varepsilon^3+\varepsilon^4)\), and old and new reciprocal derivatives contribute \(C\varepsilon^3,C\varepsilon^5\) respectively. In \(E_\lambda\) the quartic shift has cancelled. The additional factor \(\varepsilon^2 D_\alpha(I^\circ-I)\) is bounded by \(C\varepsilon^3(k')^{-d_{\rm wt}}\) and can also cancel the minimum magnitude power of the new denominator. This proves the three absolute sum estimates.
\end{proof}
\keepheading
\begin{lemma}\label{kernel:neutral}
Summing row five alone gives
\[
\begin{aligned}
 &\sum_\lambda\|H_\lambda\|_{C^{14}}\lesssim_{\rm u} L^{460},\ \sum_\lambda\|\partial_tH_\lambda\|_{C^9}\lesssim_{\rm u}
                   \varepsilon^2L^{421},\\
 &\sum_\lambda\|E_\lambda\|_{C^2}\lesssim_{\rm u}\varepsilon^3,\ \sum_\lambda\|\mathcal F_\lambda^\flat-\mathcal F_\lambda\|_{C^2}\lesssim_{\rm u}\varepsilon .
\end{aligned}
\]
\end{lemma}
\begin{proof}
Removing a pair leaves two roots with equal magnitudes and opposite temporal signs. Nonzero momentum forces opposite coordinates. Thus collecting like monomials gives
\[
 \mathcal F^\flat_\lambda=c_{jk}I^\circ_j z_k\bar z_{-k}e^{2iky},\ |c_{jk}|\lesssim |k|^8 |j|^7,\ 0<|j|,|k|\le L .
\]
The quartic kernel costs seven powers and the outer derivative one. Two disjoint pairs would give \(Q=0\). At \(j=k\) either of the two copies of \(z_k\) may be paired, and at \(j=-k\) either copy of \(\bar z_{-k}\). Fix the first in each ordering. Both choices give \(I_j^\circ z_k\bar z_{-k}\), with no extra factor two. Keep all original ordered terms. For the average use \(\sum |j|^{700}|I^\circ_j|\le\sup_t\|z(t)\|_{350}^2\). For its increments and time derivatives use row \(|j|\) of the weighted tail norm on \(0<|j|\le L\), giving \(C|j|^{-d_{\rm wt}-3}\) after removing amplitude powers. Hence
\[
 \sum_{0<|j|\le L}|j|^{700}
 (|I^\circ_j|+\varepsilon^{-1}|I^\circ_j-I_j|
                      +\varepsilon^{-5}|\dot I^\circ_j|)\lesssim1 .
\]
More precisely, replace the pair before dividing by the new denominator. For \(a\le2\),
\[
 \sum_\lambda\|\partial_y^a(\mathcal F^\flat_\lambda-\mathcal F_\lambda)\|_\infty
 \lesssim \sum_{0<|j|\le L}|j|^7|I_j^\circ-I_j|
          \sum_{0<|k|\le L}|k|^{8+a}|z_k z_{-k}|
 \lesssim_{\rm u}\varepsilon\|z\|_5^2 .
\]
Here the sum includes only row five and the \(v\) derivative vanishes. A fixed \(j,k\) admits at most \(4!\) permutations, so take absolute values separately for each. The neutral pair contributes zero to the net angle even for \(j=\pm k\). Thus the angle is always \(e_k-e_{-k}\) and the inverse radius depends only on \(|k|\). If \(|j|\ll |k|\) only two external slots reach \(|k|/6\), so the three-slot lower bound of Lemma~\ref{high:count} does not apply. For this term write \(Z=z_k\bar z_{-k}\) and \(W_*=\varepsilon^3 X_5+V_*\). Then
\[
 \mathcal R_\lambda=c_{jk}e^{2iky}
   \left\{\dot I^\circ_j Z+I^\circ_j
    \big((W_*)_k\bar z_{-k}+z_k\overline{(W_*)_{-k}}\big)\right\}.
\]
Indeed the roots cancel and the quartic frequency shift is exactly \(\varepsilon^2((\mathsf BI)_k-(\mathsf BI)_{-k})\), independent of \(j\). Even for \(j=\pm k\) differentiate the averaged action and the remaining unaveraged pair separately. In \eqref{high:secondtransport} first apply \eqref{pairing:paid} to the term with \(D_\alpha(I^\circ-I)\). Differentiating the remaining quotients and extracting \(|k|^{d_{\rm wt}}|j|^7\) leaves the respective exponent bounds
\[
\begin{array}{c|c|c}
 \text{quantity}&\text{total order\,}a+b\\ (y,v)&\text{remaining power}\\\hline
 H&\le14&8+a+10(1+b)\le158\\
 \partial_tH&\le9&9+a+10(2+b)\le119\\
 \text{second transport error}
          &\le2&9+a+10(2+b)\le49
\end{array}
\]
The last two rows reserve one power for the actual quartic frequency shift. For any sequences \(x,y'\) and remaining exponent \(a'\),
\[
 \sum_{0<|k|\le L}|k|^{d_{\rm wt}+a'}|x_k y'_{-k}|
    \le L^{(d_{\rm wt}+a'-r-r')_+}\|x\|_r\|y'\|_{r'} .
\]
Indeed, after assigning the weights \(|k|^r\) and \(|k|^{r'}\) to the two factors, bound the remaining power on \(1\le |k|\le L\) and use Cauchy--Schwarz. Reflection \(k\mapsto-k\) preserves the second weighted norm. The input sequences may have infinite support.
Take \(r=s_1\) for the unchanged \(z\) and \(r'\) for the other endpoint. Entries in the table are the exponents of \(L\) in this inequality. A dash indicates an absent operation.
\begingroup\setlength{\arraycolsep}{3pt}
\[
 \begin{array}{c|c|c|c|c}
  \text{quantity}&a'&z\ (r'=s_1)&V_*\ (r'=s)&X_5\ (r'=s+3000)\\ \hline
  H_\lambda&158&460&-&-\\
  \partial_tH_\lambda&119&421&805&0\\
  E_\lambda\ \text{with new divisor loss}&49&351&735&0
 \end{array}
\]
\endgroup
Since \(d_{\rm wt}-2s_1=302\) and \(s_1-s=384\), the exponents for the three inputs, whenever present, are \(302+a'\), \(686+a'\) and \((a'-2314)_+\), respectively. Indeed \(d_{\rm wt}-s_1-s=686\) and replacing \(s\) by \(s+3000\) in the last column gives \(686-3000=-2314\). For \(\partial_tH_\lambda\) the third column covers multiplication by the quartic shift and differentiation of \(I^\circ_j\) or the new reciprocal. Thus the three columns sum to at most
\[
 C\big((\varepsilon^2+\varepsilon^5)L^{421}
       +\varepsilon^4L^{805}+\varepsilon^3\big)
 \lesssim_{\rm u}\varepsilon^2L^{421}.
\]
For \(E_\lambda\), in \eqref{high:secondtransport} the factor \(D_\alpha(I^\circ-I)\) cancels the new denominator loss \(|k|^{d_{\rm wt}}\), leaving only \(\varepsilon^3 |k|^{49}\), directly summable. The remaining terms are bounded by
\[
 C\big(\varepsilon^5L^{351}+\varepsilon^4L^{735}+\varepsilon^3\big)
 \lesssim_{\rm u}\varepsilon^3.
\]
For the time derivative, the ratios to \(\varepsilon^2L^{421}\) are bounded by a constant, \(\varepsilon^2L^{384}\) and \(\varepsilon L^{-421}\). For the error the ratios to \(\varepsilon^3\) are \(\varepsilon^2L^{351},\ \varepsilon L^{735}\) and one. These are bounded since \(1\le L\le\varepsilon^{-1/2048}\). The same comparison gives \(\varepsilon L^{460}=o(1)\) for the final composition.

In the estimate of \(E_\lambda\) column three has only two sources, differentiation of \(I^\circ_j\) or of the new reciprocal. With the unaveraged action \(I_j\), a direct bound on \(\dot I_j\) is only third order and the same computation would give \(\varepsilon^3L^{351}\). Replacing the neutral pair before multiplying by the new reciprocal costs only \(O(\varepsilon)\).
\end{proof}

Combining Lemmas~\ref{kernel:ordinary} and \ref{kernel:neutral} gives
\[
\begin{aligned}
 &\|H\|_{C^{14}}\lesssim L^{460},\ \|\partial_t H\|_{C^9}\lesssim\varepsilon^2 L^{421},\\
 &\left\|\mathcal D_0H+\varepsilon^2\sum_\lambda
               \chi_\alpha\mathcal F_\lambda^\flat\right\|_{C^2}\lesssim\varepsilon^3,\ \left\|\mathcal F-\sum_\lambda\mathcal F_\lambda^\flat\right\|_{C^2}
       \lesssim\varepsilon .
\end{aligned}
\]
\keepheading
\begin{lemma}\label{kernel:section}
Fix \(t,\ell\). If
\[
 \max_{\tau=\pm1}\ \sup_x
 \max\big\{|\xi_\tau-\ell|, |v_0-\ell|,|v_1-\ell|\big\}
 +\sup_{\alpha\in\mathfrak H_L}
        |c_\alpha(I)-\widetilde c_\alpha|\le\rho/8,
\]
then at least one of the following holds simultaneously for both signs and all \(x\).
\begin{enumerate}
 \item \(W'_H(t,\xi_\tau)\) vanishes on the entire slice.
 \item In a neighborhood of \(v_0,v_1\) all cutoff numerators used in both divisions equal one.
\end{enumerate}
\end{lemma}
\begin{proof}
Take the supremum of the empty set as zero and use the second case then. If any angle satisfies \(|\ell-\widetilde c_\alpha(t)|\le3r_\alpha/4\), then \(|\xi_\tau-\widetilde c_\alpha|\le7r_\alpha/8\). By \eqref{high:W} the function \(W'_H(t,\xi_\tau)\) and its spatial derivatives vanish on the entire slice. Otherwise for each angle \(v_0,v_1\) lie more than \(5r_\alpha/8\) from both quotient centers, with margin at least \(r_\alpha/8\) from the inner boundary of \(\chi_{\rm res}=1\). Here \(\rho\le r_\alpha\). More explicitly for \(w=v_0,v_1\) and \(J'=I,I^\circ\) we have simultaneously
\[
 |w-c_\alpha(J')|
 \ge|\ell-\widetilde c_\alpha|-|w-\ell|
                 -|c_\alpha(J')-\widetilde c_\alpha|
 >3r_\alpha/4-\rho/8\ge5r_\alpha/8 .
\]
Here we use the assumed bound on the sum of both errors. In fact, let \(J_\theta=(1-\theta)I+\theta I^\circ\) for \(0\le\theta\le1\). On this interval \(I=I^{\rm e}\). Lemma~\ref{pairing:difference} gives \(k_\alpha^{d_{\rm wt}}|D_\alpha(I)|\ge2\gamma\) and \(k_\alpha^{d_{\rm wt}}|D_\alpha(I^\circ-I)|\le C\varepsilon\le\gamma\). Thus \(D_\alpha(J_\theta)\) keeps its sign and has modulus at least \(\gamma k_\alpha^{-d_{\rm wt}}\), hence \(c_\alpha(J_\theta)\) lies between the endpoint centers. The same distance bound holds on the entire segment. Thus on this branch, for \(w=v_0,v_1\), the ratio bound \(r_\alpha/17\) gives
\[
 |U_\alpha(J_\theta,w)|\ge\frac{\gamma}{17} r_\alpha k_\alpha^{-d_{\rm wt}},
\ \frac{|U_\alpha(I^\circ,w)-U_\alpha(I,w)|}{|U_\alpha(J_\theta,w)|}
 \lesssim_{\rm u}\varepsilon/\rho=o(1).
\]
 Equality at \(3r_\alpha/4\) belongs to the first case. A quotient in the transition region of \(\chi_{\rm res}\) or at either endpoint also gives \(|\ell-\widetilde c_\alpha|\le r_\alpha/2+\rho/8\) and hence the first case. Global regularity of \(G_\alpha\) follows from \eqref{high:inverseidentity} and smooth zero extension. Spatial derivatives of the outer weight follow directly from \eqref{high:W}.
\end{proof}
\begin{proof}[Proof of Proposition~\ref{weights:scalar}]
\emph{Spatial regularity.}
Combining the steps, first evaluate at \(y=y(t,x),\ v_0=\ell-\log y_x+\tau hQ_2\) the quantities \(P_1,L_1,\mathcal A L_1\) and set
\[
 \xi_\tau=v_0+\varepsilon L_1+\tfrac12\varepsilon^2\mathcal A L_1
    +\varepsilon^2 H(t,y+\varepsilon P_1,v_0+\varepsilon L_1).
\]
Thus \(\xi_\tau=v_2+\varepsilon^2H(t,Y,v_1)\). The table records the total derivative orders in the compositions.
\[
\begin{array}{l|c|c|l}
 \text{object}&\text{space, frequency}&\text{after }\partial_t&\text{use}\\ \hline
 \Phi&16&11&\mathcal A L_1\text{\,uses two}\\
 \mathscr G&6&\text{in second division}&\mathcal F\text{\,one change of point}\\
 H&14&9&\text{composition, transport}\\
 \xi_\tau-\ell&14&\text{characteristic in\,}C_x^2&\text{matrix uses\,}8+3\text{\,derivatives}\\
 W_H&11&2&\text{explicit term in\,}C_x^2
\end{array}
\]
In the table differentiate \(W_H\) in \(v\) and \(\xi_\tau\) in \(x,\ell\). The fifth-order characteristic bound is needed only where all cutoffs equal one. In particular for \(8+3\) mixed derivatives of the weight, the frequency derivative convention before \eqref{high:size} and the product bounds of Section~\ref{high:feedback} give worst normalized radius factor \(\rho^{-2}\). The explicit time term needs only two additional spatial derivatives. In the preceding quotient estimates \(\beta\) in \(\mathcal D_0\) has been combined as in \eqref{high:firstdivision} and \eqref{high:secondtransport}. Elsewhere only cutoff reciprocals and their derivatives occur. Thus spatial derivative bounds for \(\Phi,H\) are independent of \(a_0\). Also \(h\le1,\ \varepsilon^2 L^{460}\le\varepsilon\) and \(\mathcal A L_1\) uses at most two derivatives of \(\Phi\), so
\[
 \|\xi_\tau-\ell\|_{C^{14}_{x,\ell}}
 +\sum_{i=0}^2\|v_i-\ell\|_{C^{14}_{x,\ell}}
 \lesssim_{\rm u}\varepsilon .
\]
These coordinates are continuously differentiable in time, using only cutoff quotients. To check the sum of errors in Lemma~\ref{kernel:section}, let \(C_X\varepsilon\) bound the preceding display and \(C_D\varepsilon\) bound the weighted difference in Lemma~\ref{pairing:difference}. For \(C_D\varepsilon\le\gamma\) the logarithmic derivative in the center formula gives
\[
 \sup_\alpha |c_\alpha(I)-\widetilde c_\alpha|
             \le 2 C_D\varepsilon/\gamma .
\]
Since \(\rho/8=L^{-10}/(512b_{\rm W})\ge\varepsilon^{5/1024}/(512b_{\rm W})\), a sufficient additional condition is
\[
 512b_{\rm W}(C_X+2C_D/\gamma)\varepsilon^{1019/1024}\le1 .
\]
Both constants are fixed before decreasing \(\varepsilon\) and may themselves depend on the divisor margin. This gives the slice criterion uniformly in the carrier and in time.

\emph{Characteristic derivative outside the plateaus.}
Write \(R_H=\mathcal D_0H+\varepsilon^2\sum_\lambda
\chi_\alpha\mathcal F_\lambda^\flat\), \(V_Y=\mathfrak D_\tau Y-\omega(v_1)\) and \(V_1=\mathfrak D_\tau v_1\). Write \([f]=f(t,Y,v_1)\). For each ordered contribution in all five rows, the definition of \(E_\lambda\) and the chain rule give the following identity on every slice,
\[
\varepsilon^4[\mathcal F_\lambda]+\varepsilon^2\mathfrak D_\tau[H_\lambda]=\varepsilon^4[\mathcal F_\lambda-\chi_\alpha\mathcal F_\lambda^\flat]
   +\varepsilon^2[E_\lambda]
 +\varepsilon^2\big(V_Y[\partial_yH_\lambda]+V_1[\partial_vH_\lambda]\big).
\]
By Lemma~\ref{kernel:section}, \(W'_H(t,\xi_\tau)[1-\chi_\alpha]\) vanishes on the whole slice, as do its first two spatial derivatives. Either a plateau covers the slice or all cutoffs equal one locally. The number of overlapping plateaus does not enter. In the second case of the lemma, summing and applying \eqref{high:F} gives
\[
\begin{aligned}
 &\mathfrak D_\tau\xi_\tau=\varepsilon^4\left(\mathcal F-\sum_\lambda\mathcal F_\lambda^\flat\right)(Y,v_1)
       +\varepsilon^2R_H(Y,v_1)
\\
 &\ \ {}+\varepsilon^2\big(V_Y H_y(Y,v_1)+V_1 H_v(Y,v_1)\big)
       +O_{C_x^2}(\Delta_A\varepsilon^5).
\end{aligned}
\]
Combine the quartic terms of \(\varepsilon^2\mathcal D_0H\) and \(\mathfrak D_\tau v_2\) at the same point. Their sum in \(C_x^2\) is bounded by \(C(\varepsilon^4\varepsilon+\varepsilon^2\varepsilon^3)\) by the derivative bounds for \(H\). From \(V_Y=O_{C_x^2}(\Delta_A\varepsilon^4)\) and \(V_1=O_{C_x^2}(\varepsilon^4)\) we get
\[
 \|\mathfrak D_\tau\xi_\tau\|_{C_x^2}
 \lesssim_{\rm u}\Delta_A\varepsilon^5+\Delta_A\varepsilon^6 L^{460}
 \lesssim_{\rm u}\Delta_A\varepsilon^5 .
\]

In rows one through four, \(\mathcal F_\lambda^\flat=\mathcal F_\lambda\), so the quartic terms cancel label by label. Row five replaces only \(I_j\) by \(I_j^\circ\), leaving their difference outside the new division. Here \(\partial_yH_\lambda=2ikH_\lambda\) and \(\partial_vH_\lambda=\mathcal F_\lambda^\flat\partial_vG/i\). In \(E_\lambda\) the derivatives \(\dot I_j^\circ\) and \(\partial_tG\) at fixed \(y,v\) occur once each. For every source row, motion of the evaluation point contributes precisely the two terms involving \(V_Y,V_1\). Replacing \(v_1\) by \(v_0\) would leave only third-order control of the vertical velocity, with an extra term \(\varepsilon^5 L^{460}\) beyond the target estimate.

\emph{Composition at moving plateau boundaries.}
Fix \(t,\tau,\ell\), with \(n=e^\ell\ge A/2\). For a scalar function
\(B=B(t,v)\) write \([B]_\tau=B(t,\xi_\tau(t,x,\ell))\)
in this paragraph. For \(0\le a\le8,\ 0\le j\le3\) we have
\[
n^{-b_{\rm W}}|\partial_x^a\partial_\ell^j [W_H]_\tau|\lesssim_{\rm u} M_j^\rho,\ n^{-b_{\rm W}}|\partial_x^a\partial_\ell^j [B]_\tau|\lesssim_{\rm u}\rho^{-j},
\ B=W'_H\ \text{or}\ \varepsilon^{-5}\partial_tW_H .
\]
Here \(\partial_tW_H\) is taken at fixed \(v\). Indeed a term with
\(k\) derivatives on the outer function has \(k\) differentiated
inner factors. At most \(j\) of them can contain only \(\ell\)
derivatives. Every other factor is \(O_{\rm u}(\varepsilon)\)
by the formula for \(\xi_\tau\) and the bounds just proved. Since
\(e^{b_{\rm W}(\xi_\tau-\ell)}\lesssim_{\rm u}1\), the respective costs
are at most constant multiples of
\(M_k^\rho\varepsilon^{(k-j)_+}\) and
\(\rho^{-k}\varepsilon^{(k-j)_+}\) by \eqref{high:W}.
Use \(\varepsilon/\rho\le1\). For \(a>0,\ j=0\) the first bound even
gains \(\varepsilon\).

Now the exact chain rule reads
\[
 \mathfrak D_\tau[W_H(t,\xi_\tau)]
   =[\partial_tW_H]_\tau
      +[W'_H]_\tau\mathfrak D_\tau\xi_\tau .
\]
The second product vanishes on the entire slice in the first case of Lemma~\ref{kernel:section}, including the boundary. In the second case its normalized \(C_x^2\) norm is \(O_{\rm u}(\Delta_A\varepsilon^5)\) by the bound on \(\mathfrak D_\tau\xi_\tau\) with the \(j=0\) estimate. The choice of case is never differentiated. The explicit time term costs \(O_{\rm u}(\varepsilon^5)\) throughout, proving \eqref{high:scalar} and \eqref{weights:scalarcost}.

Finally, on \(A/2\le n\le3A/4\), smallness gives
\(e^{\xi_\tau}\le (3A/4)e^{C_X\varepsilon}<A\).
The two terms defining \(W_H\) in \eqref{high:W} then coincide before subtraction.
The resulting zero interval makes the extension in
Lemma~\ref{weights:matrix} smooth. In that lemma the diagonal
prefactor \(n^{-5/2}\) changes the weight \(n^{b_{\rm W}}\) to
\(n^{2R}\), and \(h^{-1}C_\nu,h^{-1}B_\nu\) cost \(O_{\rm u}(\varepsilon)\)
through the same mixed derivatives. The product rule and
\(M_i^\rho\le M_j^\rho\) for \(i\le j\) give \eqref{high:size} on every
comparison interval, even one meeting the zero extension.
\end{proof}

\begin{proposition}\label{coercivity:final}
Under the joint hypotheses of Proposition~\ref{weights:scalar} and the actual carrier equation, fix \(a_0\) and decrease the amplitude threshold as needed. Use the scalar characteristics, real weight and both cross-branch corrections above. Then for all \(t\in\mathcal I,\ n,m>0\),
\[
\|(\mathcal Q_{g,t})_{nm}\|_{\rm op}\lesssim_{\rm u}(1+a_0^{-1})\varepsilon^5\, n^R m^R\Xi(m-n),\ |\dot E_H|\lesssim_{\rm u}
 (1+a_0^{-1})\varepsilon^5\,(\mathfrak t_A^2+\|U\|_R^2\mathfrak t_A).
\]
The first kernel combines the action of \eqref{high:operator} on two independent carriers with the explicit weight derivative. The energy bound also includes the two terms from the actual remainder \(F\).

For the full angle set there is the following formulation on the original flow. Fix the strong ball \(B_*\) and the margin \(\gamma>0\). There are \(c_1>0,\ \bar a>0\) such that for \(0<a_0\le \bar a\) and sufficiently small \(\varepsilon\) the conclusions hold on every closed interval
\[
 0\in\mathcal I\subset[-c_1\varepsilon^{-5},c_1\varepsilon^{-5}]
\]
of an existing solution of Theorem~\ref{balanced:main} with
\(\sup_{\mathcal I}\|g\|_R\le B_*\varepsilon\) and \(\mathfrak m(0)\ge3\gamma\) in Proposition~\ref{actions:main}.
On that interval the constructed matrix vanishes for \(0<n<A/2\) and satisfies \eqref{high:size} for \(0\le j\le3\). The constants in \(\lesssim_{\rm u}\) depend only on \(B_*,\gamma\), the regularity and fixed cutoffs. The amplitude threshold may depend on \(a_0\). There is no upper bound on the frequencies in the initial tail or on the two test carriers.
\end{proposition}
\begin{proof}
Use \eqref{weights:scalarcost} with Lemmas~\ref{high:count} and \ref{kernel:neutral} for the two kinds of scalar terms. Pairing in \eqref{high:exact} adds no divisor. Since \(\Delta_A\lesssim1+a_0^{-1}\), \eqref{weights:cost} gives \(\mathfrak e\lesssim_{\rm u}(1+a_0^{-1})\varepsilon^5\) for sufficiently small \(\varepsilon\) at fixed \(a_0\). Apply Lemma~\ref{kernel:kernel} and \eqref{weights:master}, projecting the two remainders as in \eqref{high:forcing}.

To obtain the last assertion, take \(c_1\) from Proposition~\ref{actions:main}. The balanced equation, rotated as in Section~\ref{high:input}, gives \eqref{high:operator}--\eqref{high:forcing} by \eqref{balanced:P} and \eqref{balanced:kernel}. On every allowed path the coefficients are those of the full state \(g\). Invalid paths are zero as in Lemma~\ref{high:discrete}. The auxiliary background \(g_b\) is used to construct the test matrix and to estimate the difference of the two paired kernels. The equation for \(z\) in \eqref{actions:two} gives \eqref{high:weak}, with the sextic field included at order \(\varepsilon^4\). As \(\mathfrak H_L\subset\mathfrak N_L\), \eqref{actions:result} gives \eqref{high:slow}. By the column bound and \(\|z\|_{s+384}\le C(B_*)\) we may take
\[
 D_{\max}=1+20 C(B_*)^2,\ \bar a=[64(1+D_{\max})]^{-2}.
\]
The same bound holds for averaged actions. Proposition~\ref{weights:scalar} now supplies \eqref{weights:scalarcost}. Its composition estimates and Lemma~\ref{weights:matrix} give the stated mixed derivatives on the full half-axis, including both transitions. The kernel estimates just proved apply on \(\mathcal I\). None of these steps requires an energy increment bound on a larger interval.

\paragraph{Fourier bounds on the actual background.}
Let \(B_f\ge1\) bound the entrywise \(C_x^8\) norms of
\(b,\lambda-1,\mathsf R,\mathsf T\) divided by \(\varepsilon\),
and take \(B_p\ge1\) in \eqref{high:size}. Normalize by
\(C_F=16(1+B_f)\) and \(C_P=16(3/2)^3 B_p\), respectively.
By Lemma~\ref{high:discrete} the field coefficients at \(g_b\)
after division by \(C_F\) are bounded by
\(\varepsilon\langle r\rangle^{-8}\), except for
\(\lambda/C_F\) where \(\langle r\rangle^{-8}\) suffices.
Conjugation reflects \(r\). For \(s>0,\ D_s=s\partial_s\)
and \(0\le k\le3\),

\[
 \left\|D_s^k(p_{ij}/C_P)\right\|_{C_x^8}
 \le \frac{s^{2R}}{16\rho^{(k-1)_+}}
 \begin{cases}
  1,& i=j,\\
  \varepsilon/\sqrt s,&i\ne j .
 \end{cases}
\]
For \(i\ne j\) apply \((D_s-1/2)^k\) to \(s^{1/2}p_{ij}\),
using the coefficient sum \((3/2)^k\) and \(M_\nu^\rho\le M_k^\rho\)
for \(\nu\le k\). Extend by zero for \(s\le0\). On compact carrier
intervals Fourier extraction commutes with these derivatives by
joint continuity. Eight integrations by parts and the value bound
at \(q=0\) replace \(1/16\) by \(\langle q\rangle^{-8}\).
Fej\'er sums in \(x\) preserve these bounds and the zero interval,
and converge together with the derivatives on compact carrier
intervals by the approximate identity property.

After cancellation of the explicit time derivative the error is
bilinear at fixed shifts, so restoring both scales costs \(C_F C_P\).
Set \(X_{\min}=31A/64\ge1\). For fixed \(a_0\) take
\(\varepsilon\le\min(\rho,31a_0/64)\), possible since
\(\varepsilon/\rho\to0\). Then
\(\varepsilon X_{\min}\rho^2\ge31a_0/(64\varepsilon)\ge1\), giving

\[
 \frac{\varepsilon}{X_{\min}^2\rho^2}
 +\frac{1}{X_{\min}^{5/2}\rho^2}
 +\frac{\varepsilon}{X_{\min}^2\rho}
 +\frac{\varepsilon}{X_{\min}}+\frac{1}{X_{\min}^5}
 \le \frac{5\varepsilon}{X_{\min}}
 =\frac{320}{31}\frac{\varepsilon^5}{a_0}.
\]
Indeed each term except the fourth is at most \(1/(X_{\min}^2\rho^2)\).
Together with the two summable shift weights of
Lemma~\ref{high:discrete}, this bounds the sum of the entrywise
majorants independently of the upper frequency. The change from
\(g_b\) to \(g\) still uses the separate \(O(\eta_*)\) estimate there.
\end{proof}

\keepheading
\section{Selecting initial data from a finite Fourier prefix}\label{selection:sec}

The deterministic comparison in Section~\ref{actions:initial} leaves a probability question.
As \(\varepsilon\) decreases, both the list of angles and the number of measured actions grow. To find a single profile that passes every test, group the angles by their smallest active magnitude \(k\). For each \(k\), the column formula below covers all failures by finitely many strips. Each cuts out an interval in \(J_k\) or \(J_{-k}\) when the other actions are fixed.

\keepheading
\subsection{All angles and all integer prefixes}\label{selection:original}

Use the parameters of Theorem~A and put \(r_b=R+5/4\). Write \(J_j=|a_j|^2\) and \(J^{[m]}=\Pi_{\le m}J\). By Section~\ref{actions:angle}, the coefficients of \(D_\nu(x)=\sum_j D_{\nu,j}x_j\), for \(0<\|\nu\|_1\le10\), satisfy
\begin{equation}\label{selection:cols}
\begin{aligned}
 &\pi D_{\nu,j}=\sum_i\nu_i i j(\min(|i|,|j|)-|j|)-\tfrac12\nu_j |j|^3,\\
 &|D_{\nu,j}|\le20|j|^3\mathbf1_{|j|\ge k_\nu},\ D_{\nu,j}=-\nu_j |j|^3/(2\pi)\ (|j|=k_\nu).
\end{aligned}
\end{equation}
Furthermore, for \(\mu=\Pi_{\le m}\nu\) and \(|j|\le m\) we have \(D_{\mu,j}=D_{\nu,j}\). At the smallest magnitude the slope is unaffected by the slot of equal magnitude in the opposite spatial direction. We repeatedly use both facts. For \(r\ge3/2,\ q_r=2r-3,\ k=k_\nu\),
\[
\begin{aligned}
 &|D_\nu(|u|^2-|v|^2)|\le20 k^{-q_r}(\|u\|_r+\|v\|_r)\|u-v\|_r,\\
 &|D_\nu(\mathbf1_{|j|>m}|u|^2)|\le20m^{-q_r}\|u\|_r^2\ (m\ge1).
\end{aligned}
\]
For the first estimate use Cauchy--Schwarz with
\(|j|^{3-2r}\le k^{-q_r}\) on the column support. The second
follows by summing squares on \(|j|>m\).

For \(r=r_p,r_b\) take the independent disk or Gaussian variables
of the introduction with squared radii or second moments
\(\rho_j=|j|^{-2r-1}(1+\log|j|)^{-2}\). The inverse formulas of
Section~\ref{normal:sec} give real data without imposing a relation
between \(a_j\) and \(a_{-j}\).

\begin{proposition}\label{selection:all}
For any \(0<\xi<1\) one may choose \(B_0\ge1,\gamma>0\) successively so that with probability at least \(1-\xi\) the center satisfies \(\|a\|_r\le B_0\) and
\begin{equation}\label{selection:originaltest}
 k_\nu^d |D_\nu(J^{[L^2]})|\ge4\gamma
\ \text{for every integer }L\ge1\text{ and every }\nu\in\mathfrak N_L .
\end{equation}
The following implication holds for \emph{any} \(B_0\ge1,\gamma>0\).
For \(r=r_p\), assume \eqref{selection:originaltest} at the single cutoff
\(L=\lfloor\varepsilon^{-1/2048}\rfloor\) with \(\|\Pi_{\le L^2}a\|_{r_p}\le B_0\).
For uniform \(\delta,\varepsilon_0>0\), the data of Theorem~A,
\[
 w(0)=\varepsilon(\Pi_{\le L^2}a+b_{\rm in}+f),\ 0<\varepsilon\le\varepsilon_0 ,
\]
with the stated supports and norm bounds, satisfy
\begin{equation}\label{selection:start}
 \|g(0)\|_R\le C_R B_0\varepsilon,\ \min_{\nu\in\mathfrak N_L} k_\nu^d |D_\nu(I(0))|\ge3\gamma .
\end{equation}
Here \(I(0)=|z(0)|^2\) uses the degree-five state transformation of the full data. For \(r=r_b\) the balanced data \(g(0)=\varepsilon\mathcal L a\) with \(\|a\|_{r_b}\le B_0\) passing the corresponding \(L\) test \eqref{selection:originaltest} likewise satisfy \eqref{selection:start}.
\end{proposition}

\begin{proof}
Under the two laws \(J_j/\rho_j\) is respectively uniform on the unit interval and exponential with mean one. Thus \(J_j\) has density bounded by \(\rho_j^{-1}\). Monotone convergence and integral comparison give
\[
 \mathbb E\|a\|_r^2\le2\sum_{n\ge1}\frac1{n(1+\log n)^2}
 \le2\left(1+\int_1^\infty\frac{dx}{x(1+\log x)^2}\right)=4.
\]
Choose \(B_0^2\ge8/\xi\) so \(\Pr(\|a\|_r>B_0)\le\xi/2\). To cover all failures inside the ball by summable strips, put
\[
 q=2r-3,\ C_0=(1+20B_0^2/\gamma)^{1/q},\ m_0(k)=\lceil C_0k^2\rceil,\ m=\min(L^2,m_0(k)).
\]
For \(k=k_\nu\), if \(m<L^2\), discarding columns \(|j|>m\) costs at most \(20 B_0^2m^{-q}\le\gamma k^{-d}\) since \(2q>d\). If \(m=L^2\) there is no loss. Retained columns read only \(\mu=\Pi_{\le m}\nu\) with \(k_\mu=k\). Failure of \eqref{selection:originaltest} implies \(k^d|D_\mu(J^{[m]})|<5\gamma\).

For fixed \(k\) all \(L\) yield at most \(1+\lfloor\sqrt{m_0(k)}\rfloor\) choices of \(m\). For each \(m\) designate a minimal slot with four sign choices. The other nine may be empty, giving at most \(4(4m_0(k)+1)^9\) net angles. For each \(\mu\) fix a minimal slot \(j\) with \(\mu_j\ne0\). Condition on other coordinates under the original product law. By \eqref{selection:cols} the slope in \(J_j\) has magnitude at least \(k^3/(2\pi)\). A divisor interval of width \(10\gamma k^{-d}\) has preimage length at most \(20\pi\gamma k^{-d-3}\) in this coordinate. Hence the bad strip has probability at most
\[
 C\gamma k^{-d-3}\rho_j^{-1}
       =C\gamma k^{-(d+2-2r)}(1+\log k)^2 .
\]
We used the norm ball to reduce failure events and the original product measure to bound each strip. Thus the probability of any failure inside the ball is at most
\[
 C\gamma(1+C_0)^{19/2}\sum_{k\ge1}
                 k^{19-(d+2-2r)}(1+\log k)^2 .
\]
The exponents are \(-43/2\) and \(-45/2\), respectively. Since
\(1+C_0\le2(1+20B_0^2)^{1/q}\gamma^{-1/q}\) for \(\gamma\le1\),
the bound is \(C(B_0,r)\gamma^{1-19/(2q)}\). Choose \(\gamma\)
so that this is at most \(\xi/2\). Together with the norm estimate
this proves the simultaneous assertion for all \(L\).

Section~\ref{actions:initial} gives the deterministic implication
since the input norm is at most \(\varepsilon(2B_0+\delta)\le
3B_0\varepsilon\) for \(\delta\le1\).

\end{proof}

\subsection{Divisors used in the proof}\label{selection:angles}

Henceforth use physical coordinates with \(r=r_p,\ q=2r_p-3=200000.5\). Let \(\mathcal A_j(L)\) consist of net angles from \(j\) slots with zero signed time-root sum. Here \(e_k\) is the unit sequence at physical mode \(k\). Each slot \((k,\sigma)\) with \(0<|k|\le L,\ \sigma=\pm1\) contributes \(\sigma e_k,\ \sigma k,\ \sigma\sqrt{|k|}\) to net angle, momentum and time root respectively. Repetitions and neutral pairs are allowed. For \(\mathcal D_j(L)\) require also zero total momentum. Set addition takes one element from each set. Suppressing \(L\) on the right, define
\begin{equation}\label{selection:angleset}
\mathfrak R_L=\big(\mathcal D_5\cup\mathcal D_6\cup
        (\mathcal D_5+\mathcal D_5)
       \cup\mathcal A_3\cup\mathcal A_4
 {}\cup(\mathcal A_3+\mathcal A_3)
       \cup(\mathcal A_3+\mathcal D_5)\big)\setminus\{0\}.
\end{equation}
In the flow bounds and minima one can replace \(\mathfrak N_L\) throughout by \(\mathfrak R_L\). We verify that every division remains covered.

\begin{enumerate}
 \item The first action correction divides only by exact quintic divisors. The second involves sextic flux and two exact quintic sources. Both sources in \eqref{actions:ordered} are truncated on original slots, including the contracted conjugate pair. Contraction preserves the total net angle and divisor differentiation retains all ten original slots. Zero angles disappear before division by exchange cancellation or the net angle factor in the flux.
 \item Low-region shifts use the carrier root difference plus \(\varepsilon^2D_\nu(I)\). On \(n\le4A,\ 0<|Q|\le n/4\) only a uniform upper bound on \(D_\nu\) is needed. The ordered half-sum with zero total shift involves no division by \(D_\nu\). Thus no additional lower bound is needed.
 \item The first high-region division treats three-slot resonant velocities. For the second use the classification in Lemma~\ref{pairing:sources}. Rows \(1,5\) come from four-slot resonant velocities and row \(2\) from products of two three-slot velocities, giving \(\mathcal A_4,\ \mathcal A_3+\mathcal A_3\) respectively. Rows \(3,4\) insert an exact five-wave field into three slots or a five-wave flux into the old divisor, both giving \(\mathcal A_3+\mathcal D_5\). The slots removed in row \(3\) are conjugate. Row \(5\) replaces a neutral pair by a time-averaged action. Both operations preserve the net angle. In constructing moving plateaus restrict center labels to the listed high-region angles of nonzero momentum. Removing other labels only lowers the bound on the sum of radii. The outer spatial derivative has eliminated zero total shift, so all remaining cutoff quotients are protected.
\end{enumerate}
Each set is generated by finitely many slots. Averaging and continuation compare a fixed angle at different times. Column bounds still hold for all angles of length at most ten.

For Theorem~A it suffices to test the larger set \(\mathfrak N_L\)
and use the preceding probability bound.

\paragraph{The two data classes.}
To see why Theorem~B requires a separate argument, take the unit
vectors \(e_j\) and form
\(\nu_\ell=2(e_\ell+e_{-\ell})-(e_{4\ell}+e_{-4\ell})\)
for \(\ell=4,64\). These angles belong to \(\mathcal D_6(L)\) for
\(L\ge256\). The opposite modes cancel off the diagonal, so
\[
 2\pi D_{\nu_\ell}(J)
 =(4\ell)^3(J_{4\ell}+J_{-4\ell})-2\ell^3(J_\ell+J_{-\ell}).
\]
The two pairs \(\{\ell,4\ell\}\) are disjoint, and each of the four
indices has squarefree part one.
At least one pair misses the leading set in Theorem~B. At its four
signed modes, once \(F\ge256\), we have
\(w_j(0)/\varepsilon=O(\varepsilon)\) by the center and
perturbation bounds and the identity linear part of \(S_{\rm nf}\).
Thus \(J_j=|w_j(0)/\varepsilon|^2\) gives
\(\min_{\ell\in\{4,64\}}\ell^d|D_{\nu_\ell}(J)|=O_d(\varepsilon^2)\),
even if \(S\) varies with \(\varepsilon\).
A perturbation of size \(O(L^{-83/2})\) in the normalized prefix
also tends to zero at these fixed modes. Hence no admissible center
of Theorem~A can supply a fixed positive margin here.
\section{Closing the energy estimate for Theorem A}\label{lifespan:sec}
We use one closed interval about zero on the solution of
Theorem~\ref{balanced:main}. Proposition~\ref{actions:main} propagates
the frequency gaps there. Propositions~\ref{low:main} and~\ref{high:main}
then bound the two energy increments between the same endpoints.
Their sum improves the strong bound needed for continuation.
Fix the initial bound and gap first. The total plateau width then
determines the strong ball, which fixes the weak bounds and the
common frequency threshold. Only after estimating both energies do
we choose the time constant and the final amplitude threshold.

\subsection{Initial strong bound and divisor indices along the flow}\label{lifespan:fix}

Fix \(K_0\ge1,\gamma>0\) and initially take \(\mathfrak A_L=\mathfrak N_L\). The second choice is \(\mathfrak R_L\) in \eqref{selection:angleset}. Both use \eqref{actions:mixed}. Initial and subsequent tests use actual actions \(I=|z|^2\) with \(z=T_{\le5}(w)/\varepsilon\). We write \(u=g/\varepsilon\) for the normalized balanced state. We assume
\begin{equation}\label{lifespan:start}
 \|g(0)\|_R\le K_0\varepsilon,\ \min_{\alpha\in\mathfrak A_L} k_\alpha^d |D_\alpha(I(0))|\ge3\gamma.
\end{equation}
Write \(\mathfrak m(t)=\min_{\alpha\in\mathfrak A_L}
k_\alpha^d|D_\alpha(I(t))|\), with the minimum of the empty set
understood as \(+\infty\). For Theorem~A the physical test at
\(4\gamma\) gives \eqref{lifespan:start} by
Proposition~\ref{selection:all}. The proof below improves the
continuation threshold \(2\gamma\) to \(5\gamma/2\) for either list.

\begin{theorem}\label{lifespan:th}
For either index family there are \(c,C,\varepsilon_0>0\) such that all balanced data satisfying \eqref{lifespan:start} for \(0<\varepsilon\le\varepsilon_0\) determine a unique small graph solution with
\[
 |t|\le c\varepsilon^{-5},\ \mathcal N_R(t)\le C\varepsilon,\ \|I(t)-I(t')\|_+\le C(\varepsilon+\varepsilon^5|t-t'|).
\]
In the last bound both \(t,t'\) lie in the stated window. Constants may depend on \(K_0,\gamma,R\) and fixed cutoffs and are uniform over all admissible data and amplitudes.
\end{theorem}
\begin{proof}
\emph{Step one. Choosing the ball.}
Sum all possible center radii in Section~\ref{high:inverse} by maximum magnitude and take
\[
 S_*=\tfrac1{5b_{\rm W}},\ \lambda_*=\exp(-4(2R+5/2)S_*)=e^{-4/5},\ B_*=4\lambda_*^{-1/2}(K_0+1).
\]
This choice uses only the radius sum, independently of the strong
ball. Take \(B_*\varepsilon\le r_R\) within the neighborhoods of
Sections~\ref{balanced:sec} and~\ref{normal:sec}. Theorem~\ref{balanced:main}
gives a local solution. Fix \(c_1\) from Proposition~\ref{actions:main}
for \(B_*,\gamma\).

On each closed interval \(\mathcal I\) of existence containing zero with \(|t|\le c_1\varepsilon^{-5}\) and \(\|g(t)\|_R\le B_*\varepsilon\), we construct an energy \(E_{\mathcal I}\). It may depend on the whole trajectory on \(\mathcal I\), but the estimates will be independent of the interval and trajectory.

\emph{Step two. Weak variables and action increments.}
On this very interval Proposition~\ref{balanced:orbit} gives
\[
 g\in C H^R_0\cap C^1 H^{R-1}_0,\ \dot g=\mathcal V(g),\ w=\Upsilon(g)\in C H^{R+3/4}_0\cap C^1 H^{R-1/4}_0,\ \dot w=X_{\rm ww}(w).
\]
Both truncations in \eqref{actions:two} are therefore functions of the same \(g\) that supplies the carriers. We smooth those carriers only after fixing this solution.

For \(\mathfrak A_L=\mathfrak R_L\), the differentiated quintic field in
\eqref{actions:ordered} has all original slots within the cutoff \(K=L\).
Both contracted slots then lie within \(L\), so the list of
Section~\ref{selection:angles} suffices. By Proposition~\ref{actions:main},
\eqref{actions:cstar} gives the estimate in \eqref{source:slow} with
\(b=2R+45\), since \(G_a=\mathrm dI[X_{Z_a}]=\{Z_a,I\}\).
Equation~\eqref{actions:result} gives the lower bound and increments
in \eqref{high:slow}. Only the angles in
\(\mathfrak H_L\subset\mathfrak R_L\subset\mathfrak N_L\) require moving
centers. The outer derivative in \eqref{high:F} removes zero shift before
the characteristics are substituted.

With \(K=L\) the correction \(I^\sharp=|z'|^2+C_*(z)\) is the same on nested intervals. Indeed, the divisor forms are continuous by \eqref{actions:mixed}, and \eqref{actions:ratios} keeps both sets of denominators nonzero up to the endpoints. Only \(\|I^\sharp-I\|_+\) and \(\|\dot I^\sharp\|_+\) need bounds uniform in \(L\). The estimate \(\|I\|_+\le L^{305}\|z\|_{s_+}^2\) suffices for finiteness at fixed \(L\).

\emph{Step three. A common threshold.}
Having fixed \(B_*\), choose \(C_{\rm w}\) from the weak-coordinate estimates on this ball so every solution satisfying the a priori bound has \(\|z\|_{s+384}\le C_{\rm w} B_*\). By triangularity, \(|D_{\alpha,j}|\le20|j|^3\) and nonnegative averaging, take
\[
 D_{\max}=1+20(C_{\rm w}B_*)^2,\ a_0=[64(1+D_{\max})]^{-2},\ A=a_0\varepsilon^{-4}.
\]
This bounds both \(|D_\alpha(I)|\) and \(|D_\alpha(I^\circ)|\) for angles of length at most eight, independently of \(L\). Use the same cutoff \(\theta(n/A)\) in both regions and reduce \(\varepsilon_0\) after fixing \(a_0\).

For \(n\le4A,\ 0<|Q|\le n/4\), the root difference is at least \(|Q|/(3\sqrt n)\) in modulus, and its linear approximation has modulus \(|Q|/(2\sqrt n)\). Since \(2\sqrt{a_0}D_{\max}<1/32\), adding \(\varepsilon^2 D_\alpha(I)\) leaves both moduli at least \(|Q|/(4\sqrt n)\). At \(Q=0\) use the ordered half-sum. For either action \(J'=I,I^\circ\) every moving center has \(Q\ne0\), hence
\[
 \frac{e^{c_\alpha(J')}}A\ge \frac{1}{4a_0D_{\max}^2}\ge1024 .
\]
Thus the low transition ends below all moving intervals.

In the low region the two leading terms of \eqref{balanced:P}
give transport and the real half-order coefficient. The other
two paraproducts act into \(H^R\) by Lemma~\ref{limits:tails},
and the remainder lies in \(H^{R+1}\) by \eqref{balanced:kernel}.
This verifies the field hypotheses in Section~\ref{source:assume}.
Lemma~\ref{shift:transfer} takes \eqref{source:output} to
\eqref{low:in}--\eqref{low:shape}, preserving the original
carriers since \(\vartheta_{\rm L}(Q/n)=1\) for \(|Q|/n\le1/32\).
Proposition~\ref{low:main} therefore gives
\[
 \left|E_L-\sum_j P_L(|j|)|u_j|^2\right|\le C_{\rm v,L}\varepsilon,\ |\dot E_L|\le C_{\rm L}\varepsilon^5 .
\]
Here the constants may depend on the fixed \(a_0\).

In the high region \eqref{balanced:P} gives \eqref{high:operator}. After division by amplitude the actual remainder satisfies \(\|F\|_{R+1}\le C\varepsilon\|u\|_R\|u\|_3\). Proposition~\ref{weights:scalar} constructs \eqref{high:scalar} from the same weak variables and projected background \(g_b=\Pi_{\le L}g\). For the full angle set this is the trajectory formulation of Proposition~\ref{coercivity:final}. For the smaller set the same argument uses \(\mathfrak H_L\subset\mathfrak R_L\) and the increment bound obtained in Step two. Proposition~\ref{high:main} gives
\[
 \left|E_H-\sum_jP_H(t,|j|)|u_j|^2\right|\le C_{\rm v,H}\varepsilon,\ |\dot E_H|\le C_{\rm H}\varepsilon^5 .
\]
By \eqref{weights:cost} and \eqref{weights:scalarcost} take \(C_{\rm H}=(1+a_0^{-1})\Lambda_{\rm H}\) with \(\Lambda_{\rm H}=C(B_*^2+B_*^3)\), where \(C\) may depend on the strong ball, initial margin and fixed regularity, independently of \(a_0\). In particular \(\varepsilon A^{-1}=a_0^{-1}\varepsilon^5\) has the target order and reducing \(\varepsilon\) cannot improve its coefficient.

Both energies use \(U_n=(u_n,\overline{u_{-n}})^{\rm t}\). Their shift cutoffs equal one on the diagonal and \(\sum_{n>0}n^{2R}|U_n|^2=\|u\|_R^2\).

\emph{Step four. Endpoint comparison and restart.}
Set \(E_{\mathcal I}=E_L+E_H\) and \(C_{\rm v}=C_{\rm v,L}+C_{\rm v,H}\). By Section~\ref{high:input} and Proposition~\ref{weights:plateau} we have modewise
\[
 \lambda_* n^{2R}\le P_L(n)+P_H(t,n)
     = n^{-5/2}W(t,\log n)\le n^{2R}.
\]
For \(n\le16A\) equality holds on the right, including the
transition \(A\le n\le2A\) where the two factors are \(1-\theta\)
and \(\theta\). Thus \(L<n<A\) still carries the full strong weight.
For \(N(t)=\|u(t)\|_R^2\) and the sum \(p(t)\) of the principal forms, we obtain

\[
 \lambda_* N(t)\le p(t)\le N(t),\ |E_{\mathcal I}(t)-p(t)|\le C_{\rm v}\varepsilon .
\]
Integrating the derivative of \(E_L+E_H\) on this interval gives
\[
\begin{aligned}
 &\lambda_*\|u(t)\|_R^2\le E_{\mathcal I}(t)+C_{\rm v}\varepsilon
 \le E_{\mathcal I}(0)+C_{\rm v}\varepsilon
         +(C_{\rm L}+C_{\rm H})\varepsilon^5|t|
\\
 &\ \le K_0^2+2C_{\rm v}\varepsilon
         +(C_{\rm L}+C_{\rm H})\varepsilon^5|t|.
\end{aligned}
\]
An additive error in value suffices, so the first inequality holds even when the strong norm is small or zero. Constants are independent of interval length, frequency ceiling, center multiplicity and rate of tail convergence along the orbit. Since \(a_0\le1\) impose separate time restrictions for the two regions by taking
\[
 0<c\le\min\left\{1,c_1,
       \frac{(K_0+1)^2}{8(1+C_{\rm L})},
       \frac{a_0(K_0+1)^2}{8(1+2\Lambda_{\rm H})}\right\},\ 2C_{\rm v}\varepsilon_0\le(K_0+1)^2/4.
\]
Indeed \(C_{\rm L}c,C_{\rm H}c\) are each strictly below
\((K_0+1)^2/8\), since \(C_{\rm H}=(1+a_0^{-1})\Lambda_{\rm H}\)
and \(a_0\le1\). Retain the smallness conditions of
Proposition~\ref{actions:main} for \(c_1,\varepsilon_0\).
The endpoint estimate then gives, for \(|t|\le c\varepsilon^{-5}\),

\[
 \lambda_*\|u(t)\|_R^2
 \le K_0^2+\tfrac12(K_0+1)^2
 <4(K_0+1)^2=\lambda_*(B_*/2)^2 .
\]
Hence \(\|u(t)\|_R<B_*/2\). The value at zero uses the very same
\(E_{\mathcal I}\) as the value at \(t\). We never compare energies
constructed on different intervals.

A first hit of \(B_*\) in either time direction contradicts this bound on the interval from zero. Theorem~\ref{balanced:main} then excludes a finite maximal endpoint in the target window and controls \(\mathcal N_R\). Restarts require only the strong norm. The divisor test remains at time zero. Applying Proposition~\ref{actions:main} on the full interval includes increments across zero.
\end{proof}

\begin{corollary}\label{lifespan:variation}
For the solutions of Theorem~\ref{lifespan:th} put \(N(t)=\|g(t)/\varepsilon\|_R^2\) and \(J_\varepsilon=[-c\varepsilon^{-5},c\varepsilon^{-5}]\). For each \(0<\kappa\le1\) there are \(C_\kappa,\varepsilon_\kappa>0\), uniform over those data, such that for \(t,t'\in J_\varepsilon\) and \(0<\varepsilon\le\varepsilon_\kappa\),
\[
 |N(t)-N(t')|\le (1-e^{-4\kappa/5})B_*^2+
     C_\kappa(\varepsilon+\varepsilon^5|t-t'|).
\]
In particular the left side is uniformly \(o(1)\) for \(|t-t'|\le r(\varepsilon)\varepsilon^{-5}\) with any nonnegative \(r(\varepsilon)\to0\).
\end{corollary}
\begin{proof}
Keep \(c,B_*,a_0\), the actions and the moving centers on
\(J_\varepsilon\) fixed. Multiply \(\rho,r_\alpha,S_*\) by
\(\kappa\) and rebuild the high energy from the weight through
the two divisions and the characteristic coordinate.
Proposition~\ref{weights:plateau} applies since the order of the radii
is preserved, their sum is at most \(\kappa S_*\), and the speed
bound for the centers is unchanged. Each inverse radius costs an additional \(\kappa^{-1}\),
with no change in the frequency powers. Require in particular
\[
 \max\{64b_{\rm W},\,512b_{\rm W}(C_X(\kappa)+2C_D/\gamma)\}
          \varepsilon^{1019/1024}\le\kappa .
\]
Here \(C_X(\kappa)\) is the resulting characteristic bound.
Choose \(\varepsilon_\kappa\) after fixing \(\kappa\).

The same low energy and the new high energy therefore give a single sum \(E_\kappa\) on \(J_\varepsilon\) with
\[
 e^{-4\kappa/5}N-C'_\kappa\varepsilon\le E_\kappa
 \le N+C'_\kappa\varepsilon,\ |\dot E_\kappa|\le C'_\kappa\varepsilon^5.
\]
Use the lower bound at the time with the larger \(N\), and the upper bound at the other time. This gives the assertion since \(N\le B_*^2\). For the last claim take the upper limit as \(\varepsilon\to0^+\) at fixed \(\kappa\), then let \(\kappa\to0^+\).
\end{proof}

\subsection{Proof of Theorem A and size of the selected set}\label{lifespan:cor}
\begin{proof}[Proof of Theorem A]
Apply Proposition~\ref{selection:all} with the prescribed prefix.
It gives \eqref{lifespan:start} with \(\mathfrak A_L=\mathfrak N_L\)
and \(K_0=\max(1,C_RB_0)\). Theorem~\ref{lifespan:th} then gives the
claim. Uniqueness follows from Theorem~\ref{balanced:main}.
\end{proof}

\begin{corollary}\label{lifespan:prob}
For either physical product law of Section~\ref{selection:original}
and any \(0<\xi<1\), there is a set of profiles of probability at
least \(1-\xi\) on which Theorem~A holds with common constants for
all sufficiently small amplitudes and all data in
Proposition~\ref{selection:all}. In particular it holds throughout
\[
 \|w(0)-\varepsilon a\|_{r_p}<\delta'\varepsilon^{1+83/4096}.
\]
For almost every profile the conclusion holds with constants allowed
to depend on that profile.
\end{corollary}
\begin{proof}
Use Proposition~\ref{selection:all}, increasing \(B_0\) after selection
so that \(\|a\|_{r_p}\le B_0/2\). Take
\(\delta'=\min(\delta,B_0/2)\). The low projection of
\(w(0)/\varepsilon-a\) has norm at most
\(\delta\varepsilon^{83/4096}\le\delta L^{-83/2}\).
The complementary projection of \(w(0)/\varepsilon\) has norm at most
\(B_0\). The test at \(e_1\) and \eqref{selection:cols} imply
\(4\gamma\le20\|\Pi_{\le L^2}a\|_{r_p}^2\).
Thus the data have size comparable to \(\varepsilon\) after reducing
\(\varepsilon_0\). Both time scales in \cite[\S\,2.2, \(P_{2,4}\)]{Berti}
follow on the same open balls.

For each \(n\ge1\) choose such a set with \(\xi=2^{-n}\).
Their union has probability one. Every profile in it belongs to at
least one set whose constants work simultaneously for all small
amplitudes. Only the countable prefix tests enter this argument.
\end{proof}
\subsection{Perturbation exponents and regularity}\label{lifespan:scale}

The lifespan in this subsection remains \(c\varepsilon^{-5}\). We vary the exponent of the perturbation radius by increasing the regularity, using only the full angle test. The choice of a longer time scale \(c\varepsilon^{-N}\) in Theorem~B involves a different family of initial data.

\begin{corollary}\label{lifespan:arbitrary}
Given \(\delta_0>0\), one can choose a finite regularity index \(R\) as follows. Under the corresponding physical product law of Section~\ref{selection:original}, for any \(0<\xi<1\) one can choose a family of centers of probability at least \(1-\xi\) and positive constants \(b_*,c,C,\varepsilon_0\) such that for every center \(a\) in this family, every \(0<\varepsilon\le\varepsilon_0\) and all data satisfying
\[
    \|w(0)-\varepsilon a\|_{R+7/4}\le b_*\varepsilon^{1+\delta_0}
\]
the solution exists for \(|t|\le c\varepsilon^{-5}\) and satisfies \(\mathcal N_R(t)\le C\varepsilon\). All freedom in the untested tail from Theorem~A remains.
\end{corollary}
\begin{proof}
For an integer \(m\ge1\) take throughout
\[
\begin{aligned}
 &R=100000m,\ s=R-514,\ s_+=s+384,\ d=2R+42,\ b=d+3,\\
 &L=\lfloor\varepsilon^{-1/(2048m)}\rfloor,\ H=\lfloor\varepsilon^{-1/(16384m)}\rfloor .
\end{aligned}
\]
Keep \(m\) fixed before choosing \(\varepsilon_0\). A loss
\(L^a\) or \(H^a\) with fixed \(a\ge0\) costs no more than before.
For a tail gain use \(L^{-ma}\lesssim_m\varepsilon^{a/2048}\) and
\(H^{-ma}\lesssim_m\varepsilon^{a/16384}\), by rounding down.
Only estimates involving the top weights or a negative cutoff power
require checking.

In Section~\ref{actions:sec} use \(s,s-1,s_+,s_+-1\) for the state and
absolute summation indices. The differences
\(b-2s,b-s-s_+,b-2(s_+-1),d-2(s_+-1)\) remain \(1073,689,307,304\).
Thus \eqref{actions:pay}--\eqref{actions:pay2} retain the fixed
transfer of \(4096\) powers and the loss \(1262+689=1951\).
In \eqref{actions:tail} use \(40000m\) powers for the tail.
The largest third-slot requirement is
\(2(b+128+40000m-2(s-1))=80000m+2406<s-1\).
For a neutral pair \(b+128+40000m<3(s-1)\), and for \(X_5\)
the second input needs \(80000m+256<s-1\). This covers both the
\(H\) tail and the \(2048m\) field tail in \eqref{high:flux}.

In the low region take \(s_{\rm ex}=s-1000\).
The exponent \(2(2R+5003-2(s_{\rm ex}-1))=16066\) is unchanged.
A merger of the two carriers gains the ratio of the low magnitude
to the carrier raised to \(2R\), which only improves with \(m\).
Use \(4096m\) extra powers for the original low slots and \(50000m\)
for the velocity tail. The respective costs \(4006+4096m\) and
\(120+50000m\), as well as \(44768+4006\) on the remaining slots,
are below \(s-1\).

In the high region take \(\eta_*=\varepsilon L^{-50000m}\).
The Taylor estimate \(H^{90000}\to H^{80000}\) is unchanged.
First substitute in the quadratic term, then truncate the full
linear and quadratic inputs using \(20007+50000m<s-1\).
The Taylor error itself needs no such gain. For the first division
\(3(s-1-3000)>d\). For the second \eqref{high:slope} costs
\(\lceil2d/5\rceil+700=80000m+717<s-1\) per slot. For a neutral
pair the losses depend on \(d-2s,d-s-s_+,d-2s_+\) and fixed powers
only. Finally \(b_{\rm W}=2R+5/2\) and
\(\varepsilon/\rho\le64b_{\rm W}\varepsilon^{1-5/(1024m)}\).
The plateau radii retain \(b_{\rm W}\sum r_\alpha<1/5\).
Hence the energy comparison and continuation use the same margins,
with constants allowed to depend on \(m\).

Take \(r_p=R+7/4\). Then \(d+3-2r_p=83/2\) and the summability exponents in Section~\ref{selection:original} remain unchanged. Select centers within radius \(B_0/2\) and use \(B_0\) for the untested tail. Choose the constants in Section~\ref{lifespan:fix} after fixing \(m\). One may choose \(m=\lceil83/(4096\delta_0)\rceil\) at the outset. Then
\[
 \varepsilon^{\delta_0}\le\varepsilon^{83/(4096m)}\le L^{-83/2}.
\]
Thus \(b_*\le\min(\delta,B_0/2)\) suffices.
\end{proof}

\division{Part III}{Resonant blocks and polynomial time scales}

\section{Modified energies at arbitrary fixed order}\label{energy:sec}

The quartic reduction in \cite{BFP} controls the first resonant order.
For a prescribed time exponent we must iterate the energy correction
while retaining a bound independent of the high-frequency cutoff.
As long as the two largest frequencies remain separate, the transport
terms combine into a first difference. When the frequencies merge,
the old weight is evaluated at low frequency. The resulting decay
compensates for the derivative losses in all subsequent substitutions
without differentiating a kernel defined only on the lattice.

\subsection{Hypotheses and estimates}\label{energy:input}

Fix an integer \(N\ge5\) as the target time exponent. Set \(M=2N-2\) and denote the weak normal form variable by \(v\). Let \(D_{\rm nf}=4U+12M+32\) be the loss in \eqref{normal:loss}. Take an integer \(D\ge D_{\rm nf}\) and set \(s=R-D\). Increasing \(D\) preserves the output estimates of Section~\ref{normal:sec}. This choice already gives the separation condition \(D>2^{M+2}\). Indeed \(M\ge8\), and the recursion in \eqref{normal:loss} gives
\[
 U=(M-2)B_M\ge3(M-2)+\sum_{d=3}^M 2^{d-1}
   =2^M+3M-10.
\]
Indeed \((M-2)/(d-2)\ge1\) at every step.
Hence \(D_{\rm nf}\ge2^{M+2}+24M-8\). Take
\begin{equation}\label{energy:choice}
 P_*=2^N,\ B_{\rm inc}=3P_*D,\ R\ge8(M+1)P_*D .
\end{equation}
Here \(P_*\) is the separation exponent. In this section \(B_{\rm inc}\)
bounds the increase of the kernel exponent in one step.
Constants may depend on the fixed orders, cutoffs and norm bounds.

Write \(A_M=2^M\). We record the inequalities used, respectively, in the nonseparated and separated regions, in differentiation at fixed terminal weight, in summing over weak slots and in the block estimates of the last two sections.
\[
\begin{aligned}
 &P_*(D+A_M)<2P_*D<B_{\rm inc},\\
 &D+3+A_M+10(1+A_M)<5D<B_{\rm inc},\\
 &R-2>M(D+A_M),\ R>D+M+14,\\
 &R>(N-1)B_{\rm inc}+10D+P_*+22,\\
 &s>4N(2D+2N+8),\ s>ND,\ s/2>2D+2 .
\end{aligned}
\]
Indeed \(M\ge8,\ D>4A_M>M+14,\ P_*\ge32\) and \(N\le M\). In particular \(M(D+A_M)+2<2MD\) and \(D+M+14<2MD\). The fourth right-hand side is less than \(4MP_*D\). For the last line use
\[
 s\ge\big(8(M+1)P_*-1\big)D>12ND,\ 2D+2N+8<3D .
\]
The separation exponent accounts for at most \(N-1\) low slots, as shown in Lemma~\ref{substitutions:inherit}.

\paragraph{Vector field estimates.}
We use Theorems~\ref{balanced:main} and~\ref{normal:main}
independently of the two regional energies.
The bound \eqref{energy:choice} implies \(R\ge 2D+20\).
At \(N=5\) it gives \(R\ge3612672\) for \(D=1568\).

Let \(S\) consist of positive modes with distinct squarefree parts.
For \(j\ne0\), define \(\operatorname{sf}(j)\) by
\(|j|=u^2\operatorname{sf}(j)\) with \(u\) a positive integer and
\(\operatorname{sf}(j)\) squarefree. For an integer \(d\) put
\(dS=\{dk:k\in S\}\).
Only \eqref{energy:five} requires that the elements of \(S\)
themselves be squarefree.
Set \(s_0=s-D-4\). Assume \(\|g\|_R\le C_0\varepsilon\) on a closed
interval of existence. For fixed \(C_0,C_1>0\) we use either of
the following bounds on this interval.

\begin{align}
 &N=5,\ \|\Pi_{S^c}g\|_{s_0}\le C_1\varepsilon^2,\ \|\Pi_{4S\cup(-4S)}g\|_{s_0}\le C_1\varepsilon^3 .
 \label{energy:five}\\
 &N\ge5,\ \|\Pi_{S^c}v\|_s\le C_1\varepsilon^{N-2}.
 \label{energy:many}
\end{align}
Complements are in \(\mathbb Z\setminus\{0\}\).
Under \eqref{energy:many} we also use \eqref{normal:return} in the form
\begin{equation}\label{energy:replacement}
 g=\mathcal L v+\sum_{a=2}^{M-1}P_a(g)+e,\ \|e\|_{s_0}\le C\varepsilon^M .
\end{equation}
The degree-\(a\) term \(P_a\) preserves momentum, has real
coefficients and satisfies \(\|P_a(g)\|_{s_0}\le C\varepsilon^a\)
by the kernel bound \(C_M X^D\), where \(X\) is the largest input magnitude.

\begin{proposition}\label{energy:result}
Under either set of hypotheses, any two times \(t,t'\) in the closed interval satisfy
\[
 \left|\|g(t)\|_R^2-\|g(t')\|_R^2\right|
 \le C\big(\varepsilon^3+\varepsilon^{N+2}|t-t'|\big).
\]

We may take \(C=C(N,R,D,C_0,C_1,\text{fixed cutoffs})\), independently of \(S\), its cardinality, the existence interval, the highest input frequency and the high-frequency tail subject to the hypotheses.

\end{proposition}

On \(|t|\le c\varepsilon^{-N}\) the normalized energy increment is \(O(\varepsilon+c)\), while the exterior derivative bound \(O(\varepsilon^{3N-4})\) integrates to \(O(c\varepsilon^{2N-4})\). Section~\ref{polynomial:fixed} closes both estimates together. Here we locate the exterior slots, feed their nonlinear corrections into later homological equations and estimate the resulting kernels through the final integration.

\subsection{Slots, reality and the two retention rules}
A slot \((k,\sigma)\) denotes \(g_{\sigma k}^{\sigma}\), where \(z^+=z,\ z^-=\bar z\). Its momentum is \(k\) and its time frequency is \(\sigma\sqrt{|k|}\). Each term satisfies \(\sum k_i=0,\ \Phi=\sum\sigma_i\sqrt{|k_i|}\). Two involutions play different roles. Modewise conjugation \(g_j\mapsto\bar g_j\) reverses the vector field, so its coefficients in the complex modes are purely imaginary. The other reversal \(g_j\mapsto\bar g_{-j}\) preserves each momentum and flips each time sign. Both facts also follow directly from \eqref{balanced:vf}. On \((W,V)\) the first acts by \((\bar W,\bar V)(-\alpha)\) and the second by \((W,-V)\). The real even paraproduct cutoff ensures that the balancing map respects both involutions.

Fix a smooth \(0\le\varphi\le1\) equal to one on \([0,1]\) and zero on \([2,\infty)\). The parameter \({K_{\rm en}}\ge1\) cuts off only the terminal weight in
\[
 E_2=\sum_{j\ne0}|j|^{2R}\varphi(|j|/{K_{\rm en}})|g_j|^2
\]
We omit this subscript. Denote the homogeneous components of the full field by \(\mathcal V_a\), with \((\mathcal V_1)_j=-i\sqrt{|j|}g_j\). For \(3\le c\le N+1\) define
\begin{equation}\label{energy:rec}
 G_c=\sum_{r=2}^{c-1} DE_r[\mathcal V_{c+1-r}]+H_c,\ E_c=\frac{G_c-F_c}{i\Phi}.
\end{equation}
Divide only on unretained kernels with \(\Phi\ne0\) and set \(E_c\) to zero elsewhere. Initially \(H_c\) vanishes. Only under \eqref{energy:many} does it receive contributions from lower degrees.

Let \(X\) and \(m\) denote the largest and third largest magnitudes, with \(m=1\) at degree two. By momentum the second largest is at least \(X/(c-1)\). In the separated region \(X>C_c m^{P_*}\), the two highest slots have opposite spatial signs. Write their momenta as \(n,-n-Q\), where \(n>0\) and \(Q\) is the total momentum of the other slots. Call the two highest slots the carriers and the others low slots. Write \(\mu\) for the sum of the low time frequencies. The separation constants \(C_c\) increase with degree as specified below. The two disjoint parts of \(F_c\) are
\begin{enumerate}
\item all terms with \(\Phi=0\),
\item for \(c\ge5\) only, separated terms with opposite carrier time signs and \(\mu=0,\ Q\ne0\).
\end{enumerate}
Every retained term in the separated region has opposite carrier
time signs and \(\mu=0\). Indeed, for a nonzero signed sum
\(\phi\) of \(p\le M\) roots with integer radicands in \([1,x]\),
the product estimate following \eqref{normal:three} gives
\begin{equation}\label{energy:root}
 |\phi|^{-1}\le (p\sqrt x)^{2^{p-1}-1}
          \le(M\sqrt x)^{2^{M-1}-1}.
\end{equation}
Like carrier signs dominate all low roots. With opposite signs the
root difference is \(O_M(m/\sqrt n)\), less than half any nonzero
\(|\mu|\) by \eqref{energy:root} with at most \(N-1\) low roots
(see Lemma~\ref{substitutions:inherit}).

\paragraph{Exact quartic resonances.}
At fixed external labels \(E_2(\mathcal L v)\) is a sum of actions,
hence is conserved by \(X_{H_2}+X_{Z_4}\). Write \(U_c\) for degree
\(c\) of \(E_2(\mathcal L J_{<M}(g))\). Since \(U_2=E_2\),
\eqref{normal:balanced} in degrees three and four gives
\[
 DU_3[\mathcal V_1]+DE_2[\mathcal V_2]=0,\ DU_4[\mathcal V_1]+DU_3[\mathcal V_2]+DE_2[\mathcal V_3]=0 .
\]
The first equation determines \(U_3=E_3\) by \eqref{normal:three}.
In the second, \(DU_4[\mathcal V_1]\) has factor \(-i\Phi\),
so \(G_4\) vanishes on \(\Phi=0\). Only finite coefficients enter.
For small \emph{nonzero} quartic phases we will instead need reversal
of the time signs (Lemma~\ref{test:small}).

Real-valued polynomials pair terms by conjugating their coefficients and replacing every \((k,\sigma)\) by \((-k,-\sigma)\). The retention rules respect this pairing. By induction in \eqref{energy:rec}, \(E_c\) is real-valued with real coefficients and \(G_c,F_c\) are real-valued with purely imaginary coefficients. The terms \(H_c\) below share the latter property. A pure action monomial is its own conjugate, so its collected coefficient in \(F_c\) is both real and purely imaginary, hence zero. Let \(\mathcal J\) be the involution reversing all time signs at fixed momenta. Since \(\mathcal V_a(\mathcal Jg)=-\mathcal J\mathcal V_a(g)\), if \(E_r\circ\mathcal J=E_r\) then \(DE_r[\mathcal V_a]\) is odd under this reversal. In degrees three and four there is no back-substitution \(H_c\), the retention projection commutes with \(\mathcal J\) and \(\Phi\) changes sign. Thus evenness of \(E_2\) implies that through degree four \(G_c\) is odd and \(E_c\) even. This argument requires no invariance of the slot selection from degree five on.

\subsection{Exterior slots in retained terms}\label{energy:pay}
We use the squarefree balance proved in Section~\ref{normal:identity},
with the sign of each slot determined by its time frequency.

\begin{lemma}\label{bounds:slots}
Let \(S\) consist of positive modes with distinct squarefree parts. Set \(C_\sharp=16M^2\) and take all separation constants larger than \(C_\sharp\). In an exact resonance of at most \(M\) slots with \(X>C_\sharp m^2\), the two high slots form a neutral pair of conjugate slots of the same physical mode. Thus the quadratic threshold constant \(C_M\) below may be taken equal to \(C_\sharp\). For a retained term of degree \(5\le c\le N+1\) write \(\mathbf p=((k_i,\sigma_i))_{i=1}^c\) for its ordered slots. The candidates for selecting an exterior factor are
\[
 \mathcal I(\mathbf p)=
 \begin{cases}
 \{\text{all slots except the two highest}\}, & X>C_\sharp m^2,\\
 \{1,\ldots,c\}, & X\le C_\sharp m^2 .
 \end{cases}
\]
In the first line the two highest slots are strictly separated from the rest, so ties do not affect the selection. Every term with nonzero combined coefficient has an eligible exterior slot. Counting all slots, no exact resonance has precisely one exterior slot.
\end{lemma}
\begin{proof}
Consider first an exact resonance of at most \(M\) slots with \(X>C_\sharp m^2\). If the high roots had different labels, low roots alone would balance the largest root within its label, contradicting \(\sqrt X>M\sqrt m\). The high time signs must also be opposite. Write \(h\) for the common label and \(hu^2,hv^2\) for the magnitudes, with \(u\ge v\). Momentum forces opposite spatial signs. If \(u>v\), then
\[
 \sqrt X\le h(u-v)(u+v)=|hu^2-hv^2|\le Mm ,
\]
a contradiction. The two high slots are therefore conjugates of the same physical mode. For a retained term off exact resonance, separation specifies the high slots and the remaining roots sum to zero by definition. In both cases the signed root sum over \(\mathcal I(\mathbf p)\) vanishes.

If every candidate is a leading slot, each label \(h\) has a unique leading mode \(hv_h^2\). Root balance gives \(v_h\sum_{\lambda:\,h_\lambda=h}\sigma_\lambda=0\), summed only over candidates. Thus each leading mode balances separately and the candidates have zero total momentum. Any omitted high slots must then balance as well. This is the geometric conclusion. The term is a product of actions, so the reality argument following \eqref{energy:rec} forces its coefficient to vanish.

If an exact resonance has just one exterior physical mode \(\delta hu^2\) of time sign \(\sigma\), then \(S\) must contain a mode \(hv^2\) of the same label. Let \(b\) be its net multiplicity. All other leading labels balance. The root and momentum equations give \(bv+\sigma u=0,\ bv^2+\sigma\delta u^2=0\). Eliminating \(b\) yields \(\delta u=v\), placing the slot in the leading spectrum, a contradiction.
\end{proof}

The quadratic threshold determines eligibility alone. Phase division and logarithmic differentiation still use \(X>C_c m^{P_*}\). For exactly resonant terms between the thresholds we select slots by the first line and apply the global kernel bounds for the nonseparated region. Above the quadratic threshold an exact quintic resonance would leave a three-wave space-time resonance after removing the high pair, which is impossible.

Under \eqref{energy:five} no back-substitution is needed, so \(H_c=0\).

At degree six use one eligible exterior slot from Lemma~\ref{bounds:slots}. Every exactly resonant quintic term with nonzero coefficient has at least two exterior slots and satisfies \(X\le C_\sharp m^2\). If a retained quintic term off exact resonance has only one exterior low slot, the other two low slots have the same label and time sign. Since the leading modes are squarefree, both correspond to a single leading mode \(k\). The exterior mode must be \(4k\) or \(-4k\).

Thus all cases supply at least seven factors of \(\varepsilon\). We identify these slots before the summation in Section~\ref{energy:sum}.

Under \eqref{energy:many} average \eqref{energy:replacement} over the eligible exterior slots of each retained monomial of degree \(c\ge5\), expanding just one slot at a time. Estimate \(\mathcal L v,e\) and the terms with \(c+a-1\ge N+2\) directly. Add the remaining \(P_a\) terms to \(H_{c+a-1}\). The selection respects permutations and conjugation. The degree strictly increases.

\begin{lemma}\label{test:promote}
Under \eqref{energy:many} let \(Y_c\) be the direct source excluding \(H_c\), and \(T_c\) the sum of all directly estimated terms in the single-slot expansions of \(F_c\).

Write \(H_{r,a}\) for the averaged contribution of \(P_a\) in \(F_r\) to \(H_{r+a-1}\). Set \(H_{r,a}=0\) if \(r<5\), \(a<2\) or \(r+a-1>N+1\), and put \(T_3=T_4=0\).

For each fixed terminal weight we have the identity
\begin{equation}\label{test:cancel}
 \sum_{c=3}^{N+1}\big(Y_c+DE_c[\mathcal V_1]\big)
       =\sum_{c=5}^{N+1} T_c .
\end{equation}
The left-hand side excludes the unexpanded tail of the field. Here \(T_c\) includes the actual remainder terms containing \(e\), with no assumption that \(g=\mathcal L v\).
\end{lemma}
\begin{proof}
Let \(f_r=F_r^\circ\) be the mixed derivative as in \eqref{source:subset}. On an ordered list \(\mathbf p\) let \(A(\mathbf p)\) be the eligible exterior slots and \(w_\lambda=\mathbf1_{\lambda\in A}/\# A\). These weights sum to one unless \(A\) is empty, in which case the collected coefficient vanishes and we use zero weights. For \(c=r+a-1\le N+1\) the mixed derivative of \(H_{r,a}\) is
\[
 \sum_{\substack{U\subset\{1,\ldots,c\}\\ |U|=a,\ k_U\ne0}}
\ \sum_{\tau=\pm} w_1(\mathbf q) f_r(\mathbf q)
 (P_a)_{(k_U,\tau)}^{\rm mark}(\mathbf p_U),\ \mathbf q=((k_U,\tau),\mathbf p_{U^c}),\ k_U=\sum_{i\in U}k_i .
\]
Use the component or its conjugate according to \(\tau\). As in \eqref{source:subset}, \(r(r-1)!\,a!\) cancels \(r!\,a!\), now with a weight on the chosen old slot. The sign is already in \(P_a=-\mathcal L J_a\). Thus
\[
 F_r=T_r+\sum_{a=2}^{N+2-r}H_{r,a},\ H_c=\sum_{r=5}^{c-1}H_{r,c+1-r},\ Y_c+DE_c[\mathcal V_1]=F_c-H_c .
\]
Empty sums vanish. The third identity uses \(DE_c[\mathcal V_1]=-i\Phi E_c\), valid also on the retained set. Substituting the first two into the third and summing gives each \(H_{r,a}\) once with each sign. This proves \eqref{test:cancel}. We first perform the calculation on finite inputs and pass to the limit at fixed terminal weight by Section~\ref{energy:sum}.
\end{proof}

At \(N=5\) only \(H_{5,2}\) can occur under \eqref{energy:many}. Its six factors are insufficient. It cancels between \(F_5\) and \(F_6-H_{5,2}\), leaving at least \(4+3\) factors in \(T_5\) and \(5+2\) in \(T_6\). Under \eqref{energy:five} there is no substitution. For \(N\ge6\), \(G_7=Y_7+H_{5,3}+H_{6,2}\). In particular \(DE_6[\mathcal V_2]\) belongs to \(Y_7\), even for a tuple also reached from \(F_6\).

\paragraph{Quadratic back-substitution leaves the retained set.}
For \(5\le r\le N\) write \(\mathsf R_r\) for the retention projection. Then
\begin{equation}\label{bounds:gap}
 \mathsf R_{r+1}H_{r,2}=0 .
\end{equation}
A nonzero quadratic substitution changes the phase by a
three-wave sum. Since \(|\Phi_{\rm old}|\le1/32\) on the retained
set (Lemma~\ref{substitutions:inherit}), \eqref{normal:three} gives
\[
 |\Phi_{\rm new}|\ge 2-\sqrt2-1/32>1/32 .
\]
In particular all of \(H_{5,2}\) enters \(E_6\) with uniformly
bounded inverse phase.

After a cubic substitution the phase can again vanish. For
example, with \(S=\{1\}\), both \(T=g_1^2g_{16}\bar g_9^2\) and
\(Tg_1\bar g_1\) are exact. For \(N\ge6\) the terms obtained by
replacing \(g_{16}\) or \(\bar g_9\) by its product with
\(g_1\bar g_1\) enter \(H_{5,3}\) with the original weight \(1/3\).
They must be included before projecting \(G_7\).

\subsection{Induction for uniform kernel estimates}\label{energy:induct}
At degree \(c\) allow the low-frequency power \(b_c=(c-2)B_{\rm inc}\),
require decay \(J_c=2N+12-c\) of the lattice remainder relative to
the top weight, and keep \(l_c=N+5-c\) logarithmic derivatives of
the smooth part. At \(c=N+1\) these leave \(N+11\) powers of decay
and four derivatives. All kernels are mixed derivatives on distinct
labels. We keep the low slots and time signs fixed on the entire
separated half-line.

\begin{lemma}\label{substitutions:inherit}
For the parameters \eqref{energy:choice}, set
\[
 C_2=(100M)^{4P_*},\ C_c=(100M)^{P_*+3}C_{c-1}\ (3\le c\le N+2).
\]
Suppose \(3\le c\le N+1,\ r<c,\ r\ge2,\ |U|=c+1-r\). On \(X>C_c m^{P_*}\) merge \(U\) into one nonzero old slot. If the two high slots are not merged together, the old kernel and the entire segment used for differences lie in the old separated region. If both are merged, all old frequencies have magnitude at most \(Mm\).
\end{lemma}
\begin{proof}
Write the high momenta as \(n,-n-Q\), where \(Q\) is the remaining total momentum. Then \(n\ge X-Mm\) and each low subsum has magnitude at most \(Mm\). When both high slots merge, zero total momentum gives the claim. In either other case the old low magnitudes are at most \(Mm\). The positive old carrier ranges between \(n\) and \(n+l\), with \(|l|\le Mm\). The negative carrier is determined by the old momentum constraint and differs in magnitude from the positive carrier by at most \(Mm\). Set \(q_*=100M\). The recursion gives, for \(2\le r<c\le N+2\),
\[
 C_c=q_*^{4P_*+(c-2)(P_*+3)},\ \frac{C_c}{C_r M^{P_*}}=
 \frac{q_*^{(c-r)(P_*+3)}}{M^{P_*}}\ge 100^{P_*}q_*^3 .
\]
Since \(X>q_*^{4P_*}m^{P_*}>1024Mm\), both magnitudes throughout the segment are at least
\[
 X-3Mm>X/2>\max\{C_r(Mm)^{P_*},512Mm\}.
\]
This also places the field kernel with one high input in the separated extension region of Theorem~\ref{balanced:main}. The threshold at \(N+2\) is used only for this geometric comparison when pairing the ends of the field tail in Section~\ref{energy:sum}. There is no new phase division at that step.

At degree two we evaluate the terminal weight directly. For \(r\ge3\) the old third largest magnitude, both branch signs, the low root sum and the low momentum are fixed along the segment. For \(3\le c\le N+1\) there are at most \(N-1\) low roots. Put \(\nu=2^{N-1}\). Applying \eqref{energy:root} with \(N-1\) in place of \(M\) gives the exponent \(2^{N-2}-1\). For the separation test we may enlarge it to \(\nu-1\), so \(|\mu|^{-1}\le ((N-1)\sqrt m)^{\nu-1}\) for \(\mu\ne0\). Here \(P_*=2^N\ge\nu+1\), so
\[
 \frac{2Mm}{\sqrt X}\big((N-1)\sqrt m\big)^{\nu-1}
 < 2M^\nu q_*^{-2P_*}m^{(\nu+1-P_*)/2}<\frac1{32}.
\]
Thus \(|\sqrt{n+Q}-\sqrt n|\le2Mm/\sqrt X<1/32\), and the difference is smaller than \(|\mu|/4\) if \(\mu\ne0\). With like signs the high root sum exceeds twice the sum of the absolute low roots. Repeat these comparisons with the old parameters in the old separated region. Thus on each half-line retention and low-slot selection weights are independent of carrier magnitude. When using \(\mathcal I\), Lemma~\ref{bounds:slots} has already excluded both old carriers, avoiding any leading-spectrum indicator that varies with the carrier.
\end{proof}

\paragraph{Kernel class and inputs to the recursion.}
We induct on triples consisting of lattice values, a smooth extension in the separated region and a lattice remainder. Only the sum of extension and remainder must reproduce the kernel at integer points. Write \(L_n=n\partial_n\) and let \(\mathfrak K_c(b,J,l)\) denote triples satisfying the three bounds below with \(b,J,l\) replacing \(b_c,J_c,l_c\) in the bounds or derivative ranges. Abbreviate \(\mathfrak K_c=\mathfrak K_c(b_c,J_c,l_c)\). The global bound is
\begin{equation}\label{energy:all}
 |p|\le C_R X^{2R}m^{b_c}.
\end{equation}
In the separated region write \(p=p^s+p^{\rm rem}\). The first estimate below holds for \(p^s\) on the real half-line and the second for \(p^{\rm rem}\) only at integers.
\begin{equation}\label{energy:smooth}
|(n\partial_n)^j p^s|\le C_R n^{2R}m^{b_c},\ 0\le j\le l_c,\ |p^{\rm rem}|\le C_R n^{2R-J_c}m^{b_c}.
\end{equation}

For energies we also require a gain of \(n^{-1/2}\) in the bound for \(p^s\) in \eqref{energy:smooth} when the high time signs agree. The following algebraic and support conditions supplement these size estimates.
\begin{itemize}
\item Old energies have real coefficients and old sources have purely imaginary coefficients. Both respect conjugate pairing under \((k,\sigma)\mapsto(-k,-\sigma)\). Through degree four we also use parity under \(\mathcal J\) and vanishing of the exactly resonant quartic projection.
\item Retained kernels are supported on the specified phase set. Back-substitution of \(P_a=-\mathcal L J_a\) is allowed only at slots selected by Lemma~\ref{bounds:slots}.
\end{itemize}
In particular, quartic division uses a sign-flip difference of cubic kernels. The three absolute bounds alone need not persist under division for arbitrary kernels.

\begin{proposition}\label{estimates:induct}
Fix \(N\) and the parameters in \eqref{energy:choice}. From the same quadratic weight iterate \eqref{energy:rec} and Lemma~\ref{test:promote} through degree \(N+1\). Write \(Y_c=G_c-H_c\) and omit back-substitution under \eqref{energy:five}. At every step the following assertions hold simultaneously.
\begin{enumerate}
\item We have \(E_c\in\mathfrak K_c\) with the like-sign gain. For \(c\ge3\) we have \(Y_c,H_c,G_c,F_c\in\mathfrak K_c\), with transport terms in \(Y_c\) combined over both endpoints. Every old kernel retains its original decomposition.
\item Each nonzero retained kernel has an eligible exterior slot. After expansion, terms either have enough amplitude factors for order \(N+2\) or enter the strictly higher degree containing \(H_{r,a}\) with a plus sign. Quadratic back-substitution satisfies \eqref{bounds:gap} and cannot be retained at the next step.
\item Paired evaluations use the same terminal cutoff. All kernel constants are independent of \({K_{\rm en}}\), the cardinality of the leading spectrum and the input frequency bound.
\end{enumerate}
\end{proposition}

\noindent\emph{Proof.}
At degree two take \(p^s(n)=n^{2R}\varphi(n/{K_{\rm en}})\) on opposite-sign branches and set all remaining parts to zero. For \(j\ge1\), \(L_n^j\varphi(n/{K_{\rm en}})\) is supported on \(1\le n/{K_{\rm en}}\le2\) and uniformly bounded. This proves the base case for every \({K_{\rm en}}\ge1\).

Assume the conclusions below degree \(c\). Construct \(Y_c,H_c\) source by source and, for each final marked tuple, add smooth parts and lattice remainders separately before phase division. Then project onto the retained set or divide. At small quartic phases take the odd parts of both components together, as in Lemma~\ref{test:small}, which uses only the cubic result and the quartic formula before division. For symmetrization use the same permutation average on both parts. In the nonseparated region compute only lattice values, with no gluing across the separation boundary.

\paragraph{Merging subsets and the nonseparated region.}

A step from degree \(r\) to \(c\) merges a subset \(U\) of size \(a=c+1-r\). For a differentiated term the mixed derivative is
\[
 \sum_{\substack{|U|=a\\k_U\ne0}}\sum_{\tau=\pm}
 E_r^{\rm mark}((k_U,\tau),U^c)\,
 (\mathcal V_a)^{\rm mark}_{(k_U,\tau)}(U),\ k_U=\sum_{i\in U}k_i .
\]
This is the product rule for marked inputs. The multiplicity of the differentiated old slot is already included in \(E_r^{\rm mark}\). For a contribution to \(H_c\) use \(F_r,P_a\) instead and multiply by the selection indicator and averaging weight of the merged slot. In the original polynomial divide at the end by the factorials of repeated-slot multiplicities. The old maximum is at most \(M X\) and the old third largest magnitude at most \(M m\), since at most two old slots can contain either new highest slot. A zero state output \(k_U=0\) never enters the old kernel. Internal zero modes of coefficients are retained as usual.

In the nonseparated region \(X\le C_c m^{P_*}\) set the kernel growth exponent to \(\lambda_a=1\) for direct field substitution and \(\lambda_a=D\) for back-substitution. By Lemma~\ref{gain:coarse} and Theorem~\ref{normal:main} each substitution costs at most \(C_M X^{\lambda_a}\). Including division by a nonzero phase via \eqref{energy:root}, the global old kernel bound gives
\[
  C_R X^{2R}m^{b_r}X^{\lambda_a+A_M}
  \le C_R' X^{2R}m^{b_r+P_*(\lambda_a+A_M)} .
\]
Omit \(A_M\) without division. This also covers the region above the quadratic threshold but below separation.

\paragraph{Both high slots in the subset or both in its complement.}
If both high slots belong to \(U\), the merged frequency is the negative sum of the remaining low momenta. All old magnitudes are at most \(Mm\). Keep the common low-frequency factor \(m^{b_r}\). Since \(n\ge X-Mm>X/2>m^{P_*}\) and \(P_*\ge2\), we have \(m^2\le n\). Thus
\[
 (Mm)^{2R+b_r} n^D
 =M^{2R+b_r}m^{b_r}(m^2)^R n^D
 \le M^{2R+b_r}m^{b_r} n^{R+D}.
\]
Since \(R>D+M+14\) and \(J_c+2\le M+13\), we have \(R+D<2R-J_c-2\). The entire term enters the rough remainder. Here \(b_r\) affects the constant \(M^{2R+b_r}\) but leaves the power of \(n\) unchanged. Even divisors in \(P_a\) that jump with the lattice frequency need no differencing here. If \(U\) contains no high slot, the old merged magnitude is at most \(Mm\) and the field or substitution kernel is bounded by \(C_Mm^{\lambda_a}\). The old carriers stay fixed. Both parts acquire the same factor independent of \(n\), including the weight \(w_1(\mathbf q)\) in a back-substitution. By Lemma~\ref{substitutions:inherit} selection tests only old low slots for membership in the leading spectrum, so the weight is constant on the half-line. If \(U\) contains exactly one new high slot, the merged slot is an old separated carrier and its back-substitution weight is zero. Thus even for arbitrary infinite \(S\), differentiating the smooth part from back-substitution never differentiates a leading-spectrum indicator or a lattice phase projection inside \(P_a\).

\paragraph{One high slot in the differentiated subset.}
Only \(DE_r[\mathcal V_a]\) remains. Let \(U_0\) be the
\(a-1\) marked low inputs to the field, \(l\) their total momentum,
\(q\) that of the other low slots. The carriers are
\(p_+=(n,\sigma),\ p_-=(-n-q-l,\delta)\).
The two subsets \(U_0\cup\{p_\pm\}\) in the marked product rule
have multiplicity one before identifying repeated labels.
The lattice remainder costs at most one power of \(n\) at either
endpoint, covered by \(J_r\ge J_c+1\).

Let \(p(n)\) be the old smooth kernel at \(n,-n-q\).
We verify that the two terms to which we apply the difference estimate
are coefficients of the full vector field at every degree. Give the labels
in \(U_0\) independent variables with square zero and differentiate once
in the high direction. By Lemma~\ref{limits:path}, a paraproduct with
that direction on the coefficient side vanishes, and on the input side
its cutoff is one. Extracting the product of the low variables in
\eqref{balanced:P} thus gives \(b[U_0],\lambda[U_0]\) on both ends,
since the two coefficients are real and the conjugate end reflects
their frequencies. They are \(O_M(1)\) by Lemma~\ref{gain:coarse}.
The two principal terms are exactly \eqref{source:endpoints}.
The same extraction applies to the remainder estimate of
Theorem~\ref{balanced:main}. Conversion to mixed derivatives costs
at most a factorial depending on \(M\).
For transport use
\(n[p(n+l)-p(n)]=l\int_0^1(n/(n+tl))(L_np)(n+tl)\,dt\).

To track derivatives through the shift, fix \(a=tl\) and put \(z=n/(n+a)\), so \(L_n z=z(1-z)\). Starting with \(P_{0,0}=1\) and setting out-of-range terms to zero, the chain rule gives
\[
 L_n^j[p(n+a)]=\sum_{d=0}^j P_{j,d}(z)(L^d p)(n+a),\ P_{j+1,d}(z)=z(1-z)P'_{j,d}(z)+zP_{j,d-1}(z).
\]
By Lemma~\ref{substitutions:inherit}, \(1/2\le z\le2\). Hence if the old kernel and its logarithmic derivatives through order \(j+1\) are bounded by \(B x^\rho\), the two formulas give
\[
 |L_n^j[p(n+l)]|\le C_{j,\rho}B n^\rho,\ |L_n^j\{n[p(n+l)-p(n)]\}|\le C_{j,\rho}B |l| n^\rho .
\]
In the integral we used the product rule and uniform bounds for the logarithmic derivatives of \(z\) on this interval. For \(j\le l_c\) only \(l_c+1\le l_r\) old derivatives are needed. When \(\delta=-\sigma\), the factor multiplying \(-i\sigma\lambda[U_0]\) is
\[
 \sqrt n\,[p(n+l)-p(n)]+(\sqrt n-\sqrt{n+q+l})p(n).
\]
Apply the integral above to the first term and rationalize the second. Both cost \(C_M m n^{-1/2}\) times the old smooth bound. When \(\delta=\sigma\), use the gain \(n^{-1/2}\) of the old like-sign kernel at each endpoint. For \(r=2\) this kernel vanishes. This also covers \(q=l=0\).

At order zero let \(q_-\) be the coefficient called \(q\)
in \eqref{balanced:P} and \(q_+=\bar q_-\). Rotation at negative
momentum uses \((1,-\alpha)^{\rm t}/\sqrt2\) at time sign \(\alpha\).
At positive momentum reverse the signs and conjugate. Thus the entry
\(R^\pm_{\beta\alpha}\) from \(\alpha\) to \(\beta\) is the coefficient of
\((-b_x+\alpha\beta q_\pm)/2\) on \(U_0\), with \(x\) the spatial variable.
Write \(d_\pm,e_\pm\) for the values at \(\alpha\beta=1,-1\), respectively.
Writing a prime for evaluation at \(n+l\), the sum at
\((\sigma,\delta)\) is
\[
 d_+p'_{\sigma\delta}+d_-p_{\sigma\delta}
 +e_+p'_{-\sigma,\delta}+e_-p_{\sigma,-\delta}.
\]
All four coefficients are \(O_M(m)\) by Lemma~\ref{gain:coarse}. A change of branch in an
opposite-sign output uses only like-sign inputs. In the reverse
direction the new division supplies the like-sign gain.

By Lemma~\ref{gain:coarse} the term of order minus one half is \(O_M(m n^{-1/2})\). For the full remainder field use the derivative bounds following \eqref{balanced:kernel} and expand \(L_n^j\) in terms of \(n^d\partial_n^d\) to obtain \(O_{M,j}(m^2n^{-1})\). Together these terms are bounded for \(j\le l_c\) by \(C_{M,j}m^2n^{-1/2}\). No additional projection acts on the final output.

\paragraph{Division and quartic near resonances.}
For like-sign carriers the inverse phase and its logarithmic derivatives are \(O(n^{-1/2})\). For opposite signs and \(\mu\ne0\) write \(\Phi=\mu+r(n)\). Lemma~\ref{substitutions:inherit} gives \(|\Phi|\ge3|\mu|/4\). For every \(a\ge1\) rationalization of the root difference yields \(|L_n^a r|\lesssim_{a,M}m/\sqrt n\lesssim_{a,M}|\mu|\). Thus up to constants every term in \(L_n^j(\Phi^{-1})\) has the form
\[
 \Phi^{-1}\prod_{\nu=1}^q \frac{L_n^{a_\nu}r}{\Phi},
\ a_\nu\ge1,\ \sum_\nu a_\nu=j .
\]
For \(j=0\) take the empty product. At any required order \(j\) only the outer inverse needs \eqref{energy:root}, and the low-frequency power never exceeds \(2^M\). Opposite signs with \(\mu=0\) are always retained from degree five on and impossible at degree three. At degree four with \(Q=0\) the exact projection vanishes. It remains to gain \(n^{-1/2}\) in the numerator at degree four for \(Q\ne0,\ \mu=0\).

\begin{lemma}\label{test:small}
Use the cubic solution of \eqref{energy:rec}, the oddness \(G_4\circ\mathcal J=-G_4\) and the vanishing of the exact quartic projection proved above. Let \(L_n=n\partial_n\) and fix the two low slots on the separated half-line above. With opposite high time signs and \(\mu=0,\ Q\ne0\), the quartic source at integers can be written as \(A+B\) with
\[
 |L_n^j A|\le C_R m^{b_4}n^{2R-1/2}\ (0\le j\le l_4),
\ |B|\le C_R m^{b_4}n^{2R-J_4-2}.
\]
Here \(A\) extends to a real variable and \(B\) needs estimates only at integers. After separate division by \(i\Phi\) the two parts satisfy, respectively,
the two bounds in \eqref{energy:smooth}. The sign-flip gain is needed only at degrees three and four.
\end{lemma}
\begin{proof}
Write \(\mathfrak J\) for reversal of the two carrier time signs alone. For any \(|a|\le C_Mm\) on the separated half-line,
\[
 L_n^j(\sqrt{n+a}-\sqrt n)
    =L_n^j\frac{a}{\sqrt{n+a}+\sqrt n}
    =O_{j,M}(m n^{-1/2}).
\]
Likewise, if \(\mu_3\) is a nonzero low root and \(r_3=\sqrt n-\sqrt{n+a}\), then
\[
 \frac1{\mu_3+r_3}-\frac1{\mu_3-r_3}=\frac{-2r_3}{\mu_3^2-r_3^2}.
\]
Since \(|\mu_3|\ge1,\ |r_3|\le|\mu_3|/2\), the right-hand side remains \(O_{j,M}(mn^{-1/2})\) after any fixed number of applications of \(L_n\). The table lists all smooth terms. Gains are relative to \(n^{2R}\) and fixed low powers are suppressed.
\begingroup\small\setlength{\arraycolsep}{3pt}
\begingroup\setlength{\arraycolsep}{3pt}
\[
\begin{array}{c|l|l}
 \text{Source}&\text{Opposite signs, apply }1-\mathfrak J&\text{Reason}\\\hline
 DE_2[\mathcal V_2],\ DE_2[\mathcal V_3]&
 \text{transport, diagonal unchanged}&E_2\text{\ like-sign part zero}\\
 \text{same, half-order}&\text{already }n^{-1/2}&\text{difference of square roots}\\
 DE_3[\mathcal V_2]\text{\ low}&\text{old opposite-sign difference}&\text{low field commutes}\\
 DE_3[\mathcal V_2]\text{\ transport}&\text{log derivative of difference}&\text{transport in }\hbox{\eqref{source:endpoints}}\\
 DE_3[\mathcal V_2]\text{\ half-order}&\text{endpoints give }n^{-1/2}&\text{dispersion in }\hbox{\eqref{source:endpoints}}\\
 DE_3[\mathcal V_2]\text{\ order zero}&
 \text{old difference or like signs on flip}&R^\pm_{\beta\alpha}\text{\ uses sign product}\\
 \text{negative order, one high}&\text{each endpoint gains }n^{-1/2}&\hbox{\eqref{balanced:P}},\ \hbox{\eqref{balanced:kernel}}
\end{array}
\]
\endgroup
\endgroup
Write \([p]_j=\sup_{n\in I}n^{-2R}\max_{h\le j}|L_n^hp|\) on the separated half-line \(I\) of the extension.
Include any factor \(n^{1/2}\) before taking this norm.
Subscripts \({\rm o},{\rm s}\) indicate opposite and like signs
of the two high modes. The bounds are
\begin{equation}\label{substitutions:odd}
\begin{aligned}
 &[G_3^s]_{l_3}+[E_{3,{\rm o}}^s]_{l_3}+
       [n^{1/2}E_{3,{\rm s}}^s]_{l_3}\lesssim_R m^2,\\
 &[n^{1/2}(1-\mathfrak J)G_{3,{\rm o}}^s]_{l_3}\lesssim_R m^2,\\
 &[n^{1/2}(1-\mathfrak J)E_{3,{\rm o}}^s]_{l_3}\lesssim_R m^3,\\
 &[n^{1/2}(1-\mathfrak J)G_{4,{\rm o}}^s]_{l_4}\lesssim_R m^5 .
\end{aligned}
\end{equation}
Indeed, \(E_2\) uses only opposite signs, and its two diagonal evaluations are unchanged by simultaneous reversal. For direct substitution of the quadratic or cubic field, the transport difference costs \(m\), the opposite-sign real half-order difference \(m n^{-1/2}\), the order-zero term \(m\) and all other terms \(m^2 n^{-1/2}\). Only the real half-order and negative-order terms survive the opposite-sign flip difference. Like-sign cubic division uses the root sum. For opposite signs one multiplies the numerator difference by a bounded inverse and the original numerator by the inverse difference above, the latter costing another factor \(m\). This gives the first three lines. For the quartic \(DE_3[\mathcal V_2]\), merging low slots costs \(m^3\cdot m\) since the new third largest magnitude is at most \(2m\). Transport costs \(m^3\cdot m\) and the real half-order term \(m^2\cdot m\). At order zero preserving the branch costs \(m^3\cdot m\) and switching costs \(m^2\cdot m\). Negative orders cost \(m^2\cdot m^2\). All these products exclude the common factor \(n^{2R-1/2}\), leaving slack in the fifth power displayed. Shifts use only \(L_n=(n/(n+a))L_{n+a}\) and the integral formula for the transport difference, requiring at most \(l_4+1=l_3\) old derivatives. Here \(m\) is the third largest output magnitude in the current step. The proof works for any fixed terminal cutoff profile since normalized logarithmic derivatives of the quadratic weight are uniformly bounded even in the transition region.

For the part without extension, merging both high slots at degree three evaluates \(E_2\) at a magnitude \(O(m)\). Cubic phase division costs no power of \(n\), so the relative rough order is at most \(-J_3-2\). At degree four, merging both high slots directly gives \(-J_4-2\), substitution in a low slot of the old rough kernel gives \(-J_3-2\), and single-high substitution loses one order, giving \(1-J_3-2=-J_4-2\). Neither degree has a term \(H_c\). Bound the rough differences separately at each endpoint.

The low time signs are opposite and the momenta equal, so reversing the low time signs merely permutes the two labels. Full reversal thus gives \(G_4=-\mathfrak JG_4\) at integers. Take \(A=(1-\mathfrak J)G_4^s/2,\ B=(1-\mathfrak J)G_4^r/2\). For the smooth part, \(L_n^j A=n^{-1/2}(L_n-1/2)^j(n^{1/2}A)\). The last line of \eqref{substitutions:odd} thus supplies every required derivative bound without differentiating the lattice reversal identity. Finally,
\[
 \frac1{i\Phi}=-\frac{\sqrt n+\sqrt{n+Q}}{i\sigma Q},
\ |L_n^j(1/(i\Phi))|\le C_j\frac{\sqrt n}{|Q|}.
\]
Apply the product rule to the smooth part. For the rough part use only \(j=0\), giving relative order at most \(-J_4-3/2\). This proves both estimates.
\end{proof}

\paragraph{Ten operations and their composition.}
Fix \(r<c\) and set \(a=c+1-r\). The first seven rows generate new sources from old kernels. The last three generate \(E_c\) or \(F_c\) from the combined source. The last column gives the lattice remainder order after removing \(n^{2R}\) in the separated region. The derivative column lists the highest logarithmic derivative needed from the previous kernel. Low powers are relative to \(b_r\) in the first seven rows and incremental in the last three.
\begin{table}[ht]
\centering
\small\setlength{\tabcolsep}{4pt}\renewcommand{\arraystretch}{1.14}
\begin{tabular}{@{}clcccc@{}}
\toprule
 & Separated operation & Input & Low power & Deriv. & Lattice order\\ \midrule
1 & Low field input & \(E_r\) & \(1\) & \(l_c\) & \(-J_r\)\\
2 & Both high slots merged & \(E_r,F_r\) & \(0\) & none & \(-J_c-2\)\\
3 & Paired transport & \(E_r\) & \(1\) & \(l_c+1\) & \(1-J_r\)\\
4 & Real half-order & \(E_r\) & \(1\) & \(l_c+1\) & \(1-J_r\)\\
5 & Order zero, either branch & \(E_r\) & \(1\) & \(l_c\) & \(-J_r\)\\
6 & Lower orders and remainder & \(E_r\) & \(2\) & \(l_c\) & \(-J_r\)\\
7 & Exterior low substitution & \(F_r\) & \(D\) & \(l_c\) & \(-J_r\)\\ \midrule
8 & Ordinary phase division & \(G_c\) & \(0\) or \(A_M\) & \(l_c\) & \(-J_c\)\\
9 & Quartic odd part over gap & \(G_4\) & at most \(5\) & \(l_4\) & \(-J_4-3/2\)\\
10 & Retention & \(G_c\) & \(0\) & \(l_c\) & \(-J_c\)\\
\bottomrule
\end{tabular}
\end{table}
Rows 1--7 exhaust the subsets by the number of carriers they contain.
A single-carrier substitution from \(F_r\) has weight zero.
Row 4 charges a full power of \(n\) to the lattice error.
In row 8 only the first inverse costs \(m^{A_M}\), by the phase
derivative formula above. Row 9 uses the combined numerator of
Lemma~\ref{test:small}, including the fifth power in
\eqref{substitutions:odd}. No individual summand requires the odd
extension to agree with its unmodified value.

In row 10, on a separated half-line the only possible retention has
opposite time signs and \(\mu=0\), with \(Q=0\) or \(c\ge5\).
Multiply both parts by this constant indicator. With no eligible
exterior slot, multiply both by zero in the substitution, since only
their sum need vanish at the integers. Outside separation use
\(P_*(\lambda_a+A_M)\) for the whole step. The first two bounds
after \eqref{energy:choice} cover both regions.
\paragraph{Closing the induction.}
From degree \(r\) to \(c\), \(b_c-b_r=(c-r)B_{\rm inc}\) covers every low-power increment above and \(l_r-l_c=J_r-J_c=c-r\). Thus the smooth part can use one old derivative in merging, and even endpointwise estimates for the lattice remainder at the next single-high transport step give
\[
 n\big(|p^{\rm rem}(n+l)|+|p^{\rm rem}(n)|\big)
 \lesssim_R n^{2R+1-J_r}m^{b_r}
 \le n^{2R-J_c}m^{b_r} .
\]
The numerator gain in row 9 cancels the exceptional quartic half-order loss. When a subsequent branch change uses an opposite-sign energy in a like-sign source, its order-zero bound suffices. Row 8 supplies a fresh half-order gain as the source becomes a like-sign energy. Thus each old gain is used only at the current step.

Let \(A'_c\) bound all normalized estimates at degree \(c\), including \eqref{substitutions:odd} and the extra two orders of lattice decay at degree three, starting with weight derivatives through \(l_2\). Each term uses one old kernel. With at most \(2^c\) subsets and two signs per merger, \(A'_c\le C_{N,R,D}\sum_{r<c}A'_r\), so \(\sum_{r=2}^c A'_r\le (1+C_{N,R,D})^{c-2}A'_2\). The constant absorbs \(M^{b_r}\), separation constants and field bounds. All internal momenta are fixed by subsets. Neither \(S\) nor \({K_{\rm en}}\) affects this choice.

Combine conjugate pairs before applying Lemma~\ref{bounds:slots}. Under \eqref{energy:five} Section~\ref{energy:pay} gives seven factors. Under \eqref{energy:many}, inserting \(\mathcal L v\) gives order \(c-1+N-2\ge N+2\), and \(e\) gives more. Inserting \(P_a\) gives only \(c+a-1\), with no further gain from the exterior slot. Below \(N+2\) this is \(H_{c,a}\). Section~\ref{energy:sum} justifies summation, completing Proposition~\ref{estimates:induct}.
\hfill\(\square\)

\begin{corollary}\label{substitutions:paths}
At any fixed target degree \(c\le N+1\), expand recursively down to the quadratic weight. Each internal momentum is the sum of the external momenta below it. Combine both transport endpoints and the contributions required for like and opposite signs for each final marked tuple, taking odd parts together at the exceptional quartic step. Then Proposition~\ref{estimates:induct} controls all admissible substitution sequences by the same bounds.
\end{corollary}
\begin{proof}
Work at fixed terminal weight on arrays of homogeneous polynomials of degrees \(3,\ldots,N+1\), interpreted coefficientwise. Write \(\mathsf R\) for retention and \(\mathsf D\) for multiplication by \(1/(i\Phi)\) off retention and by zero on it. For \(3\le r<c\), \(a=c+1-r\), let \(\mathsf V_{cr}\) differentiate along \(\mathcal V_a\) and \(\mathsf P_{cr}\) substitute \(P_a\) into one slot with the weights of Lemma~\ref{test:promote}. Set the latter to zero for \(r<5\) or under \eqref{energy:five}. All other blocks vanish. With \(G_c^0=DE_2[\mathcal V_{c-1}]\), write
\[
 \mathsf K=\mathsf V\mathsf D+\mathsf P\mathsf R,\
 G=G^0+\mathsf K G=\sum_{h=0}^{N-2}\mathsf K^h G^0 .
\]
Indeed \(E=\mathsf D G,\ F=\mathsf R G\) and \(\mathsf K^{N-1}=0\). Thus the formula follows by substitution, independently of any convergence of the full normal form.

Here is the entry of one step in ordinary coefficients. Let \(b\) be the final counts, \(d\le b\) a child of size \(a\), and \(\xi=(k_d,\eta)\) with \(k_d\) the nonzero momentum of \(d\). Set \(u=b-d+e_\xi\). The contribution to \([g^b]G_c\) from this choice is
\[
 u_\xi [g^u]G_r
 \begin{cases}
 [g^d]\mathcal V_a^\xi/(i\Phi(u)),& u\text{ unretained},\\
 w_\xi(u)[g^d]P_a^\xi,& u\text{ retained}.
 \end{cases}
\]
Use zero for a disabled substitution. The weight is per occurrence on the old list, zero for an ineligible occurrence. Equal signed slots have the same eligibility. The factor follows from \(\binom bd u!\,d!/b!=u_\xi\). If no slot is eligible, the combined retained coefficient vanishes. This cancellation need not hold separately on paths.

To check the correspondence through arbitrarily many substitutions,
start with distinctly labelled leaves. At each merger record the
union of the chosen current blocks, the output sign and the step
number. The resulting subsets are disjoint or nested. Conversely,
in increasing step order the children of each recorded set are its
maximal earlier subsets and its remaining singletons. This recovers
every merger, including its momentum, and the last pair evaluates
\(DE_2\) with the one terminal weight. Disjoint mergers in different
orders remain distinct.

On returning from the pair to the leaves, evaluate the two alternatives
above on the current list before splitting. At each step the marked
count divided by the final factorial gives \(u_\xi\), with the same
factorial on the old list restored for the next step. Thus intermediate
factorials cancel even when a merged label coincides with an untouched
one. Recompute retention and the eligible set after splitting.
A term can return to retention after a cubic insertion. The complementary
choices stop in \(T_r\) of Lemma~\ref{test:promote}, and the field tail
stops at the last undivided insertion.

An independent check is available in the weak coordinates. Put \(\widehat\Gamma=(\mathcal L J_{<M})^{-1}\) formally, \(W=\mathcal L\circ Y_M\circ\mathcal L^{-1}\), \(\mathcal E=\sum_{r=2}^{N+1} E_r\). In the partition notation of Lemma~\ref{substitution:blocks}, for \(3\le |C|\le N+1\),
\[
 \sideset{}{'}\sum_{|\pi|\ge3} (F_{|\pi|}-H_{|\pi|})^\circ(C_\pi)h_\pi
 =\sideset{}{'}\sum_{\varnothing\ne B\subsetneq C,\,\eta}
 (\mathcal E\circ\widehat\Gamma)^\circ((k_B,\eta),B^c)
 W^\circ_{(k_B,\eta)}(B).
\]
Compose \(D\mathcal E[\mathcal V]=\sum_{r=3}^{N+1}(F_r-H_r)\)
through degree \(N+1\) with \(\widehat\Gamma\) and use
\eqref{normal:balanced}. Only field degrees through \(|C|-1<M\)
enter. Marking a block and choosing a nonempty subset \(B\) of it
for \(W\) is equivalent to partitioning the list after contracting
\(B\) and marking the block of its output. The singleton partition
has unit multiplier. Proper partitions retain the earlier \(H_r\).

Collect the subsets at each step before estimating. Outside separation use the global bound. Under separation trace the two carriers back until they first enter the same block. Lemma~\ref{substitutions:inherit} applies throughout each old segment. Between degrees \(r,c\) at most \(c-r=l_r-l_c=J_r-J_c\) single-carrier insertions occur. A joint merger uses the old global bound including all earlier projections, selections and divisors. The increments of \(b_r\) telescope. Thus the constants are independent of internal frequency cutoffs. This argument estimates neither an isolated transport endpoint nor an individual path before the quartic cancellation.
\end{proof}

\subsection{Differentiation and summation along solutions}\label{energy:sum}

\begin{lemma}\label{estimates:mixed}
Fix \(3\le r\le M\), the time signs and a regularity index
\(\rho\in\{s,R\}\). On tuples with \(\sum_\lambda k_\lambda=0\),
order the slots by decreasing magnitude, resolving ties by label.
Write \(i,j,\ell\) for the first three slots in this order.
Only a coefficient slot may have frequency zero, and we allow at most one
such slot. Put \([k]=\max(1,|k|)\), using this weight also in the norm
of the coefficient. Suppose the kernel satisfies
\[
 |p|\le C X^{2\rho}m^b,\ b\ge0,\ X=|k_i|,\ m=[k_\ell].
\]
Take \(s_0\le t_i,t_j\le\rho\) and put
\(\Delta_\rho=2\rho-t_i-t_j\).
If \(\Delta_\rho>0\), restrict the sum to \(X\le C'm^\kappa\)
for some \(\kappa\ge0\). If \(\Delta_\rho=0\), take \(\kappa=0\)
and leave \(X\) unrestricted. On each ordered region,
\begin{equation}\label{estimates:sum}
 \sum_{\sum k_\lambda=0}^{\text{region}}
  |p|\prod_{\lambda=1}^r |f_\lambda(k_\lambda)|
 \le C''\|f_i\|_{t_i}\|f_j\|_{t_j}
     \|f_\ell\|_{b+\kappa\Delta_\rho+1}
          \prod_{\lambda\notin\{i,j,\ell\}}\|f_\lambda\|_1 .
\end{equation}
Each \(f_\lambda\) may be chosen separately. The bound is uniform in the supports,
the leading spectrum, the terminal cutoff and any selection weights
of modulus at most one.

For \(2\le a\le M-1\), let \(P_a^\#\) denote the ordered Fourier
expansion of \(P_a\) with each kernel and each input replaced by its
absolute value. Then
\begin{equation}\label{estimates:positive}
 \|P_a^\#(g_1,\ldots,g_a)\|_{s_0}
 \le C\sum_{i=1}^a\|g_i\|_{s_0+D}\prod_{j\ne i}\|g_j\|_1 .
\end{equation}
\end{lemma}
\begin{proof}
By momentum conservation \(X\le(r-1)|k_j|\), so
\[
 X^{2\rho}m^b
 \le (r-1)^{t_j}|k_i|^{t_i}|k_j|^{t_j}X^{\Delta_\rho}m^b
 \lesssim |k_i|^{t_i}|k_j|^{t_j}[k_\ell]^{b+\kappa\Delta_\rho}.
\]
In particular, \(t_i=t_j=\rho=s\) leaves only \(m^b\) on the third slot.
Fix the other \(r-2\) slots and denote their total momentum by \(q\).
The map \(k_i\mapsto k_j=-k_i-q\) preserves counting measure.
Cauchy--Schwarz therefore gives the first two norms. Sum over the
remaining slots using
\(\sum_k[k]^\nu |f(k)|\le(\sum_k[k]^{-2})^{1/2}\|f\|_{\nu+1}\).
After the weights have been assigned we may drop the ordering and
selection restrictions by positivity. A time sign in the physical
index \(\sigma k\) merely reflects the corresponding sequence when
\(\sigma=-1\).

For \eqref{estimates:positive}, when input \(i\) is largest, the output weight times the kernel is at most \(Ca^{s_0}|k_i|^{s_0+D}\). Sum in \(\ell^2\) there and in \(\ell^1\) elsewhere by convolution. After pairing transport endpoints, fix the weak old slot at momentum \(k\). Majorize its entire child sum by \(P_a^\#(k)\), retaining the selection on the old list. Apply \eqref{estimates:sum} there, then \eqref{estimates:positive} with \(s_0+D\) derivatives on one child. No child frequency has to be bounded by \(|k|\), even under near cancellation.
\end{proof}

\begin{proposition}\label{estimates:limit}
For \({K_{\rm en}}\ge1\) set \(\mathcal E_{K_{\rm en}}=\sum_{c=2}^{N+1}E_c\). Along the given solution this is \(C^1\) and satisfies
\[
 |\mathcal E_{K_{\rm en}}-E_2|\le C\varepsilon^3,\ |\partial_t\mathcal E_{K_{\rm en}}|\le C\varepsilon^{N+2}.
\]
Constants have the dependence in Proposition~\ref{energy:result}.

\end{proposition}
\begin{proof}
\emph{Differentiation at fixed \({K_{\rm en}}\).}
Expand any substitution sequence for \(E_c\) down to \(E_2\). The single terminal weight is at most \((2{K_{\rm en}})^{2R}\). Each internal magnitude is at most \(M X\), each node costs at most \(C X^{D+2^M}\) and there are fewer than \(M\) nodes. Set \(J=M(D+2^M)<R-2\). At fixed cutoff the kernel is thus bounded by \(C_{R,{K_{\rm en}}} X^J\). Assign \(X^J\) to a largest slot and use unweighted absolute sums elsewhere to obtain a continuous multilinear form on \(H^{R-1}\). Differentiation along \(C^1 H^{R-1}\) curves is legitimate. At fixed degree trigonometric inputs also approximate the direct derivative by continuity of the field \(H^R\to H^{R-1}\). No projection enters the field. The constant \(C_{R,{K_{\rm en}}}\) is used only for differentiation and may grow with \({K_{\rm en}}\).

\emph{Estimates uniform in \({K_{\rm en}}\).}
Cauchy--Schwarz bounds the polarized quadratic energy by the product
of the two \(H^R\) norms, since \(0\le\varphi\le1\).
For \(3\le c\le N+1\), Lemma~\ref{estimates:mixed} with
\(\rho=t_i=t_j=R\) gives \(|E_c|\lesssim\|g\|_R^c\).
For retained terms fix the selected old slot and its support before
ordering by magnitude.

Compute \(X,m\) before expanding any child. By Lemma~\ref{bounds:slots}, if a weak input occupies either highest slot then \(X\le C_\sharp m^2\). Take \(\kappa=2,\ \Delta_R\le2(R-s_0)=2(2D+4)\). For two strong highest slots take \(\kappa=0\). The third slot has room even for the field loss \(P_*\), since by \eqref{energy:choice}
\[
 s_0-b_{N+1}-4(2D+4)-P_*-2=R-(N-1)B_{\rm inc}-10D-P_*-22>0 .
\]

Under \eqref{energy:five}, degree five has either two \(O_{s_0}(\varepsilon^2)\) slots or one \(O_{s_0}(\varepsilon^3)\) slot, and degree six has one \(O_{s_0}(\varepsilon^2)\) slot. All other inputs are \(O_R(\varepsilon)\), giving order seven in both cases. Under \eqref{energy:many} write \(o=S^c\) and keep the original \(g\) in the other \(r-1\) slots. Only the last row below re-expands the old slot.
\[
 \begin{array}{c|c|c}
 \text{Selected slot in degree }r& H^{s_0}\text{\ bound}&
                \text{Order or destination}\\\hline
 \Pi_o\mathcal L v & C\varepsilon^{N-2}&r+N-3\ge N+2\\
 \Pi_o e & C\varepsilon^{M}&r-1+M\ge N+2\\
 \Pi_o P_a,\ r+a-1\ge N+2 & C\varepsilon^a&r+a-1\ge N+2\\
 \Pi_o P_a,\ r+a-1\le N+1 & \text{no exterior gain}& H_{r,a}\text{\ at a later step}
 \end{array}
\]
The first row uses \(s_0+5/4\le s\). In the third apply \eqref{estimates:positive} after taking absolute values since \(s_0+D=s-4\le R\). The fourth cancels in the identity at fixed \({K_{\rm en}}\) by Lemma~\ref{test:promote}. This bounds all of \(T_r\) without any extra exterior smallness of \(P_a(g)\).

\paragraph{The unexpanded vector field tail.}
After combining degrees it remains to bound
\[
 \sum_{c=2}^{N+1}DE_c[\mathcal V_{\ge j}],\ j=N+3-c .
\]
By \eqref{balanced:P} and Lemma~\ref{limits:tails}, separate only transport and the real half-order term. The remaining tail of degree \(j\) and above is \(O(\varepsilon^j)\) in \(H^R\), so a single substitution costs \(O(\varepsilon^{c-1+j})=O(\varepsilon^{N+2})\). The two principal coefficient tails \(b_{\ge j-1},(\lambda-1)_{\ge j-1}\) are both \(O(\varepsilon^{j-1})\) in \(H^R\). Treat each as one new slot, possibly a zero mode. There are \(c+1\) final slots, with \(m=\max(1,\text{third largest magnitude})\). If \(c=2\) and the coefficient slot vanishes, transport and the real half-order term are purely imaginary diagonal multipliers, contributing zero to the quadratic energy. When the largest magnitude satisfies \(X\lesssim m^{P_*}\), assign the first derivative weight to the third slot. If \(X\gg m^{P_*}\), consider a paraproduct from \(k\) to \(k+l\). Since \(|l|\le2|k|/31\), if the coefficient slot \(l\) were high, \(k\) would be the other high slot with \(X=|k|\). Then \(29X/31\le |k+l|\le Mm\), contradicting separation. Thus the coefficient slot is low. For a low carrier input the merged old low magnitude is at most \(2m\), costing at most one factor \(m\). For a high input both endpoint cutoffs equal one. Use separation constant \(C_{c+1}\) here. Since \(c+1\le N+2\le M\), the bound \(X-3Mm\) in the proof of Lemma~\ref{substitutions:inherit} still covers the entire old segment even at the final step or with a zero coefficient slot. Combine endpoints using \eqref{source:endpoints}. Only \(l_c\ge4\) and \(J_c\ge N+11\) are needed, with no further phase division. For coefficient momentum \(l=0\), the factor multiplying \(-i b_l\) reduces to \(-q p(n)\), where \(q\) is the total momentum of the other low slots. This term vanishes for the quadratic energy but must be kept at higher degrees. The old like-sign gain again absorbs growth of the like-sign real half-order term, and the old lattice remainder loses at most one order at each endpoint.

Specifically, choose one of the \(c\) marked state slots for the field and use the coefficient tail as a separate slot numbered \(c+1\). If the chosen input is high, swapping the two high slots with the coefficient and low slots fixed gives another admissible source of equal marked weight. Add the endpoints before ordering frequencies. Other cases need no swap. In every case the combined absolute majorant is \(C X^{2R}m^{b_c+P_*}\) times the absolute inputs. Apply \eqref{estimates:sum} with all inputs strong and \(\Delta_R=0\).

The sum is at most \(C\varepsilon^c\varepsilon^{j-1}\). One may approximate the coefficient tail and state independently by trigonometric polynomials and pass to the limit after pairing by the preceding majorant. Identifying the individual endpoint expressions with the original derivative requires only \(H^{R-1}\) continuity at fixed \({K_{\rm en}}\).

Finally \(\sum DE_c[\mathcal V_1]\) gives \(-G_c+F_c\) for \(c\ge3\). In \eqref{energy:rec} each \(H_c\) occurs negatively and cancels one back-substitution from an earlier \(F_r\). Thus
\[
 \left|\frac{d}{dt}\sum_{c=2}^{N+1}E_c(g)\right|
 \le C\varepsilon^{N+2}
\]
for every \({K_{\rm en}}\). Integrate and discard the higher corrections at both endpoints at cost \(C\varepsilon^3\). The difference between the quadratic increment and the full norm increment is at most
\[
 \|\Pi_{>{K_{\rm en}}}g(t)\|_R^2+\|\Pi_{>{K_{\rm en}}}g(t')\|_R^2 .
\]
This tends to zero for the two fixed states, proving
Proposition~\ref{energy:result}. All constants allow the two ball
radii to be fixed before the time constant.

In fact the corrections themselves converge. Write \(E_{c,K}\) for
degree \(c\) at terminal cutoff \(K\). The recursion is linear in the
quadratic weight, with selection defined by the slots alone.
For \(K'\ge K\) its difference vanishes when \(cX\le K\), since
every intermediate momentum is a subset sum. Otherwise the two largest
magnitudes exceed \(K/[c(c-1)]\) by momentum. Applying
\eqref{estimates:sum} after pairing to the difference gives, for
\(3\le c\le N+1\),
\[
 |E_{c,K'}(g)-E_{c,K}(g)|
 \le C\|g\|_R^{c-2}
      \|\Pi_{>K/[c(c-1)]}g\|_R^2 .
\]
The tail tends to zero uniformly on a compact time interval of the
given strong solution. We have used no differentiated tail bound.

\end{proof}

\keepheading
\section{Polynomial lifespans and resonant blocks}\label{polynomial:sec}

Return to arbitrary \(N\ge5\). We first fix the leading profile
and exclude a small set of amplitudes, common to all allowed
perturbations. Section~\ref{centers:finite} prescribes the amplitude
and adjusts the center. Section~\ref{test:screen} tests a given datum.

\subsection{Fixing the direction and selecting the amplitude}

Fix \(N\ge5\) and take \(M=2N-2\) with \(D,R,s,s_0\) as in Section~\ref{energy:sec}. Put \(s_{\rm in}=R+D+4=s+2D+4\), using \(s=R-D\) throughout the rest of the main text. Let \(S\) be any set of positive squarefree integers and \(o=(\mathbb Z\setminus\{0\})\setminus S\). Write \(v=T_{\rm nf}(w)\), \(I_j=|v_j|^2\). Collect the pure action terms of \(H_2+\sum_{d=4}^M Z_d\) into \(Z^{\rm act}(I)\) and write
\[
 \Omega_j(I)=\partial_{I_j} Z^{\rm act}(I),\ \Omega_j(0)=\sqrt{|j|}.
\]
Recall that \(S_{\rm nf}^{[a]}\) maps normal form variables to \(w\) through degree \(a\). For \(B\ge1\) take physical initial data in graph coordinates
\begin{equation}\label{polynomial:data}
 w(0)=S_{\rm nf}^{[N-3]}(\varepsilon a)+\varepsilon^{N-2} f,\ a=\Pi_S a,\ \|a\|_{s_{\rm in}}+\|f\|_{R+2}\le B .
\end{equation}
Here \(f\) has unrestricted support. The data are computed in \(H^{R+2}\), while the frequency test below uses only an initial segment of \(a\).

\begin{theorem}\label{polynomial:th}
For fixed \(N,R,B\) and cutoffs, there exist constants \(c,C,\varepsilon_0>0\) depending only on these choices such that each pair \(S,a\) admits a measurable set \(\mathcal G_N(a)\subset(0,\varepsilon_0]\) satisfying, for \(0<b\le\varepsilon_0\),
\begin{equation}\label{polynomial:measure}
 \big|(0,b)\setminus\mathcal G_N(a)\big|\le C b^{1+1/(N-3)} .
\end{equation}
For every \(\varepsilon\in\mathcal G_N(a)\) and every admissible \(f\) the classical graph solution determined by \eqref{polynomial:data} satisfies
\begin{equation}\label{polynomial:conclusion}
 |t|\le c\varepsilon^{-N},\ \mathcal N_R(t)\le C\varepsilon,\ \|\Pi_o v(t)\|_s\le C\varepsilon^{N-2}.
\end{equation}
For the dyadic number \(E=2^{-n}\) with \(E/2<\varepsilon\le E\)
the test uses only leading modes \(k\le K=\lceil E^{-2N/s}\rceil\).
Here \(K\) is a data cutoff. The energy cutoff in
Section~\ref{energy:sec} has already been removed.
The test polynomials are fixed on this dyadic interval. They cover
all completions within \eqref{polynomial:data}, although the physical
center uses the full \(a\). For finitely supported \(a\), all sufficiently
small amplitudes qualify with a threshold possibly depending on \(a\).
\end{theorem}

In the weak normal form two exterior slots and any number of leading slots can produce linear coupling. We freeze each connected block once, after removing the leading phases along the solution. In comparing time frequencies in one positive and one negative direction of a block, the quartic shifts from all positive leading modes have the same sign. Thus the gap threshold can tend to zero with the two participating leading amplitudes. We give the matrix argument next.

\subsection{Resonance graph for two exterior slots and frozen matrices}\label{blocks:sec}

For each exterior \(j=\delta u^2 k\), let \(k_j=k=\operatorname{sf}(j)\),
\(u_j=u\). For now take \(k\in S\). We use \(h\) from here on
for an absolute momentum deficit. Define
\[
 \tau_j=\operatorname{sgn}(j-uk),\ h_j=|j-uk|.
\]
The positive mode with \(u=1\) already belongs to \(S\), so \(\tau_j=\delta\) and \(h_j=u(u-\delta)k>0\). Set
\begin{equation}\label{blocks:class}
 V_h=\{j\in o:k_j\in S,\ 1\le u_j\le M,\ h_j=h\},
\ V_h^\pm=\{j\in V_h:\tau_j=\pm1\}.
\end{equation}
Every nonempty block satisfies
\[
 h\ge2,\ \# V_h\le 2M-1,\ \frac{h}{M(M+1)}\le k_j\le\frac h2,\ \frac h2\le |j|\le 2h .
\]
The bounds do not require squarefreeness. Indeed, fixing \(h,\delta,u\) determines \(k=h/[u(u-\delta)]\). Thus \(\#V_h^+\le M-1\) and \(\#V_h^-\le M\). The ratio \(|j|/h=u/(u-\delta)\) lies in \([1/2,2]\) on both branches, so the entire block can use the Sobolev weight \(h^{2s}\).

\begin{lemma}\label{blocks:graph}
Apart from pure action terms, every term of \(Z_d\) with exactly two exterior slots joins distinct modes \(i,j\) in a single \(V_h\). Write the monomial or its conjugate as the exterior factor \(v_i^{-\tau_i}v_j^{\tau_j}\) times a leading factor. The latter must be
\begin{equation}\label{blocks:mon}
 (v_{k_i}^{\tau_i})^{u_i}(v_{k_j}^{-\tau_j})^{u_j}
 \prod_{\nu=1}^{p}|v_{\ell_\nu}|^2,\ \ell_\nu\in S,\ d=2+u_i+u_j+2p .
\end{equation}
Here \(v_j^+=v_j,\ v_j^-=\bar v_j\) and powers outside parentheses are ordinary integer powers. Necessarily \(u_i+u_j\ge3\). Like signatures require \(d\ge5\) and opposite signatures require \(p\ge1\), hence \(d\ge7\).
\end{lemma}
\begin{proof}
Denote the exterior time signs by \(\sigma_i,\sigma_j\). Write the leading multiplicities of \(v_k,\bar v_k\) as \(a_k,b_k\), both zero outside \(S\). By squarefree root independence the phase equation reads
\[
 a_k-b_k+\sigma_i u_i\mathbf1_{k_i=k}
              +\sigma_j u_j\mathbf1_{k_j=k}=0
\]
for each occupied label. Here \(u_i\) is the coefficient of \(\sqrt{k_i}\) in \(\sqrt{|i|}\). The factor at \(i\) still occupies just one slot with incoming momentum \(\sigma_i i\). If an exterior label lies outside \(S\), root balance by label forces its exterior partner to have the same label and magnitude with opposite time sign. The leading slots already pair off, so momentum forces identical exterior modes. Now suppose both labels lie in \(S\). Subtracting the root balance for each label multiplied by that label from the momentum sum gives
\[
 \sigma_i(i-u_i k_i)+\sigma_j(j-u_j k_j)=0.
\]
Thus \(h_i=h_j\). Conjugate to take \(\sigma_i=-\tau_i,\ \sigma_j=\tau_j\).
At a common label with opposite time signs the signed deficits must
agree. For integer multipliers the two ranges of
\(u\mapsto\delta u^2-u\) are disjoint and the map is injective on each
branch. This gives only \(i=j\) and a product of actions. In every other
case root balance requires \(u_i+u_j\) leading slots with the signs in
\eqref{blocks:mon}, whether the labels are distinct or the two time
signs agree at the same label. All further leading factors pair off.
In particular \(u_i,u_j\le M\), as required for membership in \(V_h\).

If \(u_i=u_j=1\), both modes are negative and \(h=2k_i=2k_j\),
again giving \(i=j\). For opposite signatures take \(i>0,\ j<0\).
The two exterior factors are \(\bar v_i\bar v_j\) and both leading
powers are positive. The numbers of positive and negative incoming
momenta are \(1+u_i+u_j+p\) and \(1+p\), respectively.
Lemma~\ref{normal:oneside} forces \(p\ge1\).
\end{proof}

\paragraph{Signs and coupling sizes after rotation.}
Assign each leading mode a real phase \(\theta_k(t)\) and write
\[
 A_k=e^{i\theta_k}v_k,\ y_j=(e^{iu_j\theta_{k_j}}v_j)^{\tau_j},\ J_h=\operatorname{diag}(\tau_j)_{j\in V_h}.
\]
Use the Euclidean norm on block vectors and its operator norm on matrices, and write \(B^*\) for the adjoint of a matrix \(B\). The two leading powers in \eqref{blocks:mon} exactly cancel the phases of the exterior factors. Thus all off-diagonal terms with two exterior slots combine into \(\sum_h Y_h^* B_h(A)Y_h\) with \(Y_h=(y_j)_{j\in V_h}\) and \(B_h=B_h^*\) of zero diagonal. Specifically, \(B_{ij}\) is the coefficient of \(\bar y_i y_j\). Reality determines the reverse entry. In \(i\dot Y_h\) these terms, the pure action terms and phase differentiation together give
\begin{equation}\label{blocks:rotate}
 J_h\big(\operatorname{diag}(\Omega_j(I)-u_j\dot\theta_{k_j})+B_h(A)\big)Y_h,
\ I_j=|v_j|^2 .
\end{equation}
Here \(i\) in the differential equation denotes the imaginary unit. For \(\tau_j=-1\) conjugation reverses the sign in Hamilton's equation, so \(J_h\) multiplies on the left. Formula \eqref{blocks:rotate} lists only these contributions. Terms with at least three exterior slots and errors in the weak equation remain.

Let the frozen center \(a^*\) be \(a\) or any truncation to leading modes. Set
\[
 x_i=|a^*_{k_i}|,\ B_h^0=B_h(\varepsilon a^*),\ I^0=\varepsilon^2 |a^*|^2,\ d_j^0=\Omega_j(I^0)-u_j\Omega_{k_j}(I^0).
\]
Entrywise,
\begin{equation}\label{blocks:Bsize}
 |B_{ij}^0|\le C h^{D-s_{\rm in}}x_i x_j
 \begin{cases}
 \varepsilon^3,&\tau_i=\tau_j,\\
 \varepsilon^5,&\tau_i\ne\tau_j .
 \end{cases}
\end{equation}
Fix \(u_i,u_j,p\) in \eqref{blocks:mon}. Order the neutral pairs by position, with repetitions allowed. There are at most \(d!\) slot permutations, independently of the size of \(S\). Extract one occurrence of \(x_i\) and one of \(x_j\), counting slots by position even if \(k_i=k_j\). Of the remaining \(u_i+u_j-2\ge1\) prescribed factors, one is bounded by \([M(M+1)]^{s_{\rm in}}B h^{-s_{\rm in}}\) by \eqref{blocks:class}. The coefficient is bounded by \(C h^D\prod_\nu\ell_\nu^D\). Summing all neutral pairs gives at most
\[
 C\varepsilon^{d-2} h^{D-s_{\rm in}} x_i x_j B^{u_i+u_j-2}
 \left(\sum_{\ell\in S}\ell^D|a^*_\ell|^2\right)^p .
\]
The sum of the nonnegative majorant over \(S^p\) factors by Tonelli, including tuples that repeat either prescribed label. Use the empty product for \(p=0\). The sum in parentheses is at most \(B^2\) since \(D\le 2s_{\rm in}\), and the minimum degrees in Lemma~\ref{blocks:graph} give the two powers of \(\varepsilon\).

\paragraph{Columns of the quartic frequency shift.}
Fix \(i=u^2 k\in V_h^+\) and \(j=-v^2 r\in V_h^-\). Then
\[
 h=u(u-1)k=v(v+1)r,\ i-|j|=uk+vr>0 .
\]
For \(\ell\in S\) write \(m(x)=\min(x,\ell)\). Directly from \eqref{normal:B},
\begin{equation}\label{blocks:col}
\begin{aligned}
 &\frac{\pi}{\ell}
 \big(\mathsf B_{i\ell}+\mathsf B_{j\ell}
           -u\mathsf B_{k\ell}-v\mathsf B_{r\ell}\big)\\
 &=h\big(m(i)-m(|j|)\big)
       +uk\big(m(i)-m(k)\big)+vr\big(m(|j|)-m(r)\big)
\\
 &\ +\tfrac12\ell^2
             \big(u\mathbf1_{\ell=k}+v\mathbf1_{\ell=r}\big).
\end{aligned}
\end{equation}
Here \(\ell\in S\) is essential. Since \(u\ge2\), \(i=u^2k\) is not squarefree, so \(i\ne\ell\). For an arbitrary positive column one would also subtract \(\ell^2\mathbf1_{\ell=i}/2\) on the right. The first three differences are nonnegative. The last term is strictly positive at both leading labels, and both contributions count even for coincident labels. Let \(\Delta_{ij}(\rho)\) be the polynomial obtained in \(d_i^0+d_j^0\) by replacing \(\varepsilon^2\) with \(\rho\). Since the pure action degree is at most \(N-1\) and \(\Omega_i(0)=u\Omega_k(0),\ \Omega_j(0)=v\Omega_r(0)\), only the constant coefficient is forced to vanish by the square-root identities. The quartic action shift supplies the linear coefficient. Thus
\begin{equation}\label{blocks:slope}
 \Delta_{ij}(\rho)=\rho\,p_{ij}(\rho),\ \deg p_{ij}\le N-3,\ p_{ij}(0)\ge \frac{u k^3 x_i^2+v r^3 x_j^2}{2\pi}
             \ge c_M h^3(x_i^2+x_j^2).
\end{equation}

Formula \eqref{blocks:slope} gives only the linear coefficient at \(\rho=0\). When \(x_i^2+x_j^2\) can be arbitrarily small, the leading term need not dominate the higher terms uniformly over all pairs. The freezing lemma below assumes \eqref{blocks:gap} directly. At fixed amplitude we use \eqref{centers:gap} for two small endpoints when adjusting the center, and \eqref{test:gap} to test prescribed initial data. Each gap is matched to the matrix weight used in its proof.
\begin{lemma}\label{blocks:metric}
Take \(K_0\) sufficiently large depending only on the fixed parameters and ball radius. In each block require for every \(i\in V_h^+,j\in V_h^-\) with \(x_i x_j>0\) that
\begin{equation}\label{blocks:gap}
 |d_i^0+d_j^0|\ge K_0\varepsilon^3 h^{-2N-4}(x_i^2+x_j^2).
\end{equation}
Set
\[
 L_h^0=J_h\big(\operatorname{diag}(d_j^0)+B_h^0\big).
\]
Then for uniformly small \(\varepsilon\) there are time-independent Hermitian matrices \(P_h\) such that
\begin{equation}\label{blocks:P}
 (L_h^0)^*P_h=P_hL_h^0,\ \tfrac35 I\le P_h\le\tfrac53 I,\ \|P_h-I\|\le C\varepsilon^2h^{D+2N+4-s_{\rm in}}.
\end{equation}
Here \(I\) denotes the identity. Use the identity on untested rows and columns of zero amplitude. No gaps between frequencies of like signature are required. Condition \eqref{blocks:gap} is a hypothesis here. Section~\ref{polynomial:amp} estimates the set on which it fails.
\end{lemma}
\begin{proof}
Order positive coordinates before negative ones, suppress block indices and write
\[
 L^0=\begin{pmatrix}D_++B_+&G\\-G^*&-D_--B_-\end{pmatrix},
\ D_\pm=\operatorname{diag}_{V_h^\pm}(d_j^0).
\]
Both \(B_\pm\) are Hermitian. By \eqref{blocks:Bsize} the rows and columns with \(x_i=0\) contain only real diagonal entries. Split off these coordinates as a direct summand. With only one remaining signature the matrix is already self-adjoint. Otherwise seek a matrix \(T\) from the positive to the negative subspace whose graph \(\{(z,Tz)\}\) is invariant under \(L^0\). Substitution gives precisely
\begin{equation}\label{blocks:ric}
 (d_j^0+d_i^0)T_{ji}=
 -\big(G^*+B_-T+TB_++TGT\big)_{ji},
\ j\in V_h^-,\ i\in V_h^+ .
\end{equation}
Use the weight
\[
 w_{ji}=\frac{x_j x_i}{x_j^2+x_i^2},\ \|T\|_w=\max_{ji}\frac{|T_{ji}|}{w_{ji}} .
\]
If \(\|T\|_w\le1\), then \(|T_{j\ell}|x_\ell\le x_j x_\ell^2/(x_j^2+x_\ell^2)\le x_j\). Each signature occurs at most \(M\) times, so \(\sum_\ell |T_{j\ell}|x_\ell\le M x_j\) and likewise \(\sum_\ell x_\ell|T_{\ell i}|\le M x_i\). Thus each product on the right of \eqref{blocks:ric} retains a factor \(x_jx_i\). For example \(TGT\) is bounded by the product of these two sums times \(C\varepsilon^5 h^{D-s_{\rm in}}\). For differences insert \(T-\widetilde T\) one factor at a time to get the same bound times \(C\|T-\widetilde T\|_w\).

Divide the right-hand side entrywise by the frequency sum on the left, denoting the resulting map by \(\mathcal F\). By \eqref{blocks:gap} and \eqref{blocks:Bsize}, on the indicated unit ball
\[
 \|\mathcal F(0)\|_w\le C K_0^{-1}\varepsilon^2 h^{D+2N+4-s_{\rm in}},
\ \operatorname{Lip}_w(\mathcal F)
        \le C K_0^{-1} h^{D+2N+4-s_{\rm in}}.
\]
In detail, if \(C_B\) is the common entry bound in \eqref{blocks:Bsize} after extracting the displayed factors, the constant in the first estimate is \(C_B\). In the second one may take \(C_B(2M+2M^2\varepsilon^2)\). Each linear product has one sum of length at most \(M\), and the quadratic difference has two products, each with two sums and the extra \(\varepsilon^2\) from \(G\). Since \(s_{\rm in}>D+2N+4\) and \(h\ge1\), fix \(K_0>4C_B(1+2M+2M^2)\) for \(\varepsilon\le1\). Both bounds are then below \(1/4\), independently of the smallest nonzero amplitude and the number of blocks. The contraction mapping theorem gives a solution with \(\|T\|_w\le(4/3)\|\mathcal F(0)\|_w\). Thus \(\|T\|\le C_M\|T\|_w\le C\varepsilon^2h^{D+2N+4-s_{\rm in}}\) by the block size and \(w_{ji}\le1/2\).

We allow a residual in \eqref{blocks:ric}. For any \(T\) with \(\theta=\|T\|\le1/4\) put

\[
 H=\begin{pmatrix}0&T^*\\ T&0\end{pmatrix},\ U=I+H,\ P=(I-H)U^{-1}.
\]
Since \(H=H^*\), the eigenvalues of \(P\) lie between \((1-\theta)/(1+\theta)\) and its reciprocal, and \(P-I=-2HU^{-1}\). To see the cancellation, use \(J=J_h\) on this block. Then \(J L^0\) is Hermitian and \(JUJ=I-H\). The lower left block of \(U J L^0 U\) is the negative of
\[
 \mathcal R_h(T)=-G^*-(D_-+B_-)T-T(D_++B_+)-TGT .
\]
Consequently
\[
 U\big((L^0)^*P-PL^0\big)U=[U J L^0 U,J]
 =2\begin{pmatrix}0&\mathcal R_h(T)^*\\-\mathcal R_h(T)&0\end{pmatrix}.
\]
The defect has norm at most \(2(1-\theta)^{-2}\|\mathcal R_h(T)\|\). At the fixed point \eqref{blocks:ric} the residual vanishes, and \(\theta\le1/4\) uniformly for small amplitudes. Restoring the identity on the zero-amplitude coordinates gives \eqref{blocks:P}.
\end{proof}

Take \(T_h=0\) on single-signature blocks. Once \(K_0\) is fixed,
the Euclidean bound following \eqref{blocks:ric} gives
\(\theta=\sup_h\|T_h\|\le1/4\) for small amplitudes. Put
\(C_\theta=(1+\theta)/(1-\theta)\le5/3\). Summing the preceding
inequalities over complete blocks gives
\[
 C_\theta^{-1}\sum_h h^{2s}\|Y_h\|_2^2
 \le\sum_h h^{2s}Y_h^*P_h Y_h
 \le C_\theta\sum_h h^{2s}\|Y_h\|_2^2 .
\]
The direct sum of \(\exp(-itL_h^0)\) preserves the middle form.
Its norm on this weighted space is at most \(C_\theta\), uniformly
in \(t\). Strong continuity follows by density of vectors supported
on finitely many complete blocks.

\subsection{Freezing errors from the resonant equation}\label{polynomial:actual}

Take \(a^*=\Pi_{\le K} a\), setting unobserved leading modes to zero for freezing.

No block gap hypothesis enters the proof through \eqref{polynomial:diff}. We need only the following assumptions on the frozen direction and initial data,
\begin{equation}\label{bounds:freeze}
 \|a^*\|_s\lesssim1,\ \|\Pi_S v(0)-\varepsilon a^*\|_{s/2}
       +\|\Pi_o v(0)\|_s\lesssim\varepsilon^{N-2},\ a^*=\Pi_S a^*.
\end{equation}
These assumptions also allow a prescribed initial segment of a direction or \(a^*=a\).

On a closed subinterval \(J\ni0\) of existence assume
\begin{equation}\label{polynomial:boot}
 \|g\|_R\le B_g\varepsilon,\ \|\Pi_o v\|_s\le B_o\varepsilon^{N-2},\ |t|\le\varepsilon^{-N}.
\end{equation}
The first bound and Theorem~\ref{normal:main} give \(\|v\|_s\lesssim\varepsilon\). By \eqref{normal:pre} we have \(v(0)=\varepsilon a+O_s(\varepsilon^{N-2})\). Thus \eqref{polynomial:data} satisfies \eqref{bounds:freeze}. Indeed, only the following lower norm of the leading modes is needed,
\[
 \varepsilon\|\Pi_{>K}a\|_{s/2}
 \le B\varepsilon K^{-s/2}\le B\varepsilon E^N
 \le 2^N B\varepsilon^{N+1}.
\]
If an endpoint's leading label is unobserved, \(x_i=0\) and \eqref{blocks:Bsize} leaves only a real diagonal entry at that vertex in the frozen matrix. The actual equation retains these coordinates, with off-diagonal changes controlled by \eqref{polynomial:diff}. For other initial data one can check \eqref{bounds:freeze} directly.

For \(k\in S\) put
\[
 I_j=|v_j|^2,\ \theta_k(t)=\int_0^t\Omega_k(I(t'))\,dt',\ A_k=e^{i\theta_k}v_k .
\]
Integrate the phases as real functions. They are defined even where \(v_k=0\).

\begin{lemma}\label{polynomial:out}

Under \eqref{bounds:freeze} and \eqref{polynomial:boot},
\begin{equation}\label{polynomial:action}
\|\dot A\|_{s/2}\lesssim\varepsilon^{2N-2},\ \|A-\varepsilon a^*\|_{s/2}\lesssim\varepsilon^{N-2},\ \sum_j |j|^D\big|I_j-\varepsilon^2 |a^*_j|^2\big|\lesssim\varepsilon^{N-1}.
\end{equation}

In the exterior equation separate the pure action phase and all linear couplings with exactly two exterior slots. The remaining terms can be written as
\[
 -i\Psi_j(t)v_j+r_j(t),\ \Psi_j\in\mathbb R,\ |\Psi_j|\lesssim |j|^D\varepsilon^{2N-3},
\ \|r\|_s\lesssim\varepsilon^{2N-2}.
\]
Only \(r\) is estimated in \(H^s\). We keep the real \(\Psi_j\)
in the diagonal until we pair the equation with the energy on each block.
\end{lemma}
\begin{proof}
Root balance excludes a single exterior slot and forces terms
without exterior slots to be pure actions. Differentiating a
nonaction term at a leading mode leaves at least two exterior
inputs, with \(d\ge5\). In \(H^{s-D}\), \eqref{normal:tame}
gives \(\varepsilon^{d-1+2(N-3)}\le\varepsilon^{2N-2}\), the
order of the weak remainder since \(M=2N-2\). The rotation cancels
the action terms in each coordinate. The unrotated right-hand side
after this cancellation has compact range in \(H^{s/2}\) on the
closed interval. The rotated tails are therefore uniformly small
by isometry. The finite-coordinate integrals converge uniformly
and their derivatives do too, since each phase is continuous.
This proves the first bound without dividing by a leading amplitude.

Integrating on this closed interval and using \eqref{bounds:freeze} gives \(\|A-\varepsilon a^*\|_{s/2}\lesssim\varepsilon^{N-2}\). Taking differences of squares mode by mode and applying Cauchy--Schwarz with \(\|\Pi_o v\|_s^2\lesssim\varepsilon^{2N-4}\) proves \eqref{polynomial:action}.

For exterior output \(j\) consider the real Hamiltonian terms with at least three exterior slots. In each monomial collect all conjugate pairs at each mode as \(I_i^{m_i}\), leaving one time sign per remaining mode. If \(\partial_{\bar v_j}\) hits \(I_j^{m_j}\), combining conjugate terms gives a real scalar times \(v_j\). Removing the pair leaves an exact resonance with at least one and hence at least two exterior slots and total degree at least three. Bound the kernel by \(C|j|^D\prod_{i\ {\rm remaining}}|j_i|^D\). Taking \(\ell^1_D\) norms in all remaining slots yields \(C |j|^D\varepsilon^{d-2+2(N-3)}\), as required for \(\Psi_j\).

If the derivative hits an unpaired \(\bar v_j\), at least two exterior inputs remain. We need an \(H^s\) estimate. Include the output in the original resonant tuple and again denote the largest and third largest magnitudes by \(X,m\). For \(X\le C_M m^2\) assign \(|j|^s\) to a largest input of magnitude at least \(X/(M-1)\). Assign the kernel weight \(X^D\) to another input of magnitude at least \(m\), costing at most \(2D\) extra derivatives there.

For \(X>C_M m^2\) use Lemma~\ref{bounds:slots}. If the output is high, the original tuple contains its conjugate pair. Since all remaining magnitudes are strictly smaller, the derivative must hit that action, already treated. Otherwise \(|j|^s X^D\le m^s X^D\lesssim X^s\) and one largest input absorbs the full weight. More explicitly, let \(R_d^{\rm u}\) denote the \((d-1)\)-linear form from such unpaired derivatives. Project each input onto the leading or the exterior modes as prescribed, writing \(f_\alpha\) for the result. In either region
\[
 \|R_d^{\rm u}(f_1,\ldots,f_{d-1})\|_s
 \le C \sum_{a\ne b}\|f_a\|_s
 \big\||k|^{2D}f_b(k)\big\|_{\ell^1_k}
 \prod_{\alpha\notin\{a,b\}}\|f_\alpha\|_{\ell^1}.
\]
Choose \(a\) at a largest input and \(b\) at the second input identified above (any other input in the second region). After distributing the weights, take absolute values and drop the resonance and ordering restrictions, retaining the momentum convolution. Reflect the conjugate inputs and apply Young's inequality. Since \(s>2D+1\), the product of the input \(H^s\) norms bounds the result up to a fixed constant. Both exterior factors are thus preserved, giving \(C\varepsilon^{d-1+2(N-3)}\). Adding the weak remainder gives \(r\in C H^s\).

There is a quantitative tail estimate as well. Put \(\delta_v=D-2-U\), with \(U\) from \eqref{normal:loss}. By \eqref{normal:eq},
\(\|v\|_{s+\delta_v}\lesssim\varepsilon\) and \(\delta_v>1\). Thus interpolation under \eqref{polynomial:boot} gives
\[
 \|\Pi_o v\|_{s+1}
 \lesssim \varepsilon^{N-2-(N-3)/\delta_v}.
\]
In the estimate for \(R_d^{\rm u}\) just proved, increase the output index and the index on slot \(a\) by one. This costs at most \(M-1\) in the constant since \(|j|\le(M-1)|k_a|\). Only this slot can lose the indicated fraction of an amplitude power. The weak equation defect is \(O(\varepsilon^M)\) even in \(H^{R-2-2U}\) by \eqref{bracket:cost}, and \(R-2-2U\ge s+1\). Consequently
\[
  \|\Pi_{>H}r\|_s
    \lesssim H^{-1}\varepsilon^{2N-2-(N-3)/\delta_v}
\ (H\ge1).
\]
This estimate applies after separating the real phase \(\Psi_j\). We retain the full power of \(\varepsilon\) in the \(H^s\) estimate for the time integration.
\end{proof}

\paragraph{Returning the errors to the blocks.}
Use the rotated coordinates \(y_j\) and columns \(Y_h\) of
\eqref{blocks:rotate}. Root balance cancels the leading phases,
and conjugation on the negative branch reverses the sign of \(i\).
In the notation of Lemma~\ref{polynomial:out},
\begin{equation}\label{polynomial:matrix}
 i\dot Y_h=J_h\big(\operatorname{diag}(d_j(t)+\Psi_j)+B_h(A(t))\big)Y_h+r_h',
\ d_j(t)=\Omega_j(I)-u_j\Omega_{k_j}(I),
\end{equation}
where \(r_h'\) differs from the remainder only by phases, time signs and constants of modulus one. Exterior slots outside all blocks retain only a real diagonal phase and \(r_j\). Let \(d_j^0\) and \(B_h^0\) be the values frozen at \(\varepsilon a^*\). Then
\begin{equation}\label{polynomial:diff}
 \sup_{j\in V_h}|d_j(t)+\Psi_j-d_j^0|
     \lesssim h^D\varepsilon^{N-1},\ \|B_h(A(t))-B_h^0\|\lesssim\varepsilon^N h^{D-s/2}.
\end{equation}
For the first estimate apply the action bound in \eqref{polynomial:action} to the action factors one at a time. The kernel costs at most \(D\) powers of the external frequency and \(D\) of each action. For the second, fix \(u_i,u_j,p\) in \eqref{blocks:mon} and put \(q=u_i+u_j\ge3\). Write
\[
 b_k^*=\varepsilon a_k^*,\ \varkappa_*=\varepsilon^{N-3},\ Z_k=|A_k|+|b_k^*|+(\varkappa_*)^{-1}|A_k-b_k^*| .
\]
By the amplitude bound in \eqref{polynomial:action} and the initial bounds, \(\sum_{k\in S} k^s Z_k^2\lesssim\varepsilon^2\). Each prescribed factor is bounded by \(Z_k\) and changes by at most \(\varkappa_* Z_k\). A neutral pair is bounded by \(Z_k^2\) and changes by at most \(2\varkappa_* Z_k^2\). Telescope by position, even when several positions carry the same label. Using the coefficient bound from \eqref{blocks:Bsize} before summing the neutral pairs, the sum of absolute differences for this type is bounded by
\[
 C h^D(q+2p)\varkappa_*\,Z_{k_i}^{u_i} Z_{k_j}^{u_j}
       \Big(\sum_{\ell\in S}\ell^D Z_\ell^2\Big)^p
 \lesssim h^{D-s/2}\varepsilon^{N-3+q+2p}.
\]
Indeed one prescribed factor supplies \(h^{-s/2}\) by \eqref{blocks:class}, and \(D\le s\). The remaining exponent is at least \(N\), and at least \(N+2\) if there is a neutral pair. Both the number of types and the block dimension are bounded in terms of \(M\). This proves \eqref{polynomial:diff} uniformly in the leading support, including zero amplitudes.

\subsection{A time-independent positive definite form}\label{polynomial:fixed}

Use the gap \eqref{blocks:gap} here to obtain \eqref{blocks:P}. In constructing other positive definite forms, Sections~\ref{centers:finite} and~\ref{test:screen} use only the gap-independent error estimates just proved and verify the equivalence and commutator bounds below separately.

Index the blocks by \(\mathfrak b\) and denote the deficit by
\(h(\mathfrak b)\). Here \(h\) identifies the block uniquely.
In Section~\ref{test:screen} several blocks may have the same deficit.
Keep the original weight on the exterior modes \(o_0\) outside all blocks. Set
\[
 \mathcal Q(t)=\sum_{\mathfrak b}h(\mathfrak b)^{2s}Y_{\mathfrak b}^*P_{\mathfrak b}Y_{\mathfrak b}
       +\sum_{j\in o_0}|j|^{2s}|v_j|^2 .
\]
On a single block we write \(P_h,Y_h\) for the form and the state. Since \(|j|\asymp_M h\), uniform constants \(c_s,C_s>0\) give \(c_s\|\Pi_o v\|_s^2\le\mathcal Q\le C_s\|\Pi_o v\|_s^2\). The frozen part contributes exactly zero to the time derivative. The variation \(D_h'(t)=\operatorname{diag}(d_j(t)+\Psi_j-d_j^0)\) is real diagonal, with the prime indicating a difference here. Since \(J_hD_h'\) is self-adjoint, it suffices to estimate the commutator
\[
 \|[P_h,J_hD_h']\|
 \le 2\|P_h-\mathrm{Id}\|\|D_h'\|\lesssim\varepsilon^N .
\]
The factor \(h^D\) in \eqref{polynomial:diff} is harmless since
\[
 \|P_h-I\|h^D\varepsilon^{N-1}\le
 C\varepsilon^{N+1}h^{2D+2N+4-s_{\rm in}}\le C\varepsilon^{N+1},
\]
where \(2D+2N+4-s_{\rm in}=2N-s<0\). For any finite collection of
complete blocks with \(h>H\ge1\), the two matrix errors contribute
to the energy derivative at most
\[
 C\big(\varepsilon^{N+1}H^{2N-s}+\varepsilon^N H^{D-s/2}\big)
          \sum_{\mathfrak b:\,h(\mathfrak b)>H} h(\mathfrak b)^{2s}\|Y_{\mathfrak b}\|_2^2 .
\]
Both exponents are negative. This bound is uniform in the collection and uses no summability of the diagonal frequencies. For the forcing we use Cauchy--Schwarz on the entire sum. Thus for any two endpoints,
\begin{equation}\label{polynomial:q}
 |\mathcal Q(t)-\mathcal Q(t')|
 \lesssim |t-t'|\,\big(\varepsilon^N\varepsilon^{2N-4}
                       +\varepsilon^{2N-2}\varepsilon^{N-2}\big)
 \lesssim |t-t'|\varepsilon^{3N-4}.
\end{equation}
Indeed, take a finite union \(F\) of complete blocks and independent
modes. Cancellation requires the entire block. Each coordinate is
\(C^1\), and the absolute convolution estimates give \(r\in C H^s\)
and continuity of each \(\Psi_j\). Using
\(\sum_{\mathfrak b}h(\mathfrak b)^{2s}\|r'_{\mathfrak b}\|_2^2
\lesssim\|r\|_s^2\) in the partial energy gives
\[
 |\dot{\mathcal Q}_F|
 \le C\varepsilon^N\|\Pi_o v\|_s^2+C\|\Pi_o v\|_s\|r\|_s .
\]
Integrate this bound, uniform in \(F\), then exhaust \(o\) by
such sets. At both endpoints the sums increase to finite limits by
norm equivalence. This proves \eqref{polynomial:q} without summing
the unbounded diagonal terms.

To estimate the truncation error, recall \(\delta_v=D-2-U\) and let \(F_H\) contain the full blocks with \(h\le H\) and the independent modes with \(|j|\le H\). Write \(V_H=\|\Pi_{>H/3}\Pi_o v\|_s\). For \(H'>H\ge2\), every mode in \(F_{H'}\setminus F_H\) has magnitude greater than \(H/3\). This threshold also covers the half-integer blocks of Section~\ref{test:screen}. Cancellation on the difference gives
\[
|\mathcal Q_{F_{H'}}-\mathcal Q_{F_H}|\lesssim V_H^2,\ |\dot{\mathcal Q}_{F_{H'}}-\dot{\mathcal Q}_{F_H}|\lesssim \varepsilon^N V_H^2+V_H\|r\|_s
   \lesssim \varepsilon^{2N-1}H^{-\delta_v}.
\]
Indeed \(V_H\lesssim\min(\varepsilon^{N-2},\varepsilon H^{-\delta_v})\) by the extra regularity in \eqref{normal:eq}. Use the first bound on one copy of \(V_H\) in the quadratic term and the second on the other. This also proves convergence in \(C^1(J)\). The rate uses the gap between the two Sobolev indices for \(v\). The top norm of \(g\) has no such gap, and its limit in Section~\ref{energy:sum} was taken after integration.

\begin{proposition}\label{substitutions:joint}
Assume the local hypotheses of Theorem~\ref{balanced:main} and the initial estimates \(\|g(0)\|_R\le C_B\varepsilon,\ \|\Pi_o v(0)\|_s\le C_B\varepsilon^{N-2}\). On every closed subinterval of existence satisfying \eqref{polynomial:boot} suppose the following hold.
\begin{enumerate}
\item The strong energy satisfies the increment bound of Proposition~\ref{energy:result}.
\item Use the block equations and time-independent positive definite form above. The disjoint blocks have uniformly bounded size and \(|j|\asymp_M h\). Assume the frozen matrix satisfies \(\|(L_h^0)^*P_h-P_hL_h^0\|\lesssim\varepsilon^N\) uniformly in \(h\). Off the blocks the homogeneous part rotates at real frequencies. We have \(c_s\|\Pi_o v\|_s^2\le\mathcal Q\le C_s\|\Pi_o v\|_s^2\) with \(c_s,C_s\) independent of the radii of the bootstrap balls. Uniformly over all blocks,
\[
  \|P_h\|\lesssim1,\ \|[P_h,J_hD_h']\|+\|B_h(A(t))-B_h^0\|\lesssim\varepsilon^N,\ \|r(t)\|_s\lesssim\varepsilon^{2N-2}.
\]
\end{enumerate}
Assume each coordinate is differentiable with continuous right-hand side and the increment and error estimates are uniform on such intervals once the bootstrap bounds are fixed. Then the two-sided lifespan and estimates \eqref{polynomial:conclusion} hold.
\end{proposition}
\begin{proof}
Apply the complete-block argument for \eqref{polynomial:q}. Before weighting, a frozen defect costs at most
\(\|(L_h^0)^*P_h-P_h L_h^0\|\|Y_h\|_2^2\).
The commutator and off-diagonal errors cost
\(C\varepsilon^N\|Y_h\|_2^2\), and the summed forcing costs
\(C\|\Pi_o v\|_s\|r\|_s\). Initially
\(\mathcal Q(0)\le C_s C_B^2\varepsilon^{2N-4}\).

Take \(B_g>4 C_B,\ B_o>4(1+\sqrt{C_s/c_s})C_B\). The constants \(c_s,C_s\) from uniform equivalence of the frozen form can be chosen before fixing either bootstrap radius. Consider only closed intervals where \eqref{polynomial:boot} holds. With both balls fixed, let \(C_g,C_o\ge1\) denote the constants in Proposition~\ref{energy:result} and \eqref{polynomial:q}, respectively. They may depend on both balls but are uniform over all admissible closed subintervals of \(|t|\le\varepsilon^{-N}\). Thus for \(|t|\le c\varepsilon^{-N}\) and \(0<c\le1\),
\[
 \frac{\|g(t)\|_R^2}{\varepsilon^2}\le C_B^2+C_g(\varepsilon+c),\ \frac{\|\Pi_o v(t)\|_s^2}{\varepsilon^{2N-4}}
       \le c_s^{-1}(C_s C_B^2+C_o c).
\]
Write \(d_g=B_g^2/4-C_B^2>0,\ d_o=c_s B_o^2/4-C_s C_B^2>0\). Now fix
\[
 c=\min\{1,d_g/(4C_g),d_o/(2C_o)\},\ 0<\varepsilon_0\le\min\{1,d_g/(4C_g)\},
\]
and impose all preceding smallness requirements on the amplitude threshold. Both right-hand sides are then strictly below \(B_g^2/4,B_o^2/4\), respectively. In particular the time-dependent increment of the strong energy may have the same order as the initial energy. It suffices to control its coefficient. Enlarging the balls after fixing \(C_g,C_o\) would require recomputing the constants.

Starting at time zero, consider the maximal interval in each time direction on which the bootstrap bounds hold. Strict improvement excludes a first hitting time inside the existence interval. If local existence ends sooner, restart sufficiently near the endpoint from within, using the uniform lifespan in Theorem~\ref{balanced:main}. Uniqueness on the overlap preserves the original starting time, frozen matrices and bootstrap bounds. This proves \eqref{polynomial:conclusion}.

\end{proof}

\begin{proof}[Continuation in Theorem~\ref{polynomial:th}]
Fix \(a^*=\Pi_{\le K}a\) passing \eqref{blocks:gap}.
The initial bounds follow from \eqref{normal:pre} and
Theorem~\ref{balanced:main} with a common \(C_B\). The tail
estimate preceding Lemma~\ref{polynomial:out} gives \eqref{bounds:freeze}
even on the unobserved leading modes. Throughout \eqref{polynomial:boot}
use Proposition~\ref{energy:result} with \eqref{energy:many} and
Lemma~\ref{polynomial:out} for the forcing in \eqref{polynomial:matrix}.
Lemma~\ref{blocks:metric} gives zero frozen defect, uniform comparison
constants and the decay used above for the diagonal commutator.
Estimate \eqref{polynomial:diff} includes variations even at entries
where a frozen amplitude vanishes. Proposition~\ref{substitutions:joint}
now gives \eqref{polynomial:conclusion} uniformly in the number of blocks.
\end{proof}
\subsection{Size of the good amplitude set and order of quantifiers}\label{polynomial:amp}
\begin{proof}[Measure estimate in Theorem~\ref{polynomial:th}]
On \(E/2<\varepsilon\le E\) fix \(a^*\). Only \(x_ix_j>0\) requires
testing in \eqref{blocks:gap}, hence \(h\le M(M+1)K\).
The tests are measurable since they involve finitely many polynomials
in \(\varepsilon^2\) with coefficients determined by \(|a_k^*|^2\).
In Section~\ref{normal:identity} the internal modes remain unrestricted.

For a fixed tested pair let \(p=p_{ij}\) and \(m=N-3\). By \eqref{blocks:slope} failure implies
\[
 \frac{|p(\varepsilon^2)|}{p(0)}
 < C_M K_0 E h^{-2N-7}=:\eta_h .
\]
Take \(E\) so small that \(\delta=\eta_h^{1/m}<1/2\) for every
\(h\). A constant polynomial passes. Otherwise factor
\(p(z)/p(0)=\prod_\lambda(1-z/\lambda)\), counting multiplicity.
Since \(\deg p\le m\), some root satisfies
\(|1-\varepsilon^2/\lambda|<\delta\). Thus \(|\lambda|\le2E^2\)
and \(|\varepsilon^2-\Re\lambda|<2E^2\delta\).
As \(2\varepsilon\ge E\), the excluded length per pair is at most
\(4mE\delta\). Summing over at most \(4M^2\) pairs per \(h\) gives
\[
 C E^{1+1/m}\sum_{h\ge1}h^{-(2N+7)/m}\le C' E^{1+1/m}.
\]
Here \((2N+7)/m>2\), and the bound is independent of the
smallest nonzero leading amplitude. Summing dyadically from the
interval containing \(b\) gives \eqref{polynomial:measure}. For
finite support, eventually \(a^*=a\) and only finitely many fixed
polynomials with \(p(0)>0\) occur, so all sufficiently small amplitudes pass.
\end{proof}

\division{Part IV}{Selection and testing in physical coordinates}

\section{Choosing the center at a prescribed amplitude}\label{centers:finite}

We keep the phases of all nonzero leading modes and adjust only some small magnitudes. The resulting center is independent of both the perturbation of the measured coefficients and the unobserved high-frequency tail.

\subsection{Freedom in the high-frequency initial data}\label{centers:cyl}

Here \(F\) denotes the cutoff for the physical initial data, distinct from the leading mode cutoff \(K\).

Fix integers \(N\ge5\) and \(M=2N-2\). Take any \(\beta>0\) and set
\[
 F=\lceil\varepsilon^{-\beta}\rceil,\ r_p=R+7/4 .
\]
With \(U\) from \eqref{normal:loss} and the general choice \eqref{energy:choice}, choose \(D,R\) in that order, large enough that
\begin{equation}\label{centers:budget}
 \beta(D+7/4-U)>N-3,\ s=R-D,\ 2N/s<\beta .
\end{equation}

\paragraph{An explicit regularity choice.}
Within the general prescription \eqref{energy:choice}, take the least integer \(D\) meeting the normal form loss and the first strict inequality in \eqref{centers:budget}, namely
\[
\begin{aligned}
 &D=\max\left\{D_{\rm nf},\ U+\left\lfloor\frac{N-3}{\beta}-\frac74\right\rfloor+1\right\},\\
 &P_*=2^N,\ B_{\rm inc}=3P_*D,\ R=8(M+1)P_*D .
\end{aligned}
\]
The floor plus one gives \(\beta(D+7/4-U)>N-3\). Since \(U>7/4\), this implies \(\beta D>N-3\). The comparisons following \eqref{energy:choice} give \(s>4N(2D+2N+8)>8ND\), whence \(\beta s>8N(N-3)>2N\). This proves the last condition in \eqref{centers:budget} and the additional requirement of Section~\ref{test:screen}. For example, \(N=5,\ \beta=1/2\) give \(U=360\), so \(D=1568,\ R=3612672\) suffice. This sufficient index reflects the separation exponent \(2^N\) and the accumulated loss in the induction. We make no claim of necessity. To control growth of regularity with \(N\) put \(U_m=(m-2)B_m\). By \eqref{normal:loss} we have \(U_4=22\) and, for \(m\ge5\),
\[
 U_m\le\frac{m-2}{m-3}U_{m-1}+2^{m-1}+m-2
     \le\tfrac32 U_{m-1}+2^{m-1}+m-2 .
\]
Induction using \(m-2\le2^{m-1}\) gives \(U_m\le4\cdot2^m\), whence
\[
 D\le C(2^M+N/\beta),\ R\le C(M+1)2^N(2^M+N/\beta).
\]
We can choose \(t_0\) in Section~\ref{centers:tune} no larger than \(C R/\omega\). These bounds show that finite regularity suffices. They do not estimate the lifespan constants. Outside separation the threshold \(C_c\) enters only multiplicative constants, for instance \(X^D\le C_c^D m^{P_*D}\). The derivative cost is \(P_*D\), with no additional power of \(C_c\) in the definition of \(R\).

Henceforth \(K=\lceil E^{-2N/s}\rceil\), where \(E/2<\varepsilon\le E\) and \(E\) is an integer power of two. For sufficiently small amplitudes \((N-3)K\le F\). As in Section~\ref{polynomial:sec}, \(S\) is any set of positive squarefree integers and \(o=(\mathbb Z\setminus\{0\})\setminus S\). Retain the exterior projection \(\Pi_o\) and normal form maps \(S_{\rm nf},T_{\rm nf}\). For a leading direction \(c=\Pi_Sc\) define the finitely supported center
\[
 C_N(c)=S_{\rm nf}^{[N-3]}(\varepsilon\Pi_{\le K}c).
\]
It is supported on \(|j|\le(N-3)K\) and each coefficient involves only finitely many partial sums. Given \(B\ge1\), consider the following physical initial data around \(C_N(c)\),
\begin{equation}\label{centers:cylinder}
 \|\Pi_{\le F}w(0)-C_N(c)\|_{r_p}\le B\varepsilon^{N-2},\ \|\Pi_{>F}w(0)\|_{r_p}\le B\varepsilon .
\end{equation}
If the tail bound is known in advance, for instance from \(\|w(0)\|_{r_p}\le B\varepsilon\), we need read only the finite initial segment to test the low modes. With only a total norm bound \(B_1\varepsilon\) and \(B_1>B\) we can start with the enlarged common bound \(B_1\) and reselect the constants accordingly. The finite segment alone cannot decide the original tail bound. For a zero center and zero initial segment, a zero tail passes and a single mode at \(F+1\) of norm \((B+B_1)\varepsilon/2\) fails the original test.

\begin{lemma}\label{centers:tail}
If \(c=\Pi_S c\) and \(\|c\|_{s_{\rm in}}\le 2B\), then \eqref{centers:cylinder} implies
\[
 \|g(0)\|_R\le C_B\varepsilon,\ \|v(0)-\varepsilon\Pi_{\le K}c\|_s\le C_B\varepsilon^{N-2}.
\]
Thus the initial ball of Theorem~\ref{polynomial:th} can be replaced by \eqref{centers:cylinder} with the same type of finite test on \(c\). Choose thresholds, uniform constants and amplitude ceiling anew for direction radius \(2B\) and initial bound \(C_B\).

\end{lemma}
\begin{proof}
Put \(d_0=w(0)-C_N(c)\). Then
\[
 \|d_0\|_{r_p}\le 2B\varepsilon,\ \|d_0\|_{s+U}\le B\varepsilon^{N-2}
               +B\varepsilon F^{-(D+7/4-U)}
 \le 2B\varepsilon^{N-2}.
\]
Since \(s_{\rm in}-U\ge R+2>r_p\), the direct polynomial bound gives \(\|C_N(c)\|_{r_p}\le C_B\varepsilon\) uniformly in \(K\). Thus \(\|w(0)\|_{r_p}\le C_B\varepsilon\) and Theorem~\ref{balanced:main} bounds the actual initial strong norm. By \eqref{normal:tame} and the degree exponent \(U\), the polynomial \(T_{\rm nf}\) is Lipschitz from \(H^{s+U}\) to \(H^s\) on bounded balls. To check the center put \(b=\Pi_{\le K}c\) and let \(S_j\) be the homogeneous part of \(S_{\rm nf}\) of degree \(j\). The parameter \(\lambda\) below only marks degree. Write
\[
 W(\lambda)=\sum_{j=1}^{N-3}\lambda^j S_j(b),\ [\lambda^j]T_{\rm nf}(W(\lambda))=
 \begin{cases}
 b,&j=1,\\
 0,&2\le j\le N-3 .
 \end{cases}
\]
Indeed, degree \(j\) uses neither \(S_{j+1}\) nor higher terms, so extract coefficients from the full composition in \eqref{normal:formal}. Since \(s_{\rm in}=R+D+4\ge s+2U\), two applications of \eqref{normal:tame} bound all remaining finitely many coefficients in \(H^s\) by \(C_B\) independently of \(K\). Thus
\[
\begin{aligned}
 &\|v(0)-\varepsilon b\|_s\le \|T_{\rm nf}(C_N(c)+d_0)-T_{\rm nf}(C_N(c))\|_s
\\
 &\ \ {}+\|T_{\rm nf}(W(\varepsilon))-\varepsilon b\|_s
 \le C_B\big(\|d_0\|_{s+U}+\varepsilon^{N-2}\big).
\end{aligned}
\]
The first term includes cancellation of two high modes producing a low output within one polynomial. The second uses correction through degree \(N-3\), independently of how \(c\) was selected.

Taking \(a^*=\Pi_{\le K}c\) therefore gives \eqref{bounds:freeze}, even controlling the initial leading mode error at regularity \(s\).

In the evolution argument of Sections~\ref{polynomial:actual}--\ref{polynomial:fixed} use \(\Pi_{\le K}c\) throughout as the direction. Truncating it again leaves it unchanged and the frozen matrix is exactly the one used in the finite test on \(c\). There is no need to restore the leading tail in \(H^s\). At the lower regularity \(H^{s/2}\) used for the leading phases we may estimate \(\varepsilon\|\Pi_{>K}c\|_{s/2}\le 2B\varepsilon K^{-s/2}
\lesssim\varepsilon^{N+1}\).
\end{proof}

The gain \(F^{-(D+7/4-U)}\) is uniform on the entire tail ball.
Strong approximation of the flow is only needed for each fixed
datum, as explained in Appendix~\ref{centers:limits}.
\subsection{Adjustments at a prescribed amplitude}\label{centers:tune}

\begin{lemma}\label{test:deriv}
Take \(J_\ell\ge0,\ \sum_\ell\ell^D J_\ell\le C_B\) supported on \(S\). In \(\Delta_{ij}\) set \(I^0=\varepsilon^2 J\) and denote by \(R_{ij}\) the contribution of pure action terms of degree at least six to the frequency sum. Then for the leading mode \(\kappa\in\{k_i,k_j\}\) at either endpoint,
\[
 |R_{ij}|+|\partial_{J_\kappa}R_{ij}|\le C\varepsilon^4 h^D .
\]
For \(h\le M(M+1)K\) this derivative is at most half the quartic column slope, with amplitude threshold uniform in endpoints, leading spectra and actions up to twice their original values.
\end{lemma}
\begin{proof}
A pure action monomial of degree \(2q\) contains \(q\) actions. First differentiate in some \(I_d\) with \(d=i,j,k_i,k_j\). There are at most \(q\) choices, and each of the remaining \(q-1\) slots contributes \(\varepsilon^2 J_\ell\). Differentiation in \(J_\kappa\) then offers at most \(q-1\) choices and retains the factor \(\varepsilon^2\) at the selected slot. The prescribed magnitudes are at most \(C_M h\), so at both steps the kernel power is bounded by \(C_M h^D\prod_{\ell\ \mathrm{free}}\ell^D\). Setting \(A=\sum_\ell \ell^D J_\ell\), the combined contribution is at most
\[
 C_M h^D\sum_{q=3}^{N-1}q^2\varepsilon^{2q-2}
       (A^{q-1}+A^{q-2}) .
\]
Count repeated actions by position. This applies even for \(J_\kappa=0\) since we never divide by the action. Coincident endpoint labels give a single partial derivative but retain both positive quartic column contributions. By \eqref{blocks:col} the quartic derivative is at least \(c_M\varepsilon^2 h^3\). The ratio is at most \(C\varepsilon^2 K^D\le C'\varepsilon^{2-2ND/s}\to0\), with \(s>ND\) already fixed by the regularity choice. Truncation only reduces absolute sums.
\end{proof}

\begin{theorem}\label{centers:th}
Fix \(0<\omega\le1/2\) and the preceding parameters. Take
\[
 P_0=R+2D+10,\ t_0=\left\lceil(P_0+4D+20)/\omega\right\rceil .
\]
For every leading spectrum \(S\), every \(a=\Pi_Sa\) with \(\|a\|_{t_0}\le B\) and every sufficiently small positive amplitude, there exists \(\tilde a\) preserving the support and phases of all nonzero coefficients, changing only coefficients with \(k\le K\) and satisfying
\begin{equation}\label{centers:move}
 \|\tilde a\|_{t_0}\le 2B,\ \|\tilde a-a\|_{R+2+U}\le C\varepsilon^{3-\omega},\ \|C_N(\tilde a)-C_N(a)\|_{R+2}\le C\varepsilon^{4-\omega}.
\end{equation}
All initial data in \eqref{centers:cylinder} with \(c=\tilde a\) satisfy
\[
 |t|\le c_0\varepsilon^{-N},\ \mathcal N_R(t)\le C\varepsilon,\ \|\Pi_o v(t)\|_s\le C\varepsilon^{N-2}.
\]
Constants and the amplitude threshold are uniform over the given norm ball and leading spectra. The adjustment uses only the first \(K\) positive Fourier coordinates of the original direction and may depend on amplitude. In particular this does not extend the good amplitude set of Theorem~\ref{polynomial:th} for each original center to the entire interval.
\end{theorem}

\paragraph{Order of choices for constants and finite data.}
Fix \(N,\beta,\omega,B\) and the regularity first. Compute all slope, matrix entry and difference bounds below with normalized actions at most twice their original values. Choose the threshold \(C_1\) separating strong and weak endpoints, then \(A_0\) by the contraction condition and \(\Lambda_0\) by the total bad length. With these constants fixed, reduce the amplitude threshold. Each amplitude then determines its dyadic interval, leading cutoff \(K\), finite grid and physical cutoff \(F\). Each leading label has one grid coordinate shared by all blocks containing it. Finally apply uniform continuation constants at the selected center, independently of the smallest nonzero endpoint amplitude.
\begin{proof}
\emph{Step one. Gaps controlled directly.}
Consider only blocks \(h\) with nonzero endpoints of both signatures. By \eqref{blocks:class} we have \(h\le M(M+1)K\). All other blocks are self-adjoint after splitting off zero-amplitude coordinates. For \(\Pi_{\le K}a\) write \(b_i=|a_{k_i}|\), set to zero beyond \(K\). Allow each nonzero action to range between its original value and twice that value. Write \(x_i\) for the resulting frozen endpoint amplitude, \(b_i\le x_i\le\sqrt2 b_i\), and evaluate all frequencies at the adjusted values. Set \(\Delta_{ij}=d_i^0+d_j^0\) for \(i\) of positive signature and \(j\) of negative signature. Formulas \eqref{blocks:col} and \eqref{blocks:slope} give
\begin{equation}\label{centers:slopes}
 \Delta_{ij}\ge c_M\varepsilon^2 h^3 (x_i^2+x_j^2)-C\varepsilon^4h^D,
\ \partial_{J_\kappa}\Delta_{ij}\ge c_M'\varepsilon^2 h^3
\ (\kappa=k_i\ \text{or}\ k_j).
\end{equation}
Here \(J_\kappa\) is the action of the normalized leading direction.
Apply Lemma~\ref{test:deriv} to \(I^0=\varepsilon^2J\). Since the
active endpoints satisfy \(h\le M(M+1)K\), the relative derivative
error is \(O_M(\varepsilon^2 K^D)=o(1)\) throughout the prescribed
range. No division by \(x_i^2+x_j^2\) is needed. For coincident
labels the two terms in \eqref{blocks:col} add in a single variable.

Initially place all labels satisfying \(0<|a_k|\le C_1\varepsilon k^{D/2}\) and \(k\in S,\ k\le K\) in \(W\). Call the corresponding endpoints weak and all other nonzero endpoints strong. Choose \(C_1\) sufficiently large. By \(k_i,k_j\asymp_M h\) and \eqref{centers:slopes}, one strong endpoint suffices for the uniform bound
\begin{equation}\label{centers:strong}
 \Delta_{ij}\ge c\varepsilon^2 h^3(x_i^2+x_j^2).
\end{equation}
At a weak endpoint we have both \(x_i\lesssim\varepsilon h^{D/2}\) and \(x_i\lesssim h^{-t_0}\). Raising the first bound to power \(1-\omega\) and the second to power \(\omega\) and multiplying gives
\[
 x_i\le C\varepsilon^{1-\omega} h^{-P_0-3D-10}.
\]
This interpolation provides amplitude smallness and frequency decay simultaneously.

\emph{Step two. A common choice of coefficients for weak pairs.}
Fix \(A_0\ge1\) as required by the contraction estimate in the next step. For each pair of weak endpoints require
\begin{equation}\label{centers:gap}
 |\Delta_{ij}|\ge A_0\varepsilon^{4-\omega}
                         h^{-P_0}(x_i^2+x_j^2).
\end{equation}
Only for \(k\in W\) set
\[
 \tilde a_k=a_k\sqrt{1+\Lambda_0\varepsilon^{2-\omega}k^{-P_0} u_k},
\ 0\le u_k\le1,
\]
and leave all other coordinates unchanged. After fixing \(\Lambda_0\), decrease the amplitude so the radicand is at most two. Equip the finite-dimensional parameter cube with normalized Lebesgue measure. For a fixed pair let \(\kappa\) be the label of the larger original amplitude among \(b_i,b_j\). Fix all parameters except \(u_\kappa\). Failure of \eqref{centers:gap} implies
\[
 |\Delta_{ij}|<4 A_0\varepsilon^{4-\omega}h^{-P_0}|a_\kappa|^2 .
\]
By \eqref{centers:slopes} and \(\kappa\le h\) the derivative in \(u_\kappa\) is at least \(c_M'\Lambda_0\varepsilon^{4-\omega} h^{3-P_0}|a_\kappa|^2\). The bad volume for this pair is thus at most \(C_M A_0\Lambda_0^{-1}h^{-3}\). There are at most \(4M^2\) pairs per \(h\). Choose \(\Lambda_0\) large enough to make the sum below \(1/2\). The estimate holds also for the enlarged closed bad strips. Choose one integration coordinate per pair. Even when pairs share a coordinate, each section bound is uniform in the remaining parameters. The union bound requires no independence.

Now choose from a finite grid. There are at most \(L_0=4M^3(M+1)K\) tested pairs. Put \(Q=8L_0\) and restrict each \(u_k\) to \(0,1/Q,\ldots,(Q-1)/Q\). For fixed remaining grid coordinates, strict monotonicity makes the section of the enlarged closed bad strip an interval or the empty set. The bad proportion is thus at most the length bound plus \(2/Q\). Averaging over the other coordinates and summing gives total bad proportion below \(1/2+2L_0/Q<1\). Choose the first strictly admissible parameter tuple in a fixed lexicographic order. If \(W\) is empty make no adjustment. The grid has \(Q^{|W|}\) points. We use exact real comparisons and make no claim on bit complexity.

\emph{Step three. Sufficiency of the smaller gaps.}
Continue with the frozen matrix, omitting zero-amplitude coordinates. Set
\[
 r=\varepsilon^{1-\omega},\ r_{ji}=\begin{cases}1&\text{both weak},\\r&\text{at least one strong},\end{cases}
\ \|T\|_\#=\max_{j,i}\frac{|T_{ji}|}{w_{ji}r_{ji}},
\ w_{ji}=\frac{x_jx_i}{x_j^2+x_i^2}.
\]
Set \(Z_h=h^{-P_0-2D-10}\). In \eqref{blocks:mon} extract
\(x_i x_j\) from two prescribed slots, even if \(k_i=k_j\).
The remaining \(u_i+u_j-2\ge1\) prescribed factors supply one
bound \(C h^{-t_0}\), improved by the interpolation bound above for two
weak endpoints. Estimating the kernel and summing neutral pairs
as in \eqref{blocks:Bsize} gives
\[
 |(B_\pm)_{ij}|\le C\varepsilon^3 Z_h x_i x_j,\ |G_{ij}|\le C\varepsilon^5 Z_h x_i x_j .
\]
For two weak endpoints the right-hand side gains another factor \(r\). A zero endpoint amplitude therefore decouples its row and column in the frozen coupling. Its variation is still included in \eqref{polynomial:diff}.

For \(\|T\|_\#,\|T'\|_\#\le1\) write \(\mathscr B(T)=B_-T+TB_++TGT\). Applying \(w_{j\ell}x_\ell\le x_j\) and \(x_\ell w_{\ell i}\le x_i\) termwise gives
\[
 |(\mathscr B(T)-\mathscr B(T'))_{ji}|
 \le C\varepsilon^3 Z_h x_jx_i \|T-T'\|_\#
 \begin{cases}r&\text{both weak},\\1&\text{otherwise}.\end{cases}
\]
For the first line consider \(B_-T\). A weak intermediate endpoint gives an extra \(r\) from \(B_-\), a strong one an extra \(r\) from the weight of \(T\). The same holds for \(TB_+\). In \(TGT\), two weak intermediate endpoints give an extra \(r\) from \(G\). Otherwise the adjacent \(T\) supplies it. Replacing either \(T\) by a difference leaves the argument intact.

Define \(\mathcal F\) by dividing the right-hand side of \eqref{blocks:ric} by \(\Delta_{ij}\). After further division in each row by \(w_{ji}r_{ji}\), formulas \eqref{centers:strong} and \eqref{centers:gap} yield the following bounds with common constants suppressed.
\[
\begin{array}{c|cc}
 &\text{Value at zero}&\text{Lipschitz constant}\\\hline
 \text{Both weak}& A_0^{-1}\varepsilon^2 Z_h h^{P_0}
              & A_0^{-1} Z_h h^{P_0}\\
 \text{Strong endpoint}&\varepsilon^{2+\omega} Z_h h^{-3}
              &\varepsilon^\omega Z_h h^{-3}
\end{array}
\]
Fix \(A_0\) and then \(\Lambda_0\), and finally shrink the amplitude so both columns are bounded by \(1/4\). Constants use only the doubled action bound. Since \(Z_h h^{-3}\le Z_h h^{P_0}=h^{-2D-10}\), the same choices work for all \(h\). The contraction fixed point satisfies \(\|T\|\le C_M\|T\|_\#\le C\varepsilon^2 h^{-2D-10}\). The proof of Lemma~\ref{blocks:metric} gives a positive definite form satisfying
\[
 (L_h^0)^*P_h=P_h L_h^0,\ \tfrac12 I\le P_h\le2I,\ \|P_h-I\|\le C\varepsilon^2 h^{-2D-10}.
\]
No eigenvalue gap within a block of like signature is required.

\emph{Step four. Return to the full equation.}
Lemma~\ref{centers:tail} gives the initial strong bound and weak error. Freeze at \(\Pi_{\le K}\tilde a\). The real diagonal error \(D'_h\) in \eqref{polynomial:diff} satisfies
\[
 \|[P_h,J_hD'_h]\|
 \le2\|P_h-I\|\,\|D'_h\|
 \le C\varepsilon^{N+1}h^{-D-10} .
\] The off-diagonal error remains \(O(\varepsilon^N)\). Both hypotheses of Proposition~\ref{substitutions:joint} therefore hold, giving the stated lifespan. Finally, for \(k\in W\),
\[
 |\tilde a_k-a_k|\le\Lambda_0\varepsilon^{2-\omega}k^{-P_0}|a_k|
 \le C\varepsilon^{3-\omega}k^{-P_0+D/2}.
\]
After multiplication by \(k^{R+2+U}\) the frequency power is \(U-3D/2-8<-1\). Take square sums termwise and use Lipschitz continuity of \(S_{\rm nf}^{[N-3]}\) on bounded balls from \(H^{R+2+U}\to H^{R+2}\) to obtain \eqref{centers:move}.
\end{proof}

\begin{proof}[Proof of Theorem~B]
Apply Theorem~\ref{centers:th} with \(p_\varepsilon=C_N(\tilde a)\). To compare with the full prescribed direction use the stronger assumption \(\|a\|_{t_0}\le B\) here. Since \(t_0-(R+2+U)\ge s\),
\[
 \|\Pi_{>K}a\|_{R+2+U}\le B K^{-s}\le B E^{2N}.
\]
Using \(\varepsilon E^{2N}\le 2^{2N}\varepsilon^{2N+1}\) and applying the same polynomial estimate as in \eqref{centers:move} gives \(\|C_N(a)-S_{\rm nf}^{[N-3]}(\varepsilon a)\|_{R+2}
\le C\varepsilon^{2N+1}\). The triangle inequality proves the center comparison.
The reference curve includes the corrections of degrees \(2,\ldots,N-3\).
For \(N=5\) the displacement is \(o(\varepsilon^3)\). For \(N\ge6\)
its bound is too large to recenter the prefix ball on this curve.
We freeze at \(b=\Pi_{\le K}\tilde a\) throughout. By
Lemma~\ref{centers:tail}, both \(\|w(0)-p_\varepsilon\|_{s+U}\)
and \(\|v(0)-\varepsilon b\|_s\) are \(O(\varepsilon^{N-2})\).
The latter estimate enters \eqref{bounds:freeze}.
Since \(\Pi_{>F}p_\varepsilon=0\), the cylinder
\eqref{centers:cylinder} contains the closed \(H^{r_p}_0\) ball of
radius \(B\varepsilon^{N-2}\) about \(p_\varepsilon\).

\end{proof}

\section{Testing given data and allowing distinct squarefree parts}\label{test:screen}
We now allow square factors in the leading modes, keeping their
squarefree parts distinct. The additional couplings occur in independent
two-dimensional blocks with half-integer multipliers. As the
\hyperref[centers:apart]{two angles in the introduction} show, this
extension still permits arbitrarily small scaled divisors. The block structure
gives a test for data supplied in physical coordinates. Only finitely
many coefficients and an a priori norm bound are needed.

\subsection{A test using finitely many coefficients}
Take \(N\ge5,\ \beta>0\), the parameters of
\eqref{centers:budget} and the cutoffs \(F,K\). Assume also
\(s>4N(2D+2N+8)\). Let \(S\subset[1,K]\cap\mathbb Z\) be a leading
spectrum on which the squarefree part \(\operatorname{sf}\) is injective.
Take \(b\) supported on \(S\) and set \(I^0=\varepsilon^2|b|^2\).
If a mode \(k_j\in S\) has the same squarefree part as \(|j|\), it is
unique, and we set \(u_j=\sqrt{|j|/k_j}\). The following two frequency
lists depend only on \(S\) and \(M=2N-2\).
\begin{enumerate}
 \item For each \(k\in S\) list \(j=\delta u^2 k\) as in \eqref{blocks:class} with integer \(1\le u\le M\), omitting \(j=k\). Test every pair of opposite signatures in the block with common \(h=|j-uk|\).
 \item For each \(k\in S\) with \(4\mid k\) list also the two-dimensional blocks
 \[
 i=(\vartheta+1)^2k,\ j=-\vartheta^2k,\ h=\vartheta(\vartheta+1)k,\ \vartheta\in\tfrac12+\mathbb Z_{\ge0},\ 2\vartheta+1\le M .
 \]
 These blocks are independent even when \(h\) agrees. Both endpoints have leading mode \(k\), with root multipliers \(\vartheta+1,\vartheta\), respectively.
\end{enumerate}
Write any opposite-signature pair as \(i=u^2 k,\ j=-\vartheta^2 r\) and set \(x_i=|b_k|,\ x_j=|b_r|\). Using the action polynomials of Section~\ref{polynomial:sec} compute
\[
 \Delta_{ij}=\Omega_i(I^0)+\Omega_j(I^0)-u\Omega_k(I^0)-\vartheta\Omega_r(I^0).
\]
Use the following common sufficient condition for both block types,
\begin{equation}\label{test:gap}
 |\Delta_{ij}|> A_1\varepsilon^4 h^{2D+2}(x_i^2+x_j^2)
\ (x_i x_j>0).
\end{equation}

\begin{theorem}\label{test:test}
Given \(B_1\ge1\), choose \(A_1,c,C,\varepsilon_0>0\) according to the parameters above. For \(0<\varepsilon\le\varepsilon_0\) suppose \(\|w(0)\|_{r_p}<B_1\varepsilon\). Using only \(w_F=\Pi_{\le F}w(0)\) form \(v_F=T_{\rm nf}^{[M-1]}(w_F)\). If some \(S,b\) as above satisfy \eqref{test:gap} and
\begin{equation}\label{test:testdata}
 \|b\|_s<B_1,\ \|v_F-\varepsilon b\|_s<B_1\varepsilon^{N-2},
\end{equation}
then the solution for these data satisfies
\[
 |t|\le c\varepsilon^{-N},\ \mathcal N_R(t)\le C\varepsilon,\ \|\Pi_{S^c}v(t)\|_s\le C\varepsilon^{N-2}.
\]
The set of data passing the test is open in the prescribed norm ball. Constants are independent of the choice of admissible pair \((S,b)\). One may try \(b=\varepsilon^{-1}\Pi_Sv_F\) directly or allow other \(b\) satisfying \eqref{test:testdata}. The test leaves the prescribed initial data unchanged.
\end{theorem}

In testing \eqref{test:testdata} the cutoff \(F\) acts only on the physical input. The substitution through degree \(M-1\) on \(w_F\) has output supported in \(|j|\le(M-1)F\) because output frequencies are signed sums of inputs. Compute internal frequencies as the corresponding partial sums and retain the full \(v_F\) in the norm, without projecting back onto \(|j|\le F\). Hence at fixed amplitude and a priori bound all admissible high-frequency extensions of the same initial segment admit the same pair.

For fixed \(S,b\) the test involves finitely many operations.
To decide whether such a pair exists, enumerate the possible \(S\).
For each set, take the real and imaginary parts of \(b\) as unknowns
and write the squared norms and gaps as polynomial inequalities.
Treat zero endpoints separately or omit them from \(S\).
This criterion for exact real inputs gives no complexity bound for
floating-point decisions. Each fixed pair defines an open set by strict
inequalities between continuous functions. Their union is open.

\subsection{Resonances with two exterior slots}
\begin{lemma}\label{test:half}
For this leading spectrum the two frequency lists cover all exact nonaction terms with two exterior slots and nonzero coefficient. Integer blocks satisfy Lemma~\ref{blocks:graph}. Up to conjugation the opposite-signature terms in a two-dimensional block have the form
\[
 \bar v_i\bar v_j\,v_k^{2\vartheta+1}
       \prod_{\lambda=1}^{p}|v_{\ell_\lambda}|^2,\ p\ge1 .
\]
The lowest possible degree is six.
\end{lemma}
\begin{proof}
Balance signed roots separately for each label. Distinct leading labels force every term without exterior slots to consist of actions. For a sole exterior slot sharing the label of a leading mode \(k\), the ratio \(u\) of its positive root to \(\sqrt k\) must be integral. Momentum then gives \(\delta u^2=u\), impossible outside the leading spectrum. With two exterior slots, if one label is absent from the leading spectrum, only the other exterior slot can balance it, with equal magnitude and opposite time sign. All leading slots already balance, so momentum forces the exterior slots to form a conjugate pair of one variable.

For distinct labels both represented in the leading spectrum, separate root balances force integer multipliers, giving \eqref{blocks:mon}. For equal labels with common leading mode \(k\) write the exterior modes as \(\delta_1 a^2 k,\delta_2 b^2 k\) with rational \(a,b>0\). Set \(f_\delta(x)=\delta x^2-x\). Subtracting the leading root balance multiplied by \(k\) from total momentum gives two cases according to the relative time signs,
\[
\begin{array}{c|c|c}
 \text{Time signs}&\text{Root condition}&\text{Deficit condition}\\\hline
 \text{opposite}&a-b\in\mathbb Z&f_{\delta_1}(a)=f_{\delta_2}(b)\\
 \text{like}&a+b\in\mathbb Z&f_{\delta_1}(a)+f_{\delta_2}(b)=0 .
\end{array}
\]
In the first row take \(a\ge b\) by relabeling. If \(a>b\) then
\(a\ge b+1\) and \(|f_{\delta_1}(a)|\ge a(a-1)\ge b(b+1)
\ge |f_{\delta_2}(b)|\). Equality throughout requires opposite
directions, with opposite nonzero deficits. Thus \(a=b\), and equality
of the deficits gives the same physical mode.

In the second row two negative directions are impossible. Two positive
directions give \(m^2\le2m\) for \(m=a+b\), since \(a^2+b^2=m\).
Then \(m=1\) forces \(ab=0\) and \(m=2\) forces \(a=b=1\).
For opposite directions take the first positive. We obtain
\((a+b)(a-b-1)=0\). Thus \(a=b+1\), and \(2b+1\) leading slots
are required. Apart from the integer case, \(b\) is a half-integer
and \(4\mid k\). Conversely this divisibility makes both modes integral.
The partner is unique and a different leading label would require an
integer multiplier. With no neutral pair the only negative incoming
momentum is \(-i\), excluded by Lemma~\ref{normal:oneside}.
The degree is therefore \(2+(2b+1)+2p\ge6\).
\end{proof}

Pairs of either type satisfy \(h=u(u-1)k=\vartheta(\vartheta+1)r\). Although \(i\) may contain a square factor, only \(i\notin S\) is needed, so \eqref{blocks:col} still holds. For \(\vartheta\ge1\) the original proof applies termwise. The only new case is \(\vartheta=1/2,\ u=3/2,\ k=r\). Put \(x=m(i),y=m(|j|),z=m(k)\) with \(m(t)=\min(t,\ell)\). Since \(x\ge z\ge y\), the first three terms of the column formula sum to
\[
 (h+uk)(x-z)+(h-\vartheta k)(z-y)\ge0,\ h-\vartheta k=k/4 .
\]
The two diagonal contributions together still give the lower bound in \eqref{blocks:slope}.
\paragraph{Comparison constants for block weights.}
For integer blocks the comparison following \eqref{blocks:class} gives \(h/2\le |j|\le2h\). In half-integer blocks \(4\mid k\), so \(h=\vartheta(\vartheta+1)k\) is a positive integer. Direct division gives
\[
 \frac{|i|}{h}=\frac{\vartheta+1}{\vartheta},\ \frac{|j|}{h}=\frac{\vartheta}{\vartheta+1},\ \frac{h}{M(M+1)}\le k=\frac{h}{\vartheta(\vartheta+1)}\le\frac{4h}{3}.
\]
Thus every exterior slot \(\ell\) in either block type satisfies \(h/3\le|\ell|\le3h\). The uniform constant three is sharp. For \(k=4,\ \vartheta=1/2\) we have \((i,j,h)=(9,-1,3)\) with equality at opposite ends. The integer-block upper bound \(k\le h/2\) also fails here. Each half-integer \(\vartheta\) and \(h\) determine at most one \(k\), so the number of tested pairs for fixed \(h\) still has a bound depending only on \(M\).

\keepheading
\subsection{Uniform positive definite forms and the original equation}
\paragraph{Initial errors and rotation.}
By \eqref{centers:budget} and the state kernel estimates in Theorem~\ref{normal:main},
\[
 \|v(0)-v_F\|_s\le C\|w(0)-w_F\|_{s+U}
 \le C B_1\varepsilon F^{-(D+7/4-U)}
 =o(\varepsilon^{N-2}).
\]
The graph data estimate gives \(\|g(0)\|_R\lesssim\varepsilon\). Thus freezing at \(b\) gives a weak initial error of \(O_s(\varepsilon^{N-2})\).

One can quantify the dependence on the unobserved input even on the observed modes. Put \(\sigma=\beta(D+7/4-U)-(N-3)>0\). Let \(w,\tilde w\) agree through frequency \(F\), both with \(H^{r_p}\) norm at most \(B_1\varepsilon\). Writing \(T=T_{\rm nf}^{[M-1]}\), we have
\[
 \|T(w)-T(\tilde w)\|_s\le C\varepsilon^{N-2+\sigma},\ \|\Pi_{\le F}(T(w)-T(\tilde w))\|_s\le C\varepsilon^{N-1+\sigma}.
\]
Indeed \(\|w-\tilde w\|_{s+U}\le2B_1\varepsilon F^{-(D+7/4-U)}\). The linear difference vanishes after projection. Telescoping each nonlinear term in \eqref{normal:tame} gives one difference and at least one further input of size \(O(\varepsilon)\) in \(H^{s+U}\). This includes tuples in which two large frequencies nearly cancel and the output lies below \(K\).

This is precisely \eqref{bounds:freeze} with \(a^*=b\). We construct the positive definite form directly from \eqref{test:gap} without needing to infer \eqref{blocks:gap}.

Give blocks distinct indices \(\mathfrak b\) and weights \(h(\mathfrak b)^{2s}\). Below we suppress the extra index and use \(P_h\) for the current block only. Integer blocks use \eqref{blocks:rotate}. For half-integer blocks use phases \((\vartheta+1)\theta_k,\vartheta\theta_k\), whose sum is \((2\vartheta+1)\theta_k\). Here \(\theta_k\) is a real time integral and no fractional power of a complex number occurs. Factoring out the two endpoint amplitudes gives the following frozen coupling bounds,
\[
 |(B_\pm)_{ij}|\le C\varepsilon^3 h^D x_i x_j,\ |G_{ij}|\le C\varepsilon^4 h^D x_i x_j.
\]
Integer blocks use \eqref{blocks:mon}. Half-integer blocks have only the second term. Sum neutral pairs with \(\sum\ell^D |b_\ell|^2\). The smallest half-integer block has only two prescribed leading factors, so no decay from a third is assumed.

\paragraph{Integer blocks.}
Split off zero-amplitude coordinates and set \(x_i=|b_{k_i}|\). In this paragraph call an endpoint weak if \(x_i\le C_1\varepsilon k_i^{D/2}\). The proof of Lemma~\ref{test:deriv} uses only comparability of the actual leading magnitudes \(k,r\) to \(h\) and positivity of the column. Thus \eqref{centers:slopes} still holds, and for fixed sufficiently large \(C_1\) each row with a strong endpoint satisfies \eqref{centers:strong}. A row here means one ordered pair \((j,i)\) in equation \eqref{blocks:ric}. By \eqref{blocks:mon}, extracting \(x_i x_j\) leaves another prescribed leading factor. Use \(C h^{-s}\) generally or \(C\varepsilon h^{D/2}\) for two weak endpoints. Dividing \(|(B_\pm)_{ij}|\) by \(x_i x_j\) therefore gives the general bound \(C\varepsilon^3 h^{D-s}\) and, for two weak endpoints, also \(C\varepsilon^4 h^{3D/2}\). For \(|G_{ij}|\) both bounds gain a further factor \(\varepsilon^2\).

Use \(\|\cdot\|_\#\) of Section~\ref{centers:tune} with
\(r=L_1\varepsilon\le1\). On its unit ball the same product estimate
for \(\mathscr B(T)=B_-T+TB_++TGT\), after division of the entrywise
difference by \(x_i x_j\|T-T'\|_\#\), gives \(C\varepsilon^3h^{D-s}\).
For weak endpoints each product either uses a coupling between weak
indices or has a strong intermediate index adjacent to \(T,T'\) or
\(T-T'\), gaining \(L_1\varepsilon\) in the latter case. Thus the bound
there is \(C(1+L_1)\varepsilon^4h^{3D/2}\). Multiplication by
\((x_i^2+x_j^2)/(|\Delta_{ij}|r_{ji})\) gives
\[
\begin{array}{c|cc}
 &\operatorname{Lip}_\#(\mathcal F)\text{\ row bound}&
       \|\mathcal F(0)\|_\#\text{\ row bound}\\\hline
 \text{Strong endpoint}& C L_1^{-1} h^{D-s-3}&C L_1^{-1}\varepsilon^2h^{D-s-3}\\
 \text{Both weak}& C(1+L_1) A_1^{-1}h^{-D/2-2}&
                     C A_1^{-1}\varepsilon^2 h^{-D/2-2}
\end{array}
\]
First choose \(L_1\) large enough to make both bounds on strong-endpoint rows below \(1/4\), then \(A_1\) large enough for the same on weak pairs, and finally decrease the amplitude. Contraction gives \(\|T\|\le C\varepsilon^2\), hence by Lemma~\ref{blocks:metric} we have \(\|P_h-I\|\le C\varepsilon^2\). Using \(h\le C_M K\) and the first bound in \eqref{polynomial:diff},
\[
 \|[P_h,J_hD_h']\|\lesssim \varepsilon^{N+1}h^D
 \lesssim \varepsilon^N(\varepsilon K^D)\lesssim\varepsilon^N .
\]
Here \(\varepsilon K^{2D}=o(1)\) suffices. Half-integer blocks may have only two prescribed leading factors, requiring direct control of the sum of the two endpoint frequency variations.

\begin{lemma}\label{substitutions:pair}
For a half-integer block of Lemma~\ref{test:half} assume \eqref{test:gap}, \eqref{bounds:freeze} and the bootstrap bound \eqref{polynomial:boot}. Under the rotation above there is a time-independent \(P_h\) such that
\[
 \tfrac12 I\le P_h\le2 I,\ (L^0)^*P_h=P_h L^0,\ \|[P_h,J_hD_h']\|\le C\varepsilon^N .
\]
Constants depend neither on a lower bound for nonzero endpoint amplitudes nor on the number of blocks sharing the leading mode.
\end{lemma}
\begin{proof}
A half-integer block has no edge of like signature. If the endpoint amplitude vanishes, take the identity. Otherwise write \(G=G_{ij}\) and \(\Delta=\Delta_{ij}=d_i^0+d_j^0\). Take directly
\[
 L^0=\begin{pmatrix}d_i^0&G\\-\bar G&-d_j^0\end{pmatrix},
\ P_h=\begin{pmatrix}1&q_{\mathfrak b}\\\bar q_{\mathfrak b}&1\end{pmatrix},
\ q_{\mathfrak b}=2G/\Delta .
\]
The diagonal entries of \(P_h L^0\) are real and the off-diagonal entries are conjugate precisely because \(q_{\mathfrak b}(d_i^0+d_j^0)=2G\). By \eqref{test:gap} we have \(|q_{\mathfrak b}|\le C A_1^{-1} h^{-D-2}\le1/2\). This proves uniform smallness. To gain an additional factor of \(\varepsilon\) put
\[
 d_\ell'=d_\ell(t)+\Psi_\ell-d_\ell^0,\ \|[P_h,J_h\operatorname{diag}(d_i',d_j')]\|
       =|q_{\mathfrak b}|\,|d_i'+d_j'| .
\]
For a half-integer block the column of the quartic shift in the sum of the two diagonal entries is
\[
\pi c_\ell={}\ell\big[i\min(i,\ell)-|j|\min(|j|,\ell)
                  -(2\vartheta+1)k\min(k,\ell)\big]
 +\tfrac12(2\vartheta+1)k^3\mathbf1_{\ell=k},\ \ell\in S .
\]
Indeed the two leading terms have multipliers \(\vartheta+1,\vartheta\). The positive exterior index \(i\) differs from \(k\) and has the same squarefree part, so \(i\notin S\).
Exact cancellation is possible. Take \(S=\{1,8\}\), \(k=8,\ \vartheta=1/2\), so \((i,j,h)=(18,-2,6)\). In the column \(\ell=1\), the two contributions multiplied by \(\pi\) are \(18-12=6\) and \(-2-4=-6\). Thus \(c_1=0\) even though each individual column is nonzero. In the other column \(\pi c_8=18\cdot8^2-2\cdot8\cdot2-2(8^3/2)=608\). For fixed \(b_1\ne0\), taking absolute values before adding the two shifts retains \(12|b_1|^2/\pi\) from column one, while the combined quartic coefficient \(608|b_8|^2/\pi\) tends to zero as \(b_8\to0\).

Let \(p_0=p_{ij}(0)\) be the quartic term in \eqref{blocks:slope}. If \(p_0\ge C_2\varepsilon^2 h^D\), the higher-order bound gives \(|\Delta|\ge\varepsilon^2p_0/2\) for sufficiently large \(C_2\). By \(|G|\le C\varepsilon^4h^D x_i x_j\) and \(p_0\ge c_M h^3(x_i^2+x_j^2)\),
\[
 |q_{\mathfrak b}|\le C\varepsilon^2 h^{D-3}
      \frac{x_ix_j}{x_i^2+x_j^2}\le C\varepsilon^2 h^{D-3}.
\]
Multiplying by \(C\varepsilon^{N-1} h^D\) and using \(h\le C_M K\) for active endpoints gives
\[
 C\varepsilon^{N+1} h^{2D-3}
 \le C_M'\varepsilon^N h^{-2}\big(\varepsilon K^{2D-1}\big)
 \lesssim \varepsilon^N h^{-2}.
\]
The parenthesized quantity tends to zero with amplitude.

It remains to consider \(p_0<C_2\varepsilon^2 h^D\). Write \(p_0=\sum_{\ell\in S}c_\ell |b_\ell|^2\), where \(c_\ell\) is the quartic column of the frequency sum. The positive slope calculation above gives \(0\le c_\ell\le C h^D\ell^D\). Set \(e=A-\varepsilon b\). By the leading mode bound in Lemma~\ref{polynomial:out}, \(\sum_{\ell\in S}c_\ell|e_\ell|^2\lesssim h^D\varepsilon^{2N-4}\). Hence
\[
 \sum_{\ell\in S}c_\ell\big|I_\ell-I_\ell^0\big|\le 2\varepsilon\sqrt{p_0}\Big(\sum_{\ell\in S}c_\ell|e_\ell|^2\Big)^{1/2}
       +\sum_{\ell\in S}c_\ell |e_\ell|^2
 \lesssim h^D\varepsilon^N .
\]
Exterior columns need no sign restriction. Summing absolute values gives \(C h^D\varepsilon^{2N-4}\). In differences of pure action shifts from degree six on, at least one action remains besides the difference in \eqref{polynomial:action}, giving \(O(h^D\varepsilon^{N+1})\). The two \(\Psi\) terms together are at most \(C h^D\varepsilon^{2N-3}\). Thus \(|q_{\mathfrak b}|\,|d_i'+d_j'|\le C\varepsilon^N h^{-2}\). Combining the frequencies before taking absolute values is essential since individual frequency columns may be negative.

\end{proof}
\begin{proof}[Proof of Theorem~\ref{test:test}]
The initial estimates at the start of this subsection give \eqref{bounds:freeze} for \(a^*=b\). On a closed interval satisfying \eqref{polynomial:boot} use the invariant graph form above on integer blocks and the two-dimensional form of Lemma~\ref{substitutions:pair} on half-integer blocks. Use \(\mathcal Q\) from Section~\ref{polynomial:fixed} with \(\tfrac12 I\le P_{\mathfrak b}\le2I\) for every block, counting equal deficits separately. The root label and multiplier of each exterior coordinate determine at most one block. For unassigned slots keep the original weight. Rotation and conjugation preserve magnitudes, so
\[
 \tfrac12\,3^{-2s}\|\Pi_{S^c}v\|_s^2\le\mathcal Q\le 2\cdot3^{2s}\|\Pi_{S^c}v\|_s^2,\ \sum_{\mathfrak b} h(\mathfrak b)^{2s}\|r'_{\mathfrak b}\|_2^2\le 3^{2s}\|r\|_s^2 .
\]
The norm within each block is Euclidean. Neither bound has a block count factor, so \(c_s,C_s\) in Proposition~\ref{substitutions:joint} can be fixed before \(B_g,B_o\). Lemma~\ref{polynomial:out} uses only independence of the leading roots, absence of terms with one exterior slot and the quadratic threshold for exact resonances. Lemmas~\ref{test:half} and~\ref{bounds:slots} preserve these facts.

For the off-diagonal difference in \eqref{polynomial:diff} we need only one leading factor of frequency comparable to \(h\) left after replacing a factor. Half-integer blocks have at least two such factors and degree at least six. Each difference term has one replacement of size \(O_{s/2}(\varepsilon^{N-2})\) and at least three leading factors of size \(O_{s/2}(\varepsilon)\). At least one of the two prescribed leading slots remains unchanged, supplying decay \(h^{-s/2}\). If a neutral pair is replaced as a unit, use \(\sum_\ell|\ell|^D|I_\ell-I_\ell^0|\lesssim\varepsilon^{N-1}\). Both prescribed leading factors then remain, with product bounded by \(C\varepsilon^2 h^{-s/2}\). The off-diagonal difference is therefore at most \(C\varepsilon^{N+1}h^{D-s/2}\) in half-integer blocks. Since \(s/2>D\) and \(h\ge1\), together with the commutator bound \(C\varepsilon^Nh^{-2}\) above this gives at most \(C\varepsilon^N\). After blockwise integration the preceding estimate and Cauchy--Schwarz control the summed remainders. Real diagonal phases outside blocks preserve magnitudes. Thus \eqref{polynomial:q} still holds.

Here \(S\) satisfies the hypotheses of Section~\ref{energy:input} for \eqref{energy:many}, so Proposition~\ref{energy:result} applies directly even with half-integer blocks.

This verifies every assumption of Proposition~\ref{substitutions:joint} and proves the two-sided lifespan. For half-integer blocks only the preceding commutator bound is needed, without assuming \(P_h-I\) uniformly of order \(O(\varepsilon^2)\).
\end{proof}

\keepheading
\subsection{Nonemptiness of the test set and exceptional amplitudes}
\begin{corollary}\label{test:open}
Take any positive leading spectrum, possibly infinite, with distinct squarefree parts. Choose a nonzero direction \(a\) on it with \(\|a\|_{s_{\rm in}}\le B\). Use the physical data about \(C_N(a)\) specified by \eqref{centers:cylinder}. For every sufficiently small \(b_0>0\), removing from \((0,b_0)\) a set of amplitudes of length at most \(C b_0^{1+\vartheta_N}\) leaves amplitudes for which all these data pass Theorem~\ref{test:test}. The bound \(B_1\) may be fixed in advance from the prescribed bounds. For a fixed finitely supported direction all sufficiently small amplitudes pass.
Here the exponent is
\[
 \vartheta_N=\frac{2-(2N/s)(2D+N-4)}{N-3}>\frac{3}{2(N-3)} .
\]
\end{corollary}
\begin{proof}
On \(E/2<\varepsilon\le E\) take \(b=\Pi_{\le K}a\) with nonzero support \(S\). By the initial estimates in Lemma~\ref{centers:tail} and the difference bound between \(v_F\) and \(v(0)\), sufficiently large \(B_1\) ensures \eqref{test:testdata} and the norm bound. Both steps use only polynomial substitution estimates, independently of root labels. The test uses the support of the truncated direction. If the original leading spectrum is larger, its exterior projection only reduces the bounds from \eqref{test:testdata} and Theorem~\ref{test:test}. Choose \(B_1\) before \(A_1\). For each tested pair failing the gap test, the slope lower bound and \(h\le C_M K\) give
\[
 \frac{|p_{ij}(\varepsilon^2)|}{p_{ij}(0)}
  \le C A_1 E^2 h^{2D-1}=:\eta_h .
\]
Put \(m=N-3\). The cutoff \(K\) and the coefficients of every test polynomial are fixed on this dyadic interval. Since \(K\lesssim E^{-2N/s}\) and \(s>4N(2D+2N+8)\), we have \(\sup_{h\le C_M K}\eta_h^{1/m}<1/2\) for small \(E\). The complex root factorization in Section~\ref{polynomial:amp} bounds the bad length per pair by \(C_m E\eta_h^{1/m}\). There are at most \(4M^2+M\) pairs per integer \(h\), using at most \(2M\) vertices in the integer block and at most \(M\) half-integer choices of \(\vartheta\). Keeping the actual upper limit in the sum gives
\[
 C E^{1+2/m}\sum_{1\le h\le C_M K}h^{(2D-1)/m}
 \le C' E^{1+2/m}K^{1+(2D-1)/m}
 \le C'' E^{1+\vartheta_N}.
\]
The strict lower bound on \(\vartheta_N\) follows from the same inequality for \(s\). Sum the geometric series starting with the dyadic interval containing \(b_0\). For finite support the tested pairs eventually stabilize and \(p_{ij}(0)>0\) for each, so no amplitudes need be removed. Each fixed nonzero leading coefficient in the physical data is comparable in magnitude to \(\varepsilon\).
\end{proof}

For example, take \(a=e_4+e_{18}+e_{75}\). The three squarefree
parts are \(1,2,3\). Since the support is finite, the whole
neighborhood in \eqref{centers:cylinder} is admissible at every
sufficiently small amplitude. The mode \(4\) gives the pair
\((9,-1)\), which requires the half-integer blocks above.
This example gives no measure estimate for general small data.

\par\medskip
\subsection{Extended leading spectra at every prescribed amplitude}

\begin{corollary}\label{test:extend}
Theorem~B allows \(S\) to be any positive leading spectrum with distinct squarefree parts. The center error \(C\varepsilon^{4-\omega}\) and both physical perturbation radii remain unchanged.
\end{corollary}
\begin{proof}
Use \(P_0,t_0\) from Section~\ref{centers:tune}. First choose \(B_1\)
uniformly for all directions \(c\) with \(\|c\|_{t_0}\le2B\).
Indeed, the norm estimates in the proof of Lemma~\ref{centers:tail}
use no arithmetic condition on the support. Applied to \(w(0)\) they
give the physical norm bound, and applied to \(w_F\), whose tail is
zero, they give \eqref{test:testdata} with \(b=\Pi_{\le K}c\).
Take \(B_1\) large enough for all these inequalities to be strict, then fix
\(A_1\) by Theorem~\ref{test:test}.

We shall use \(c=\tilde a\) with the same support as \(a\).
Test only \(S'=\operatorname{supp}(\Pi_{\le K}a)\subseteq S\).
If \(S'\) is empty the gap condition is vacuous.
Before making any adjustment set
\(W=\{k\in S':|a_k|\le C_1\varepsilon k^{D/2}\}\).
Choose \(C_1\) so that \eqref{centers:strong} holds for both block types
whenever one label lies outside \(W\), uniformly as each nonzero
action ranges from its original value to twice that value.
This implies \eqref{test:gap} for such pairs since
\(\varepsilon^2 K^{2D}=o(1)\). For \(k\in W\) take
\[
 \tilde a_k=a_k\sqrt{1+\Lambda\varepsilon^2 k^{2D+2}u_k},\ 0\le u_k\le1 .
\]
Keep the remaining coordinates fixed. For fixed \(\Lambda\) the bound
\(\varepsilon^2 K^{2D+2}=o(1)\) keeps all actions in the indicated range
and gives \(\|\tilde a\|_{t_0}\le2B\).
For a pair with both labels in \(W\), let \(\kappa\) be the label
of the larger original amplitude, breaking ties arbitrarily.
Lemma~\ref{test:deriv} and \(\kappa\asymp_M h\) give
\[
 \partial_{u_\kappa}\Delta_{ij}\ge
 c\Lambda\varepsilon^4 h^{2D+5}|a_\kappa|^2 .
\]
Since \(x_i^2+x_j^2\le4|a_\kappa|^2\), failure of \eqref{test:gap}
implies \(|\Delta_{ij}|\le4A_1\varepsilon^4h^{2D+2}|a_\kappa|^2\).
With the other coordinates fixed this closed strip cuts out an interval
of length at most \(C A_1\Lambda^{-1}h^{-3}\), possibly empty.
There are at most \(4M^2+M\) pairs per integer \(h\) and
\(h\le M(M+1)K\). Fix \(\Lambda\) so that the sum of the length
bounds over all \(h\ge1\) and pairs is less than \(1/2\), then
decrease \(\varepsilon_0\) to enforce the action bounds above.
For each \(\varepsilon\) take \(Q=8(4M^2+M)M(M+1)K\) and use the
grid \(u_k\in\{0,1/Q,\ldots,(Q-1)/Q\}\). Each pair adds at most
\(2/Q\) to its length bound. The excluded fraction is therefore
less than \(1/2+1/4\), leaving a strictly admissible point.

For \(k=4\) and \(\vartheta=1/2\), the pair \((9,-1)\) has
\(h=3<k\). Both ends use \(u_4\), so the derivative is the combined
positive column times \(\Lambda\varepsilon^2 4^{2D+2}|a_4|^2\).
The section bounds are uniform in all other parameters, so the
union bound also covers pairs sharing a parameter.

It remains to compare the selected center with the polynomial evaluated
on the full direction. Only \(k\in W\) move, and
\[
 k^{R+2+U}|\tilde a_k-a_k|\lesssim \varepsilon^2 k^{A_0'}|a_k|,
\ A_0'=R+4+U+2D .
\]
On \(W\) we have
\[
 |a_k|\le (C_1\varepsilon k^{D/2})^{1-\omega}(Bk^{-t_0})^\omega,
\ A_0'+(1-\omega)D/2-\omega t_0\le U-7D/2-26<-1 .
\]
Thus square summation gives
\(\|\tilde a-a\|_{R+2+U}\lesssim\varepsilon^{3-\omega}\)
uniformly in \(K\).

Set \(p_\varepsilon=C_N(\tilde a)\). The polynomial Lipschitz
bound in \eqref{centers:move} gives
\[
\begin{aligned}
 &\|p_\varepsilon-S_{\rm nf}^{[N-3]}(\varepsilon a)\|_{R+2}\\
 &\ \le C\varepsilon\big(\|\tilde a-a\|_{R+2+U}+\|\Pi_{>K}a\|_{R+2+U}\big)
 \le C'(\varepsilon^{4-\omega}+\varepsilon^{2N+1})
 \lesssim\varepsilon^{4-\omega}.
\end{aligned}
\]
Here \(t_0-(R+2+U)\ge s\) gives the tail bound
\(BK^{-s}\lesssim\varepsilon^{2N}\).
Theorem~\ref{test:test} now applies with \(b=\Pi_{\le K}\tilde a\)
to every datum in \eqref{centers:cylinder} about \(p_\varepsilon\).
Since \(S'\subseteq S\), the exterior estimate also holds for
\(\Pi_{S^c}v\).
\end{proof}

\par\addvspace{12pt}

\appendix
\tocpart{Appendices}
\section{Resonant coefficients of degrees five and six}\label{resonance:sec}

Both monomials below have zero temporal frequency and zero incoming momentum. We obtain
\begin{equation}\label{resonance:examples}
 [v_1^2v_{16}\bar v_9^2]Z_5=\frac{27}{\pi^{3/2}},\ [v_1^3\bar v_{-9}v_{-6}\bar v_6]Z_6=-\frac{18\sqrt2}{\pi^2}.
\end{equation}
\paragraph{Two negative potential frequencies in each nonlinear term.}
Complexify the real Fourier coordinates of the graph equations, treating positive and negative frequencies independently. Set
\[
 X(\alpha)=\alpha+i u(\alpha),\ \eta(X(\alpha))=u(\alpha),\ \psi(X(\alpha))=f(\alpha)+c .
\]
Take \(u,f\) of mean zero and choose \(c\) to give the physical potential zero mean. Expand formally only in the displacement. The substitution works order by order since periodic total derivatives have zero constant term. We have \(\int\eta\,dx=\int u\,d\alpha=0\) and \(\delta\eta(X)=\delta u/X'\), so \(\int\psi\,\delta\eta\,dx=\int f\,\delta u\,d\alpha\). This defines a translation-equivariant complex symplectic change tangent to the identity. The potential energy reduces to \(\tfrac12\int u^2\,d\alpha\).

Write \(e_b(\alpha)=e^{ib\alpha}/\sqrt{2\pi}\) and \(F(\alpha)=\alpha+2iu(\alpha)\). The original harmonic trace \(e_b(x)e^{|b|\eta(x)}\) evaluated at \(X\) is \(e_b(\alpha)\) for \(b>0\) and \(e_b(F(\alpha))\) for \(b<0\). With \(\Pi_-\) the strictly negative frequency projection define
\[
 E q=q\circ F\ (q=\Pi_-q),\ \mathcal R=E(\Pi_- E)^{-1},\ Q=\mathcal R\Pi_- f .
\]
The inverse is the identity at degree zero and is obtained recursively thereafter. Up to constants the negative and positive harmonic traces are \(Q\) and \(f-Q\), respectively. By the harmonic trace identity preceding \eqref{normal:DN}, they contribute \(iQ'\) and \(-i(f-Q)'\) to \(X'(G(\eta)\psi)\circ X\), respectively. The kinetic energy therefore equals \(i\int f Q'\,d\alpha\). Write \(T_{ab}=[\mathcal R e_{-b}]_a\ (a,b>0)\), where the subscript \(a\) denotes a Fourier coefficient. The transformed Hamiltonian is
\begin{equation}\label{sextic:kin}
 H_2+\sum_{d\ge3} C_d,\ \sum_{d\ge3} C_d=-\sum_{a,b>0}a f_{-a}f_{-b} T_{ab}(u),
\ aT_{ab}=bT_{ba}.
\end{equation}
The last equality follows from \(\int(\mathcal R e_{-a})(\mathcal R e_{-b})'\,d\alpha=0\). After changing variables to \(F\) both factors have strictly negative frequencies only.

Each nonlinear vertex has at least two negative incoming momenta. A bracket joining two vertices removes just one negative momentum, so a term with \(r\) nonlinear vertices has at least \(r+1\) negative momenta. Phase projection, division and brackets with \(H_2\) preserve the count. Apply Section~\ref{normal:identity} to put \eqref{sextic:kin} in normal form and denote the result by \(\widetilde Z_d\). Degrees below refer to the original Hamiltonian and signs of directions refer to incoming momenta independently of time signs.

\paragraph{Return to the real normal form.}
We compare the normal form in these variables with that of Section~\ref{normal:sec}. The connecting transformation is translation-equivariant, complex symplectic and tangent to the identity. Factor it degree by degree into time-one maps of homogeneous Hamiltonians \(R_d\). Indeed, if the first nonidentity term has degree \(d-1\), symplecticity makes its contraction with the constant symplectic form a closed one-form. Radial integration gives a momentum-preserving primitive of degree \(d\). Composing with the inverse generating flow strictly raises the first nonidentity degree. Here as before all operations work termwise at fixed labels using partial momentum sums.

Orient the transformation so the second Hamiltonian is the pullback of the first. Absence of three-wave resonances gives \(R_3=0\). The nonresonant projections at degrees four and five yield \(\{R_d,H_2\}=0\ (d=4,5)\), and the normal forms agree at both degrees. Thus
\[
 \widetilde Z_6-Z_6=\Pi_0\{R_4,Z_4\},\ \widetilde Z_7-Z_7=\Pi_0\big(\{R_4,Z_5\}+\{R_5,Z_4\}\big).
\]
Here \(\Pi_0\) projects onto the resonant monomials. The bracket
with \(Z_4\) multiplies a monomial by its signed quartic frequency
shift up to a constant factor. It cannot change a pure action
coefficient or one without an action pair at degree six.

\paragraph{Direct calculation.}
Apply \eqref{sextic:kin}. Each target has exactly two negative momenta, so vertex counting leaves only a single vertex. Returning to real variables preserves the quintic normal form. The sextic target has no action pair and is unaffected by \(\{R_4,Z_4\}\). Both negative momenta equal \(-b\). The other momenta consist of \(a\) copies of \(1\) and one \(L=2b-a\). Take \((b,a,L)=(9,2,16),(6,3,9)\), respectively. Retaining only \(u_1,u_L\), we enforce \(\Pi_- E q=e_{-b}\) by writing
\[
 q=\sum_{p=0}^a c_p\big(u_1/\sqrt{2\pi}\big)^p e_{-b+p}
             +O(u_1^{a+1}).
\]
Since \(L>b\), the shift involving \(u_L\) has already reached positive frequencies and does not enter the inversion at negative frequencies. Comparing the negative coefficients gives
\[
 c_0=1,\ c_j=-\sum_{p<j}c_p\,\frac{(2(b-p))^{j-p}}{(j-p)!}.
\]
Reading frequency \(b\) in \(E q\) now yields
\[
 (2\pi)^{(a+1)/2}[u_1^a u_L]T_{bb}
    =\sum_{p=0}^a c_p\,\frac{(2(b-p))^{a-p+1}}{(a-p)!}.
\]
\[
 \begin{array}{c|r|r|r}
 b&(c_0,\ldots,c_a)&\text{contributions}&\text{sum}\\\hline
 9&(1,-18,126)&2916-4608+1764&72\\
 6&(1,-12,48,-72)&3456-6000+3072-432&96
 \end{array}
\]
Multiply each sum by \(-b\) and the orthonormalization factor. The complex height multipliers give \(L^{1/4}2^{-(a+1)/2}\) in the two cases. For \(f_{-b}^2\) take two conjugate slots in the first row and multiply by \(-1/(2\sqrt b)\). In the second take one of each sign and multiply by \(1/\sqrt b\). This gives \eqref{resonance:examples}. In particular the two potential slots in the second row are distinct complex variables, so there is no further factor of one half.

\section{Frequency cutoffs and uniform bounds}\label{centers:limits}
\begin{lemma}\label{substitutions:limit}
On a fixed orbit over a closed interval \(J\), let \(E_K=Q_K+C_K\),
with \(|C_K|\le\delta\) and \(Q_K(t)\to Q(t)\). If
\[
 |E_K(t)-E_K(t')|\le b+a|t-t'|+\rho_K(g,J),\ \rho_K(g,J)\to0,
\]
then \(|Q(t)-Q(t')|\le2\delta+b+a|t-t'|\) with the same constants.
\end{lemma}
\begin{proof}
Bound the corrections at both endpoints before taking the limit
with \(g,t,t'\) fixed. No limit of \(C_K\) is needed.
\end{proof}
In Section~\ref{high:limit}, compactness of \(U(\mathcal I)\) gives
\(b_{K_{\rm sm}}\to0\) and the integrated commutator is
\(O(|\mathcal I|\varepsilon b_{K_{\rm sm}}^2)\).
Section~\ref{energy:sum} passes to the limit in the quadratic
weight after integration. Section~\ref{polynomial:fixed} sums
complete blocks to cancel the diagonal terms before taking the
limit. By \eqref{balanced:tame}, the \(H^{r+1}\) norm of the Taylor tail
of \(\mathcal R_{+1}\) from degree \(p_0\) is bounded by \(B\sum_{p\ge p_0}C_0^p p^{r+3}b^{p-1}\)
on \(\|g\|_3\le b,\ \|g\|_r\le B,\ C_0b<1\).

Use the initial map \(\mathscr I_R\) of \eqref{local:initial}.
\begin{proposition}\label{continuation:restart}
Let \(R\ge8\) be an integer and \(0<T<\infty\). Suppose
\(w_m^0\to w^0\) in \(H^{R+7/4}_0\) within the neighborhood of
\eqref{local:initial}. If the full solutions from
\(\mathscr I_R(w_m^0)\) satisfy \(\|g_m(t)\|_R\le b<r_R\) on
\([-T,T]\), the solution from \(\mathscr I_R(w^0)\) exists there,
obeys the same bound and is the limit in \(C([-T,T];H^R_0)\).
\end{proposition}
\begin{proof}
Equation~\eqref{local:initial} gives convergence at zero.
Cover each time direction by successive steps of length at most
\(\tau_R/2\) from Theorem~\ref{balanced:main}. Continuous dependence
gives convergence on each step. Uniqueness identifies the
approximants with \(g_m\), so the limiting endpoint retains the
bound \(b\) required for the next step.
\end{proof}

At fixed \(\varepsilon\), truncation beyond the tested prefix
(\(L^2\) in Theorem~A, \(F\) in Theorems~B and~\ref{test:test})
reduces the tail norm and preserves every admissible pair \((S,b)\) for
\(v_F\). Proposition~\ref{continuation:restart} passes a common
bound \(C\varepsilon<r_R\) to the limit. Each truncated datum
evolves by the full equation.

Uniform tail decay can fail in the data norm even at time zero.
Fix an admissible prefix \(w_{\rm lo}\) through \(F_0\), a permitted
tail size \(B_{\rm tail}\varepsilon>0\) and set
\(w^{(n)}=w_{\rm lo}+B_{\rm tail}\varepsilon n^{-r_p}e_n\)
for \(n>F_0\). For every integer \(m\ge F_0\),
\[
 \sup_{n>F_0}\|\Pi_{>m}w^{(n)}\|_{r_p-\sigma}
 =B_{\rm tail}\varepsilon(m+1)^{-\sigma},\ \sigma\ge0.
\]

\par\phantomsection

\end{document}